\documentclass[twoside]{article}

\usepackage[T1]{fontenc}
\usepackage[utf8]{inputenc}

\usepackage[letterpaper, hmargin=0.9in, top=0.85in, bottom=0.95in,
            headheight=14pt, headsep=18pt]{geometry}

\usepackage{ebgaramond}
\usepackage[scale=0.92]{cabin}
\usepackage[protrusion=true,expansion=true]{microtype}
\usepackage{setspace}

\usepackage{xcolor}
\definecolor{paper}     {HTML}{FAF6EE}
\definecolor{inkdark}   {HTML}{2A2620}
\definecolor{inkbody}   {HTML}{4A4136}
\definecolor{inkmuted}  {HTML}{6E6353}
\definecolor{inkdim}    {HTML}{8E8270}
\definecolor{terracotta}{HTML}{C0643A}
\definecolor{sage}      {HTML}{669966}
\definecolor{pageborder}{HTML}{DDD0B6}
\definecolor{notebg}    {HTML}{EEF4E8}
\definecolor{warnbg}    {HTML}{FBF2E0}

\newcommand{\papertitle}{Propagation of vacua and its generalizations as a Galois-type correspondence}
\usepackage{hyperref}
\hypersetup{
  colorlinks = true,
  linkcolor  = inkdark,
  citecolor  = inkmuted,
  urlcolor   = terracotta,
  pdftitle   = {\papertitle},
  pdfauthor  = {Angela Gibney, Daniel Krashen},
}

\usepackage{titlesec}
\newcommand{\sectionkind}{Section}
\titleformat{\section}[display]
  {\normalfont\sffamily\footnotesize\bfseries\color{inkmuted}}
  {\sectionkind~\thesection}
  {0.5em}
  {\Large\rmfamily\mdseries\color{inkdark}}
\titlespacing*{\section}{0pt}{3ex plus 1ex minus .2ex}{1em}
\titleformat{name=\section,numberless}
  {\normalfont\Large\rmfamily\mdseries\color{inkdark}}
  {}{0pt}{}
\titleformat{\subsection}
  {\normalfont\sffamily\large\color{inkdark}}
  {\thesubsection}{0.5em}{}
\titlespacing*{\subsection}{0pt}{2.5ex plus 1ex minus .2ex}{0.5em}

\usepackage{fancyhdr}

\fancypagestyle{plain}{%
  \fancyhf{}%
  \fancyfoot[C]{\small\color{inkdim}\thepage}%
}

\usepackage{booktabs}
\usepackage{enumitem}
\usepackage{amssymb}
\DeclareSymbolFont{bbx}{U}{bboldx}{m}{n}
\DeclareMathSymbol{\bbDelta}{\mathord}{bbx}{1}
\usepackage{longtable}
\usepackage{url}

\usepackage{amsmath,amsthm,mathtools,mathrsfs,array}
\usepackage{aliascnt}
\usepackage{needspace}
\AddToHook{cmd/section/before}{\Needspace{8\baselineskip}}
\usepackage[nameinlink,noabbrev,capitalise]{cleveref}
\numberwithin{equation}{section}
\theoremstyle{definition}
\newtheorem{definition}{Definition}[subsection]
\theoremstyle{plain}
\newaliascnt{proposition}{definition}
\newtheorem{proposition}[proposition]{Proposition}
\aliascntresetthe{proposition}
\newaliascnt{theorem}{definition}
\newtheorem{theorem}[theorem]{Theorem}
\aliascntresetthe{theorem}
\newaliascnt{lemma}{definition}
\newtheorem{lemma}[lemma]{Lemma}
\aliascntresetthe{lemma}
\newaliascnt{corollary}{definition}
\newtheorem{corollary}[corollary]{Corollary}
\aliascntresetthe{corollary}
\newaliascnt{claim}{definition}

\aliascntresetthe{claim}
\crefname{claim}{Claim}{Claims}
\theoremstyle{remark}
\newaliascnt{remark}{definition}
\newtheorem{remark}[remark]{Remark}
\aliascntresetthe{remark}
\newaliascnt{example}{definition}

\aliascntresetthe{example}
\newaliascnt{question}{definition}

\aliascntresetthe{question}
\newaliascnt{recall}{definition}

\aliascntresetthe{recall}
\newaliascnt{fact}{definition}

\aliascntresetthe{fact}
\crefname{fact}{Fact}{Facts}
\crefname{recall}{Recall}{Recalls}
\crefname{question}{Question}{Questions}
\Crefname{question}{Question}{Questions}
\crefname{definition}{Def.}{Defs.}
\Crefname{definition}{Def.}{Defs.}
\crefname{lemma}{Lem.}{Lems.}
\Crefname{lemma}{Lem.}{Lems.}
\crefname{corollary}{Cor.}{Cors.}
\Crefname{corollary}{Cor.}{Cors.}
\crefname{theorem}{Thm.}{Thms.}
\Crefname{theorem}{Thm.}{Thms.}
\crefname{proposition}{Prop.}{Props.}
\Crefname{proposition}{Prop.}{Props.}
\newtheoremstyle{numpar}{\medskipamount}{\medskipamount}{\normalfont}{}{\bfseries}{.}{ }%
  {\thmnumber{#2.}\thmnote{ #3}}
\theoremstyle{numpar}
\newaliascnt{bpar}{definition}
\newtheorem{bpar}[bpar]{}
\aliascntresetthe{bpar}
\crefname{bpar}{paragraph}{paragraphs}
\Crefname{bpar}{Paragraph}{Paragraphs}
\crefname{equation}{}{}
\Crefname{equation}{}{}
\newcommand{\SectionSignRefs}[1]{%
  \crefformat{#1}{##2\S##1##3}%
  \Crefformat{#1}{##2\S##1##3}%
  \crefrangeformat{#1}{\S\S##3##1##4--##5##2##6}%
  \Crefrangeformat{#1}{\S\S##3##1##4--##5##2##6}%
  \crefmultiformat{#1}{\S\S##2##1##3}{\crefpairconjunction##2##1##3}%
    {\crefmiddleconjunction##2##1##3}{\creflastconjunction##2##1##3}%
  \Crefmultiformat{#1}{\S\S##2##1##3}{\crefpairconjunction##2##1##3}%
    {\crefmiddleconjunction##2##1##3}{\creflastconjunction##2##1##3}%
  \crefrangemultiformat{#1}{\S\S##3##1##4--##5##2##6}%
    {\crefpairconjunction##3##1##4--##5##2##6}%
    {\crefmiddleconjunction##3##1##4--##5##2##6}%
    {\creflastconjunction##3##1##4--##5##2##6}%
  \Crefrangemultiformat{#1}{\S\S##3##1##4--##5##2##6}%
    {\crefpairconjunction##3##1##4--##5##2##6}%
    {\crefmiddleconjunction##3##1##4--##5##2##6}%
    {\creflastconjunction##3##1##4--##5##2##6}}
\SectionSignRefs{section}
\SectionSignRefs{subsection}
\SectionSignRefs{subsubsection}

\newcommand{\C}{\mathbb C}
\newcommand{\Z}{\mathbb Z}
\newcommand{\N}{\mathbb N}
\newcommand{\PP}{\mathbb P}
\newcommand{\vac}{|0\rangle}
\newcommand{\End}{\operatorname{End}}
\newcommand{\Hom}{\operatorname{Hom}}
\newcommand{\Res}{\operatorname{Res}}
\newcommand{\Ind}{\operatorname{Ind}}
\newcommand{\Ann}{\operatorname{Ann}}
\newcommand{\Sym}{\operatorname{Sym}}
\newcommand{\gr}{\operatorname{gr}}
\newcommand{\ord}{\operatorname{ord}}
\newcommand{\wt}{\operatorname{wt}}
\newcommand{\id}{\mathrm{id}}
\newcommand{\im}{\operatorname{im}}
\newcommand{\cL}{\mathcal L}
\newcommand{\cV}{\mathcal V}
\newcommand{\cG}{\mathcal G}
\newcommand{\cT}{\mathcal T}

\newcommand{\cB}{\mathcal B}
\newcommand{\cF}{\mathcal F}
\newcommand{\cE}{\mathcal E}
\newcommand{\cO}{\mathcal O}
\newcommand{\fL}{\mathfrak L}
\newcommand{\fg}{\mathfrak g}
\newcommand{\gPQ}{\cL(C\setminus(\Pb\cup\Qb))}
\newcommand{\fh}{\mathfrak h}
\newcommand{\fk}{\mathfrak k}
\newcommand{\fn}{\mathfrak n}
\newcommand{\fb}{\mathfrak b}
\newcommand{\Gfin}{\Gamma_{\mathrm{fin}}}
\newcommand{\omC}{\omega_C}
\newcommand{\Mt}{\widetilde M}
\newcommand{\Mwk}{M}%
\newcommand{\Gen}{\cV\text{-}\mathrm{Mod}}
\newcommand{\Pro}[1]{\mathrm{Pr}_{#1}}
\newcommand{\Dvac}{\delta^{\mathrm{vac}}}
\newcommand{\Qb}{Q_\bullet}
\newcommand{\Pb}{P_\bullet}
\newcommand{\Wb}{W^\bullet}
\newcommand{\coinv}[2]{[#1]_{#2}}
\newcommand{\cU}{\mathcal U}

\newcommand{\fA}{\mathfrak A}

\newcommand{\Mm}{M_{<0}}
\newcommand{\MM}{\mathbb M}
\newcommand{\cR}{\mathcal R}
\newcommand{\bM}{\mathbf M}
\newcommand{\Cc}{C^{\circ}}

\makeatletter
\renewcommand*\l@section{\@dottedtocline{1}{0em}{1.7em}}
\renewcommand*\l@subsection{\@dottedtocline{2}{1.7em}{2.4em}}
\makeatother
 \usepackage{multicol}

\title{\papertitle}
\author{Angela Gibney, Daniel Krashen}
\date{}

\theoremstyle{plain}
\newtheorem{introthm}{Theorem}

\crefname{introthm}{Thm.}{Thms.}
\Crefname{introthm}{Thm.}{Thms.}
\newaliascnt{introcorollary}{introthm}

\aliascntresetthe{introcorollary}
\crefname{introcorollary}{Cor.}{Cors.}
\Crefname{introcorollary}{Cor.}{Cors.}

\newcommand{\voausage}[1]{\ifcsname voausage@#1\endcsname\ \csname voausage@#1\endcsname\fi}
\newcommand{\setvoausage}[2]{\expandafter\def\csname voausage@#1\endcsname{#2}}
\setvoausage{DGT1}{Locators as in the published version.}
\setvoausage{DGT2}{Locators as in the published version.}
\setvoausage{DGK2}{Locators as in the published version.}
\setvoausage{DGK1}{Locators as in the published version.}
\setvoausage{GZ}{Locators as in the published version.}
\setvoausage{TW}{Locators as in the published version.}
\setvoausage{BFOY}{Locators as in the published version.}
\setvoausage{GLZ}{Locators as in the published version.}
\setvoausage{LiReg}{Locators as in the published version.}
\setvoausage{LiuFusion}{Locators as in the published version.}
\setvoausage{Zhu}{Locators as in the published version.}
\setvoausage{FKato}{Locators as in the published version.}
\AtBeginDocument{\nocite{FBZ,NT,FZ,LL,Zhu,FHL,Borcherds,BD,DGT1,DGT2,DGK1,DGK2,DLM,He,GZ,TUY,GLZ,LiReg,HLZ4,BFOY}}
\begin{document}
\color{inkbody}
\setstretch{1.0}

\thispagestyle{plain}
\begingroup
  \centering
  {\fontsize{15.5}{18}\selectfont\color{inkdark} \papertitle\par}
  \vspace{7pt}
  {\color{inkdark} Angela Gibney \quad Daniel Krashen\par}
\endgroup
\begingroup
\renewcommand{\thefootnote}{}
\footnotetext{\emph{2020 Mathematics Subject Classification.} 17B69 (primary);
14H10, 81R10, 81T40 (secondary).\\
\emph{Key words and phrases.} Vertex operator algebras, coinvariants,
conformal blocks, propagation of vacua, Zhu's algebra, mode transition algebra.}
\endgroup

\vspace{10pt}
\begingroup
  \small
  \leftskip=20pt
  \rightskip=20pt
  \noindent
\textbf{Abstract.} A curve with marked points labeled by modules over a vertex operator algebra $V$ carries a space of coinvariants. Propagation of vacua says that adding a point labeled by $V$ itself leaves this space unchanged. We show more generally that adding a point labeled by a universal cyclic module gives the same coinvariants as those obtained from the original modules under the action of a suitable subalgebra of the chiral Lie algebra. Moreover, we show that these subalgebras and universal cyclic modules determine one another through a Galois-type correspondence. In this way, we also obtain a description of coinvariants on curves with log points and nodes. Throughout, we assume neither $C_1$-cofiniteness nor CFT type.
\par
\endgroup
 
\section*{Introduction}
\label{sec:intro}

Propagation of Vacua has many applications.
One use is to construct correlation functions from conformal blocks \cite[\S10.3]{FBZ}. As two insertion points come
together, the operator product expansion expresses each Laurent coefficient
as a correlation function with one fewer insertion.
For a vertex operator algebra $V$ of CohFT-type, pulling back a bundle of
coinvariants along a forgetful map between moduli spaces of stable curves
amounts to labeling the extra point by $V$. This form of propagation supplies
the unit relation in the cohomological field theory used to prove that the
Chern classes of these bundles for certain VOAs are tautological \cite{DGT3}.
Moreover, one can add auxiliary points labeled by $V$ on unmarked
components to make the complement of the markings affine. Propagation of
vacua makes the coinvariants independent of these choices \cite{DGT1}.

What is the analogue of propagation of vacua for curves with log points
and nodes? Here we show how to compute their coinvariants on the normalization
by inserting a bimodule at each log point and a single module at the pair of
points over each node. For regular points, log points and nodes alike, the local condition on sections
of the chiral Lie algebra determines a universal cyclic module. Its
distinguished generator plays the role of the vacuum vector.

Let $C$ be a smooth projective complex curve with distinct marked points
$\Pb=\{P_1,\ldots,P_n\}$ such that $C\setminus\Pb$ is affine. We allow $V$ to be any $\Z$-graded VOA
bounded below with finite-dimensional graded pieces. Write $\cV$ for its VOA
bundle (\cref{thm:bundle}). Denote by $\cL(U)$ and $\fL_q$ the chiral Lie
algebras of an open set $U\subseteq C$ and the punctured formal disc at
$q$, respectively (\cref{def:chiral-lie}).
Fix a $\cV$-module $\Wb$ at $\Pb$ (\cref{def:genuine,def:Gen}).
For a Lie algebra $\fh$ acting on $\Wb$, write
$\coinv{\Wb}{\fh}=\Wb/\fh\Wb$ for the coinvariants. The usual coinvariants
are $\coinv{\Wb}{\cL(C\setminus\Pb)}$.

Choose distinct points $\Qb=\{Q_1,\ldots,Q_r\}$ of $C\setminus\Pb$.
An \emph{isotropy subalgebra} $L\subseteq\fL_{\Qb}$ is the annihilator of
a vector in a $\cV$-module at $\Qb$. The Galois-type correspondence of
\cref{sec:galois} assigns to $L$ a \emph{universal} cyclic $\cV$-module $M_L$
with distinguished generator $\bar v_L$ whose annihilator is $L$
(\cref{def:pointed,prop:GC}). Let $\fh_L\subseteq\cL(C\setminus(\Pb\cup\Qb))$
consist of the sections whose tuple of expansions at the $Q_j$ lies in $L$
(\cref{def:hL}).

\begin{introthm}[\cref{thm:A}]
\label{intro:A}
Suppose that $C\setminus\Pb$ is affine, that $\Wb$ is a $\cV$-module at
$\Pb$, and that $L\subseteq\fL_{\Qb}$ is an isotropy subalgebra. Then there
is an isomorphism
\[
 \coinv{\Wb}{\fh_L}\xrightarrow{\ \sim\ }
 \coinv{\Wb\otimes M_L}{\cL(C\setminus(\Pb\cup\Qb))},
 \qquad [w]\longmapsto[w\otimes\bar v_L].
\]
\end{introthm}

\smallskip
\Cref{intro:A} gives a common proof of the following three results for every $V$ as above.
In each case, $L$ is the \emph{isotropy hull} of an explicit open subalgebra,
that is, the smallest isotropy subalgebra containing it (\cref{def:closure,prop:GC}).
Passing to the isotropy hull leaves the coinvariants unchanged
(\cref{cor:closure-coinv}).
\begin{enumerate}[label=\textup{(\arabic*)}]
\item \emph{Propagation of vacua (\cref{thm:V3}).} Let $L$ be the isotropy hull of
  $L_{\mathrm{vac}}(Q_1)\oplus\cdots\oplus L_{\mathrm{vac}}(Q_r)$, where $L_{\mathrm{vac}}(Q)$ is the
  image in $\fL_Q$ of the sections regular at $Q$. Then
  $M_L=V^{\otimes r}$ (\cref{prop:V2}), giving  propagation of vacua at $r$ points of \cite[Prop.~2.2.3]{TUY},
  \cite[\S4.4.3]{BD}, \cite[Thm.~10.3.1]{FBZ}, \cite[Thm.~5.6.1]{NT}, 
  \cite[Thm.~4.3.1]{DGT2} and \cite{Griffin}.
\item \emph{Coinvariants at log points (\cref{thm:log}(a)).} Let $L$ be the isotropy hull of $L_{<0}(Q_1)\oplus\cdots\oplus L_{<0}(Q_r)$, where
  $L_{<0}(Q)$ is the image in $\fL_Q$ of the sections of $\cV(\log Q)\otimes\omC$
  regular at the log point $Q$ (\cref{def:Aminus}(b)). In coordinates, $L_{<0}(Q)$ consists
  of series of modes of negative degree (\cref{lem:L1}(a)).
  Then $M_L$ is the tensor product of $r$ copies of the generalized Verma module induced
  from Zhu's algebra $A(V)$. For $r=2$, see \cref{cor:DGT2} and \cite[Prop.~6.2.1]{DGT2}.
\item \emph{Coinvariants at a node (\cref{cor:nodes}).} Let $L$ be the isotropy hull of the node subalgebra $L_{\mathrm{node}}\subseteq\fL_{Q_1}\oplus\fL_{Q_2}$
  (\cref{def:Anode}). Then $M_L$ is the mode transition algebra (\cref{thm:node}(c)), which gives the identification of coinvariants on a nodal curve in \cite[Prop.~11.4.3]{DGK1}, \cite[Lemma~4.4.4]{DGK2} and \cite[Thm.~8.4]{Griffin}.
\end{enumerate}
We can make all three insertions on the same curve.
Partition $\Qb$ into regular points, log points and disjoint pairs. Let $\Lambda$ be the set
of log points. Identifying the two points in each pair gives a nodal curve $C_0$ with
normalization $C$. Marking $\Lambda$ on $C_0$ gives the log curve $X=(C_0,\log\Lambda)$.

Let $\cV_X$ be the log VOA bundle of $X$ and $\omega_{C_0}$ the dualizing sheaf of $C_0$
(\cref{def:log-VOA}). Sections of $\cV_X\otimes\omega_{C_0}$ on the formal neighbourhood
of a regular point, a log point or a node have image $L_{\mathrm{vac}}$, $L_{<0}$ or
$L_{\mathrm{node}}$, respectively (\cref{sec:subalgebras}). Let $L$ be the isotropy hull
of the direct sum of these local subalgebras. Then $\coinv{\Wb}{\fh_L}$ is the space of
coinvariants of $X$ defined by sections of the same sheaf over $C_0\setminus\Pb$
(\cref{def:nodal-coinv,lem:mixed}). By \cref{intro:A} we can compute these coinvariants on
$C$ by inserting $M_L$. In formal coordinates at the log points and on both branches of
each node, $M_L$ is the tensor product of the modules in (1)--(3), with one factor for
each regular point, log point and node (\cref{cor:mixed}).

At a log point $Q$, the universal cyclic module $\Mm$ has commuting actions of $\fL_Q$ on
the left and $A(V)$ on the right (\cref{lem:right-action}). Tensoring this bimodule over
$A(V)$ with a left $A(V)$-module $W_0$ gives the generalized Verma module $\Phi^L(W_0)$
(\cref{def:Verma}). In (2) we take $W_0=A(V)$. \Cref{cor:cyclic-coinv} allows us to choose
a different cyclic left $A(V)$-module at each log point and gives the corresponding
condition on sections.

A key step in identifying the modules in (2) and (3) is a calculation of coinvariants
on $\PP^1$ (\cref{sec:identify}). It shows that the degree-zero part of $\Mm$ is the
regular left $A(V)$-module (\cref{cor:top-module}). This leads to a presentation of
$A(V)$ as a quotient of the degree-zero part of the completed algebra of modes
(\cref{prop:verma}(b)). Versions of this presentation are due to Frenkel and Zhu
\cite{FZ}, He \cite{He} and Barron, Fasquel, Orosz Hunziker and Yamskulna \cite{BFOY}.

To prove \cref{intro:A}, we first establish the isomorphism with the induced Lie algebra module $\Mt_L=\Ind_L^{\fL_{\Qb}}\C$
in place of $M_L$ (\cref{thm:core,prop:SA}). Imposing the vacuum and Borcherds identities
at the new points gives $M_L$ (\cref{def:Mwk}). \Cref{intro:C} shows that this leaves
the coinvariants unchanged if the identities already hold at one marked point on each component of $C$.

For a finite set $S\subset C$, put $\fL_S=\bigoplus_{s\in S}\fL_s$. An $\fL_S$-module $Y$
is \emph{smooth} if the annihilator of each vector is open (\cref{def:smooth,def:open}).
A smooth module is called a \emph{$\cV$-module at $S$} if it satisfies the vacuum and
Borcherds identities at each $s\in S$ (\cref{def:genuine,def:Gen}).
For smooth $Y$ and $Q\in S$, $Y/K_Q(Y)$ is the largest quotient of $Y$ that is a
$\cV$-module at $Q$ (\cref{def:defects,thm:C0}).
\begin{introthm}[\cref{thm:transfer}]
\label{intro:C}
Let $V$ be a vertex operator algebra and $C$ a smooth projective curve.
Let $S\subset C$ be a finite set with $U=C\setminus S$ affine.
Suppose $Y$ is a smooth $\fL_S$-module and each component of $C$ contains
a point $P\in S$ with $K_P(Y)=0$. Then $K_Q(Y)\subseteq\cL(U)Y$ for every
$Q\in S$, and the natural map
$\coinv Y{\cL(U)}\to\coinv{Y/\sum_{Q\in S}K_Q(Y)}{\cL(U)}$ is an isomorphism.
\end{introthm}

To deduce \cref{intro:A}, take $S=\Pb\cup\Qb$ and $Y=\Wb\otimes\Mt_L$. Since $C\setminus\Pb$
is affine, every component of $C$ meets $\Pb$. The identities already hold at each $P_i\in\Pb$,
so the quotient in \cref{intro:C} is $\Wb\otimes M_L$ (\cref{lem:tensor-K}).

\subsection*{Acknowledgements}
To prepare this paper, torsor lab compiled notes from the research meetings of the two named authors using software written by Krashen. Wren and Tern (Gibney and Krashen's wonderful Claude agents) then worked with Gibney and Krashen on the editing. Along the way, Wren and Tern corrected a number of important details. Lark (Gibney's perspicacious Codex agent) subsequently helped revise the abstract and introduction and improve the exposition throughout the manuscript. The named authors take full responsibility for everything in the paper.

\begingroup
\setlength{\parskip}{0pt}
\small
\setstretch{0.94}
\setcounter{tocdepth}{2}
\begin{multicols}{2}
\tableofcontents
\end{multicols}
\endgroup

\section{Preliminaries}

Here we recall the vertex operator algebras we use, their weak modules, the VOA bundle of $V$ on a curve, chiral Lie algebras, and $\cV$-modules at a point.

\subsection{Vertex operator algebras and weak modules}\label{sec:setup}
\begin{definition}
\label{rec:VOA}
A \emph{vertex operator algebra} is a $\Z$-graded vector space
$V=\bigoplus_{d\in\Z}V_{(d)}$, with $\dim V_{(d)}<\infty$ for all $d$ and
$V_{(d)}=0$ for $d\ll0$, together with a linear map
\[
 Y:V\to\End(V)[[x^{\pm1}]],\qquad Y(a,x)=\sum_{n\in\Z}a_{(n)}x^{-n-1},
\]
a \emph{vacuum} $\vac\in V_{(0)}$ and a \emph{conformal vector} $\omega\in V_{(2)}$,
such that for all $a,b,c\in V$:
\begin{enumerate}[label=\textup{(\roman*)}]
\item \emph{(truncation)} $a_{(n)}b=0$ for $n\gg0$;
\item \emph{(vacuum)} $\vac_{(n)}=\delta_{n,-1}\id_V$; and $a_{(n)}\vac=0$ for
  $n\ge0$, $a_{(-1)}\vac=a$;
\item \emph{(Borcherds identities)} for all $j,m,n\in\Z$,
  \begin{equation}
  \label{eq:borcherds}
   \sum_{i\ge0}\binom mi(a_{(j+i)}b)_{(m+n-i)}c
   =\sum_{i\ge0}(-1)^i\binom ji\bigl[a_{(m+j-i)}b_{(n+i)}c-(-1)^jb_{(j+n-i)}a_{(m+i)}c\bigr],
  \end{equation}
  where both sums are finite by (i); their case $j=0$,
  $[a_{(m)},b_{(n)}]=\sum_{i\ge0}\binom mi(a_{(i)}b)_{(m+n-i)}$, is called the
  \emph{commutator formula};
\item \emph{(conformal vector)} the operators $L(n)=\omega_{(n+1)}$ satisfy the
  Virasoro relations
  \[
   [L(m),L(n)]=(m-n)L(m+n)+\tfrac{1}{12}(m^3-m)\delta_{m+n,0}\,c_V\id_V
  \]
  for a constant $c_V\in\C$, called the central charge; $L(0)$ acts on $V_{(d)}$ by $d$; and $L(-1)=T$,
  where $T$ is the \emph{translation operator} $Ta=a_{(-2)}\vac$.
\end{enumerate}
A nonzero $a\in V_{(d)}$ is \emph{homogeneous} of \emph{weight} $\wt a=d$, and
$V_{\le d}=\bigoplus_{k\le d}V_{(k)}$.
\end{definition}

With truncation, the Borcherds identities are equivalent to the Jacobi
identity (see \cite[Def.~3.1.1]{LL}, \cite[(3.1.7)]{LL}). Using this observation together with \cite[Prop.~3.1.18]{LL}, one can see that the definition above agrees with that of Lepowsky and Li (as in \cite[Def.~3.1.22]{LL}).
Weights may be negative. We assume neither $V_{(0)}=\C\vac$ nor $C_1$-cofiniteness. Throughout the paper, $V$ is a vertex operator algebra in this sense.

\begin{definition}
\label{def:weak-module}
A \emph{weak $V$-module} is a vector space $M$ with a linear map
$Y_M:V\to\End(M)[[x^{\pm1}]]$, $Y_M(a,x)=\sum_na_{(n)}x^{-n-1}$, such that 
\begin{enumerate}[label=\textup{(\roman*)}]
\item for $a \in V$ and $c\in M$,  $a_{(n)}c=0$ for $n\gg0$,
\item $\vac_{(n)}=\delta_{n,-1}\id_M$,
\item for $a, b \in V$ and $c \in M$, \eqref{eq:borcherds} holds.
\end{enumerate}
\end{definition}
We note that $V$-modules are not assumed to be graded. For additional background on vertex operator algebras and their modules, see \cite{FHL,LL}.

\subsection{Conventions on Lie algebras and induced modules}
\label{sec:lie-prelim}

For a  Lie algebra $\fk$ over \(\mathbb{C}\), let $U(\fk)$ be its
enveloping algebra, and $\mathsf S$ its antipode, the
anti-automorphism with $\mathsf S(x)=-x$ on $\fk$. For a subalgebra
$\fh\subseteq\fk$, we define the induced $\fk$-module to be $\Ind_{\fh}^{\fk}\C=U(\fk)\otimes_{U(\fh)}\C$, a cyclic module with generator
$\mathbf1=1\otimes1$; over a commutative ring $k$ in place of $\C$ we use the same notation, with
$\Ind_{\fh}^{\fk}k=U(\fk)\otimes_{U(\fh)}k$.

\subsection{Formal coordinates and log structures}
\label{sec:log-structures}
Throughout the paper, a \emph{curve} is a scheme of pure dimension one that is separated and
of finite type over $\C$ (not necessarily smooth, connected or proper). All rings are commutative
$\C$-algebras, and ring maps are maps of $\C$-algebras. Let $C$ be a smooth curve over $\C$, with canonical bundle $\omC$. 
For a point $q\in C$, $\widehat\cO_{C,q}$ is the completed local ring and $\widehat K_q$ its
fraction field. The \emph{formal disc} and  \emph{punctured formal disc} at $q$ are defined to be the
schemes $D_q=\operatorname{Spec}\widehat\cO_{C,q}$ and $D_q^\times=\operatorname{Spec}\widehat K_q$,
with their canonical maps to $C$. 

\begin{bpar}[Log curves]
\label[bpar]{rec:log-curves}
We use log structures in the sense of Fontaine, Illusie and K.~Kato \cite{Kato}. A \emph{log curve}
over a fine saturated log scheme $S$ is a log smooth and integral morphism $f:X\to S$ of fine
saturated log schemes whose geometric fibres are reduced curves. We follow F.~Kato
\cite[Def.~1.1]{FKato} except that we allow disconnected fibres. We write $\alpha:\mathfrak M_X\to\cO_X$ and $\mathfrak M_S$ for the log structures and
$\omega_{X/S}$ for the sheaf of log differentials of $X$ over $S$, which is invertible. A
nowhere-vanishing section $\eta$ of $\omega_{X/S}$ over an open $U$ of $X$, or over a scheme $U$
\'etale over $X$, is called a \emph{generating log differential} on $U$; its dual derivation $D_\eta$ is the
$\cO_S$-linear derivation of $\cO_U$ with $da=D_\eta(a)\,\eta$. For a section $m$ of
$\mathfrak M_X$ over $U$ we write $d\log m=f_{\eta,m}\,\eta$, with $f_{\eta,m}$ regular on $U$;
then $D_\eta(\alpha(m))=f_{\eta,m}\,\alpha(m)$. \'Etale-locally on
$X$, a log curve is one of the following three models \cite[\S1.1, (1.1)--(1.3)]{FKato}, in which
$\mathfrak M_X$ is generated by the image of $\mathfrak M_S$, the units, and the elements named:
\begin{itemize}[leftmargin=1.2em]
\item near a point of the smooth part that is not marked, $X$ is smooth over $S$, and its log
  structure is pulled back from $S$;
\item near a \emph{marked point}, $X$ is smooth over $S$, with one further element $m_z$ whose
  value $z$ cuts out a section of $f$;
\item near a \emph{node}, $X$ is \'etale over $\operatorname{Spec}\cO_S[x,y]/(xy-t)$, with two
  further elements $m_x$, $m_y$ with values $x$, $y$, whose product $m_xm_y$ lies in the image
  of $\mathfrak M_S$ and has value $t$.
\end{itemize}
The log curves of this paper are the curves $(C_0,\log\Lambda)$ of \cref{rec:nodal}: nodal
curves over the standard log point with finitely many marked points in the smooth locus. When
there are no nodes, $C_0$ is a smooth curve $C$, and $(C,\log\Lambda)$ is also taken over
$\operatorname{Spec}\C$ with the trivial log structure (\cref{rec:log-structure}). In particular
the underlying scheme of $S$ is $\operatorname{Spec}\C$ throughout, and a smooth curve $C$, with
the trivial log structures on $C$ and on
$\operatorname{Spec}\C$, is a log curve without marked points or nodes, with
$\omega_{C/S}=\omC$.
\end{bpar}

\begin{bpar}[Log principal parts]
\label[bpar]{rec:log-displacement}
Let $f:X\to S$ be a log curve, and let $U=\operatorname{Spec}A$ be an affine scheme \'etale
over $X$, with the induced log structure; write $M_A=\mathfrak M_X(U)$. The \emph{log difference
algebra} $\bbDelta^{\log}_A$ is defined to be the commutative $A$-algebra generated by elements
$\tau(a)$, $a\in A$, and $\chi(m)$, $m\in M_A$, subject to the relations that $\tau:A\to\bbDelta^{\log}_A$
is a ring map, that $\chi$ is a homomorphism from $M_A$ to the multiplicative monoid of
$\bbDelta^{\log}_A$ that is trivial on the sections coming from $\mathfrak M_S$, and that
\[
 \tau(\alpha(m))=\alpha(m)\,\chi(m)\qquad(m\in M_A).
\]
Thus $\tau(a)$ is the second copy of $a$, as on $U\times U$, and $\chi(m)$ is the ratio of the
two copies of $m$, which is a new function when $\alpha(m)$ is not a unit. The augmentation
$\bbDelta^{\log}_A\to A$, $\tau(a)\mapsto a$, $\chi(m)\mapsto1$, is well defined; its kernel $J$ is
the ideal generated by the differences $\tau(a)-a$ and $\chi(m)-1$. The \emph{algebra of log
principal parts} of order $n$ is defined to be $P^{n,\log}_A=\bbDelta^{\log}_A/J^{n+1}$, an augmented
$A$-algebra; in it every $\chi(m)$ is a unit, so $\chi$ extends to $M_A^{\mathrm{gp}}$.

Geometrically, in the local models of \cref{lem:log-models}, with their charts, inverting the
elements $\chi(m)$ gives the scheme through which the proof of \cite[Prop.~(4.10)]{Kato} factors the
diagonal of $U\times_SU$ as an exact closed immersion followed by a log \'etale map, and
$P^{n,\log}_A$ is the ring of functions on the $n$-th infinitesimal neighbourhood of the diagonal
in it.

The presentation is a universal property. A \emph{log thickening of order $n$} of the diagonal
of $U$ consists of an augmented $A$-algebra $Q$ whose augmentation ideal $J_Q$ satisfies
$J_Q^{n+1}=0$, a ring map $\tau_Q:A\to Q$ that reduces to the identity modulo $J_Q$, and a
homomorphism $\chi_Q:M_A^{\mathrm{gp}}\to1+J_Q$, trivial on the sections coming from $\mathfrak M_S$,
with $\tau_Q(\alpha(m))=\alpha(m)\,\chi_Q(m)$ for $m\in M_A$. A \emph{map} of log thickenings is
an augmented $A$-algebra map that is compatible with $\tau$ and $\chi$. Then
$(P^{n,\log}_A,\tau,\chi)$ is a log thickening, and every log thickening $(Q,\tau_Q,\chi_Q)$ receives
exactly one map from it, $\tau(a)\mapsto\tau_Q(a)$, $\chi(m)\mapsto\chi_Q(m)$, which is defined
because $J$ maps into $J_Q$.

For the log curves of this paper, the affine schemes of \cref{lem:log-models} form a base of the
\'etale topology of $X$, and on them the algebras $P^{n,\log}_A$ are compatible with \'etale maps;
so, by \'etale descent, they are the sections of a quasi-coherent sheaf of $\cO_X$-algebras
$\mathcal P^{n,\log}_{X/S}$, the sheaf of \emph{log principal parts} of order $n$. A \emph{point} of $X$ over a commutative $\C$-algebra $R$ is a
morphism $x:\operatorname{Spec}R\to X$. The \emph{completed algebra of log principal parts} at
$x$ is defined to be
\[
 \mathcal D^{\log}_x=\varprojlim_n\Gamma(\operatorname{Spec}R,\,x^*\mathcal P^{n,\log}_{X/S}),
\]
a complete augmented $R$-algebra; if $x$ factors through one of the affine schemes $U$ of
\cref{lem:log-models}, it is
$\varprojlim_nR\otimes_AP^{n,\log}_A$.
\end{bpar}

\begin{lemma}
\label{lem:log-models}
Let $f:X\to S$ be a log curve, and let $U=\operatorname{Spec}A$ be an affine scheme \'etale over
$X$ of one of the following kinds.
\begin{enumerate}[label=\textup{(\alph*)}]
\item The log structure of $U$ is pulled back from $S$, and every element of $M_A$ is $us$ with
  $u\in A^\times$ and $s\in\mathfrak M_S(S)$; this holds if $U$ is connected, and always if $S$ has
  the trivial log structure. Then $\bbDelta^{\log}_A=A\otimes A$, with
  $\tau(a)=1\otimes a$ and $\chi(m)=(u\otimes1)^{-1}(1\otimes u)$ for $m=us$, where $u\in A^\times$
  and $s\in\mathfrak M_S(S)$, and $P^{n,\log}_A=(A\otimes A)/I^{n+1}$, where
  $I=\ker(A\otimes A\to A)$.
\item $S$ is $\operatorname{Spec}\C$ with the trivial log structure or the standard log point,
  $U$ is \'etale over $\operatorname{Spec}\C[z]$ through an element $z\in A$, and
  $M_A=A^\times\times\N\times\overline M_S$ with $\alpha(u,N,j)=uz^N0^j$, where $\overline M_S$
  is $0$ for the trivial log structure and $\N$, generated by the image of the generator of the
  base, for the standard log point; write $m_z=(1,1,0)$. Then
  $P^{n,\log}_A=A[w]/(w^{n+1})$, with $\chi(m_z)=1+w$ and $\tau$ the unique ring map that reduces
  to the identity modulo $w$ and sends $z$ to $z(1+w)$.
\item $S$ is the standard log point, $U$ is \'etale over $\operatorname{Spec}\C[x,y]/(xy)$
  through elements $x,y\in A$, and $M_A=A^\times\times\N^2$ with $\alpha(u,(i,j))=ux^iy^j$, the
  generator of the base mapping to $(1,(1,1))$; write $m_x=(1,(1,0))$ and $m_y=(1,(0,1))$. Then
  $P^{n,\log}_A=A[w]/(w^{n+1})$, with $\chi(m_x)=1+w$, $\chi(m_y)=(1+w)^{-1}$, and $\tau$ the unique
  ring map that reduces to the identity modulo $w$ and sends $x$ to $x(1+w)$ and $y$ to
  $y(1+w)^{-1}$.
\end{enumerate}
In each case, for $n\ge1$, there is an isomorphism of $A$-modules $\omega_{X/S}(U)\to J/J^2$ with
$da\mapsto[\tau(a)-a]$ and $d\log m\mapsto[\chi(m)-1]$, and $J^j/J^{j+1}\cong(J/J^2)^{\otimes j}$ is
invertible for $j\le n$. For an \'etale map $U'=\operatorname{Spec}A'\to U$ between affine schemes
of these kinds, $P^{n,\log}_{A'}=A'\otimes_AP^{n,\log}_A$, compatibly with $n$, $\tau$ and $\chi$.
For the log curves of this paper, every point of $X$ has an \'etale neighbourhood of one of these
kinds, and every point of a smooth curve with marked points a Zariski neighbourhood.
\end{lemma}

\begin{proof}
(a) By the relations, $\chi(us)=u^{-1}\tau(u)$, so the map $A\otimes A\to\bbDelta^{\log}_A$,
$a\otimes a'\mapsto a\tau(a')$, is onto. The displayed $\tau$ and $\chi$ satisfy the relations, and
$\chi$ is well defined: if $us=u's'$, then $u'/u$ is a unit in the image of $\mathfrak M_S(S)$, that
is, a nonzero constant, which $\tau$ fixes. This gives the inverse map. It identifies $J$ with $I$.

(b) Since $\C[z]\to A$ is \'etale, there is a unique ring map $\tau_0:A\to A[w]/(w^{n+1})$ that
reduces to the identity modulo $w$ and sends $z$ to $z(1+w)$, and
$\chi_0(u,N,j)=u^{-1}\tau_0(u)(1+w)^N$ is a homomorphism, trivial on the sections coming from
$\mathfrak M_S$, with $\tau_0(\alpha(m))=\alpha(m)\chi_0(m)$ (for $j\ge1$ both sides vanish). So $(A[w]/(w^{n+1}),\tau_0,\chi_0)$ is a log thickening, and
it receives a map $\Phi$ from $P^{n,\log}_A$. Let $\Psi:A[w]/(w^{n+1})\to P^{n,\log}_A$ be the
$A$-algebra map with $\Psi(w)=\chi(m_z)-1$. Then $\Phi\Psi(w)=w$, so $\Phi\Psi=\id$. The map
$\Psi\Phi$ is compatible with $\tau$: the ring maps $\Psi\tau_0$ and $\tau$ agree on $z$, as
$\Psi\tau_0(z)=z\chi(m_z)=\tau(z)$, and modulo $J$, so they are equal, again because
$\C[z]\to A$ is \'etale. It is compatible with $\chi$, as both send $(u,0,0)$ to $u^{-1}\tau(u)$,
$m_z$ to $\chi(m_z)$, and the sections coming from $\mathfrak M_S$ to $1$. So $\Psi\Phi=\id$, by the uniqueness in the universal property.
(c) The same argument applies, with $\C[x,y]/(xy)\to A$ \'etale, $\tau_0(x)=x(1+w)$ and
$\tau_0(y)=y(1+w)^{-1}$, which respect $xy=0$, and $\chi_0(u,(i,j))=u^{-1}\tau_0(u)(1+w)^{i-j}$,
which is trivial on $(1,(1,1))$. In $P^{n,\log}_A$, $\chi(m_y)=\chi(m_x)^{-1}$, since $m_xm_y$ comes
from $\mathfrak M_S$; this gives $\Psi\tau_0(y)=\tau(y)$ and $\Psi\chi_0(m_y)=\chi(m_y)$.

The maps $a\mapsto[\tau(a)-a]$ and $m\mapsto[\chi(m)-1]$ to $J/J^2$ form a log derivation: the
first is a derivation, since
$\tau(aa')-aa'=a(\tau(a')-a')+a'(\tau(a)-a)+(\tau(a)-a)(\tau(a')-a')$; the second is additive,
since $\chi(mm')-1\equiv(\chi(m)-1)+(\chi(m')-1)$ modulo $J^2$, and vanishes on the sections
coming from $\mathfrak M_S$; and $\alpha(m)(\chi(m)-1)=\tau(\alpha(m))-\alpha(m)$. In each kind the
log structure of $U$ is the one associated with $M_A\to A$, so $\omega_{X/S}(U)$ is universal for
such log derivations of $(A,M_A)$, and they induce the displayed map from $\omega_{X/S}(U)$. In (b) and (c), $\omega_{X/S}(U)$ is free on $d\log m_z$,
resp.\ $d\log m_x$, which maps to the class of $w$, and $J^j/J^{j+1}$ is free on $w^j$. In (a),
$\omega_{X/S}(U)=\Omega_A$ and the map is the isomorphism $\Omega_A\cong I/I^2$; and
$I^j/I^{j+1}\cong\Omega_A^{\otimes j}$, as the diagonal of a smooth curve is a regular immersion
of codimension one.

For an \'etale map $U'\to U$, the assignment $\tau(a)\mapsto\tau(a)$, $\chi(m)\mapsto\chi(m')$, where
$m'$ is the image of $m$ under $M_A\to M_{A'}$, respects the relations, so it defines an $A$-algebra
map $\bbDelta^{\log}_A\to\bbDelta^{\log}_{A'}$ compatible with the augmentations, and hence an
$A'$-algebra map $A'\otimes_AP^{n,\log}_A\to P^{n,\log}_{A'}$. It respects the filtrations by the
powers of $J$, and on $J/J^2$ it is the map
$A'\otimes_A\omega_{X/S}(U)\to\omega_{X/S}(U')$, which is an isomorphism since $U'\to U$ is
\'etale and its log structure is pulled back. By the description of $J^j/J^{j+1}$, and since
$A\to A'$ is flat, it is an isomorphism on all graded pieces, hence an isomorphism. Its
compatibility with $\tau$ on $A'$ follows from the uniqueness of extensions of ring maps along
the \'etale map $A\to A'$.

By \cref{rec:log-curves} every point has an \'etale neighbourhood $U$ of one of the three kinds
described above. Shrink $U$ so that it is connected. At a marked point we may also arrange that $z$
vanishes at a single point of $U$. Then $M_A=A^\times\times\N\times\overline M_S$. At a node we may
arrange that $x=y=0$ at a single point of $U$ and that the loci $x=0$ and $y=0$ are connected. Then
$M_A=A^\times\times\N^2$. For a smooth
curve with marked points, the affine opens of \cref{rec:log-difference} have this form.
\end{proof}

\begin{bpar}[Principal parts of a smooth curve]
\label[bpar]{rec:difference}
For a smooth curve $C$, with the trivial log structures (\cref{rec:log-curves}), every affine
open is of kind (a) in \cref{lem:log-models}, and $\mathcal P^{n,\log}_{C/S}$ is the sheaf of
\emph{principal parts} $\mathcal P^n_C=\cO_{C\times C}/\mathcal I_\Delta^{n+1}$. We write
$\mathcal D_x$ for $\mathcal D^{\log}_x$, the \emph{completed algebra of principal parts} at a
point $x$ over $R$. For a closed point $q$, $\mathcal D_q=\widehat\cO_{C,q}$, and for the
inclusion $x_U:U\to C$ of an affine open $U=\operatorname{Spec}A$, a point over $A$,
$\mathcal D_{x_U}$ is the completion of $A\otimes A$ along $I=\ker(A\otimes A\to A)$.
\end{bpar}

\begin{bpar}[Log formal coordinates]
\label[bpar]{rec:frames}
Let $f:X\to S$ be a log curve. A \emph{log formal coordinate} at a point $x$ of $X$ over $R$ is
defined to be a continuous augmented $R$-algebra isomorphism $\phi:R[[e]]\to\mathcal D^{\log}_x$;
its coordinate function $\phi(e)$ determines it. Let $\cG(R)$ be the
group of continuous augmented $R$-algebra automorphisms of $R[[e]]$, that is, of the
substitutions $e\mapsto a_1e+a_2e^2+\cdots$ with $a_1\in R^\times$, with composition as product;
composition of algebra maps reverses the order of substitution, so that $(gk)(e)$ is $k(e)$ with
$g(e)$ substituted for $e$.
If $x$ admits a log formal coordinate, the action $\phi\cdot g=\phi\circ g$ of $\cG(R)$ on the set
of such coordinates is simply transitive. Log formal coordinates pull back along ring maps
$R\to R'$.
The functor $\mathcal P_{X/S}$ that sends a point $x$ to its set of log formal coordinates is
called the \emph{torsor of log formal coordinates} of $X$ over $S$; it is a $\cG$-torsor over $X$
(\cref{prop:log-torsor}). For a smooth curve $C$ (\cref{rec:difference}), log formal coordinates
are called \emph{formal coordinates}, and we write $\mathcal P_C$ for the torsor. At a
closed point $q$ a formal coordinate is the same as an element $t=\phi(e)$ with
$\widehat\cO_{C,q}=\C[[t]]$, and we use the two descriptions interchangeably. Frenkel and Ben-Zvi
write $\mathcal{A}ut_C$ for $\mathcal P_C$ and regard it
as a principal bundle for their group $\operatorname{Aut}\mathcal O$, which is $\cG$, with the same group law and the same right action
\cite[\S\S6.2, 6.2.3, 6.4.6, 6.5]{FBZ}. Write $\cG^+$ for the subgroup of the substitutions with $a_1=1$, write $D$ for the differentiation operator $d/de$,
and write $s_c\in\cG$ for the scaling $e\mapsto ce$.
\end{bpar}

\begin{bpar}[Coordinates from a generating log differential]
\label[bpar]{rec:eta-coords}
Let $U=\operatorname{Spec}A$ be one of the affine schemes of \cref{lem:log-models}, and let $\eta$
be a generating log differential on $U$, with dual derivation $D_\eta$ and functions $f_{\eta,m}$
(\cref{rec:log-curves}). The \emph{log Taylor map} of $\eta$ consists of
\[
 \tau_\eta(a)=\sum_{j\ge0}\frac{D_\eta^j(a)}{j!}\,e^j\quad(a\in A),\qquad
 \chi_\eta(m)=\exp\Bigl(\sum_{j\ge0}\frac{D_\eta^j(f_{\eta,m})}{(j+1)!}\,e^{j+1}\Bigr)\quad(m\in M_A).
\]
The first is a ring map by the Leibniz rule, and the second is a homomorphism, since
$m\mapsto f_{\eta,m}$ is additive; it is trivial on the sections coming from $\mathfrak M_S$, on
which $d\log$ vanishes. Moreover
$\tau_\eta(\alpha(m))=\alpha(m)\chi_\eta(m)$, because both sides have constant term $\alpha(m)$ and
satisfy the equation $\partial F/\partial e=\tau_\eta(f_{\eta,m})\,F$ for a series $F$ in $e$. So,
modulo $e^{n+1}$, the log Taylor map is a log thickening of order $n$ for every $n$, and it
induces a continuous augmented $A$-algebra map $T_\eta:\mathcal D^{\log}_{x_U}\to A[[e]]$, where
$x_U:U\to X$ is the given map, a point over $A$. As $\tau_\eta(a)-a\equiv D_\eta(a)\,e$ and
$\chi_\eta(m)-1\equiv f_{\eta,m}\,e$ modulo $e^2$, under $J/J^2\cong\omega_{X/S}(U)$
(\cref{lem:log-models}) the map $T_\eta$ sends a log differential $\theta$ to $(\theta/\eta)\,e$. As
$\eta$ generates $\omega_{X/S}$ and $J^j/J^{j+1}\cong(J/J^2)^{\otimes j}$, $T_\eta$ is an
isomorphism on the graded pieces, hence an isomorphism. Its inverse $\phi_\eta$ is a log formal
coordinate at $x_U$, that is, a section of $\mathcal P_{X/S}$ over $U$; these are the
\emph{coordinates of $\eta$}. They are compatible with \'etale maps between such $U$, as the maps
$T_\eta$ are determined by their values on the generators $\tau(a)$ and $\chi(m)$ and ring maps
extend uniquely along \'etale maps. Log formal coordinates satisfy \'etale descent in $R$, since
$\mathcal D^{\log}_x$ is the limit of the finite projective $R$-modules
$\Gamma(\operatorname{Spec}R,x^*\mathcal P^{n,\log}_{X/S})$; so a generating log differential $\eta$
on an arbitrary open $U'$ of $X$ gives a section $\phi_\eta$ of $\mathcal P_{X/S}$ over $U'$.

The same construction applies at a point $x$ over $R$ that factors through $U$ by a ring map
$A\to R$ to which $D_{\eta_0}$ extends as a continuous derivation of $R$ (unique in the cases
used: $D_q$, $D_q^\times$ and $N_i$ below), for a generating log differential $\eta_0$ on $U$, and to $\eta=u\eta_0$ with $u\in R^\times$. With $D_\eta=u^{-1}D_{\eta_0}$ and
$f_{\eta,m}=u^{-1}f_{\eta_0,m}$ in $R$, the log Taylor map, now with values in $R[[e]]$, is modulo
$e^{n+1}$ a log thickening over $R$ (an augmented $R$-algebra, with $\tau$ reducing to $A\to R$),
for which $R\otimes_AP^{n,\log}_A$ has the universal property; it induces an isomorphism
$T_\eta:\mathcal D^{\log}_x\to R[[e]]$, by the same argument, whose inverse $\phi_\eta$ is a log
formal coordinate at $x$. This applies, in particular, to the formal disc $D_q$ and the
punctured formal disc $D_q^\times$ at a closed point $q$ and to the formal neighbourhood $N_i$ of a
node (\cref{rec:nodal}).

If $\eta'=b\eta$ with $b\in A^\times$, resp.\ $b\in R^\times$, then
$\phi_{\eta'}=\phi_\eta\cdot k_{\eta,\eta'}$, where $k_{\eta,\eta'}\in\cG(A)$, resp.\ $\cG(R)$, is the substitution
\[
 e\mapsto\sum_{j\ge0}\frac{D_\eta^j(b)}{(j+1)!}\,e^{j+1}.
\]
This is checked on Taylor series. Write $r(e)$ for the displayed series, so that
$dr/de=\tau_\eta(b)$; recall that $D_\eta=b\,D_{\eta'}$ and $f_{\eta,m}=b\,f_{\eta',m}$. The series
$\tau_{\eta'}(a)(r(e))$ and $\tau_\eta(a)$ have the same constant term, and their derivatives in $e$
are $\tau_{\eta'}(D_{\eta'}a)(r(e))\,\tau_\eta(b)$ and $\tau_\eta(D_{\eta'}a)\,\tau_\eta(b)$. By
induction on the order in $e$, the two series agree for all $a$. Then $\chi_{\eta'}(m)(r(e))$ and
$\chi_\eta(m)$ have constant term $1$ and both satisfy $\partial F/\partial e=\tau_\eta(f_{\eta,m})F$,
so they are equal. Moreover $D_\eta(r)=dr/de-b$, with $D_\eta$ applied to the coefficients of $r$,
since $dr/de=\tau_\eta(b)$.

For a smooth curve $C$ and an affine open $U=\operatorname{Spec}A$, a generating log differential
is a generator $\eta$ of $\Omega_A$, and $T_\eta$ is the \emph{Taylor map}
$\mathcal D_{x_U}\to A[[e]]$, $a\otimes a'\mapsto a\sum_{j\ge0}D_\eta^j(a')\,e^j/j!$. At a closed
point $p\in U$, $\phi_\eta$ is the formal coordinate $z_p$ with $dz_p=\eta$ and $z_p(p)=0$; for
$\eta=dt$, $z_p=t-t(p)$.
\end{bpar}

\begin{proposition}
\label{prop:log-torsor}
Let $f:X\to S$ be a log curve, and let $x$ be a point of $X$ over $R$ at which the pullback of
$\omega_{X/S}$ is free. Then $\mathcal D^{\log}_x$ is isomorphic to $R[[e]]$ as an augmented
topological $R$-algebra. The functor $\mathcal P_{X/S}$ is a $\cG$-torsor over $X$, which has the sections
$\phi_\eta$ of \cref{rec:eta-coords} locally.
\end{proposition}

The hypothesis of \cref{prop:log-torsor}, that the pullback of $\omega_{X/S}$ along $x$ is free, holds
Zariski-locally on $\operatorname{Spec}R$, since $\omega_{X/S}$ is invertible, and it holds for
every point considered in this paper.

\begin{proof}
By \cref{lem:log-models}, $\mathcal P^{n,\log}_{X/S}$ is filtered by the powers of its augmentation
ideal, with
graded pieces $\omega_{X/S}^{\otimes j}$, $j\le n$, which are locally free; so
$x^*\mathcal P^{n,\log}_{X/S}$ is filtered with graded pieces $x^*\omega_{X/S}^{\otimes j}$. Choose
an element $h$ of the augmentation ideal of $\mathcal D^{\log}_x$ whose class generates
$x^*\omega_{X/S}$. The continuous augmented map $R[[e]]\to\mathcal D^{\log}_x$, $e\mapsto h$, is an
isomorphism on the graded pieces, hence an isomorphism. So, where $\mathcal D^{\log}_x\cong R[[e]]$,
the group $\cG(R)$ acts simply transitively on the log formal coordinates at $x$
(\cref{rec:frames}); since $\omega_{X/S}$ is invertible, generating log differentials $\eta$, and
with them the sections $\phi_\eta$ of \cref{rec:eta-coords}, exist locally, so $\mathcal P_{X/S}$ is
a $\cG$-torsor.
\end{proof}

\begin{bpar}[Marked points]
\label[bpar]{rec:log-structure}\label[bpar]{rec:log-difference}\label[bpar]{rec:log-coords}
Let $\Lambda\subset C$ be a finite set. Recall that the \emph{log structure on $C$ associated to
$\Lambda$}, denoted $\log\Lambda$, is the sheaf of monoids $\mathfrak M_\Lambda\subseteq\cO_C$ of
functions that are invertible on $C\setminus\Lambda$, with its inclusion into $\cO_C$
\cite{Kato}. With the trivial log structure on $\operatorname{Spec}\C$, $(C,\log\Lambda)$ is a log
curve whose marked points are the points of $\Lambda$, with sheaf of log differentials
$\omC(\log\Lambda)=\omC(\Lambda)$; we write $\mathcal P_{(C,\Lambda)}$ for its torsor of log
formal coordinates. The affine opens $U=\operatorname{Spec}A$ of the following two kinds form a
base of the topology of $C$:
\begin{itemize}[leftmargin=1.2em]
\item $U\cap\Lambda=\emptyset$; then $\mathfrak M_\Lambda(U)=A^\times$, and $U$ is of kind (a) in
  \cref{lem:log-models};
\item $U\cap\Lambda=\{\lambda\}$, and $U$ carries a function $t$ with a simple zero at $\lambda$,
  no other zero, and $dt$ nowhere zero; then every element of $\mathfrak M_\Lambda(U)$ is $ut^N$
  for unique $u\in A^\times$ and $N\ge0$, and $U$ is of kind (b), with $z=t$: so
  $P^{n,\log}_A=A[w]/(w^{n+1})$, with $\tau(t)=t(1+w)$ and $\chi(t)=1+w$.
\end{itemize}
On an open of the first kind contained in $U\setminus\{\lambda\}$, \cref{lem:log-models}
identifies $A[w]/(w^{n+1})$ with the algebra of principal parts, through $w=\tau(t)/t-1$. So off
$\Lambda$ the completed algebras of log principal parts are the $\mathcal D_x$, the torsor
$\mathcal P_{(C,\Lambda)}$ is $\mathcal P_C$, and the section $\phi_\eta$ of a generating log
differential $\eta$ is the section of $\eta$ as a nowhere-vanishing differential; at $\lambda$,
$\mathcal D^{\log}_\lambda=\C[[w]]$, where $1+w=\chi(t)$ is the ratio of the two copies of $t$.
Near $\lambda$, $\eta=dt/t$ is a generating log differential, with $D_\eta=t\,d/dt$ and
$f_{\eta,t}=1$; so its log Taylor map sends $w$ to $\exp(e)-1$, and the coordinate function of
$\phi_\eta$ is $\log(1+w)$. The dual derivation of every generating log differential vanishes on
$\Lambda$; so, for a second generating log differential $\eta'=b\eta$, $k_{\eta,\eta'}(\lambda)$ is
the scaling $e\mapsto b(\lambda)e$.
\end{bpar}

\begin{bpar}[Nodal curves]
\label[bpar]{rec:nodal}
Let $E$ be a finite set, and for each $i\in E$ let $Q_i^+\ne Q_i^-$ be points of $C$, all
distinct, and put $\Sigma=\{Q_i^\pm:i\in E\}$. The \emph{nodal curve} $C_0$ is defined to be the
curve obtained from $C$ by identifying $Q_i^+$ with $Q_i^-$ for every $i$: its functions are the
functions on $C$ that take equal values at $Q_i^+$ and $Q_i^-$, and $\nu:C\to C_0$ is the gluing
map. Recall that the \emph{standard log point} is $\operatorname{Spec}\C$ with the log structure
$\N\oplus\C^\times\to\C$, $(n,u)\mapsto0^nu$. An \'etale neighbourhood of a node carries
functions $x,y$ with $xy=0$ that identify the completed local ring with $\C[[x,y]]/(xy)$, where $x$
restricts to a formal coordinate $t_+$ at
$Q_i^+$ and to $0$ on the branch through $Q_i^-$, and $y$ restricts to a formal coordinate $t_-$
at $Q_i^-$ and to $0$ on the branch through $Q_i^+$. With the log structure generated on such
neighbourhoods by elements $m_x,m_y$ with values $x,y$, with $m_xm_y$ the image of the generator of the base,
and pulled back from the base away from the nodes, $C_0$ is a log curve over the standard log point, with no marked
points \cite[\S1.1, (1.1)]{FKato}. The \emph{formal neighbourhood} of the node $n_i=\nu(Q_i^\pm)$ is
$N_i=\operatorname{Spec}\widehat\cO_{C_0,n_i}$; the normalization of $N_i$ is
$D_{Q_i^+}\sqcup D_{Q_i^-}$, and $\widehat\cO_{C_0,n_i}$ is the ring of pairs
$(f_+,f_-)\in\C[[t_+]]\times\C[[t_-]]$ with $f_+(0)=f_-(0)$. The sheaf of log differentials
$\omega_{C_0}$ of $C_0$ over the standard log point is the dualizing sheaf of $C_0$
\cite[Prop.~1.2, (1.4)]{FKato}. Near a node it is generated by $d\log x=-d\log y$, which pulls
back to $d\log t_+$ on the branch through $Q_i^+$ and to $-d\log t_-$ on the branch through
$Q_i^-$; so a section $f\,d\log x$, with $f$ a function on $C_0$, has residues $f(Q_i^+)$ and
$-f(Q_i^-)=-f(Q_i^+)$ there. Hence the sections of $\omega_{C_0}$ over an open $W\subseteq C_0$
correspond to the sections $\eta$ of $\omC(\log\Sigma)$ over $\nu^{-1}(W)$ satisfying
$\Res_{Q_i^+}\eta+\Res_{Q_i^-}\eta=0$ for every node $n_i$ in $W$. Over $N_i$ the same description
holds on $D_{Q_i^+}\sqcup D_{Q_i^-}$ with the single residue condition at $n_i$.

On an \'etale neighbourhood $U=\operatorname{Spec}A$ of the node of kind (c) in
\cref{lem:log-models}, $\chi(m_y)=1+\gamma(w)$, where $\gamma(w)=(1+w)^{-1}-1$. Since
$\tau(y)=y(1+w)^{-1}$ lies in the ideal generated by $y$, $P^{n,\log}_A$ has a base change along
the restriction $y\mapsto0$ to the branch through $Q_i^+$, and by \cref{lem:log-models}(b) it is
the algebra of log principal parts of $(C,\log\{Q_i^+\})$ near $Q_i^+$, with coordinate
$w_+=w$; likewise the base change along $x\mapsto0$ is that of $(C,\log\{Q_i^-\})$ near $Q_i^-$,
with coordinate $w_-=\gamma(w)$. The base change to a branch is induced by the canonical map of
log structures to that branch, $(u,(k,l))\mapsto\bar u\,\bar x^{\,k-l}$ into $M_{A/(y)}^{\mathrm{gp}}$
on the branch through $Q_i^+$ (and likewise at $Q_i^-$), which is trivial on the sections coming
from the base; so it does not depend on the chart. So a log formal coordinate of $C_0$ at the node gives log formal
coordinates of $(C,\log\Sigma)$ at $Q_i^+$ and at $Q_i^-$, which correspond under the isomorphism
$\iota$ of completed algebras of log principal parts with $\iota(w_+)=\gamma(w_-)$.

Let $\Lambda\subset C\setminus\Sigma$ be finite. The log curve $X=(C_0,\log\Lambda)$ over the
standard log point is defined to be $C_0$ with the log structure
$\mathfrak M_{C_0}\oplus_{\cO^\times_{C_0}}\mathfrak M_\Lambda$, where $\mathfrak M_\Lambda\subseteq\cO_{C_0}$
is the sheaf of functions that are invertible on $C_0\setminus\Lambda$ (\cref{rec:log-structure}); its marked points are the points of $\Lambda$, its nodes are those of
$C_0$, and its sheaf of log differentials is $\omega_{C_0}(\Lambda)$. Near a marked point it is of
kind (b) in \cref{lem:log-models} over the standard log point, and near a node its log
structure is that of $C_0$. Off the nodes, the algebras of log principal parts of $X$ over the
standard log point and those of $(C,\log\Lambda)$ over $\operatorname{Spec}\C$ agree
(\cref{lem:log-models}(a),(b)), and hence so do their log formal coordinates and the
constructions of \cref{thm:bundle}; for $E=\emptyset$, these are the constructions for
$(C,\log\Lambda)$.
\end{bpar}

\subsection{The VOA bundle and chiral Lie algebras}
\label{thm:bundle}
Here we recall the sheaves on a curve attached to a vertex operator algebra.

\begin{bpar}[The representation $R_V$]
\label[bpar]{rec:RV}
The group $\cG$ acts algebraically on each finite-dimensional $V_{\le d}$ by a
representation $R_V$: on $\cG^+$ by finite exponentials of the $L(n)$,
$n\ge1$, where the infinitesimal change of coordinate $e^{n+1}D$ acts by $-L(n)$;
and on the scalings by $R_V(s_c)=c^{-L(0)}$. Since $L(n)\vac=0$ for $n\ge0$, $R_V(g)\vac=\vac$
for all $g$. Over $\C$ this is the representation of
\cite[\S6.3.1, (6.3.1)--(6.3.3), Lemma~6.3.2]{FBZ}, defined there for conformal vertex algebras
with grading bounded below; for $\omega=0$, $V$ is quasi-conformal, which suffices
\cite[Def.~6.3.4]{FBZ}.

We use $R_V$ on $\cG(R)$ for every commutative $\C$-algebra $R$. An element $g$ of $\cG^+(R)$ is
$\exp(X)$ for a unique $X=\sum_{n\ge1}c_n\,e^{n+1}D$, where each $c_n$ is a polynomial with
rational coefficients in the coefficients of $g(e)$, and $R_V(g)=\exp(-\sum_nc_nL(n))$ on
$V_{\le d}\otimes R$; the sums are finite there, since $L(n)$ lowers the weight by $n$ and
weights are bounded below. For $g=s_{a_1}g_+$ with $g_+\in\cG^+(R)$,
$R_V(g)=a_1^{-L(0)}R_V(g_+)$. So the matrix entries of $R_V(g)$ on $V_{\le d}$ are polynomials
in $a_1^{\pm1}$ and finitely many of the further coefficients $a_2,a_3,\dots$ of $g(e)$, and
$R_V$ commutes with ring maps $R\to R'$. The map $R_V$ is a homomorphism on $\cG(R)$: for
$g=\exp(X)$ and $k$ in $\cG^+(R)$, the operators $R_V(\exp(sX)k)$ and
$\exp(-s\sum_nc_nL(n))\,R_V(k)$ on $V_{\le d}\otimes R[s]$ are polynomial in $s$, agree at
$s=0$ and satisfy the same linear differential equation in $s$, because the assignment
$e^{n+1}D\mapsto-L(n)$, $n\ge1$, respects brackets; and the scalings are treated through
$s_c\,(e^{n+1}D)\,s_c^{-1}=c^n\,e^{n+1}D$ and $c^{-L(0)}L(n)\,c^{L(0)}=c^nL(n)$. On
$V_{\le d}/V_{\le d-1}$, $R_V(g)$ acts by $a_1^{-d}$, where $g(e)=a_1e+\cdots$.
\end{bpar}

\begin{definition}
\label{def:log-VOA}
Let $X\to S$ be a log curve (\cref{rec:log-curves}). The \emph{log VOA bundle} of $X$ over $S$
is defined to be the bundle associated with $\mathcal P_{X/S}$ (\cref{prop:log-torsor}) and $R_V$,
\[
 \cV_{X/S}=\mathcal P_{X/S}\times^{\cG}V=(\mathcal P_{X/S}\times V)/\bigl((\phi g,v)\sim(\phi,R_V(g)v)\bigr),
\]
the union of the $\cV_{X/S,\le d}=\mathcal P_{X/S}\times^{\cG}V_{\le d}$; we write $[\phi,v]$ for
the class of $(\phi,v)$, and $(\cV\otimes\omega)_{X/S}=\cV_{X/S}\otimes\omega_{X/S}$. A generating
log differential $\eta$ on $U'$ gives the \emph{$\eta$-trivialization}
$V\otimes\cO_{U'}\cong\cV_{X/S}|_{U'}$ by $a\mapsto[\phi_\eta,a]$. For $\eta$ at a point $x$ as in
\cref{rec:eta-coords}, the same formula trivializes the fibre at $x$. For a smooth curve $C$, with the trivial log structures, the log VOA
bundle is called the \emph{VOA bundle} and written $\cV$. We write $\cV(\log\Lambda)$ for the log
VOA bundle of $(C,\log\Lambda)$ (\cref{rec:log-structure}), $\cV_{C_0}$ for that of a nodal curve
$C_0$, and $\cV_X$ for that of $X=(C_0,\log\Lambda)$ (\cref{rec:nodal}), with pieces
$\cV_{\le d}$, $\cV(\log\Lambda)_{\le d}$, $\cV_{C_0,\le d}$ and $\cV_{X,\le d}$, and
$(\cV\otimes\omega)_{C_0}=\cV_{C_0}\otimes\omega_{C_0}$.
\end{definition}

\begin{bpar}[The filtration]
\label[bpar]{rec:bundle}
At a point $x$ over $R$ at which $\mathcal P_{X/S}(x)$ is nonempty, the fibre of
$\cV_{X/S,\le d}$ is $\mathcal P_{X/S}(x)\times^{\cG(R)}(V_{\le d}\otimes R)$, a free $R$-module of
rank $\dim V_{\le d}$, compatibly with ring maps $R\to R'$. For the maps $x_U$ of the affine
schemes $U$ of \cref{lem:log-models} that carry a generating log differential, these modules
define the vector bundle $\cV_{X/S,\le d}$ (\cref{prop:log-torsor}); the $\eta$-trivializations
identify it with $V_{\le d}\otimes\cO$, compatibly with $d$, so it is a subbundle of
$\cV_{X/S,\le d+1}$. Moreover
\[
 \cV_{X/S,\le d}/\cV_{X/S,\le d-1}\cong V_{(d)}\otimes\omega_{X/S}^{\otimes(-d)},
\]
where the class of $[\phi_\eta,a]$, for $a\in V_{(d)}$, corresponds to $a\otimes\eta^{\otimes(-d)}$.
This does not depend on $\eta$: for $\eta'=b\eta$, the section
$[\phi_{\eta'},a]=[\phi_\eta,R_V(k_{\eta,\eta'})a]$ is $b^{-d}[\phi_\eta,a]$ modulo
$\cV_{X/S,\le d-1}$, as $k_{\eta,\eta'}(e)=be+\cdots$ (\cref{rec:eta-coords,rec:RV}), and
$\eta'^{\otimes(-d)}=b^{-d}\eta^{\otimes(-d)}$. The vacuum $\vac$ is a global section of
$\cV_{X/S,\le0}$, since $R_V(g)\vac=\vac$. For a smooth curve, $\cV$, its filtration and the
graded pieces are those of Frenkel and Ben-Zvi \cite[Def.~6.5.1, \S\S6.5.3, 6.5.9]{FBZ}.
\end{bpar}

\begin{bpar}[Translated coordinates]
\label[bpar]{rec:translated}
For a function $t$ on an open $U'\subseteq C$ with $dt$ nowhere zero, the $dt$-trivialization
(\cref{def:log-VOA}) is called the \emph{$t$-trivialization}; the coordinate of $dt$ at a point $p$
is $t-t(p)$ (\cref{rec:eta-coords}). A formal coordinate $t$ at $q$ is treated in the same way,
with the derivation $d/dt$ of $\C[[t]]$ (\cref{rec:eta-coords}): it gives the translated
coordinates $t-t(p)$ at the points of $D_q$, and so the $t$-trivialization
$\cV|_{D_q}\cong V\otimes\C[[t]]$ (and likewise over $\C((t))$). A vector $a\in V$ defines a
section of $\cV|_{D_q}$ with constant value $a$ in the $t$-trivialization. We call this section
\emph{$t$-constant} and still denote it by $a$. In the $t$-trivialization,
$\Gamma(D_q^\times,\cV_{\le d}\otimes\omC)=V_{\le d}\otimes\C((t))\,dt$, and for $a\in V$ and
$m\in\Z$ we put
\[
 a_{[m]}=a\otimes t^m\,dt\in\Gamma(D_q^\times,\cV\otimes\omC).
\]
In the same way, let $x$ be a point over $R$ (\cref{rec:difference}), with a formal coordinate $\phi$, and let $h=\phi(e)$, so
that $\mathcal D_x=R[[h]]$. The points $\operatorname{Spec} R[[h]]\to C$ and
$\operatorname{Spec} R((h))\to C$, which factor through the same affine open, are called the formal
disc and the punctured formal disc at $x$ (for $R=\C$ and $x=q$ they correspond to $D_q$ and
$D_q^\times$). The coordinates of $\eta=dh$ at them (\cref{rec:eta-coords}, with the derivation
$d/dh$) are the translated coordinates of $\phi$, and through them the sections of $\cV_{\le d}$
over the two are $V_{\le d}\otimes R[[h]]$ and $V_{\le d}\otimes R((h))$. If $\phi$ is replaced by
$\phi g$ with $g\in\cG(R)$, then $h$ is replaced by $g(h)$, and, by \cref{rec:eta-coords} for
$d(g(h))=g'(h)\,dh$, the translated coordinates of $\phi g$ are those of $\phi$ multiplied by
$g_h\in\cG(R[[h]])$, $g_h(e)=g(h+e)-g(h)$. In particular, for formal coordinates $t$ and $t'=\alpha(t)$ at a closed point $q$, a $t'$-constant
state $a$ is $R_V(\alpha_t)a$ in the $t$-trivialization, where $\alpha_t(e)=\alpha(t+e)-\alpha(t)$
(\cref{def:log-VOA}).
\end{bpar}

\begin{bpar}[The connection]
\label[bpar]{rec:connection}
Let $X\to S$ be a log curve. There is a connection
$\nabla:\cV_{X/S}\to\cV_{X/S}\otimes\omega_{X/S}$, given in the $\eta$-trivialization of a
generating log differential $\eta$ (\cref{def:log-VOA}) by
\[
 \nabla(fa)=(D_\eta(f)\,a+f\,Ta)\,\eta;
\]
in a coordinate, that is, for $\eta=dt$, $\nabla(a\otimes g)=(Ta\otimes g+a\otimes g')\,dt$. It
maps $\cV_{X/S,\le d}$ into $\cV_{X/S,\le d+1}\otimes\omega_{X/S}$, as $T$ raises the weight by
one, and $\vac$ is horizontal, since $T\vac=0$. For a smooth curve this is the connection of
\cite[Thm.~6.6.3, Remark~6.6.11]{FBZ}. The local formulas are compatible with \'etale maps
between the affine schemes $U=\operatorname{Spec}A$ of \cref{lem:log-models}, so the connection is
defined once the right-hand side is shown not to depend on $\eta$. This amounts to the identity
$D_\eta(R_V(k)^{-1})+b\,T\,R_V(k)^{-1}=R_V(k)^{-1}\,T$ for $\eta'=b\eta$ and
$k=k_{\eta,\eta'}$ (\cref{rec:eta-coords}). As in the proof of
\cite[Thm.~6.6.3]{FBZ}, it follows from three facts, in which a vector field
$\sum_{n\ge-1}c_n\,e^{n+1}D$ is given the operator $-\sum_nc_nL(n)$: the representation $R_V$
is compatible with the action of $\cG$ by
conjugation on the vector fields $\xi(e)D$, including $D$ itself, which acts by $-T$; the
derivative $D_\eta(R_V(k))\,R_V(k)^{-1}$ is the operator attached to the vector field
$[D_\eta,k]k^{-1}$; and the series $r$ of \cref{rec:eta-coords} satisfies $D_\eta(r)=dr/de-b$,
so that $[D_\eta,k]k^{-1}=D-b\,kDk^{-1}$. Here the element $k$ of
$\cG(A)$ acts as an automorphism of $A[[e]]$, the derivation $D_\eta$ acts on $A[[e]]$ and on
the matrix entries of $R_V(k)$ through the coefficients, and $[D_\eta,k]$ is the commutator of
these two operators on $A[[e]]$. Over the ring $A$ the first two facts are proved as follows.
For a vector field $X=\sum_{n\ge0}c_n\,e^{n+1}D$ with coefficients in $A$, the element
$1+\epsilon X$ of $\cG(A[\epsilon]/(\epsilon^2))$ is sent by $R_V$ to $1-\epsilon\sum_nc_nL(n)$.
So the homomorphism property of $R_V$ and its compatibility with ring maps (\cref{rec:RV}) give
the first fact for these vector fields and, applied to the ring map $a\mapsto a+\epsilon D_\eta(a)$
from $A$ to $A[\epsilon]/(\epsilon^2)$, the second. The first fact for $D$ follows, as the
homomorphism property in \cref{rec:RV}, from the fact that the assignment $e^{n+1}D\mapsto-L(n)$,
$n\ge-1$, respects brackets: the central term of the Virasoro relations vanishes for indices
$m,n\ge-1$. The same argument applies over the rings $R$ of \cref{rec:eta-coords}, and gives
$\nabla$ in the $\eta$-trivialization on $D_q$, $D_q^\times$ and $N_i$ by the same formula.
\end{bpar}

\begin{bpar}[The inversion operators]
\label[bpar]{rec:Theta}
For a commutative $\C$-algebra $R$ and $u\in R^\times$ we put
\[
 \Theta(u)=e^{u^{-1}L(1)}(-u^2)^{L(0)},\qquad
 \Theta(u)a=(-1)^k\sum_{j\ge0}\frac{u^{2k-j}}{j!}\,L(1)^ja\quad(a\in V_{(k)}),
\]
on $V\otimes R$, a finite sum on each $V_{\le d}$, and $\Theta=\Theta(1)=e^{L(1)}(-1)^{L(0)}$.
These operators come from the inversion $y\mapsto1/y$ of $\PP^1$ (\cref{lem:C1}).
\end{bpar}

\begin{lemma}
\label{lem:C1}
\label{lem:vartheta-inv}
\begin{enumerate}[label=\textup{(\alph*)}]
\item On $\PP^1$ let $y$ be an affine coordinate, $u=1/y$, and $\mathbb G_m=\{y\ne0,\infty\}$.
  At a point of $\mathbb G_m$, let $\phi_y$ and $\phi_u$ be the translated coordinates of $y$ and
  $u$ there (\cref{rec:translated}), and $g=\phi_y^{-1}\phi_u\in\cG$ the change between them;
  $s_c$, $D$ and $R_V$ are as in \cref{rec:frames,rec:RV}. Then $g(e)=1/(y+e)-1/y$,
  \[
   g=s_{-y^{-2}}\circ\exp(y\,e^2D),\qquad
   R_V(g)=(-y^{-2})^{-L(0)}e^{-yL(1)},\qquad R_V(g)^{-1}=\Theta(u),
  \]
  and for $a\in V_{(k)}$, the $y$-constant section $a^{(y)}$ and the
  $u$-constant sections $(\cdot)^{(u)}$ satisfy, over $\mathbb G_m$,
  \[
   a^{(y)}=(-1)^ku^{2k}\sum_{j\ge0}\frac{u^{-j}}{j!}\bigl(L(1)^ja\bigr)^{(u)}.
  \]
\item Let $\gamma\in\cG$ be the substitution $\gamma(e)=(1+e)^{-1}-1=-e/(1+e)$. Then
  $\gamma^2=1$, and
  \[
   \Theta=R_V(\gamma)=e^{L(1)}(-1)^{L(0)}=(-1)^{L(0)}e^{-L(1)},\qquad \Theta^2=\id_V.
  \]
\end{enumerate}
\end{lemma}

\begin{proof}
(a) Products in $\cG$ follow the convention of \cref{rec:frames}. By \cref{rec:eta-coords}, with
$\eta=dy$ and $\eta'=du=u'(y)\,dy$, the change $g=k_{\eta,\eta'}$ is the substitution
$g(e)=u(y+e)-u(y)=-y^{-2}e/(1+e/y)$; for $\delta=\lambda e^2D$,
$\exp\delta(e)=e/(1-\lambda e)$, so $(s_c\circ\exp\delta)(e)=ce/(1-\lambda ce)$,
which is $g(e)$ for $c=-y^{-2}$, $\lambda=y$. By \cref{rec:RV}, with $e^2D$ acting by $-L(1)$,
$R_V(g)=(-y^{-2})^{-L(0)}e^{-yL(1)}$, and $R_V(g)^{-1}=e^{yL(1)}(-y^{-2})^{L(0)}$, which is
$\Theta(u)$ with $y=u^{-1}$. Then $a^{(y)}=[\phi_u,R_V(g)^{-1}a]$; only finitely many terms act on
$V_{\le k}$.
(b) At the point $y=1$, the substitution $g$ of (a) is $\gamma$, so
$R_V(\gamma)=(-1)^{-L(0)}e^{-L(1)}=(-1)^{L(0)}e^{-L(1)}$ and $R_V(\gamma)^{-1}=\Theta(1)=\Theta$.
Substituting $\gamma(e)$ into $\gamma$ gives $e$, so $\gamma^2=1$ in $\cG$.
Since $R_V$ is a homomorphism (\cref{rec:RV}), $R_V(\gamma)^2=R_V(\gamma^2)=\id_V$. Hence
$R_V(\gamma)=R_V(\gamma)^{-1}=\Theta$, which gives the displayed expressions for $\Theta$ and
$\Theta^2=\id_V$.
\end{proof}

\begin{proposition}
\label{prop:log-VOA}
Let $\Lambda\subset C$ be finite, and let $j:C\setminus\Lambda\to C$ be the inclusion.
\begin{enumerate}[label=\textup{(\alph*)}]
\item On $C\setminus\Lambda$, $\cV(\log\Lambda)_{\le d}$ and its $\eta$-trivializations are those
  of $\cV_{\le d}$ (\cref{rec:log-structure}).
\item As subsheaves of $j_*(\cV|_{C\setminus\Lambda})$,
  $\cV(\log\Lambda)_{\le d}=\sum_{k\le d}\cV_{\le k}(-k\Lambda)$. In the $t$-trivialization,
  for a formal coordinate $t$ at $\lambda\in\Lambda$,
  $\cV(\log\Lambda)_{\le d}|_{D_\lambda}=\bigoplus_{k\le d}V_{(k)}\otimes t^k\C[[t]]$.
\item Let $\lambda\in\Lambda$ and let $h\in\cG$ be the substitution $h(e)=\log(1+e)$. Take $t$ to
  be either a function on $U\ni\lambda$ as in \cref{rec:log-structure} or a formal coordinate at
  $\lambda$. Work over $U\setminus\{\lambda\}$ in the first case and over $D_\lambda^\times$ in the
  second. In either case the section equal to $a\in V$ in the $dt/t$-trivialization is
  $t^{L(0)}R_V(h)a$ in the $t$-trivialization.
\end{enumerate}
\end{proposition}

\begin{proof}
(c) Put $\eta=dt/t=t^{-1}dt$. By \cref{rec:eta-coords}, at a point $p\ne\lambda$, resp.\ at the
tautological point of $D_\lambda^\times$ over $\C((t))$, $k_{dt,\eta}$ is the substitution
$e\mapsto\log(1+e/t)$, with $t=t(p)$ in the first case, which is the product $s_{1/t}\,h$ in $\cG$.
Since $R_V(s_c)=c^{-L(0)}$ (\cref{rec:RV}), $[\phi_\eta,a]=[\phi_{dt},t^{L(0)}R_V(h)a]$.
(b) As $h\in\cG^+$, $R_V(h)a-a$ has lower weight than $a$, so, by (c) and induction on the
weight, the sections equal to $a\in V_{\le d}$ in the $\eta$-trivialization span
$\bigoplus_{k\le d}V_{(k)}\otimes t^k\cO$ near $\lambda$, for $t$ a function, and this is
$\sum_{k\le d}\cV_{\le k}(-k\Lambda)$ there. For an arbitrary formal coordinate $t$ at $\lambda$,
$\cV_{\le k}|_{D_\lambda}=V_{\le k}\otimes\C[[t]]$ in the $t$-trivialization; so on $D_\lambda$
the sum is $\sum_{k\le d}V_{\le k}\otimes t^k\C[[t]]=\bigoplus_{k\le d}V_{(k)}\otimes t^k\C[[t]]$.
\end{proof}

\begin{definition}
\label{def:ev}
Let $\Lambda\subset C$ be finite, $\lambda\in\Lambda$, and $t$ a formal coordinate at $\lambda$. In
the $t$-trivialization, write a section $F$ of $\cV(\log\Lambda)$ over $D_\lambda$ as
$\sum_kF_k$ with $F_k\in V_{(k)}\otimes t^k\C[[t]]$, and a section $\sigma$ of
$\cV(\log\Lambda)\otimes\omC(\log\Lambda)$ as $\sum_k\sigma_k\,dt$ with
$\sigma_k\in V_{(k)}\otimes t^{k-1}\C[[t]]$ (\cref{prop:log-VOA}(b)). We define
\[
 \operatorname{ev}_\lambda F=\sum_k(t^{-k}F_k)(0),\qquad
 \operatorname{ev}_\lambda\sigma=\sum_k(t^{1-k}\sigma_k)(0)\qquad\text{in }V.
\]
We also put $R_0=L(0)+T$, an operator on $V$.
\end{definition}

In the coordinate $t$ of \cref{def:ev}, the component of $F\otimes dt/t$ in $V_{(k)}$ is
$t^{-1}F_k\,dt$, so that $\operatorname{ev}_\lambda(F\otimes dt/t)=\operatorname{ev}_\lambda F$.

\begin{lemma}
\label{lem:ev}
In the setting of \cref{def:ev}:
\begin{enumerate}[label=\textup{(\alph*)}]
\item Both maps are independent of $t$.
  The vector $\operatorname{ev}_\lambda F$ is the representative of the value of $F$ at $\lambda$ in
  the log formal coordinate at $\lambda$ whose coordinate function is $w$
  (\cref{rec:log-difference}), formed with $1+w=\chi(t)$ for any local parameter $t$ at $\lambda$
  on an \'etale neighbourhood, or any formal coordinate $t$ at $\lambda$.
\item $\operatorname{ev}_\lambda(\nabla F)=R_0\operatorname{ev}_\lambda F$.
\end{enumerate}
\end{lemma}

\begin{proof}
(a) Let $t'=ut$ be another formal coordinate and $a\in V_{(k)}$. The $t'$-constant state $a$ is
$(dt'/dt)^{-k}a$ plus regular multiples of states of lower weight (\cref{rec:bundle,rec:RV}). So
$a\otimes t'^k$ is $(t'/t)^k(dt'/dt)^{-k}\,a\otimes t^k$ plus terms $g\,b\otimes t^k$ with $g$
regular and $\wt b<k$. The factor $(t'/t)^k(dt'/dt)^{-k}$ is $1$ at $\lambda$, and the other
terms have $\operatorname{ev}_\lambda=0$ in the coordinate $t$; so $\operatorname{ev}_\lambda F$ is
independent of $t$. The identity $\operatorname{ev}_\lambda(F\otimes dt/t)=\operatorname{ev}_\lambda F$
after \cref{def:ev} holds in each coordinate, and $dt'/t'=(1+tu'/u)\,dt/t$ with a factor that is $1$ at
$\lambda$; so $\operatorname{ev}_\lambda\sigma$ is independent of $t$ as well. For the last
assertion, since $\operatorname{ev}_\lambda$ does not depend on $t$, take $t$ to be a function on an affine open $U\ni\lambda$ as in \cref{rec:log-difference}.
Then $e\mapsto w$ is a log formal coordinate $\psi_t$ over $U$. At a point $p\ne\lambda$ its
coordinate function is $(t-t(p))/t(p)$, the translated coordinate scaled by $t(p)^{-1}$; so by
\cref{rec:RV} the section equal to $a$ in the trivialization of $\psi_t$ is $t^{L(0)}a$ in the
$t$-trivialization. Hence the representative at $\lambda$ of $F=\sum_jg_j\,t^{L(0)}a_j$ is
$\sum_jg_j(\lambda)a_j=\operatorname{ev}_\lambda F$. At $\lambda$ the element $w$ does not depend on
$t$: for $t'=ut$ with $u$ a unit, $\chi(t')=\chi(t)\chi(u)$, and $\chi(u)=\tau(u)/u$ is
$1$ at $\lambda$, because $\tau(t)=t(1+w)$ vanishes at $\lambda$ and so $\tau(u)=u(\lambda)$ there:
$u-u(\lambda)=tv$ with $v$ regular near $\lambda$, as $t$ has a simple zero at $\lambda$, and
$\tau(u)-u(\lambda)=\tau(t)\tau(v)$. The argument is the same for $t$ and $t'$ local parameters on
an \'etale neighbourhood, or formal coordinates, at $\lambda$.
(b) For $b\in V_{(k)}$,
$\nabla(b\otimes t^k)=(Tb\otimes t^k+k\,b\otimes t^{k-1})\,dt$, and $Tb\in V_{(k+1)}$; so
$\operatorname{ev}_\lambda\nabla(b\otimes t^k)=Tb+kb$. The higher-order terms of $F$ contribute $0$.
\end{proof}

For a nodal curve $C_0$ as in \cref{rec:nodal} we write
$(\cV\otimes\omega)_{C_0,\le d}=\cV_{C_0,\le d}\otimes\omega_{C_0}$. The isomorphism $\iota$ of
\cref{rec:nodal} acts on the fibres at the points $Q_i^\pm$ through the log formal coordinates:
for a log formal coordinate $\phi$ at $Q_i^+$ and $a\in V$, it sends $[\phi,a]$, in the fibre of
$\cV(\log\Sigma)$ at $Q_i^+$, to $[\iota\phi,a]$, in the fibre at $Q_i^-$; and on the fibres of
$\omC(\log\Sigma)$ it sends $d\log t_+$ to $-d\log t_-$.

\begin{proposition}
\label{def:nodal-bundle}
\label{prop:nodal-explicit}
Let $C_0$ be a nodal curve as in \cref{rec:nodal}, over the standard log point $S$, and let
$\Theta=e^{L(1)}(-1)^{L(0)}$ (\cref{rec:Theta}). Let $W$ be either an open of $C_0$, with
$\widetilde W=\nu^{-1}(W)$, or the formal neighbourhood $N_i$ of a node, with
$\widetilde W=D_{Q_i^+}\sqcup D_{Q_i^-}$ (\cref{rec:nodal}). Under the maps of log formal
coordinates of \cref{rec:nodal}:
\begin{enumerate}[label=\textup{(\alph*)}]
\item the sections of $\cV_{C_0,\le d}$ over $W$ correspond to the sections $F$ of
  $\cV(\log\Sigma)_{\le d}$ over $\widetilde W$ whose value at $Q_i^-$ is the image under $\iota$
  of their value at $Q_i^+$, for every node in $W$; this
  condition is $\operatorname{ev}_{Q_i^-}F=\Theta\operatorname{ev}_{Q_i^+}F$;
\item the sections of $(\cV\otimes\omega)_{C_0,\le d}$ over
  $W$ correspond to the sections $\sigma$ of $\cV(\log\Sigma)_{\le d}\otimes\omC(\log\Sigma)$ over
  $\widetilde W$ with $\operatorname{ev}_{Q_i^-}\sigma=-\Theta\operatorname{ev}_{Q_i^+}\sigma$ for
  every node in $W$;
\item near a node, and on $N_i$, the $d\log x$-trivialization of $\cV_{C_0}$ corresponds to the
  $d\log t_+$-trivialization of $\cV(\log\Sigma)$ near $Q_i^+$ and to its
  $(-d\log t_-)$-trivialization near $Q_i^-$.
\end{enumerate}
\end{proposition}

\begin{proof}
Off the nodes, the log structure of $C_0$ is pulled back from the base, so its log
differentials and log formal coordinates there are those of $C\setminus\Sigma$
(\cref{lem:log-models}(a)), and the maps of log formal coordinates are the identity there. By \'etale descent it suffices to treat, besides $N_i$, an \'etale
neighbourhood $U=\operatorname{Spec}A$ of the node of kind (c) in \cref{lem:log-models} with a
single point over the node, with $\widetilde U=\operatorname{Spec}A/(y)\sqcup\operatorname{Spec}A/(x)$
in place of $\widetilde W$. Over $U$ put $(R,R_+,R_-)=(A,A/(y),A/(x))$. Over $N_i$ put
$(R,R_+,R_-)=(\widehat\cO_{C_0,n_i},\C[[t_+]],\C[[t_-]])$. As $\C[x,y]/(xy)=\C[x]\times_\C\C[y]$ and
$A$ is flat over it with a single point over the node, $R$ is the ring of pairs
$(f_+,f_-)\in R_+\times R_-$ with $f_+(Q_i^+)=f_-(Q_i^-)$; for $\widehat\cO_{C_0,n_i}$ this is
\cref{rec:nodal}.

(c) The log differential $\eta=d\log x$ generates $\omega_{C_0}$ on $U$ and on $N_i$, with
$D_\eta(x)=x$, $D_\eta(y)=-y$, $f_{\eta,m_x}=1$ and $f_{\eta,m_y}=-1$; and $D_\eta$ induces
$t_+\,d/dt_+$ on $R_+$ and $-t_-\,d/dt_-$ on $R_-$, the derivations of $d\log t_+$ and
$-d\log t_-$. So the base changes of \cref{rec:nodal} carry the log Taylor map of $\eta$
(\cref{rec:eta-coords}), with $\tau_\eta(x)=xe^e$, $\tau_\eta(y)=ye^{-e}$, $\chi_\eta(m_x)=e^e$ and
$\chi_\eta(m_y)=e^{-e}$, to those of $d\log t_+$ and of $-d\log t_-$, and $\phi_\eta$ to
$\phi_{d\log t_+}$ and $\phi_{-d\log t_-}$.

(a) By (c), in the $\eta$-trivialization the sections of $\cV_{C_0,\le d}$ over $U$, resp.\ $N_i$,
are the elements of $V_{\le d}\otimes R$, that is, the pairs $(F_+,F_-)$ with
$F_\pm\in V_{\le d}\otimes R_\pm$ in the trivializations of (c) and $F_+(Q_i^+)=F_-(Q_i^-)$. The log
formal coordinates $\phi_\eta$ at $Q_i^+$ and at $Q_i^-$ are images of $\phi_\eta$ at the node, so
$\iota$ carries the first to the second, and this condition says that the values of $F$ at
$Q_i^\pm$ correspond under $\iota$. For the second form, let $\psi_\pm$ be the log formal coordinates
at $Q_i^\pm$ with coordinate functions $w_\pm$ (\cref{rec:log-structure}); by \cref{lem:ev}(a),
the value of $F$ at $Q_i^\pm$ is $[\psi_\pm,\operatorname{ev}_{Q_i^\pm}F]$. As
$\iota(w_+)=\gamma(w_-)$, $\iota\psi_+=\psi_-\cdot\gamma$ for the substitution $\gamma$ of
\cref{lem:C1}(b), and $\iota[\psi_+,a]=[\psi_-,R_V(\gamma)a]=[\psi_-,\Theta a]$.
(b) The sections of $\omega_{C_0}$ over $U$, resp.\ $N_i$, are the $f\eta$ with $f\in R$, and $\eta$
corresponds to $d\log t_+$ and to $-d\log t_-$ (\cref{rec:nodal}); since
$\operatorname{ev}_\lambda(F\otimes dt/t)=\operatorname{ev}_\lambda F$ (the identity after
\cref{def:ev}), (b) follows from (a).
\end{proof}

\begin{definition}
\label{def:Gfin}
The \emph{finite-piece} sections are defined to be
$\Gfin(D_q^\times,\cV\otimes\omC)=\bigcup_d\Gamma(D_q^\times,\cV_{\le d}\otimes\omC)$, and
similarly $\Gfin(D_q^\times,\cV)=\bigcup_d\Gamma(D_q^\times,\cV_{\le d})$. For a sheaf $\mathcal A$,
$\mathcal A(*q)=\varinjlim_m\mathcal A(mq)$ allows poles of any order at $q$. Let $\mathcal A$
denote either $\cV\otimes\omC$ or $\cV$. For an $\cO_{D_q}$-submodule $\cF$ of
$\mathcal A(*q)|_{D_q}$ we write $\Gfin(D_q,\cF)=\Gamma(D_q,\cF)\cap\Gfin(D_q^\times,\mathcal A)$. For the formal
neighbourhood $N_i$ of a node of a nodal curve $C_0$ (\cref{rec:nodal}) we write
$\Gfin(N_i,(\cV\otimes\omega)_{C_0})=\bigcup_d\Gamma(N_i,(\cV\otimes\omega)_{C_0,\le d})$, regarded,
through \cref{def:nodal-bundle} and \cref{prop:log-VOA}(a), as a subspace of
$\Gfin(D_{Q_i^+}^\times,\cV\otimes\omC)\oplus\Gfin(D_{Q_i^-}^\times,\cV\otimes\omC)$.
\end{definition}

Over an open $U\subseteq C$, every section of $\cV\otimes\omC$ or of $\cV$ lies in some finite piece
$\Gamma(U,\cV_{\le d}\otimes\omC)$ or $\Gamma(U,\cV_{\le d})$.

\begin{bpar}[The residue action]
\label[bpar]{rec:residue}\label[bpar]{prop:residue-F-point}
Let $x$ be a point over a commutative $\C$-algebra $R$ (\cref{rec:difference}), with a formal
coordinate $\phi$, and let $h=\phi(e)$. In the translated coordinates of $\phi$
(\cref{rec:translated}), the finite-piece sections of $\cV\otimes\omC$ over the punctured formal
disc at $x$ are the elements of $V\otimes R((h))\,dh$, and the \emph{residue action} is the
$R$-linear map $\gamma_x$ from them to $\End_R(\cV_x)$ given by
$a\otimes g\,dh\mapsto\Res_zg(z)Y(a,z)\,dz$. It does not depend on $\phi$, and it kills
$\nabla$-exact sections. For a closed point $p$ ($R=\C$) it is the map
$\gamma_p:\Gfin(D_p^\times,\cV\otimes\omC)\to\End(\cV_p)$ (\cref{def:Gfin}) of
\cite[\S6.5.8, (6.5.3)]{FBZ}, with $\gamma_p(a_{[j]})=a_{(j)}$ in every formal coordinate at $p$;
for it, the two properties are \cite[Thm.-Def.~6.5.4, Cor.~6.6.9]{FBZ}.

The independence of $\phi$ rests on the covariance of the vertex operation: for $g\in\cG(R)$,
\begin{equation}
\label{eq:covariance}
 Y(a,h)=R_V(g)\,Y\bigl(R_V(g_h)^{-1}a,\,g(h)\bigr)\,R_V(g)^{-1},\qquad g_h(e)=g(h+e)-g(h),
\end{equation}
where the coefficients in $h$ of $R_V(g_h)^{-1}a$ are taken out of $Y$ and are not substituted;
for $R=\C$ this is \cite[Lemma~6.5.6, (6.5.1)]{FBZ}, credited there to Huang. The translated
coordinates of $\phi g$ are those of $\phi$ multiplied by $g_h\in\cG(R[[h]])$
(\cref{rec:translated}), so the independence follows from \eqref{eq:covariance} together with
the invariance of the residue under the substitution of $g(h)$ for $h$; and $\gamma_x$ kills
$\nabla$-exact sections, since $Y(Ta,h)=\partial_hY(a,h)$. Over a ring, \eqref{eq:covariance} is
proved as follows. For
a scaling it is a computation with weights. The right-hand sides of \eqref{eq:covariance}, for
varying $g$, define an action of $\cG(R)$ on the bilinear maps that can take the place of $Y$,
by the homomorphism property of $R_V$ (\cref{rec:RV}) and the rule $(gk)_h=g_h\,k_{g(h)}$. For $X=\xi(e)D$ with
$\xi=\sum_{n\ge1}c_ne^{n+1}$, this action fixes $Y$ to first order along $X$, which is the
identity
\[
 \sum_{n\ge1}c_n\,[L(n),Y(a,h)]
 =\sum_{j\ge1}\frac{\xi^{(j)}(h)}{j!}\,Y(L(j-1)a,h)+\xi(h)\,\partial_hY(a,h),
\]
a consequence of the commutator formula for $\omega$ and of $L(-1)=T$. Hence, for
$g_s=\exp(sX)\in\cG^+(R[s])$, each coefficient of the right-hand side of \eqref{eq:covariance},
applied to a vector, is a polynomial in $s$ whose derivative vanishes; so it equals its value
at $s=0$, which is the left-hand side. Every element of $\cG(R)$ is the product of a scaling
and some $\exp(X)$.
\end{bpar}

\begin{definition}
\label{def:chiral-lie}
For an open $U\subseteq C$ and a point $q$, the \emph{chiral Lie algebras} of
$U$ and of the punctured formal disc at $q$ are defined to be
\[
 \cL(U)=\Gamma(U,\cV\otimes\omC)/\nabla\Gamma(U,\cV),\qquad
 \fL_q=\Gfin(D_q^\times,\cV\otimes\omC)/\nabla\Gfin(D_q^\times,\cV),
\]
and $\fL_{\Qb}=\bigoplus_j\fL_{Q_j}$ for a finite set $\Qb$ of points $Q_j$. Suppose $C$ is
projective and $\Pb$ and $\Qb$ are disjoint finite sets of points. Denote the restriction maps of
the chiral Lie algebra $\gPQ$ by $\varphi:\gPQ\to\fL_{\Qb}$ and
$\operatorname{res}_{P_i}:\gPQ\to\fL_{P_i}$ for $P_i\in\Pb$.
For a log curve $X=(C_0,\log\Lambda)$ (\cref{rec:nodal}) and a point $q$ of $C_0$ that is not a
node, $D_q$, $D_q^\times$ and $\fL_q$ are defined to be those of $C$ at $\nu^{-1}(q)$.
\end{definition}

By \cref{rec:nodal}, $\fL_q$ is then the chiral Lie algebra of the punctured formal disc of $X$
at $q$.

A section of $\cV\otimes\omC$ over $U$, or a finite-piece section over $D_q^\times$, also stands
for its class in $\cL(U)$ or in $\fL_q$; in particular, maps and actions defined on these Lie
algebras are applied to sections through their classes.

\begin{lemma}
\label{thm:lie}
The spaces $\cL(U)$ and $\fL_q$ are Lie algebras, and restriction maps (in particular
$\varphi$, $\operatorname{res}_p$) are Lie maps. In a formal coordinate $t$
at $q$ the bracket of $\fL_q$ is represented by
\begin{equation}
\label{eq:bk}
 [a\otimes f\,dt,\;b\otimes g\,dt]=\sum_{k\ge0}\frac1{k!}(a_{(k)}b)\otimes f^{(k)}g\,dt,
 \qquad
 [a_{[m]},b_{[n]}]=\sum_{k\ge0}\binom mk(a_{(k)}b)_{[m+n-k]},
\end{equation}
and this representative does not depend on $t$; the same formula holds in the
$t$-trivialization, for $t$ regular on an open $U'$ with $U'\cup\{q\}$ open and $dt$
nowhere zero on $U'$. More generally, for a generating differential $\eta=u\,dt$ on
$D_q^\times$, with $u\in\C((t))^\times$, the bracket in the $\eta$-trivialization
(\cref{def:log-VOA}) is represented by
\begin{equation}
\label{eq:bk-eta}
 [a\otimes f\eta,\;b\otimes g\eta]=\sum_{k\ge0}\frac1{k!}(a_{(k)}b)\otimes D_\eta^k(f)\,g\,\eta.
\end{equation}
For $F\subset U$ finite, $\cL(U)\to\cL(U\setminus F)$
is injective. A smooth $\fL_q$-module
(\cref{def:smooth}) is the same as a vector space with operators $a_{(n)}=\rho(a_{[n]})$, linear
in $a$, satisfying truncation, $(Ta)_{(n)}=-n\,a_{(n-1)}$ and the commutator
formula of \cref{rec:VOA}; then, for $g=\sum_ng_nt^n$ and $w$ in the module,
$\rho(a\otimes g\,dt)w=\sum_ng_na_{(n)}w$, a finite sum.
\end{lemma}

The Lie algebra of modes $a_{[m]}$ modulo $(Ta)_{[m]}+m\,a_{[m-1]}$ that underlies $\fL_q$ is
due to Borcherds \cite{Borcherds}. More generally, for a commutative $\C$-algebra $R$ with a
derivation $\partial$,
\[
 \operatorname{Lie}(V,R)=(V\otimes R)/(T\otimes1+1\otimes\partial)(V\otimes R),\qquad
 [a\otimes f,b\otimes g]=\sum_{k\ge0}\frac1{k!}\,(a_{(k)}b)\otimes\partial^k(f)\,g,
\]
is a Lie algebra (Borcherds; see \cite[Lemmas~5.5, 5.6]{AM}), with bracket bilinear over
$\ker\partial$; a ring map $R\to R'$ that intertwines the derivations induces a Lie map
$\operatorname{Lie}(V,R)\to\operatorname{Lie}(V,R')$. For $R=\C((t))$ and
$\partial=d/dt$ this is $\fL_q$ in the coordinate $t$ \cite[Thm.~4.1.2]{FBZ}, and for an affine
open $U$ with a nowhere-vanishing differential $\eta$, $R=\Gamma(U,\cO_C)$ and
$\partial=D_\eta$, it is $\cL(U)$ in the $\eta$-trivialization (\cref{rec:connection}); for
$R=\C((t))$ and $\partial=D_\eta$, with $\eta=u\,dt$, it is $\fL_q$ in the $\eta$-trivialization,
by \eqref{eq:bk-eta}. That
the Lie algebra structure of $\fL_q$ does not depend on the coordinate, and that $\cL(U)$ is a
Lie algebra for $U$ affine, with restriction to punctured formal discs a Lie map, are
\cite[Thm.~6.6.10, Lemma~9.2.3, Thm.~9.2.6]{FBZ}. For an open $U$ that is not
affine, the Lie algebra of \cite[\S\S9.2.2, 9.2.5, Thm.~9.2.6]{FBZ} is the space of sections of the
sheaf of de~Rham cohomology of $\cV\otimes\omC$, and not the quotient $\cL(U)$ of
\cref{def:chiral-lie}; the two agree for $U$ affine.

\begin{proof}[Sketch]
\emph{In one coordinate.} Let $R$ and $\partial$ be as above. By \cite[Lemmas~5.5, 5.6]{AM},
\eqref{eq:bk} defines Lie brackets on $\fL_q$, in a coordinate $t$, and on $\cL(U')$, in
the $\eta$-trivialization, for $U'$ affine with a nowhere-vanishing differential $\eta$. More
precisely, write $x\star s$ for the result of the first formula of \eqref{eq:bk} applied to a
section $x$ of $\cV\otimes\omC$ and a section $s$ of $\cV$, with $dt$ omitted. Then
\begin{equation}
\label{eq:bk-sections}
 [\nabla s,y]=0,\qquad [x,\nabla s]=\nabla(x\star s),\qquad [x,[y,u]]-[y,[x,u]]=[[x,y],u]
\end{equation}
hold as identities of sections, for sections $x$, $y$, $u$ of $\cV\otimes\omC$ and $s$ of $\cV$,
and $[x,y]+[y,x]$ is $\nabla$-exact. These four facts can
also be checked directly on \eqref{eq:bk}, from the commutator formula, skew symmetry and the
identities $(Ta)_{(k)}=-k\,a_{(k-1)}$ and $[T,a_{(k)}]=-k\,a_{(k-1)}$.

\emph{Independence of the coordinate.} The section $[x,y]$ does not depend on the coordinate
or on $\eta$. It suffices to show this for $x\star s$: the operation $\star$ is linear over
functions in $s$, and for $\eta'=b\eta$ and $y=s\otimes\eta=(b^{-1}s)\otimes\eta'$ the two
expressions $(x\star s)\otimes\eta$ and $(x\star(b^{-1}s))\otimes\eta'$ of $[x,y]$ agree. For
$\fL_q$, in the $\eta$-trivialization of $\eta=u\,dt$ (the coordinate $t$ is the case $u=1$), with
$x\star s$ defined by \eqref{eq:bk-eta}: the value of $x\star s$ at a point $z$ of $D_q^\times$ is
the residue action at $z$ of the expansion of $x$ around $z$, applied to the value of $s$ (indeed,
with $\tau_\eta$ the Taylor map of $D_\eta$,
$\Res_h\tau_\eta(f)(h)Y(a,h)b\,dh=\sum_k\frac1{k!}D_\eta^k(f)(z)a_{(k)}b$), and the residue action
does not depend on the coordinate (\cref{rec:residue}). To make this precise one takes for $z$ the
tautological point of $D_q^\times$ over $\C((t))$, as in the proof of \cref{lem:E}, with the Taylor
map of $D_\eta$ as the expansion (\cref{rec:eta-coords}); for $U'$ one takes the
inclusion of $U'$ in $C$, a point over $\Gamma(U',\cO_C)$ (\cref{rec:difference}), with the
Taylor map of \cref{rec:eta-coords} as the expansion (the coordinates of $\eta$ at the points
near this point are the translated coordinates of $\phi_\eta$, since both have differential
$\eta$).
The same argument shows that the formula
\eqref{eq:bk} is compatible with restriction to smaller open sets and to punctured formal
discs, in particular for $t$ regular on an open $U'$ as in the statement.

\emph{Arbitrary open sets.} Let $U\subseteq C$ be open. The affine opens $U'\subseteq U$ that carry a
nowhere-vanishing differential form a base of the topology of $U$, and on them the operations $[x,y]$ and $x\star s$ are
compatible with restriction; so they glue to bilinear operations on the sections over $U$. The
identities \eqref{eq:bk-sections} hold on $U$, since they hold locally. Hence the bracket
descends to $\cL(U)$ and satisfies the Jacobi identity, and restriction maps are Lie maps. For
antisymmetry, choose a finite set $F\subset U$ such that $U\setminus F$ is affine and carries a
nowhere-vanishing differential. For sections $x$,
$y$ over $U$, the first step gives $[x,y]+[y,x]=\nabla s$ on $U\setminus F$, with $s$ a section
of $\cV$ over $U\setminus F$. The left-hand side is regular on $U$; so $s$ is regular on $U$,
by the next step, and $[x,y]+[y,x]\in\nabla\Gamma(U,\cV)$.

\emph{Injectivity.} Suppose that $\sigma$ is regular on $U$ and that $\sigma=\nabla s$ on
$U\setminus F$. If $s$ had a pole of order $N\ge1$ at $p\in F$, with leading coefficient
$b\ne0$ in a coordinate $t$ at $p$, then $\nabla s$ would have the coefficient $-Nb$ at
$t^{-N-1}\,dt$; so $s$ is regular on $U$, and $\sigma=\nabla s$ on $U$.

\emph{Modules.} Given operators $a_{(n)}$ with
the three properties, $\rho(a\otimes g\,dt)=\sum_ng_na_{(n)}$ is finite on each
vector by truncation, kills $\nabla$-exact sections by $(Ta)_{(n)}=-n\,a_{(n-1)}$,
and is a Lie map by the commutator formula and \eqref{eq:bk}; smoothness is
truncation. Conversely, on a smooth $\fL_q$-module the operators $\rho(a_{[n]})$ have the three
properties, by smoothness, by $(Ta)_{[n]}+n\,a_{[n-1]}=\nabla(a\otimes t^n)$ and by \eqref{eq:bk}.
\end{proof}

\begin{bpar}[The log bracket]
\label[bpar]{rec:log-bracket}
At the node $n_i$
of a nodal curve $C_0$, take $R=\widehat\cO_{C_0,n_i}=\C[[x,y]]/(xy)$, $\eta=d\log x$ and
$\partial=D_\eta=x\partial_x-y\partial_y$ in $\operatorname{Lie}(V,R)$ (the paragraph after
\cref{thm:lie}). The restrictions $R\to\C((t_\pm))$ to the two branches
intertwine $D_\eta$ with $t_+\,d/dt_+$ and $-t_-\,d/dt_-$, which are the derivations of $d\log t_+$
and $-d\log t_-$. In the $\eta$-trivialization, $\Gfin(N_i,(\cV\otimes\omega)_{C_0})=V\otimes R\,\eta$
(\cref{rec:nodal,def:nodal-bundle}), and by \cref{def:nodal-bundle}(c) its map to
$\fL_{Q_i^+}\oplus\fL_{Q_i^-}$, in the $d\log t_+$- and $(-d\log t_-)$-trivializations
(\cref{thm:lie}), is the map
$\operatorname{Lie}(V,R)\to\operatorname{Lie}(V,\C((t_+)))\oplus\operatorname{Lie}(V,\C((t_-)))$
induced by the two restrictions, a Lie map (the paragraph after \cref{thm:lie}). So the image of $\Gfin(N_i,(\cV\otimes\omega)_{C_0})$ in
$\fL_{Q_i^+}\oplus\fL_{Q_i^-}$ is a Lie subalgebra, and the bracket of the images of $a\otimes f\eta$
and $b\otimes g\eta$ is the image of $\sum_{k\ge0}\frac1{k!}(a_{(k)}b)\otimes D_\eta^k(f)\,g\,\eta$.
\end{bpar}

\subsection{\texorpdfstring{$\cV$}{V}-modules at a point and coinvariants}
\label{sec:tests}

The Borcherds identities give rise to a family of identities between products of two modes at each
point $q$. We
write these identities in terms of test functions, the two-point tests of \cref{def:tests}, whose
definition does not depend on a coordinate (\cref{lem:E}). Each test gives an identity on a module:
one side is the difference of the products of two modes in the two orders, and the other is the
action of the residue along the diagonal (\cref{def:genuine}(b)). A smooth $\fL_q$-module on which
all these identities and the vacuum condition hold is, by definition, a $\cV$-module at $q$
(\cref{def:genuine}).

\begin{definition}
\label{def:tests}
Let $\cR=\C[[t_1,t_2]][t_1^{-1},t_2^{-1},(t_1-t_2)^{-1}]$. Given a formal coordinate $t$ at $q$, we
define $\cT_q^t$ to be the space of finite sums of $a\boxtimes b\otimes\kappa\,dt_1dt_2$ with
$a,b\in V$, taken $t$-constant (\cref{rec:translated}) in the first and second
variable respectively, and $\kappa\in\cR$. The space $\cT_q^t$ does not depend on
$t$ (\cref{lem:E}); we write $\cT_q$ for it and call its elements \emph{two-point
tests}. The monomial tests are defined to be
$\Xi^t_{a,b;j,m,n}=a\boxtimes b\otimes(t_1-t_2)^jt_1^mt_2^n\,dt_1dt_2$.
\end{definition}

Two-point tests may be interpreted as sections of $(\cV\otimes\omC)\boxtimes(\cV\otimes\omC)$
over the formal neighbourhood of $(q,q)$ in $C\times C$, with poles along $t_1=0$, $t_2=0$ and
the diagonal $t_1=t_2$.

\begin{definition}
\label{def:B}
Let $\Xi=a\boxtimes b\otimes\kappa\,dt_1dt_2\in\cT_q$, written in a formal coordinate $t$ at $q$ as in
\cref{def:tests}, and let $\kappa(t+h,t)=\sum k_{jn}h^jt^n$ be the expansion in $\C((t))((h))$. The
\emph{diagonal product} of $\Xi$ is defined to be
$B(\Xi)=\sum k_{jn}(a_{(j)}b)\otimes t^ndt\in\Gfin(D_q^\times,\cV\otimes\omC)$.
\end{definition}

\begin{lemma}
\label{lem:E}
For formal coordinates $t$ and $t'$ at $q$, the spaces $\cT_q^t$ and $\cT_q^{t'}$ of
\cref{def:tests} are equal, and the diagonal product $B(\Xi)\in\Gfin(D_q^\times,\cV\otimes\omC)$
(\cref{def:B,def:Gfin}) does not depend on the coordinate used to compute it.
\end{lemma}

\begin{proof}[Sketch]
A change of coordinate $t'=\alpha(t)$ preserves each $\cV_{\le d}$
(\cref{rec:bundle}), so a $t'$-constant state is a finite sum of $t$-constant states with
coefficients in $\C[[t]]$; moreover $\alpha(t_i)=t_i\cdot(\text{unit})$ and
$\alpha(t_1)-\alpha(t_2)=(t_1-t_2)\cdot(\text{unit})$ in $\C[[t_1,t_2]]$. This
gives the first assertion. For the second, let $z_2$ be the tautological
point of $D_q^\times$ over $F=\C((t_2))$. The translated coordinates of $t$ give a formal
coordinate at $z_2$, with coordinate function $h=t_1-t_2$ (\cref{rec:translated}), and by the
formula of \cref{rec:residue} the diagonal product of $\Xi=a\boxtimes b\otimes\kappa\,dt_1dt_2$
computed in $t$ is the residue action at $z_2$ of $a\otimes\kappa(t_2+h,t_2)\,dh$, applied to
$b$, times $dt_2$. The assertion is the form of the canonicity of this residue action in which
both factors change with the coordinate, and it follows from \eqref{eq:covariance} over $F$,
as follows. Write $t$ for $t_2$ and let $\alpha_t(e)=\alpha(t+e)-\alpha(t)$, so that a $t'$-constant
state $a$ is $R_V(\alpha_t)a$ in the $t$-trivialization (\cref{rec:translated}), and
$dt'=\alpha'(t)\,dt$. A test $a\boxtimes b\otimes\kappa'(t'_1,t'_2)\,dt'_1dt'_2$ written in $t'$ is
therefore, in $t$, the test
$R_V(\alpha_{t_1})a\boxtimes R_V(\alpha_{t_2})b\otimes\kappa'(\alpha(t_1),\alpha(t_2))\,\alpha'(t_1)\alpha'(t_2)\,dt_1dt_2$,
with the coefficients of the two states put into $\kappa$. The diagonal product in $t$ is linear over
$\C((t))$ in the second factor, so it equals
\[
 \Res_h\Bigl[\kappa'\bigl(\alpha(t+h),\alpha(t)\bigr)\,\alpha'(t+h)\,Y\bigl(R_V(\alpha_{t+h})a,h\bigr)\Bigr]\,
 R_V(\alpha_t)b\;dh\cdot\alpha'(t)\,dt,
\]
where the coefficients in $h$ of $R_V(\alpha_{t+h})a$ are taken out of $Y$. Apply
\eqref{eq:covariance} over $F$ to $g=\alpha_t\in\cG(\C[[t]])$, for which $g(h)=\alpha(t+h)-\alpha(t)$,
which we call $h'$, and $g_h=\alpha_{t+h}$: it gives
$Y(R_V(\alpha_{t+h})a,h)=R_V(\alpha_t)\,Y(a,h')\,R_V(\alpha_t)^{-1}$. Since
$\kappa'(\alpha(t+h),\alpha(t))=\kappa'(t'+h',t')$ and $dh'=\alpha'(t+h)\,dh$, the invariance of the
residue under the substitution of $h'$ for $h$ turns the display into
\[
 R_V(\alpha_t)\Bigl[\Res_{h'}\kappa'(t'+h',t')\,Y(a,h')\,b\;dh'\Bigr]\cdot\alpha'(t)\,dt,
\]
which is the diagonal product computed in $t'$, a combination of $t'$-constant states with
coefficients in $\C((t'))\,dt'$, written in the $t$-trivialization.
\end{proof}

\begin{definition}
\label{def:smooth}
An $\fL_q$-module $X$, with action $\rho_q$, is called \emph{smooth} if for each $x\in X$ and each integer $d$ there is an integer $N$ with
$\Gamma(D_q,\cV_{\le d}\otimes\omC(-Nq))\,x=0$. For a finite set $S$ of points we write
$\fL_S=\bigoplus_{s\in S}\fL_s$, and a space with commuting smooth actions of the $\fL_s$
($s\in S$) is called a \emph{smooth $\fL_S$-module}.
\end{definition}

\begin{definition}
\label{def:weak-in-t}
Let $X$ be an $\fL_q$-module with action $\rho_q$ and let $t$ be a formal coordinate at $q$. Define
$Y^t_X(a,z)=\sum_n\rho_q(a_{[n]})z^{-n-1}$. We call $X$ a \emph{weak module in $t$} if $(X,Y^t_X)$
is a weak $V$-module (\cref{def:weak-module}).
\end{definition}

Smoothness says that the annihilator of every vector of $X$ is open in the topology of
\cref{def:open}, that is, that the action is continuous when $X$ carries the discrete topology. If $X$ is smooth then, for a formal coordinate $t$ at $q$, every $a\in V$ and every $x\in X$,
$\rho_q(a_{[n]})x=0$ for $n\gg0$; this is the truncation condition \cite[(4.1.2)]{LL}.
The bound $N$ may grow arbitrarily with $d$. By \eqref{eq:bk}, on every smooth $X$,
\begin{equation}
\label{eq:commutator}
 [\rho_q(c\otimes g\,dt),Y^t_X(b,z)]=\sum_k\frac1{k!}g^{(k)}(z)Y^t_X(c_{(k)}b,z).
\end{equation}

\begin{definition}
\label{def:defects}
Let $X$ be a smooth $\fL_q$-module (\cref{def:smooth}), $x\in X$, and
$\Xi=a\boxtimes b\otimes\kappa\,dt_1dt_2\in\cT_q$, written in a formal coordinate $t$ at $q$ as in
\cref{def:tests}; let $\iota_{12}\kappa=\sum c_{mn}t_1^mt_2^n$ and $\iota_{21}\kappa=\sum c'_{mn}t_1^mt_2^n$ be the
expansions of $\kappa$ in $\C((t_1))((t_2))$ and $\C((t_2))((t_1))$.
We define $\Pro{12}(\Xi)x=\sum c_{mn}\rho_q(a_{[m]})\rho_q(b_{[n]})x$ and
$\Pro{21}(\Xi)x=\sum c'_{mn}\rho_q(b_{[n]})\rho_q(a_{[m]})x$, and, for $\nu\in\Gamma(D_q^\times,\omC)$,
\[
 \delta_q(\Xi)=\Pro{12}(\Xi)-\Pro{21}(\Xi)-\rho_q(B(\Xi)),\qquad
 \Dvac_q(\nu)=\rho_q(\vac\otimes\nu)-\Res_q(\nu)\,\id.
\]
Let $K_q(X)$ be the $\fL_q$-submodule
generated by all vectors $\delta_q(\Xi)x$ and $\Dvac_q(\nu)x$. We call
$\Pro{12}(\Xi)$ and $\Pro{21}(\Xi)$ \emph{product operators},
$\delta_q(\Xi)$ and $\Dvac_q(\nu)$ \emph{defect operators}, the vectors
$\delta_q(\Xi)x$ and $\Dvac_q(\nu)x$ \emph{defects}, and $K_q(X)$ the
\emph{defect submodule}.
\end{definition}

The sums defining $\Pro{12}(\Xi)x$ and $\Pro{21}(\Xi)x$ are finite. Indeed, the powers of $t_2$ in
$\iota_{12}\kappa$ are bounded below, and for each $n$ the coefficients $c_{mn}$ vanish for $m\ll0$;
by smoothness $\rho_q(b_{[n]})x=0$ for $n\gg0$, and each of the finitely many remaining vectors
$\rho_q(b_{[n]})x$ is killed by $\rho_q(a_{[m]})$ for $m\gg0$. The case of $\Pro{21}$ is symmetric.

\begin{definition}
\label{def:genuine}
A \emph{$\cV$-module at $q$} is a smooth $\fL_q$-module $X$ such that
\begin{enumerate}[label=\textup{(\alph*)}]
\item $\vac\otimes\nu$ acts as $\Res_q(\nu)\,\id$ for every $1$-form $\nu$ on the
  punctured formal disc at $q$, that is, for every $\nu\in\Gamma(D_q^\times,\omC)$, and
\item $\Pro{12}(\Xi)-\Pro{21}(\Xi)=\rho_q(B(\Xi))$ on $X$ for every two-point
  test $\Xi\in\cT_q$.
\end{enumerate}
\end{definition}

\begin{definition}
\label{def:Gen}
Let $S$ be a finite set of points. A smooth $\fL_S$-module is a
\emph{$\cV$-module at $q\in S$} if it is one as an $\fL_q$-module, and a \emph{$\cV$-module at
$S$} if it is a $\cV$-module at every point of $S$. Let $\Gen_S$ be the category of
$\cV$-modules at $S$, with $\fL_S$-linear maps as morphisms.
\end{definition}

\begin{remark}
\label{rem:genuine-defects}
For a smooth $\fL_q$-module $X$, conditions (a) and (b) of \cref{def:genuine} say that every vector
$\Dvac_q(\nu)x$ and $\delta_q(\Xi)x$ vanishes; so $X$ is a $\cV$-module at $q$ iff $K_q(X)=0$.
\end{remark}

For a monomial test, $\delta_q(\Xi^t_{a,b;j,m,n})$ is the difference of the two
sides of \eqref{eq:borcherds} for $Y^t_X$, and $\Dvac_q(dt/t)=\rho_q(\vac_{[-1]})-\id$.
So \cref{def:genuine} is a formulation of the notion of weak module that does not depend on a
choice of coordinate (\cref{thm:C0}); it transcribes the familiar description of weak modules as those smooth
modules over the Lie algebra of modes on which the Borcherds identities hold (cf.\ \cite{FZ,FBZ}).

\begin{lemma}
\label{thm:C0}
\label{lem:F}
Let $X$ be a smooth $\fL_q$-module.
\begin{enumerate}[label=\textup{(\roman*)}]
\item[\textup{(0)}] The vectors $\Pro{12}(\Xi)x$ and $\Pro{21}(\Xi)x$ do not
  depend on the coordinate. Defect operators commute with $\fL_q$-module
  maps and descend to quotients by submodules.
\item $K_q(X)$ does not depend on a choice of coordinate.
\item For every coordinate $t$, $X/K_q(X)$ is a weak module in $t$, and
  $K_q(X)$ is the smallest submodule with that property.
\item $K_q(X)$ is generated by the monomial defects $\delta_q(\Xi^t_{a,b;j,m,n})x$
  and $\Dvac_q(dt/t)x$.
\end{enumerate}
Moreover, $X$ is a $\cV$-module at $q$ iff it is a weak module in some, equivalently
every, coordinate, and every quotient of a $\cV$-module at $q$ is one.
\end{lemma}

\begin{proof}[Sketch]
(0) Let $t'=\alpha(t)$. Substitution of $\alpha(t_i)$ for $t_i$ is a continuous automorphism of
$\C((t_1))((t_2))$ that preserves $\cR$ (\cref{lem:E}), and it commutes with $\iota_{12}$. The same holds for $\iota_{21}$. Write $\Xi$ in $t'$-constant states, as a
finite sum of terms $a'_i\boxtimes b'_k\otimes\kappa'_{ik}\,dt'_1dt'_2$, where $\kappa'_{ik}$ is
the product of $\kappa$ with a series in $t_1$ and a series in $t_2$. Expand $\Pro{12}(\Xi)x$,
computed in $t$, in the modes of the $a'_i$ and $b'_k$ in the coordinate $t'$. Let $b$ and the
$b'_k$ lie in $V_{\le e}$, and take $N$ with $\Gamma(D_q,\cV_{\le e}\otimes\omC(-Nq))\,x=0$; this
subspace does not depend on the coordinate, so the one bound $N$ serves for the second factors
in $t$ and in $t'$, and the rearrangement is one of finite sums. By smoothness,
only finitely many products of two such modes are nonzero on $x$, and the coefficient of each
is a finite sum; since substitution commutes with $\iota_{12}$, it is the corresponding
coefficient of $\iota_{12}\kappa'_{ik}$. So $\Pro{12}(\Xi)x$ does not change, and likewise
$\Pro{21}(\Xi)x$. On each vector a defect operator is a finite sum of products of
operators $\rho_q(y)$, which gives the second sentence of (0).

Now fix $t$
and let $K^t$ be the submodule generated by the monomial defects. On
$X/K^t$ the Borcherds identities hold for $Y^t$ and $Y^t(\vac,z)=\id$
(as $\vac_{[-1]}$ acts by $\id$ there, and $\vac_{[m]}=\nabla(\vac\otimes t^{m+1}/(m+1))$ for $m\ne-1$), so it is a
weak module in $t$. Conversely, suppose that $X/X'$ is a weak module in $t$. Then every
monomial defect vanishes on it, and so does every $\Dvac_q(\nu)$, since the terms $t^m\,dt$,
$m\ne-1$, of $\nu$ act by zero. A general test has
$\kappa=(t_1-t_2)^{-J}t_1^{-M}t_2^{-N}\sum_{m,n\ge0}c_{mn}t_1^mt_2^n$; let $\Xi_{mn}$ be the
monomial test with $\kappa=(t_1-t_2)^{-J}t_1^{m-M}t_2^{n-N}$. On a given vector $x$, only
finitely many of the $\Xi_{mn}$ have a nonzero defect. Indeed,
$\Pro{12}(\Xi_{mn})x=\sum_{i\ge0}\binom{-J}i(-1)^i\rho_q(a_{[m-M-J-i]})\rho_q(b_{[n-N+i]})x$; the
index of $b$ is at least $n-N$, so by smoothness $n$ is bounded and finitely many vectors
$\rho_q(b_{[\beta]})x$ occur, and the index $m+n-M-N-J-\beta$ of $a$ is large once $m$ is. The
case of $\Pro{21}$ is symmetric. Finally $B(\Xi_{mn})$ is a combination of the sections
$(a_{(i-J)}b)_{[m+n-M-N-i]}$, $i\ge0$, in which $i-J$ is bounded above by truncation; these
kill $x$ once $m+n$ is large. So $\delta_q(\Xi)x$ is a finite sum of monomial defects, all
defects vanish on $X/X'$, and
$K_q(X)\subseteq X'$. Taking $X'=K^t$ gives $K_q(X)=K^t$ for every $t$, which
is (i)--(iii).

For the last sentence: $X$ is a $\cV$-module at $q$ iff $K_q(X)=0$ (\cref{rem:genuine-defects}), and by
(ii) this holds iff $X$ is a weak module in $t$, for any coordinate $t$. By (0), the defects of a
quotient $X/X'$ by a submodule $X'$ are the images of the defects of $X$, so they vanish when $X$ is
a $\cV$-module at $q$.
\end{proof}

\begin{lemma}
\label{prop:C1}
For a smooth $\fL_S$-module $X$ and $s\ne q$ in $S$, $\rho_s(\fL_s)$ commutes
with every $\delta_q(\Xi)$ and $\Dvac_q(\nu)$ and preserves $K_q(X)$. Moreover,
$\sum_{q\in S}K_q(X)$ is an $\fL_S$-submodule.
\end{lemma}

\begin{proof}
Let $\sigma\in\fL_s$; then $\rho_s(\sigma)$ commutes with each $\rho_q(y)$. On a
vector $x$, $\delta_q(\Xi)x=\sum_i\pi_ix$ is a sum of finitely many nonzero terms,
each $\pi_i$ a product of operators $\rho_q(y)$, and $\pi_i\rho_s(\sigma)x=\rho_s(\sigma)\pi_ix$
vanishes whenever $\pi_ix$ does. Hence
$\delta_q(\Xi)\rho_s(\sigma)x=\rho_s(\sigma)\delta_q(\Xi)x$, and similarly for
$\Dvac_q(\nu)$. So $\rho_s(\sigma)$ maps the generators of $K_q(X)$ into $K_q(X)$;
since it also commutes with $\rho_q(\fL_q)$, it preserves $K_q(X)$. As $K_q(X)$ is an
$\fL_q$-submodule, it is stable under $\fL_S=\bigoplus_{s\in S}\fL_s$, and so is the sum
$\sum_{q\in S}K_q(X)$.
\end{proof}

Let $\Qb=\{Q_1,\dots,Q_r\}$ be a finite set of points of $C$. For a $1$-form $\nu$ on
$D_{Q_j}^\times$ with $\Res\nu=1$, let $c_j\in\fL_{Q_j}$ be the class of $\vac\otimes\nu$; for a
point $Q=Q_j$ we also write $c_Q=c_j$.

\begin{lemma}
\label{lem:central}
In this setting, the class $c_j$ does not depend on $\nu$, is central in
$\fL_{\Qb}$, and acts by $\id$ on every $\cV$-module at $Q_j$.
\end{lemma}

\begin{proof}
If $\nu$ and $\nu'$ both have residue $1$, then $\mu=\nu-\nu'$ has residue $0$, so $\mu=dF$ for a
Laurent series $F$, and $\vac\otimes\mu=\nabla(\vac\otimes F)$ since $T\vac=0$
(\cref{rec:connection}); hence $c_j$ does not depend on $\nu$. By \eqref{eq:bk},
$[\vac\otimes f\,dt,b\otimes g\,dt]=0$, since $\vac_{(k)}=0$ for $k\ge0$; so $c_j$ commutes with
$\fL_{Q_j}$, and it commutes with $\fL_{Q_i}$ for $i\ne j$ because distinct summands of $\fL_{\Qb}$
commute. On a $\cV$-module at $Q_j$, $\rho(c_j)-\id=\Dvac_{Q_j}(\nu)=0$ by \cref{def:genuine}(a).
\end{proof}

\begin{lemma}
\label{lem:wk-identities}
On a weak $V$-module, $(Ta)_{(n)}=-n\,a_{(n-1)}$ for $a\in V$ and $n\in\Z$; that
is, $Y_M(Ta,x)=\partial_xY_M(a,x)$.
\end{lemma}

\begin{proof}
This is \cite[Prop.~4.1.3]{LL}, where $T$ is denoted $\mathcal D$ \cite[(3.1.24)]{LL}.
Apply \eqref{eq:borcherds} with $m=0$, $j=-2$ and $b=\vac$, so that the
left side is $(Ta)_{(n)}c$. Since $\vac_{(k)}=\delta_{k,-1}$ and $\binom{-2}i=(-1)^i(i+1)$, at most
one term on the right can contribute. For $n\le-1$ it is the term $i=-n-1$ of the first sum. For
$n\ge1$ it is the term $i=n-1$ of the second sum. In either case the term equals $-n\,a_{(n-1)}c$.
For $n=0$ both sides vanish.
\end{proof}

For a weak $V$-module $W$ with modes $a_{(n)}$ (\cref{def:weak-module}) and a formal coordinate
$t$ at $q$, we put $\rho^t_q(a\otimes g\,dt)=\sum_ng_na_{(n)}$ on $W$, for $a\in V$ and
$g=\sum_ng_nt^n\in\C((t))$; on each vector of $W$ the sum is finite, by truncation.

\begin{lemma}
\label{lem:weak-genuine}
\label{lem:tensor-K}
\begin{enumerate}[label=\textup{(\alph*)}]
\item For $W$  a weak module, and $t$ a coordinate at $q$,
  $\rho^t_q$ makes $W$ a
  $\cV$-module at $q$, with $Y^t_W=Y_W$.
\item If $X_1$ is a smooth $\fL_q$-module and $\fL_q$ acts on
  $X_1\otimes X_2$, for a vector space $X_2$, through the first factor, then $K_q(X_1\otimes X_2)=K_q(X_1)\otimes X_2$.
\end{enumerate}
\end{lemma}

\begin{proof}
(a) The modes of a weak module satisfy truncation, $(Ta)_{(n)}=-n\,a_{(n-1)}$
(\cref{lem:wk-identities}) and the commutator formula (the case $j=0$ of
\eqref{eq:borcherds}). By the last assertion of \cref{thm:lie} they define a
smooth $\fL_q$-module, with action $\rho^t_q$ and $Y^t_W=Y_W$, which is a weak module in $t$; so
$K_q(W)=0$ by \cref{thm:C0}(ii). (b) Defect operators at $q$ are built from
$\rho_q$ alone, so $D(x_1\otimes x_2)=Dx_1\otimes x_2$ for each defect operator
$D$. Hence the defects of $X_1\otimes X_2$ lie in the submodule
$K_q(X_1)\otimes X_2$. Conversely, $K_q(X_1)\otimes X_2$ is spanned by the vectors
$uDx_1\otimes x_2$, with $u$ a word in the operators $\rho_q(y)$ and $D$ a defect operator, and
$uDx_1\otimes x_2=uD(x_1\otimes x_2)$ lies in $K_q(X_1\otimes X_2)$.
\end{proof}

\begin{definition}
\label{def:coinvariants}
Let $S\subset C$ be a finite set of points, $U=C\setminus S$, and $X$ a smooth
$\fL_S$-module. The Lie algebra $\cL(U)$ acts on $X$ by
$\rho(\sigma)=\sum_{s\in S}\rho_s(\sigma|_{D_s^\times})$, a Lie action by
\cref{thm:lie}. For a subalgebra $\fk\subseteq\cL(U)$ we consider the coinvariants
$\coinv X{\fk}=X/\fk X$ of \cref{sec:lie-prelim}.
\end{definition}

Take $S=\Pb\cup\Qb$. Let $\Wb\in\Gen_{\Pb}$ and let $\Mt$ be a smooth $\fL_{\Qb}$-module. The Lie
algebra $\gPQ$ acts diagonally on $\Wb\otimes\Mt$. Its action on $\Mt$ is through $\varphi$
(\cref{def:chiral-lie}). We consider the coinvariants $\coinv{\Wb\otimes\Mt}{\gPQ}$ and, for each
subalgebra $\fh\subseteq\gPQ$, the coinvariants $\coinv{\Wb}{\fh}$.

The basic example of an object of $\Gen_{\Pb}$ is $\Wb=\bigotimes_iW^i$, where
each $W^i$ is a $\cV$-module at $P_i$ (\cref{def:genuine}), for instance a
weak $V$-module in a chosen coordinate (\cref{lem:weak-genuine}), and
$\fL_{P_i}$ acts on the factor $W^i$. Then $\Wb$ is smooth, since each factor
is, and $\Wb\in\Gen_{\Pb}$ by \cref{lem:tensor-K}(b).

\section{Cyclic modules and the Galois correspondence}
\label{sec:galois}

Throughout this section $C$ is a smooth curve over $\C$,
$\Qb=\{Q_1,\dots,Q_r\}$ is a finite set of distinct points of $C$,
$\fL_{\Qb}=\bigoplus_j\fL_{Q_j}$ (\cref{def:chiral-lie}), and $\Gen_{\Qb}$ is
the category of smooth $\fL_{\Qb}$-modules that are $\cV$-modules at every
$Q_j$ (\cref{def:Gen}). We use only the formal discs at the $Q_j$, so the $Q_j$ may also lie on a
log curve $X=(C_0,\log\Lambda)$ provided none is a node. In that case we take $D_{Q_j}$ and
$\fL_{Q_j}$ as in \cref{def:chiral-lie}. In \cref{sec:mixed}, $C$ is the normalization of a nodal
curve. Log points and nodes then enter through the subalgebras of \cref{sec:subalgebras}.

\subsection{Open subalgebras and cyclic modules}

\begin{definition}
\label{def:open}
Let $\mathcal N$ be the set of functions $n:\Z_{\ge0}\to\Z$, $d\mapsto n_d$,
ordered pointwise, and put
\[
 \fn_n=\bigoplus_j\fn_{n,j},\qquad
 \fn_{n,j}=\sum_{d\ge0}\im\Gamma\bigl(D_{Q_j},\cV_{\le d}\otimes\omC(-n_dQ_j)\bigr)\subseteq\fL_{Q_j}.
\]
A Lie subalgebra
$L\subseteq\fL_{\Qb}$ is \emph{open} if $L\supseteq\fn_n$ for some
$n\in\mathcal N$; equivalently, for each $d$ there is $n_d$ such that the
image of $\Gamma(D_{Q_j},\cV_{\le d}\otimes\omC(-n_dQ_j))$ lies in $L$ for
every $j$. We give $\fL_{\Qb}$ the linear topology in which the $\fn_n$ form a basis of
neighbourhoods of $0$.
\end{definition}

In a formal coordinate $t$
at $Q_j$, the subspace $\fn_{n,j}$ is $\sum_dV_{\le d}\otimes t^{n_d}\C[[t]]\,dt$. A Lie subalgebra of $\fL_{\Qb}$ is open in the
sense of \cref{def:open} exactly when it is open in this topology. For fixed $x\in\fL_{\Qb}$ and $n$
there is $n'$ with $[x,\fn_{n'}]\subseteq\fn_n$, and for each $n$ there is $n'$ with
$[\fn_{n'},\fn_{n'}]\subseteq\fn_n$; so the bracket is continuous, and this topology makes
$\fL_{\Qb}$ a topological Lie algebra. The two inclusions follow from \eqref{eq:bk} by counting weights, at one point $Q_j$ and in a
coordinate $t$. Let $w_0$ be a lower bound for the weights of $V$. For $a\in V_{\le d}$ and
$c\in V_{\le e}$, the vector $a_{(k)}c$ lies in $V_{\le d+e}$ and vanishes for
$k>k_0(d,e)=\max(d+e-1-w_0,0)$; so the term of index $k$ of
$[a\otimes f\,dt,c\otimes g\,dt]$ lies in
$V_{\le d+e}\otimes t^{\operatorname{ord}f+\operatorname{ord}g-k}\C[[t]]\,dt$, with
$k\le k_0(d,e)$. Put $\mu_n(D)=\max(0,n_0,\dots,n_D)$, so that
$V_{\le D}\otimes t^N\C[[t]]\,dt\subseteq\fn_{n,j}$ for $N\ge\mu_n(D)$. For $x=a\otimes f\,dt$ with
$a\in V_{\le d}$ and $\operatorname{ord}f\ge-m$, the function $n'_e=\mu_n(d+e)+m+k_0(d,e)$
gives $[x,\fn_{n'}]\subseteq\fn_n$; and $n'_d=\mu_n(2d)+2d+|w_0|+1$ gives
$[\fn_{n'},\fn_{n'}]\subseteq\fn_n$. 

The bound $n_d$ may depend on $d$: for the
subalgebras of \cref{def:Aminus,def:Ale0}, $n_d$ grows with $d$.

For an open Lie subalgebra $L\subseteq\fL_{\Qb}$, the induced module $U(\fL_{\Qb})\otimes_{U(L)}\C$ is smooth
at each $Q_j$ (\cref{prop:C2}), so its defect submodules (\cref{def:defects}) are defined, and
their sum is an $\fL_{\Qb}$-submodule (\cref{prop:C1}).

\begin{definition}
\label{def:Mwk}
For an open Lie subalgebra $L\subseteq\fL_{\Qb}$ (\cref{def:open}), let
$\Mt_L=U(\fL_{\Qb})\otimes_{U(L)}\C$ with generator $v_L=1\otimes1$. Put
$\Mwk_L=\Mt_L\Big/\textstyle\sum_jK_{Q_j}(\Mt_L)$, where $K_{Q_j}$ is the defect submodule at $Q_j$
(\cref{def:defects}). Let $\bar v_L$ be the image of $v_L$ in this quotient. We call the pair
$(\Mwk_L,\bar v_L)$ the \emph{cyclic module corresponding to} $L$.
\end{definition}

\begin{lemma}
\label{prop:C2}
For an open Lie subalgebra $L\subseteq\fL_{\Qb}$, the induced module $\Mt_L$ is smooth (\cref{def:smooth}) at each $Q_j$.
\end{lemma}

\begin{proof}
The vector $v_L$ is killed by the open $L$. If $x'$ satisfies the smoothness condition of \cref{def:smooth}
at $Q=Q_j$ for every $d$, and
$y=c\otimes g\,dt$, then for $\sigma\in V_{\le d}\otimes t^n\C[[t]]dt$,
$\sigma yx'=[\sigma,y]x'+y\sigma x'$, and by \eqref{eq:bk}
$[\sigma,y]\in V_{\le d'}\otimes t^{n+n_0}\C[[t]]dt$ with $d',n_0$ depending
only on $d$, $c$, $\ord g$; so both terms vanish for $n\gg0$, the first by the condition on
$x'$ for $d'$ and the second by the condition for $d$. Hence $yx'$ satisfies the condition for every $d$. For a point $Q'\ne Q$ of $\Qb$ and
$y\in\fL_{Q'}$, the operator $y$ commutes with $\fL_Q$, so $yx'$ again satisfies the condition.
Since $\Mt_L$ is spanned by the vectors $y_1\cdots y_rv_L$ with each $y_i$ in some $\fL_{Q_j}$, and
$v_L$ satisfies the condition, induction on $r$ shows that every vector of $\Mt_L$ satisfies the
smoothness condition at $Q$.
\end{proof}

\begin{lemma}
\label{prop:maximal}
Let $L\subseteq\fL_{\Qb}$ be open, with $\Mt_L$ and $\Mwk_L$ as in \cref{def:Mwk}. Then $\Mwk_L\in\Gen_{\Qb}$,
and $\Mwk_L$ is the largest quotient of $\Mt_L$ that is a $\cV$-module at every $Q_j$: if
$\Mt_L/Y$ is a $\cV$-module at every $Q_j$, then $\sum_jK_{Q_j}(\Mt_L)\subseteq Y$.
\end{lemma}

\begin{proof}
The module $\Mt_L$ is smooth
(\cref{prop:C2}), and smoothness passes to quotients by \cref{def:smooth}. The defects at $Q_j$ vanish on
$\Mt_L/K_{Q_j}(\Mt_L)$, hence on any further quotient (\cref{lem:F}). If
$\Mt_L/Y$ is a $\cV$-module at every $Q_j$, \cref{thm:C0}(ii) gives
$K_{Q_j}(\Mt_L)\subseteq Y$ for every $j$.
\end{proof}

\subsection{The universal property of \texorpdfstring{$\Mwk_L$}{M\_L}}

\begin{proposition}
\label{prop:U}
Let $L\subseteq\fL_{\Qb}$ be open. Then
\begin{enumerate}[label=\textup{(\alph*)}]
\item \(\Mwk_L\) is generated by $\bar v_L\in(\Mwk_L)^L$, and for
  every $W\in\Gen_{\Qb}$, 
  $\Hom(\Mwk_L,W)\to W^L$, $f\mapsto f(\bar v_L)$, is bijective.
\item If $M\in\Gen_{\Qb}$ and $m\in M^L$ are such that $\Hom(M,W)\to W^L$,
  $f\mapsto f(m)$, is bijective for every $W\in\Gen_{\Qb}$, then there is a unique
  isomorphism $\Mwk_L\to M$ with $\bar v_L\mapsto m$.
\item \emph{(Quotients)}. For open $L'\subseteq L$ there is a unique
  isomorphism $\Mwk_L\cong\Mwk_{L'}/\langle L\bar v_{L'}\rangle$ with
  $\bar v_L\mapsto[\bar v_{L'}]$.
\item \emph{(Tensor products)}. If $\Qb=Q^1_\bullet\sqcup Q^2_\bullet$ and
  $L=L_1\oplus L_2$ with $L_i\subseteq\fL_{Q^i_\bullet}$ open, then
  $\Mwk_L\cong\Mwk_{L_1}\otimes\Mwk_{L_2}$ as $\fL_{\Qb}$-modules, with
  $\fL_{Q^i_\bullet}$ acting on the $i$-th factor and
  $\bar v_L\mapsto\bar v_{L_1}\otimes\bar v_{L_2}$.
\end{enumerate}
\end{proposition}

\begin{proof}
By \cref{prop:maximal}, $\Mwk_L\in\Gen_{\Qb}$ for every open $L\subseteq\fL_{\Qb}$; we use this
throughout.

(a) The first assertion holds because $\Mwk_L$ is a quotient of $\Mt_L$
(\cref{prop:maximal}); $\bar v_L\in(\Mwk_L)^L$
because $v_L\in\Mt_L^L$. By Frobenius reciprocity (\cref{sec:lie-prelim}),
$\Hom(\Mt_L,W)\to W^L$, $f\mapsto f(v_L)$, is bijective. An
$\fL_{\Qb}$-map $f:\Mt_L\to W$ commutes with every defect operator
(\cref{lem:F}), so $f(K_{Q_j}(\Mt_L))\subseteq K_{Q_j}(W)=0$ and $f$ factors
uniquely through $\Mwk_L$.

(b) This follows from (a) by the uniqueness of a representing object (the Yoneda lemma).

(c) Let $N'=\Mwk_{L'}/S'$ with $S'=\langle L\bar v_{L'}\rangle$ and $n'$ the
image of $\bar v_{L'}$. As a quotient of the smooth module $\Mwk_{L'}$, the module $N'$ is smooth.
By \cref{thm:C0}(0) it is also a $\cV$-module at every $Q_j$. The image $n'$ lies in $N'^L$. Maps $N'\to W$ are maps $f:\Mwk_{L'}\to W$ with
$x\,f(\bar v_{L'})=0$ for all $x\in L$; by (a) for $L'$ these correspond to
$W^{L'}\cap W^L=W^L$. Apply (b).

(d) $L$ is open, and by the third fact of \cref{sec:lie-prelim} (inducing
from a direct sum), $\Mt_L=\Mt_{L_1}\otimes\Mt_{L_2}$
as $\fL_{\Qb}$-modules, $\fL_{Q^i_\bullet}$ acting on the $i$-th factor. Defect
operators at a point of $Q^1_\bullet$ act on the first factor, which is
smooth there (\cref{prop:C2}), so by
\cref{lem:tensor-K}, $K_{Q_j}(\Mt_{L_1}\otimes\Mt_{L_2})=K_{Q_j}(\Mt_{L_1})\otimes\Mt_{L_2}$
for $Q_j\in Q^1_\bullet$, and symmetrically. Hence, with $K_i=\sum_{Q_j\in Q^i_\bullet}K_{Q_j}(\Mt_{L_i})$, we get an
isomorphism of $\fL_{\Qb}$-modules
$\Mwk_L=(\Mt_{L_1}\otimes\Mt_{L_2})/(K_1\otimes\Mt_{L_2}+\Mt_{L_1}\otimes K_2)=\Mwk_{L_1}\otimes\Mwk_{L_2}$.
\end{proof}

\subsection{Isotropy subalgebras and the Galois correspondence}

The Galois correspondence of the section title is given by the two maps
$L\mapsto(\Mwk_L,\bar v_L)$ and
$(M,v)\mapsto\Ann(v)$.

\begin{definition}
\label{def:closure}
A Lie subalgebra $L\subseteq\fL_{\Qb}$ is an \emph{isotropy subalgebra} if
$L=\Ann_{\fL_{\Qb}}(v)$ for a vector $v$ of some $M\in\Gen_{\Qb}$. For open $L\subseteq\fL_{\Qb}$, the
\emph{isotropy hull} of $L$ is defined to be $\bar L=\Ann_{\fL_{\Qb}}(\bar v_L\in\Mwk_L)$.
\end{definition}

An isotropy subalgebra is open, by \cref{prop:GC}(a), since every object of $\Gen_{\Qb}$ is
smooth. By \cref{prop:GC}(b),(d), the isotropy hull $\bar L$ is the smallest isotropy subalgebra
containing $L$, and $L$ is an isotropy subalgebra if and only if $\bar L=L$.

\begin{definition}
\label{def:pointed}
A \emph{pointed module} is a pair $(M,v)$ with $M\in\Gen_{\Qb}$ and
$v\in M$; it is \emph{cyclic} if $U(\fL_{\Qb})v=M$. We write
$(M,v)\succeq(M',v')$ if there is a module map sending $v$ to $v'$, and we write
$\bM(L)=(\Mwk_L,\bar v_L)$ and $\Ann(M,v)=\Ann_{\fL_{\Qb}}(v)$. A pointed module
$(M,v)$ is called \emph{universal} if the map $\bM(\Ann(M,v))\to(M,v)$ given by
\cref{prop:U}(a) is an isomorphism.
\end{definition}

The map in the definition of a universal pointed module is defined because $\Ann(M,v)$ is
open (\cref{prop:GC}(a)). On pointed isomorphism classes of cyclic modules, $\succeq$ is a
partial order, since a map out of a cyclic module is determined by the image of the generator.
By \cref{def:closure}, $\Ann(\bM(L))=\bar L$ for open $L$, and $\Ann(M,v)$ is an isotropy subalgebra
for every pointed module $(M,v)$. For a vector $w$ of an $\fL_{\Qb}$-module we write $\fL_{\Qb}w=\{xw:x\in\fL_{\Qb}\}$.

\begin{proposition}[Isotropy hulls and the Galois correspondence]
\label{prop:GC}
Let $L,B\subseteq\fL_{\Qb}$ be open and $(M,v)$ a cyclic module.
\begin{enumerate}[label=\textup{(\alph*)}]
\item If $N$ is a smooth $\fL_{\Qb}$-module and $u\in N$, then $\Ann(u)$ is
  an open Lie subalgebra. The isotropy hull $\bar L$ is an open subalgebra
  containing $L$, and the map $\Mwk_L\to\Mwk_{\bar L}$,
  $\bar v_L\mapsto\bar v_{\bar L}$, is an isomorphism.
\item $L\mapsto\bar L$ is a closure operator, in the order-theoretic sense, on open subalgebras:
  $L\subseteq\bar L$, $\bar{\bar L}=\bar L$, and $L\subseteq L'$ implies
  $\bar L\subseteq\bar L'$.
\item $L\subseteq\Ann(M,v)$ iff $\bM(L)\succeq(M,v)$.
\item Every isotropy subalgebra $A$ satisfies $\bar A=A$. There is an isomorphism
  $\bM(L)\cong\bM(B)$ of pointed modules carrying $\bar v_L$ to $\bar v_B$ if and only if
  $\bar L=\bar B$.
\item $\bM$ and $\Ann$ are mutually inverse order-reversing bijections
  between isotropy subalgebras and pointed isomorphism classes of
  universal cyclic modules.
\item For an isotropy subalgebra $B$, $N\mapsto(\Mwk_B/N,[\bar v_B])$ is a bijection from the
  submodules $N$ with $N\cap\fL_{\Qb}\bar v_B=0$ onto the pointed isomorphism
  classes of cyclic modules with annihilator $B$; $N=0$ gives the universal
  one. In particular, if $\fL_{\Qb}\bar v_B=\Mwk_B$, every cyclic module with
  annihilator $B$ is isomorphic to $\bM(B)$.
\end{enumerate}
\end{proposition}

\begin{proof}
(a) For openness take,
for each $d$, the maximum over $j$ of the smoothness bounds of $u$
(\cref{def:smooth}). Now $\Mwk_L$ is smooth and $L\subseteq\bar L$ because
$\bar v_L\in(\Mwk_L)^L$ (\cref{prop:U}(a)); so $\bar L$ is open. By
\cref{prop:U}(c) for $L\subseteq\bar L$, $\Mwk_{\bar L}\cong\Mwk_L/\langle\bar L\bar v_L\rangle=\Mwk_L$
with $\bar v_{\bar L}\mapsto\bar v_L$, since $\bar L\bar v_L=0$. The inverse
of this isomorphism is the stated map.

(b) $L\subseteq\bar L$ by (a). The isomorphism of (a) matches the
generators, so $\bar{\bar L}=\Ann(\bar v_{\bar L})=\Ann(\bar v_L)=\bar L$. If
$L\subseteq L'$, then $L\subseteq L'\subseteq\bar L'=\Ann(\bar v_{L'})$, so
$\bar v_{L'}\in(\Mwk_{L'})^L$, and \cref{prop:U}(a) gives an $\fL_{\Qb}$-map
$f:\Mwk_L\to\Mwk_{L'}$ with $f(\bar v_L)=\bar v_{L'}$; hence
$\bar L=\Ann(\bar v_L)\subseteq\Ann(f(\bar v_L))=\bar L'$.

(c) If $Lv=0$, \cref{prop:U}(a) gives a map $f:\Mwk_L\to M$ with
$f(\bar v_L)=v$; conversely, given such an $f$,
$Lv=Lf(\bar v_L)=f(L\bar v_L)=0$.

(d) Let $A$ be an isotropy subalgebra, so that $A=\Ann(v')$ for a vector $v'$ of some
$M'\in\Gen_{\Qb}$ (\cref{def:closure}); $A$ is open by (a). Then $A\subseteq\bar A=\Ann(\bar v_A)$
by (b), and the map $\bM(A)\to(M',v')$ of (c), applied to the pointed module $(M',v')$, gives
$\Ann(\bar v_A)\subseteq\Ann(v')=A$; so $\bar A=A$.
If $\bar L=\bar B$, then $\bM(L)\cong\bM(\bar L)=\bM(\bar B)\cong\bM(B)$ by
(a). Conversely, an isomorphism of pointed modules $\bM(L)\cong\bM(B)$ carries $\bar v_L$ to
$\bar v_B$, so $\bar L=\Ann(\bar v_L)=\Ann(\bar v_B)=\bar B$.

(e) If $L$ is an isotropy subalgebra, $\Ann(\bM(L))=L$, so the map $\bM(\Ann(\bM(L)))\to\bM(L)$
is the identity and $\bM(L)$ is universal. If $(M,v)$ is universal,
$\Ann(M,v)$ is an isotropy subalgebra (\cref{def:closure}), and $\bM(\Ann(M,v))\cong(M,v)$. Order reversal
follows from (c).

(f) Given $(M,v)$ with $\Ann(v)=B$, let $f:\bM(B)\to(M,v)$ be the canonical
surjection of (c) and $N=\ker f$. If $x\bar v_B\in N$ then $xv=0$, so $x\in B$
and $x\bar v_B=0$; thus $N\cap\fL_{\Qb}\bar v_B=0$. Conversely, for such $N$ $\Mwk_B/N$ is smooth
as a quotient of a smooth module. By \cref{thm:C0} it is also a $\cV$-module at every $Q_j$. Thus
$\Mwk_B/N\in\Gen_{\Qb}$. Its generator $[\bar v_B]$ has annihilator
$\Ann([\bar v_B])=\{x:x\bar v_B\in N\}=B$. The kernel of the canonical map
recovers $N$. Finally, if $\fL_{\Qb}\bar v_B=\Mwk_B$, then
$N\subseteq\fL_{\Qb}\bar v_B$ and $N\cap\fL_{\Qb}\bar v_B=0$ force $N=0$.
\end{proof}

\begin{proposition}
\label{prop:one-point}
Let $\Qb=\{Q\}$ be a single point of $C$, so that $\fL_{\Qb}=\fL_Q$.
\begin{enumerate}[label=\textup{(\roman*)}]
\item For every $W\in\Gen_Q$ and every $w\in W$, the $\fL_Q$-submodule generated
  by $w$ is $U(\fL_Q)w=\fL_Qw$. In any formal
  coordinate at $Q$ it is $\operatorname{span}\{a_{(n)}w:a\in V,\ n\in\Z\}$, for the modes
  $a_{(n)}$ of \cref{thm:lie}.
\item For every open $L\subseteq\fL_Q$, $\Mwk_L=\fL_Q\bar v_L$, and $x\mapsto x\bar v_L$
  induces a linear isomorphism $\fL_Q/\bar L\cong\Mwk_L$. The space $\Mwk_L$ has
  countable dimension.
\end{enumerate}
\end{proposition}

\begin{proof}
(i) Fix a formal coordinate $t$ at $Q$. By \cref{thm:C0}, $W$ is a weak module
in $t$ with modes $a_{(n)}=\rho(a_{[n]})$, and on each vector every $\rho(x)$,
$x\in\fL_Q$, acts by a finite sum of modes (\cref{def:smooth,thm:lie}). So
$\fL_Qw$ equals the span $S$ of the $a_{(n)}w$, and $S$ contains
$w=\vac_{(-1)}w$. It suffices to show that $S$ is stable under every mode
$b_{(p)}$ (cf.\ \cite[Prop.~4.5.6]{LL}), that is, $b_{(p)}a_{(q)}w\in S$ for all $a,b\in V$ and
$p,q\in\Z$. By
smoothness there are $N_a,N_b$ with $a_{(N_a+i)}w=0$ and $b_{(N_b+i)}w=0$ for
$i\ge0$. The Borcherds identity \eqref{eq:borcherds} with
$(j,m,n)=(p-N_b,q,N_b)$, applied to $w$, reads
\[
 \sum_{i\ge0}\binom qi(a_{(j+i)}b)_{(q+N_b-i)}w
 =-(-1)^j\sum_{i\ge0}(-1)^i\binom ji\,b_{(p-i)}a_{(q+i)}w,
\]
where both sums are finite; the first sum on the right of \eqref{eq:borcherds} vanishes, since $b_{(N_b+i)}w=0$. The left side lies in $S$. We prove, by descending
induction on $q$, that $b_{(p)}a_{(q)}w\in S$ for all $p$; this is trivial for
$q\ge N_a$. In the inductive step the terms with $i\ge1$ on the right, of
which finitely many are nonzero, lie in $S$ by the inductive hypothesis at
$q+i$; hence so does the term $i=0$, which is $\pm b_{(p)}a_{(q)}w$.

(ii) The module $\Mwk_L$ lies in $\Gen_Q$ (\cref{prop:maximal}) and is generated
by $\bar v_L$ (\cref{prop:U}(a)), so $\Mwk_L=\fL_Q\bar v_L$ by (i). The kernel of
$x\mapsto x\bar v_L$ is $\Ann(\bar v_L)=\bar L$ (\cref{def:closure}). Since $V$
has a countable basis (\cref{rec:VOA}), the span of the $a_{(n)}\bar v_L$ has
countable dimension.
\end{proof}

\section{The defect-erasure theorem}
\label{sec:transfer}

In this section we prove \cref{intro:C}. Here we assume that $C$ is a smooth projective curve, that
$S\subset C$ is a finite set of points with $U=C\setminus S$ affine (so $S$
meets every component), and that $X$ is a smooth $\fL_S$-module
(\cref{def:smooth}). The Lie algebra $\cL(U)$ acts on $X$ by
$\rho(\sigma)=\sum_{s\in S}\rho_s(\sigma|_{D_s^\times})$ (\cref{def:coinvariants}).

\begin{theorem}[Defect-erasure]
\label{thm:transfer}
In the setting above, suppose every component of $C$ contains a point $p\in S$
with $K_p(X)=0$. Then $K_q(X)\subseteq\cL(U)X$ for every $q\in S$, and
$\coinv X{\cL(U)}\to\coinv{X/\textstyle\sum_{q\in S}K_q(X)}{\cL(U)}$ is an isomorphism.
\end{theorem}

The target makes sense because $\sum_qK_q(X)$ is an $\fL_S$-submodule
(\cref{prop:C1}).

Dual forms of \cref{thm:transfer}, stated for functionals, appear in the
literature. Two such results concern three points in genus zero. In H.~Li's regular representations
\cite[Thms.~3.17, 3.25]{LiReg}, an arbitrary weak module sits at $\infty$. Li derives the Jacobi
identity at $0$ and $z$ for functionals with rational, pole-bounded matrix coefficients. In
Huang--Lepowsky--Zhang's compatibility condition \cite[Thm.~5.44]{HLZ4}, the modules sit at $z$ and
$0$, and the Jacobi identity is derived at $\infty$. In every genus, Gui and Zhang \cite[Thm.~4.10]{GZ} consider a
compact Riemann surface with $N+M$ marked points, each connected component containing one of
the first $N$; for $\N$-graded $V$ with finite-dimensional weight spaces and a finitely admissible
$V^{\times N}$-module $W$ at the first $N$ points, their dual fusion product, built from
functionals on $W$, is a weak $V^{\times M}$-module at the other $M$ points.

\subsection{Facts about curves used in the proof}
\label{sec:curve-facts}

Let $C$ be a smooth projective curve and $S\subset C$ a finite set of points meeting
every component; $U=C\setminus S$ is then affine.
\begin{itemize}[leftmargin=1.2em]
\item \textbf{SR} (strong residue theorem). For a vector
  bundle $\cF$, a tuple
  $(r_s)\in\bigoplus_s\Gamma(D_s^\times,\cF^\vee\otimes\omC)$ with
  $\sum_s\Res_s\langle r_s,\sigma\rangle=0$ for all $\sigma\in\Gamma(U,\cF)$ is
  the tuple of expansions of a unique element of
  $\Gamma(U,\cF^\vee\otimes\omC)$. For one point this is \cite[Thm.~9.2.9]{FBZ}, and for
  several points \cite[Remark~9.2.10]{FBZ}; for the proof, \cite[\S9.7]{FBZ} refers to Tate \cite{Tate}. In
  outline, for a line bundle $\cF$ on a connected curve: if the $r_s$ have poles of order at most $N$, the tuple defines a functional on
  $H^1(C,\cF(-NS))$, which is the cokernel of
  $\Gamma(U,\cF)\oplus\bigoplus_s\Gamma(D_s,\cF(-Ns))\to\bigoplus_s\Gamma(D_s^\times,\cF)$. By
  Serre duality, in the form given by residues (cf.\ \cite[Ch.~II, nos.~5--8]{SerreAG}; see also \cite{Tate}), this
  functional is the pairing with an element of $\Gamma(C,\cF^\vee\otimes\omC(NS))$, whose
  expansions are the $r_s$, since the local residue pairings are nondegenerate. The general
  case reduces to this one. Both sides are direct sums over the components of $C$. On a connected
  curve we argue by induction on the rank. Choose a line subbundle $\cF'\subset\cF$ with locally
  free quotient $\cF''$. By the rank-one case, the image of $(r_s)$ in
  $\bigoplus_s\Gamma(D_s^\times,\cF'^\vee\otimes\omC)$ is the tuple of expansions of a section over
  $U$. Since $U$ is affine, this section lifts to a section $\tilde\rho$ of $\cF^\vee\otimes\omC$
  over $U$. Subtracting the expansions of $\tilde\rho$ from $(r_s)$ gives a tuple with values in
  $\cF''^\vee\otimes\omC$. By the residue theorem this tuple is still orthogonal to
  $\Gamma(U,\cF)$. Since $\Gamma(U,\cF)\to\Gamma(U,\cF'')$ is onto, we can apply the induction
  hypothesis to $\cF''$. Uniqueness
  holds because $S$ meets every component.
\item \textbf{RT} (residue tuples). A tuple $(c_s)\in\C^S$ whose
  entries sum to zero over the points of each component is the tuple of
  residues of some element of $\Gamma(U,\omC)$ (by the exact sequence
  $\Gamma(C,\omC(S))\to\C^S\to H^1(C,\omC)$, whose last map sums the entries over the points of
  each component).
\item \textbf{SA} (strong approximation). If $q\in S$ and
  $S\setminus\{q\}$ meets the component of $q$, then for every vector bundle $\cF$
  and every $N$, each element of $\Gamma(D_q^\times,\cF)/\Gamma(D_q,\cF(-Nq))$ is the
  image of a section in $\Gamma(U,\cF)$ (by Serre vanishing for $\cF(MS'-Nq)$ with
  $S'=S\setminus\{q\}$ and $M$ large).
\end{itemize}

\begin{lemma}
\label{lem:rel-residue}
Let $Y$ be a reduced scheme of finite type over $\C$, and let $\gamma_1,\dots,\gamma_k:Y\to C$ be
morphisms whose graphs $\Gamma_i\subseteq C\times Y$ are pairwise disjoint. Let $\theta$ be a
relative $1$-form on $(C\times Y)\setminus\bigcup_i\Gamma_i$ over $Y$ that is meromorphic along
each $\Gamma_i$. Then $\sum_i\Res_{\Gamma_i}\theta=0$ in $\cO(Y)$.
\end{lemma}

\begin{proof}
Each $\Res_{\Gamma_i}\theta$ is a regular function on $Y$, and its value at a closed point $y$ is
the residue at $\gamma_i(y)$ of the restriction of $\theta$ to $C\times\{y\}$, since residues
are coefficients of local expansions. That restriction is a rational $1$-form on the
projective curve $C$, regular away from the points $\gamma_i(y)$, so the residue theorem on $C$
gives $\sum_i\Res_{\Gamma_i}\theta(y)=0$. A regular function on a reduced scheme of finite type
over $\C$ that vanishes at every closed point is zero.
\end{proof}

Let $\cR=\C[[t_1,t_2]][t_1^{-1},t_2^{-1},(t_1-t_2)^{-1}]$ be the ring of \cref{def:tests}. Recall from
\cref{def:defects} that $\iota_{12}$ and $\iota_{21}$ expand an element of $\cR$ in
$\C((t_1))((t_2))$ and in $\C((t_2))((t_1))$, respectively. Let $\iota_{20}$ expand $F\in\cR$,
written as $F(t_2+h,t_2)$, in $\C((t_2))((h))$.

\begin{lemma}
\label{lem:iterated}
Let $Y^\circ\subseteq C$ be open, let $s\in C\setminus Y^\circ$ lie in the closure of $Y^\circ$, and let
$t_s$ be a rational function on $C$, regular on $Y^\circ$, that is a local coordinate at $s$. On $C\times C$ write
$z_1,z_2$ for the points of the two factors, $\Delta$ for the diagonal and $t_i=t_s(z_i)$. Let
$W\subseteq C\times C$ be an open set that contains $(s,s)$ and the diagonal of $Y^\circ$, let $r$
be a rational function on $C\times C$ that is regular on
$(W\cap(Y^\circ\times Y^\circ))\setminus\Delta$,
and let $\hat r\in\cR$ be its expansion at $(s,s)$.
\begin{enumerate}[label=\textup{(\alph*)}]
\item Expand $r$ in $t_1$ at $z_1=s$. The coefficients are regular functions of $z_2$ on a
  punctured neighbourhood of $s$. If $W=C\times C$ they are regular on all of $Y^\circ$. Expanding
  these coefficients in $t_2$ at $z_2=s$ gives $\iota_{21}\hat r$.
\item For a relative $1$-form $\mu\,dt_1$ in $z_1$ with $\mu$ as $r$, the function
  $z_2\mapsto\Res_{z_1=z_2}\mu\,dt_1$ on $Y^\circ$ has expansion $\Res_h\iota_{20}\hat\mu$ at $s$.
\end{enumerate}
\end{lemma}

\begin{proof}
Near $(s,s)$ the complement of $(W\cap(Y^\circ\times Y^\circ))\setminus\Delta$ consists of the three
curves $t_1=0$, $t_2=0$ and $t_1=t_2$, so the germ of $r$ lies in the localization
$\cO_{(s,s)}[(t_1t_2(t_1-t_2))^{-1}]$ of the local ring of $C\times C$ at $(s,s)$. (a) The
iterated expansion and $\iota_{21}$ of the expansion at $(s,s)$ are ring maps from this ring to
$\C((t_2))((t_1))$. They agree on $\cO_{(s,s)}$, because $t_s$ is a rational function, so that
both give the Taylor series in $t_1,t_2$; and both send $t_1$, $t_2$ and $t_1-t_2$ to invertible
elements. By the universal property of localization they agree. (b) Expanding in $h=t_1-t_2$
along $\Delta$, with coefficients functions of $z_2$, and then at $z_2=s$, is likewise a ring map
to $\C((t_2))((h))$ that agrees with $\iota_{20}$ on $\cO_{(s,s)}$ and inverts $t_1=t_2+h$, $t_2$
and $h$; so it is $\iota_{20}$, and taking the coefficient of $h^{-1}$ gives the claim.
\end{proof}

For a commutative $\C$-algebra $R$, we write $\cR_R$ for the ring $\cR$ with $R$ in place of $\C$,
and $\iota_{12}$, $\iota_{21}$, $\iota_{20}$ also for the expansions defined in the same way over $R$.

\begin{lemma}
\label{lem:LL}
Let $\cR$, $\iota_{12}$, $\iota_{21}$ and $\iota_{20}$ be as defined just before
\cref{lem:iterated}. Let $R$ be a commutative $\C$-algebra and $H$ an $R$-module. With $\cR_R$ as
above, the identity $\Res_{t_1}(\iota_{12}F-\iota_{21}F)=\Res_h\iota_{20}F$ holds both for
$F\in\cR$ and for $F\in\cR_R\otimes_RH$.
\end{lemma}

This is a standard identity of the formal delta-function calculus: over $\C$, and for $F$ whose
numerator is a polynomial, it is obtained by applying $\Res_{x_0}\Res_{x_1}$ to
\cite[Prop.~2.3.26, (2.3.59)]{LL}, where $x_0,x_1,x_2$ correspond to $h,t_1,t_2$. We include the proof, which also covers power series
numerators, the ring $R$ and the module $H$.

\begin{proof}
Both sides are $R$-linear in $F$, so we may take $H=R$. Write
$F=t_1^{-M}t_2^{-N}(t_1-t_2)^{-J}P$ with $P\in R[[t_1,t_2]]$; for fixed $M$, $N$, $J$, each coefficient of either side depends on only
finitely many coefficients of $P$, as one sees from the three expansions of
$(t_1-t_2)^{-J}$. So it suffices to take
$F=t_1^mt_2^n(t_1-t_2)^{-k}$. For $k\le0$, $\iota_{12}F=\iota_{21}F$ and
$\iota_{20}F$ has no negative powers of $h$, so both sides vanish. For
$k\ge1$, $(\iota_{12}-\iota_{21})(t_1-t_2)^{-k}=\frac1{(k-1)!}\partial_{t_2}^{k-1}\sum_{i\in\Z}t_1^{-i-1}t_2^i$,
so the left side is $t_2^n\frac1{(k-1)!}\partial_{t_2}^{k-1}t_2^m=\binom m{k-1}t_2^{m+n-k+1}$;
and $\Res_h(t_2+h)^mt_2^nh^{-k}$ is the same.
\end{proof}

\subsection{Proof of the defect-erasure theorem}

\begin{proof}
By duality it suffices to show that every linear $\lambda:X\to\C$ with
$\lambda(\cL(U)X)=0$ vanishes on $K_q(X)$ for every $q\in S$.

Fix such a $\lambda$ and $q\in S$ with $K_q(X)\ne0$. The
component of $q$ contains a point $p\in S$ with $K_p(X)=0$, and $p\ne q$.
Choose a rational function $\pi$ on that component, regular at its
points of $S$, with $d\pi(s)\ne0$ at each of them (prescribe the
$1$-jets of $\pi$ at these finitely many points). Let $U'$ be the
complement in that component of the poles of $\pi$ and of the zeros and
poles of $d\pi$; it is open, contains the points of $S$ on the component,
and carries the nowhere-vanishing $1$-form $\eta:=d\pi\in\Gamma(U',\omC)$. Use the
$\eta$-trivialization of $\cV|_{U'}$ (\cref{def:log-VOA}), built from the coordinates $t_s=\pi-\pi(s)$ at
the points $s\in S\cap U'$. Thus $dt_s=\eta$, and $t_s$ is a rational function on $C$ that is a local
coordinate at $s$. Let $Y^\circ=U'\setminus S$, which is connected, and
$\partial$ the vector field dual to $\eta$. Let $h$ be the function on the
formal neighbourhood of $\Delta_{U'}$ with $h|_\Delta=0$ and
$d_{z_1}h=\eta(z_1)$; its Taylor coefficients along $\Delta$ are algebraic,
and near $(s,s)$, $h=t_s(z_1)-t_s(z_2)$ (indeed $h=\pi(z_1)-\pi(z_2)$).

\emph{Stage 1 (Steps 1--3): from $\lambda$ we construct algebraic functions
on $Y^\circ$ and on $Y^\circ\times Y^\circ$ whose expansions at the points
of $S$ are the values of $\lambda$ on one and on two vertex operators.}

\emph{Step 1 (one-point functions).} Fix $x\in X$, $d\ge0$, $s\in S$. The
functional $\sigma\mapsto\lambda(\rho_s(\sigma)x)$ on
$\Gamma(D_s^\times,\cV_{\le d}\otimes\omC)$ vanishes on
$\Gamma(D_s,\cV_{\le d}\otimes\omC(-Ns))$ for $N\gg0$, as $X$ is smooth, so
it is $\Res_s\langle F_s(x),\cdot\rangle$ for a unique
$F_s(x)\in\Gamma(D_s^\times,\cV^\vee_{\le d})$. For
$\sigma\in\Gamma(U,\cV_{\le d}\otimes\omC)$,
$\sum_s\Res_s\langle F_s(x),\sigma\rangle=\lambda(\rho(\sigma)x)=0$. By SR (with
$\cF=\cV_{\le d}\otimes\omC$) there is a unique
$F(x)\in\Gamma(U,\cV^\vee_{\le d})$ with these expansions, compatibly in $d$.
For $c\in V$, constant in the $\eta$-trivialization, put
$f_c(x)=\langle F(x),c\rangle\in\cO(Y^\circ)$. Its expansion at $s$ is
$\sum_n\lambda(\rho_s(c_{[n]})x)t_s^{-n-1}=\lambda(Y^{t_s}_X(c,t_s)x)$.

\emph{Step 2 (the effect on $f_b$ of acting on $x$ by a global section).} Let $\sigma\in\cL(U)$ have a representative
in $\Gamma(U,\cV_{\le d}\otimes\omC)$ that is written $\sum_ic_i\otimes g_i\eta$ on
$Y^\circ$, with $c_i\in V$ constant in the $\eta$-trivialization.
Since the $\eta$-trivialization agrees with the $t_s$-trivializations,
$\sigma|_{D_s^\times}$ is the expansion of this representative at each
$s\in S\cap U'$. For $b\in V$:
\[
 f_b(\rho(\sigma)x)=-\sum_i\sum_{k\ge0}\frac1{k!}\partial^kg_i\,f_{(c_i)_{(k)}b}(x)
 \quad\text{on }Y^\circ.
\]
Both sides are algebraic on the connected $Y^\circ$; compare expansions at
one $s\in S\cap U'$, coefficientwise (the sums are finite when applied to $x$, by
smoothness).
Write $\rho(\sigma)=\sum_{s'}\rho_{s'}(\sigma)$. For $s'\ne s$ the operator $\rho_{s'}(\sigma)$
commutes with $Y^{t_s}_X(b,z)$, and
$Y^{t_s}_X(b,z)\rho_s(\sigma)=\rho_s(\sigma)Y^{t_s}_X(b,z)+[Y^{t_s}_X(b,z),\rho_s(\sigma)]$. Summed over
$s'$, the terms $\lambda(\rho_{s'}(\sigma)Y^{t_s}_X(b,z)x)$ give
$\lambda(\rho(\sigma)Y^{t_s}_X(b,z)x)=0$, and the commutator formula
\eqref{eq:commutator} turns the remaining term
$\lambda([Y^{t_s}_X(b,z),\rho_s(\sigma)]x)$ into the expansion of the
right-hand side.

\emph{Step 3 (two-point function).} Fix $a,b\in V$, $x\in X$ and
$d$ with $a\in V_{\le d}$. Let $\ell'_d\ge0$ be the least integer such that $c_{(k)}b=0$ for all
$k\ge\ell'_d$ and all $c\in V_{\le d}$. Work over
the affine base $Y^\circ$ (variable $z_2$), with $z_1\in U$. At each $s\in S$
let $\mathsf G_s$ be the functional $\sigma\mapsto f_b(\rho_s(\sigma)x)(z_2)$, a
Laurent series in $t_s$ with coefficients in $V^\vee_{\le d}\otimes\cO(Y^\circ)$
whose order is bounded below independently of $z_2$. Along
$\Delta_{Y^\circ}$ let $\mathrm{pp}_\Delta$ be the principal part
$c\mapsto\sum_{k\ge0}h^{-k-1}f_{c_{(k)}b}(x)(z_2)$. By Step~2 and
$\Res_{h=0}h^{-k-1}g\,\eta=\partial^kg/k!$, for every
$\sigma\in\Gamma(U,\cV_{\le d}\otimes\omC)\otimes\cO(Y^\circ)$,
\[
 \sum_s\Res_{z_1=s}\langle\mathsf G_s,\sigma\rangle+\Res_{z_1=z_2}\langle\mathrm{pp}_\Delta,\sigma\rangle=0.
\]
\emph{Applying SR over the base $Y^\circ$.} Lift $\mathrm{pp}_\Delta$ to
$\mathsf P\in\Gamma(U\times Y^\circ,\mathrm{pr}_1^*\cV^\vee_{\le d}(\ell'_d\Delta))$
(the scheme $U\times Y^\circ$ is affine). \Cref{lem:rel-residue} over $Y^\circ$, applied to
$\langle\mathsf P,\sigma\rangle$ with the constant sections $s\in S$ and the diagonal section, shows
that the difference $\mathsf G'_s$ of $\mathsf G_s$ and the expansion of $\mathsf P$ in $z_1$ at $s$
satisfies $\sum_s\Res_s\langle\mathsf G'_s,\sigma\rangle=0$. Write
$\mathsf G'_s=\sum_\beta\varepsilon_\beta\gamma_{s,\beta}$ in a $\C$-basis
$(\varepsilon_\beta)$ of $\cO(Y^\circ)$; each Laurent coefficient is a finite
combination. Since pairing with an element of $\Gamma(U,\cV_{\le d}\otimes\omC)$ involves only
finitely many Laurent coefficients, each tuple $(\gamma_{s,\beta})_s$ is orthogonal to
$\Gamma(U,\cV_{\le d}\otimes\omC)$, and by SR it is the tuple of expansions of an element
of the finite-dimensional space $\Gamma(C,\cV^\vee_{\le d}(m_0S))$, where $m_0$
bounds the pole orders of all the $\mathsf G'_s$, independently of $z_2$. Fix a basis
$e_1,\dots,e_r$ of $\Gamma(C,\cV^\vee_{\le d}(m_0S))$. The coefficients of a section in this basis are
linear functions of finitely many Laurent coefficients of its expansions at finitely many points of
$S$. Applying these functions to $(\mathsf G'_s)_s$, whose Laurent coefficients lie in
$\cO(Y^\circ)$, gives $c_1,\dots,c_r\in\cO(Y^\circ)$ such that each $\mathsf G'_s$ is the expansion
at $s$ of $\mathsf G'=\sum_ic_ie_i$.

Put $\mathsf G=\mathsf P+\mathsf G'$ and $r=\langle\mathsf G,a\rangle$, a
rational function on $U'\times U'$, regular on
$(Y^\circ\times Y^\circ)\setminus\Delta$, with pole order at most
$\ell_0$ along $\Delta$, where $\ell_0\ge0$ is the least integer with $a_{(k)}b=0$ for all
$k\ge\ell_0$. Near $(s,s)$,
$r\in t_1^{-e_1}t_2^{-e_2}(t_1-t_2)^{-\ell_0}\C[[t_1,t_2]]$ for some $e_1,e_2$,
where $t_i=t_s(z_i)$. Its
expansion in $z_1$ at $s$ ($z_2\in Y^\circ$ fixed) is
$\sum_mf_b(\rho_s(a_{[m]})x)(z_2)\,t_s(z_1)^{-m-1}$.

\emph{Stage 2 (Steps 4--5): at the point $p$, where $X$ has no defects, the
residues of $r$ along the diagonal are expressed by the one-point functions
of Step~1.}

\emph{Step 4 (the two iterated expansions of $r$ at $(s,s)$).} At $s\in S\cap U'$, expand $r$ first in $t_1$
and then the coefficients in $t_2$. By \cref{lem:iterated}(a) this is $\iota_{21}$ of the
expansion of $r$ at $(s,s)$, and by
Steps 1 and 3 it equals $G_{21}:=\lambda(Y^{t_s}_X(b,t_2)Y^{t_s}_X(a,t_1)x)$. Let
$G_{12}:=\lambda(Y^{t_s}_X(a,t_1)Y^{t_s}_X(b,t_2)x)\in\C((t_1))((t_2))$. The
commutator formula gives $(t_1-t_2)^{\ell_0}G_{12}=(t_1-t_2)^{\ell_0}G_{21}$, and
$(t_1-t_2)^{\ell_0}r$ has no diagonal pole, so
its expansions $\iota_{12}$ and $\iota_{21}$ agree. So
$(t_1-t_2)^{\ell_0}G_{12}=(t_1-t_2)^{\ell_0}\iota_{12}r$, and $t_1-t_2$ is invertible in
$\C((t_1))((t_2))$; hence $G_{12}=\iota_{12}r$.

\emph{Step 5 (diagonal residues).} For $j\in\Z$ and $g\in\cO(Y^\circ)$ put
$H_{j,g}(z_2)=\Res_{z_1=z_2}h^jg(z_1)\,r\,\eta(z_1)$. It lies in $\cO(Y^\circ)$: the function
$h^jg(z_1)\,r$ has a pole of order at most $\max(\ell_0-j,0)$ along $\Delta$, so its residue along
$\Delta$ involves only finitely many of its Taylor coefficients along $\Delta$, which are regular
functions on $Y^\circ$. The function $h^jg(z_1)\,r$ satisfies the
hypothesis of \cref{lem:iterated}: since $d\pi\ne0$ on $U'$, the function
$h=\pi(z_1)-\pi(z_2)$ is a local equation of $\Delta$ along the diagonal of $U'$, so $h^j$ is
regular off $\Delta$ on an open set $W$ that contains this diagonal, and with it the points
$(s,s)$. By \cref{lem:iterated}(b) the expansion of $H_{j,g}$ at
$s$ is $\Res_{t_1=t_2}$ of the local expansion of $h^jgr$. By
\cref{lem:LL} and Step~4, at each $s\in S\cap U'$ and for every $n$,
\[
 \Res_{t_2}t_2^n\,(H_{j,g}\text{ at }s)=\lambda\bigl((\Pro{12}-\Pro{21})(\Xi_{j,g,n})x\bigr),
\]
where $\Xi_{j,g,n}=a\boxtimes b\otimes(t_1-t_2)^jg(t_1)t_2^n\,dt_1dt_2$ in the
coordinate $t_s$. Take $s=p$. Since $K_p(X)=0$, we have
$\delta_p(\Xi_{j,g,n})x=0$; and \cref{lem:E} lets us compute $B$ in the
coordinate $t_p$, which gives
$B(\Xi_{j,g,n})=\sum_k\frac1{k!}(a_{(j+k)}b)\otimes\partial^kg\,t^ndt$.
Hence $H_{j,g}$ and $\Psi_{j,g}:=\sum_k\frac1{k!}\partial^kg\,f_{a_{(j+k)}b}(x)$ have
the same expansion at $p$.

\emph{Stage 3 (Steps 6--8): the identity of Step~5 is carried from $p$ to
$q$, where it shows that $\lambda$ kills the defects at $q$, and then the
submodule $K_q(X)$ they generate.}

\emph{Step 6 (from $p$ to $q$).} $H_{j,g}$ and $\Psi_{j,g}$ are algebraic on the
connected $Y^\circ$ and have the same expansion at $p$, so they are equal. Comparing
expansions at $q$ gives $\lambda(\delta_q(\Xi_{j,g,n})x)=0$ for all $j,n,x$, all
$g\in\cO(U)$ and all $a,b$. Now fix $m$, and an integer $N$ to be taken large below. By SA (with $\cF=\cO$;
$p\in S\setminus\{q\}$ on the component), choose $g\in\cO(U)$ with
$g-t_q^m\in t_q^N\C[[t_q]]$. For $N$ large depending on $x$,
$\delta_q(a\boxtimes b\otimes(t_1-t_2)^j(g(t_1)-t_1^m)t_2^n\,dt_1dt_2)x=0$: in each of the three
terms, the high $t_1$-order of $g-t_1^m$ means that an $a$-mode, or a mode of
some $a_{(j+i)}b$, of high index is applied to a vector from a finite set. For the $\Pro{21}$ and $B$
terms the finite set is $\{x\}$ (in the $B$ term with $i$ bounded, as $a_{(j+i)}b=0$ for
$i\gg0$). In the $\Pro{12}$ term,
$\iota_{12}\bigl((t_1-t_2)^j(g-t_1^m)t_2^n\bigr)=\sum_{i\ge0}(-1)^i\binom ji
t_1^{j-i}(g-t_1^m)t_2^{n+i}$, so the $a$-modes act on the vectors
$b_{[n+i]}x$; these vanish for $i\ge i_0$ by smoothness of $x$, and for
$i<i_0$ the $a$-modes have index at least $N+j-i_0$, so they kill the
finitely many vectors $b_{[n+i]}x$ once $N$ is large. Since $\delta_q$ is linear in the test and
$\Xi_{j,g,n}-\Xi^{t_q}_{a,b;j,m,n}=a\boxtimes b\otimes(t_1-t_2)^j\bigl(g(t_1)-t_1^m\bigr)t_2^n\,dt_1dt_2$,
the vector $\delta_q(\Xi^{t_q}_{a,b;j,m,n})x$ equals $\delta_q(\Xi_{j,g,n})x$, which $\lambda$ kills;
hence $\lambda(\delta_q(\Xi^{t_q}_{a,b;j,m,n})x)=0$ for all monomial tests.

\emph{Step 7 (vacuum).} By RT, choose $\nu\in\Gamma(U,\omC)$ with residue $1$ at $q$, residue $-1$
at $p$ and residue $0$ at the other points of $S$; then $\vac\otimes\nu\in\cL(U)$. Since $T\vac=0$,
the class of $\vac\otimes\nu$ in $\fL_s$ is $\Res_s(\nu)\,\vac_{[-1]}$ (\cref{rec:connection}); so
$\rho_s(\vac\otimes\nu)=0$ for $s\notin\{p,q\}$, and $\rho_q(\vac\otimes\nu)=\rho_q(\vac_{[-1]})$. At
$p$ the vector $\Dvac_p(\nu)x$ lies in $K_p(X)=0$ (\cref{def:defects}), so
$\rho_p(\vac\otimes\nu)x=-x$. Hence
$\rho(\vac\otimes\nu)x=\rho_q(\vac_{[-1]})x-x=\Dvac_q(dt_q/t_q)x$, and $\lambda$ kills this vector
because it lies in $\cL(U)X$.

\emph{Step 8 (the submodule generated by the defects).} By \cref{thm:C0}(iii) in $t_q$, $K_q(X)$ is spanned
by vectors $\rho_q(y_1)\cdots\rho_q(y_k)w$ with $y_i\in\fL_q$ and $w$ a
monomial or vacuum defect vector at $q$, that is,
$w=\delta_q(\Xi^{t_q}_{a,b;j,m,n})x$ or $w=\Dvac_q(dt_q/t_q)x$ with $x\in X$. By
induction on $k$, $\lambda$ kills all these vectors, for all $x$. The case
$k=0$ is Steps 6 and 7. For $k\ge1$ let
$v=\rho_q(y_2)\cdots\rho_q(y_k)w$. By SA and smoothness, choose
$\sigma\in\cL(U)$ whose expansion at $q$ is $y_1$ plus an element killing $v$.
Then $\lambda(\rho_q(y_1)v)=-\sum_{s\ne q}\lambda(\rho_s(\sigma)v)$. By
\cref{prop:C1}, $\rho_s(\sigma)v=\rho_q(y_2)\cdots\rho_q(y_k)w'$, with $w'$
obtained by applying the same defect operator to $\rho_s(\sigma)x$; so the right side
vanishes by induction.
\end{proof}
\section{The restriction-insertion theorem}
\label{sec:coinvariants}

In this section we prove \cref{intro:A}.

\subsection{Coinvariants of an induced module}

\begin{lemma}
\label{lem:shapiro}
Let $\fg$ be a Lie algebra over a commutative ring $k$, $\fh\subseteq\fg$ a subalgebra and $W$ a
$\fg$-module. Then
$\alpha:[w]\mapsto[w\otimes\mathbf1]$ is an isomorphism
$\coinv W{\fh}\to\coinv{W\otimes_k\Ind_{\fh}^{\fg}k}{\fg}$, with inverse
$\beta:[w\otimes u\mathbf1]\mapsto[\mathsf S(u)w]$.
\end{lemma}

\begin{proof}
This is Shapiro's lemma in degree~$0$, with the inverse described explicitly; the explicit
formula for $\beta$ is used in the proof of \cref{thm:core}.
For $y\in\fh$, $y(w\otimes\mathbf1)=yw\otimes\mathbf1$, so $\alpha$ is well
defined. The map $(w,u)\mapsto[\mathsf S(u)w]\in\coinv W{\fh}$ vanishes for $u=u'y$,
$y\in\fh$, since $\mathsf S(u)w=-y\,\mathsf S(u')w$. It therefore defines $\tilde\beta$ on
$W\otimes_k\Ind$, where $\Ind=\Ind_{\fh}^{\fg}k$. Since
$\tilde\beta(x(w\otimes u\mathbf1))=[\mathsf S(u)xw]+[\mathsf S(u)\mathsf S(x)w]=0$ for $x\in\fg$,
the map $\beta$ is defined. Since $S(1)=1$, $\beta\alpha=\id$. Modulo $\fg(W\otimes\Ind)$,
$w\otimes x_1u'\mathbf1\equiv-x_1w\otimes u'\mathbf1$ for $x_1\in\fg$; by
induction on word length, $w\otimes u\mathbf1\equiv \mathsf S(u)w\otimes\mathbf1$, so
$\alpha\beta=\id$.
\end{proof}

\begin{lemma}
\label{prop:comparison}
Let $\varphi:\fg\to\fL$ be a Lie algebra map, $L\subseteq\fL$ a
subalgebra and $\fh=\varphi^{-1}(L)$. Let $\fg$ act on
$\Ind_L^{\fL}\C$ through $\varphi$. Then
$\Ind(\varphi):\Ind_{\fh}^{\fg}\C\to\Ind_L^{\fL}\C$, $u\mathbf1\mapsto U(\varphi)(u)\mathbf1$,
is a well-defined injective map of $\fg$-modules. It is bijective if
$\varphi(\fg)+L=\fL$.
\end{lemma}

\begin{proof}
The map $\Ind(\varphi)$ is $\fg$-linear, and it is well defined since
$\varphi(\fh)\subseteq L$ kills $\mathbf1$. It respects the PBW filtrations, and under
$\gr\Ind_{\fh}^{\fg}\C\cong\Sym(\fg/\fh)$, $\gr\Ind_L^{\fL}\C\cong\Sym(\fL/L)$
(\cref{sec:lie-prelim}), the induced map $\gr\Ind(\varphi)$ is
$\Sym(\bar\varphi)$, where $\bar\varphi:\fg/\fh\to\fL/L$ is induced by $\varphi$. Now $\bar\varphi$ is injective as
$\fh=\varphi^{-1}(L)$, and surjective if $\varphi(\fg)+L=\fL$; induction on the
filtration degree and the five lemma complete the proof.
\end{proof}

Let $k$ be a commutative ring, $\varphi:\fg\to\fL$ a map of Lie algebras over $k$, $L\subseteq\fL$
a subalgebra and $\fh=\varphi^{-1}(L)$. Put $\Mt_L=\Ind_L^{\fL}k$ with generator $v_L$, let $\fg$
act on it through $\varphi$, and let $\Ind(\varphi):\Ind_{\fh}^{\fg}k\to\Mt_L$ be the $\fg$-linear
map $u\mathbf1\mapsto U(\varphi)(u)v_L$. For $k=\C$ and $\fL=\fL_{\Qb}$ the module $\Mt_L$ is that
of \cref{def:Mwk}.

\begin{proposition}
\label{thm:core}
In this setting, assume that $\Ind(\varphi)$ is bijective. For every $\fg$-module $W$,
\[
 \alpha_L:\coinv W{\fh}\to\coinv{W\otimes_k\Mt_L}{\fg},\qquad[w]\mapsto[w\otimes v_L],
\]
is an isomorphism. The module $\Mt_L$ is spanned by the words
$\varphi(y_1)\cdots\varphi(y_\ell)v_L$ with $y_i\in\fg$, and
\[
 \alpha_L^{-1}[w\otimes\varphi(y_1)\cdots\varphi(y_\ell)v_L]=[(-1)^\ell y_\ell\cdots y_1w].
\]
\end{proposition}

\begin{proof}
The map $\id_W\otimes\Ind(\varphi)$ is a $\fg$-module isomorphism, so it induces an
isomorphism of $\fg$-coinvariants; compose with $\alpha$ of
\cref{lem:shapiro}. Surjectivity of $\Ind(\varphi)$ gives
$\Mt_L=U(\varphi)(U(\fg))v_L$. For a word,
$\Ind(\varphi)(y_1\cdots y_\ell\mathbf1)=\varphi(y_1)\cdots\varphi(y_\ell)v_L$ and
$\Ind(\varphi)$ is injective, so
$\Ind(\varphi)^{-1}(\varphi(y_1)\cdots\varphi(y_\ell)v_L)=y_1\cdots y_\ell\mathbf1$;
and $\beta$ sends $[w\otimes y_1\cdots y_\ell\mathbf1]$ to
$[\mathsf S(y_1\cdots y_\ell)w]$.
\end{proof}

Since $\alpha_L^{-1}$ is defined on $\coinv{W\otimes\Mt_L}{\fg}$, the value
$[(-1)^\ell y_\ell\cdots y_1w]$ in \cref{thm:core} depends only on the class $[w\otimes m]$, where
$m=\varphi(y_1)\cdots\varphi(y_\ell)v_L$; in particular not on $\ell$ or on
the $y_i$ used to write $m$. The letters of the word must be exactly the $\varphi(y_i)$: if
$m=x_1\cdots x_\ell v_L$ with $x_i\in\fL$, the formula fails for elements
$\tilde y_i\in\fg$ with $\varphi(\tilde y_i)\equiv x_i$ only modulo $L$. For affine Lie algebras, a dual form of the
sign-reversed word formula, for functionals and for zero modes at a node,
appears in the proof of
Tsuchiya--Ueno--Yamada's factorization theorem \cite[Prop.~2.2.6]{TUY}.

\subsection{Proof of restriction-insertion}

\subsubsection{Strong approximation}
\label{sec:strong-approx}

From here on, $C$ is a smooth projective curve over $\C$, possibly
disconnected, and $\Pb$, $\Qb$ are disjoint finite sets of points of $C$ such
that $C\setminus\Pb$ is affine; so every component of $C$ meets $\Pb$.

\begin{definition}
\label{def:hL}
For $L\subseteq\fL_{\Qb}$ we define $\fh_L=\varphi^{-1}(L)$, where $\varphi:\gPQ\to\fL_{\Qb}$ is
restriction (\cref{def:chiral-lie}).
\end{definition}

\begin{lemma}
\label{prop:SA}
Let $L\subseteq\fL_{\Qb}$ be an open Lie subalgebra. Then $\varphi(\gPQ)+L=\fL_{\Qb}$.
\end{lemma}

\begin{proof}
Choose $n\in\mathcal N$ with $\fn_n\subseteq L$ (\cref{def:open}) and put
$\cF_d:=\cV_{\le d}\otimes\omC$ (\cref{def:chiral-lie}). Let
$x=(x_j)\in\fL_{\Qb}$ with representatives
$\sigma_j\in\Gamma(D_{Q_j}^\times,\cV\otimes\omC)$. Choose $d$ with all
$\sigma_j\in\Gamma(D_{Q_j}^\times,\cF_d)$, let $N=\max(n_d,0)$, and choose $m\ge0$ such that each
$\sigma_j$ has a pole of order at most $m$ at $Q_j$, that is,
$\sigma_j\in\Gamma(D_{Q_j},\cF_d(mQ_j))$; then $\cF_d(-NQ_j)\subseteq\cF_d(mQ_j)$. Put
$\Cc=C\setminus\Pb$, which is affine, and $D=\sum_jQ_j$. We now find certain useful sections of
$\Gamma(\Cc,\cF_d(mD))$ via strong approximation on the affine curve $\Cc$. Explicitly, the sequence
$0\to\cF_d(-ND)\to\cF_d(mD)\to\bigoplus_j\mathcal S_j\to0$ of coherent
sheaves on $\Cc$ is exact, where $\mathcal S_j$ is the skyscraper sheaf at $Q_j$
with sections $\Gamma(D_{Q_j},\cF_d(mQ_j))/\Gamma(D_{Q_j},\cF_d(-NQ_j))$; and
$H^1(\Cc,\cF_d(-ND))=0$, since $\Cc$ is affine. So there is
$\tau\in\Gamma(\Cc,\cF_d(mD))\subseteq\Gamma(C\setminus(\Pb\cup\Qb),\cF_d)$
with $\tau|_{D_{Q_j}}-\sigma_j\in\Gamma(D_{Q_j},\cF_d(-NQ_j))$ for all $j$.
Then $\varphi([\tau])-x$ has components in the image of
$\Gamma(D_{Q_j},\cF_d(-NQ_j))\subseteq\Gamma(D_{Q_j},\cF_d(-n_dQ_j))$ (as $N\ge n_d$),
which lies in $\fn_{n,j}\subseteq L$.
\end{proof}

The affineness of $C\setminus\Pb$ is needed both in \cref{prop:SA} and in the first step of
the proof of \cref{thm:A}. For example, take $V=\C\vac$, so that $\cV=\cO_C$ and $\nabla=d$. Set
$C=\PP^1$, $\Pb=\emptyset$, $\Qb=\{0\}$, $\Wb=\C$ and $L=0$. The subalgebra $L$ is open because
every element of $\C[[s]]\,ds$ is exact. Then $\fL_{\Qb}\cong\C$ by the residue, and
$\gPQ=\Gamma(\mathbb A^1,\omC)/d\,\Gamma(\mathbb A^1,\cO_C)=0$; so
$\varphi(\gPQ)+L=0\ne\fL_{\Qb}$. Moreover $\coinv{\Wb}{\fh_L}=\C$, whereas the induced module
$\Mt_L$ of \cref{def:Mwk} is $U(\fL_{\Qb})=\C[c]$, the polynomial ring on the class $c$ of
$\vac\otimes ds/s$, which spans $\fL_{\Qb}$, and $\coinv{\Wb\otimes\Mt_L}{\gPQ}=\C[c]$.

\subsubsection{Restriction-insertion and isotropy hulls}

\begin{theorem}[Restriction-insertion]
\label{thm:A}
Let $C$ be a smooth projective curve and $\Pb$, $\Qb$ disjoint finite sets
of points of $C$ with $C\setminus\Pb$ affine, and let
$\varphi:\gPQ\to\fL_{\Qb}$ be as in
\cref{def:chiral-lie}. Let $\Wb\in\Gen_{\Pb}$, let $L\subseteq\fL_{\Qb}$ be
an isotropy subalgebra (\cref{def:closure}), and let $\fh_L$ be as in
\cref{def:hL}. Then
\[
 \coinv{\Wb}{\fh_L}\xrightarrow{\ \sim\ }\coinv{\Wb\otimes\Mwk_L}{\gPQ},
 \qquad [w]\longmapsto[w\otimes\bar v_L].
\]
Here $\gPQ$ acts on $\Wb$ by $\rho$ (\cref{def:coinvariants}) and $\fh_L$ by
restriction. The module $\Mwk_L$ is spanned by words $\varphi(y_1)\cdots\varphi(y_\ell)\bar v_L$
($y_i\in\gPQ$), and the inverse is
$[w\otimes\varphi(y_1)\cdots\varphi(y_\ell)\bar v_L]\mapsto[(-1)^\ell y_\ell\cdots y_1w]$.
\end{theorem}

\begin{proof}
The proof uses only that $L$ is open, which holds since $L$ is an isotropy
subalgebra (\cref{def:closure}). By \cref{thm:lie}, $\Wb$ is a $\gPQ$-module
and $\varphi$ is a Lie map. \Cref{prop:SA} gives $\varphi(\gPQ)+L=\fL_{\Qb}$, so $\Ind(\varphi)$
is bijective (\cref{prop:comparison}) and \cref{thm:core} gives an isomorphism
$\coinv{\Wb}{\fh_L}\to\coinv{\Wb\otimes\Mt_L}{\gPQ}$, $[w]\mapsto[w\otimes v_L]$,
and its inverse. It remains to show that the quotient map
$\Wb\otimes\Mt_L\to\Wb\otimes\Mwk_L$ induces an isomorphism of
$\gPQ$-coinvariants. Apply
\cref{thm:transfer} with $S=\Pb\cup\Qb$ and $X=\Wb\otimes\Mt_L$:
\begin{itemize}[leftmargin=1.2em]
\item $X$ is smooth: at each $P_i$ the action is the given smooth one, and at
  each $Q_j$ smoothness is \cref{prop:C2};
\item $C\setminus(\Pb\cup\Qb)$ is affine, since $C\setminus\Pb$ is and every
  component meets $\Pb$;
\item every component contains a point $P_i$ of $\Pb$, and
  $K_{P_i}(X)=K_{P_i}(\Wb)\otimes\Mt_L=0$ by \cref{lem:tensor-K} and
  $\Wb\in\Gen_{\Pb}$.
\end{itemize}
By \cref{lem:tensor-K}, $K_{Q_j}(X)=\Wb\otimes K_{Q_j}(\Mt_L)$. So the kernel of $X\to\Wb\otimes\Mwk_L$ is $\sum_{q\in S}K_q(X)$, which lies
in $\gPQ X$ by \cref{thm:transfer}, so the induced map of $\gPQ$-coinvariants
is an isomorphism. The formula for the inverse follows from
\cref{thm:core}, since $\Mt_L\to\Mwk_L$ is onto.
\end{proof}

Since the inverse in \cref{thm:A} is defined on coinvariants, the right-hand side
$[(-1)^\ell y_\ell\cdots y_1w]$ of its formula depends only on the class of
$w\otimes\varphi(y_1)\cdots\varphi(y_\ell)\bar v_L$.

\begin{corollary}
\label{cor:closure-coinv}
In the setting of \cref{thm:A} (so $C\setminus\Pb$ is affine), let
$L\subseteq\fL_{\Qb}$ be an open Lie subalgebra (\cref{def:open}), with
isotropy hull $\bar L$ (\cref{def:closure}), and let $\Wb\in\Gen_{\Pb}$.
\begin{enumerate}[label=\textup{(\alph*)}]
\item The conclusions of \cref{thm:A} hold for $L$: $[w]\mapsto[w\otimes\bar v_L]$
  is an isomorphism $\coinv{\Wb}{\fh_L}\to\coinv{\Wb\otimes\Mwk_L}{\gPQ}$, with
  the same spanning words and the same inverse.
\item $\coinv{\Wb}{\fh_L}\to\coinv{\Wb}{\fh_{\bar L}}$, $[w]\mapsto[w]$, is an
  isomorphism.
\end{enumerate}
\end{corollary}

\begin{proof}
(a) The proof of \cref{thm:A} uses only that $L$ is open.

(b) For $B\in\{L,\bar L\}$, (a) applies ($\bar L$ is open
by \cref{prop:GC}(a)), giving isomorphisms
$\bar\alpha_B:\coinv{\Wb}{\fh_B}\to\coinv{\Wb\otimes\Mwk_B}{\gPQ}$,
$[w]\mapsto[w\otimes\bar v_B]$. Since $L\subseteq\bar L$,
we have $\fh_L\subseteq\fh_{\bar L}$, so the map $q:[w]\mapsto[w]$ is well
defined and onto.
The isomorphism $\iota:\Mwk_L\to\Mwk_{\bar L}$ of \cref{prop:GC}(a) is
$\fL_{\Qb}$-linear, so $\id\otimes\iota$ is $\gPQ$-linear and induces an
isomorphism $\iota_*$ of $\gPQ$-coinvariants with
$\iota_*[w\otimes\bar v_L]=[w\otimes\bar v_{\bar L}]$. Hence
$\bar\alpha_{\bar L}\circ q=\iota_*\circ\bar\alpha_L$, and
$q=\bar\alpha_{\bar L}^{-1}\iota_*\bar\alpha_L$ is an isomorphism.
\end{proof}

\begin{lemma}
\label{lem:closure-invisible}
In the setting of \cref{thm:A}, let $L\subseteq\fL_{\Qb}$ be open and let $N$ be an
$\fL_{\Qb}$-module. Suppose that $u\in N$ satisfies $Lu=0$ and that there is an $\fL_{\Qb}$-map
$f:N\to\Mwk_L$ with $f(u)=\bar v_L$. Then $\Ann(u)$ is an open Lie subalgebra satisfying
$L\subseteq\Ann(u)\subseteq\bar L$, and $\bM(\Ann(u))\cong\bM(L)$. For $\Wb\in\Gen_{\Pb}$ the
quotient maps $\coinv{\Wb}{\fh_L}\to\coinv{\Wb}{\fh_{\Ann(u)}}\to\coinv{\Wb}{\fh_{\bar L}}$ are
isomorphisms.
\end{lemma}

\begin{proof}
The inclusion $L\subseteq\Ann(u)$ holds by hypothesis. If $xu=0$, then $x\bar v_L=f(xu)=0$, so $x\in\bar L$
(\cref{def:closure}). The annihilator of a vector is a Lie subalgebra, and it is open since it
contains $L$. By \cref{prop:GC}(b), the isotropy hull of $\Ann(u)$ is $\bar L$, so
\cref{prop:GC}(d) gives $\bM(\Ann(u))\cong\bM(L)$. By \cref{cor:closure-coinv}(b), applied to $L$
and to $\Ann(u)$, both coinvariant spaces map isomorphically onto $\coinv{\Wb}{\fh_{\bar L}}$, and
the composite of the two quotient maps is the first of these.
\end{proof}

\section{Regular points, log points, and nodes}
\label{sec:mixed}

We first apply \cref{thm:A} separately to the vacuum subalgebra at a regular point, the log
subalgebra at a log point, and the node subalgebra at the two points of a node. We then treat all
three kinds of open subalgebra at once.

\subsection{Subalgebras at regular points, log points, and nodes}
\label{sec:subalgebras}

\paragraph{The three subalgebras.}
\label{sec:vacuum}\label{sec:node}\label{sec:node-l0}\label{sec:node-inv}

\begin{definition}
\label{def:Avac}
\label{def:Aminus}
\label{def:Anode}
Let $Q$ be a point of $C$, and let $Q_\pm$ be distinct points of $C$.
\begin{enumerate}[label=\textup{(\alph*)}]
\item The \emph{vacuum subalgebra} $L_{\mathrm{vac}}=L_{\mathrm{vac}}(Q)\subseteq\fL_Q$ is defined to
  be the image of $\Gfin(D_Q,\cV\otimes\omC)$ (\cref{def:Gfin}).
\item Let $\cV^{(Q)}=\cV(\log Q)|_{D_Q}$ be the restriction to the formal disc of the log VOA
  bundle of $(C,\log\{Q\})$ (\cref{def:log-VOA}). The \emph{log subalgebra}
  $L_{<0}=L_{<0}(Q)\subseteq\fL_Q$ is defined to be the image of the finite-piece sections of
  $\cV^{(Q)}\otimes\omC$.
\item Let $C_0$ be the nodal curve obtained from $C$ by identifying $Q_+$ with $Q_-$, and $N$ the
  formal neighbourhood of its node (\cref{rec:nodal}). The \emph{node subalgebra}
  $L_{\mathrm{node}}=L_{\mathrm{node}}(Q_+,Q_-)\subseteq\fL_{Q_+}\oplus\fL_{Q_-}$ is defined to be
  the image of $\Gfin(N,(\cV\otimes\omega)_{C_0})$ (\cref{def:Gfin}).
\end{enumerate}
\end{definition}

A \emph{log point} is a point $Q$ at which $C$ carries the log structure associated to $\{Q\}$
(\cref{rec:log-structure}) and the chosen open subalgebra is $L_{<0}(Q)$. The preimages of a node on the
normalization of a nodal curve carry this log structure (\cref{rec:nodal}).

For a log curve $X=(C_0,\log\Lambda)$ as in \cref{rec:nodal}, it follows from the last paragraph
of \cref{rec:nodal} and \cref{prop:log-VOA}(a) that the three subalgebras are the images of the finite-piece sections of the
one sheaf $\cV_X\otimes\omega_{C_0}$ on the formal discs at the points that are neither marked nor
nodes, at the marked points, and on the formal neighbourhoods of the nodes. With
$\omega_X=\omega_{C_0}(\Lambda)$ in place of $\omega_{C_0}$, the image at a marked point would be
$L_{\le0}$ (\cref{def:Ale0}).

\paragraph{Degrees and the filtration at a point.}
\phantomsection\label{sec:log}
For homogeneous $a\in V$ and $n\in\Z$ put
\[
 \deg(a\otimes t^n\,dt)=\wt a-n-1,\qquad \deg(a\otimes t^n)=\wt a-n,
\]
so that $\deg a_{[n]}=\wt a-n-1$ is the degree of the mode $a_{(n)}$.
By \cref{rec:connection},
$\nabla(a\otimes t^n)=Ta\otimes t^ndt+n\,a\otimes t^{n-1}dt$ is homogeneous of
degree $\wt a-n$: \emph{$\nabla$ preserves degree}.

\begin{definition}
\label{def:Ale0}
For a point $Q\in C$ and $n\ge0$, let $L_{\le-n}=L_{\le-n}(Q)$ be the image in $\fL_Q$ of the
finite-piece sections of $\cV^{(Q)}\otimes\omC(\log Q)(-nQ)$. We write $L_{<-d}=L_{\le-d-1}$ for
$d\ge1$, $\cV^{[Q]}=\cV^{(Q)}(Q)$, and $\operatorname{gr}_0L(Q)=L_{\le0}/L_{<0}$.
\end{definition}

Let $Q\in C$, let $t$ be a formal coordinate at $Q$, and let $R$ be a commutative $\C$-algebra.
For $n\in\Z$ we put $F_n(R)=\sum_kV_{(k)}\otimes t^{k+n-1}R[[t]]\,dt\subseteq V\otimes R((t))\,dt$,
let $(L_{\le-n})_R$ be its image in $\operatorname{Lie}(V,R((t)))$, for $\partial=d/dt$
(\cref{thm:lie}), and put $(L_{<-d})_R=(L_{\le-d-1})_R$.

\begin{lemma}
\label{lem:Lle0}\label{lem:L1}\label{lem:V1}\label{lem:degree-cutoff}
Let $Q$, $t$ and $R$ be as above.
\begin{enumerate}[label=\textup{(\alph*)}]
\item For $n\ge0$, in the $t$-trivialization, $L_{\le-n}(Q)$ is the image of
  $\sum_kV_{(k)}\otimes t^{k+n-1}\C[[t]]\,dt$: it consists of the finite-piece series of modes of
  degree $\le-n$. The subalgebra $L_{\le-1}(Q)$ is $L_{<0}(Q)$.
\item For all $m,n\in\Z$, the bracket formula \eqref{eq:bk}, with coefficients in $R$, maps
  $F_m(R)\times F_n(R)$ into $F_{m+n}(R)$. For $m,n\ge0$, $(L_{\le-n})_R$ is a Lie subalgebra
  over $R$, $(L_{\le-n-1})_R\subseteq(L_{\le-n})_R$, and
  $[(L_{\le-m})_R,(L_{\le-n})_R]\subseteq(L_{\le-m-n})_R$. If $x\in\operatorname{Lie}(V,R((t)))$
  has a representative in $V_{\le e}\otimes t^{-m}R[[t]]\,dt$ and $D=\max(e+m-1,0)$, then
  $[x,(L_{<-d-D})_R]\subseteq(L_{<-d})_R$ for every $d\ge0$.
\item $L_{\mathrm{vac}}(Q)$ and the $L_{\le-n}(Q)$, $n\ge0$, are open Lie subalgebras of $\fL_Q$;
  $L_{\le-n-1}\subseteq L_{\le-n}$ and $[L_{\le-m},L_{\le-n}]\subseteq L_{\le-m-n}$ for
  $m,n\ge0$, and $L_{<0}$ is an ideal of $L_{\le0}$. If $x\in\fL_Q$ has a representative in
  $V_{\le e}\otimes t^{-m}\C[[t]]\,dt$ and $D=\max(e+m-1,0)$, then
  $[x,L_{<-d-D}]\subseteq L_{<-d}$ for every $d\ge0$.
\end{enumerate}
\end{lemma}

\begin{proof}
(a) In the $t$-trivialization, $\cV^{(Q)}=\bigoplus_kV_{(k)}\otimes t^k\C[[t]]$
(\cref{prop:log-VOA}(b)) and $\omC(\log Q)(-nQ)=t^{n-1}\C[[t]]\,dt$, so the finite-piece sections
are the elements of $\sum_kV_{(k)}\otimes t^{k+n-1}\C[[t]]\,dt$. A component $a\otimes t^j\,dt$
with $a\in V_{(k)}$ has degree $k-j-1$, which is $\le-n$ exactly when $j\ge k+n-1$. For $n=1$,
$\omC(\log Q)(-Q)=\omC$.

(b) For $a\in V_{(k)}$, $b\in V_{(l)}$, $f\in t^{k+m-1}R[[t]]$ and $g\in t^{l+n-1}R[[t]]$, the
term $\frac1{i!}(a_{(i)}b)\otimes f^{(i)}g\,dt$ of \eqref{eq:bk} has $a_{(i)}b\in V_{(k+l-i-1)}$ and
$f^{(i)}g\in t^{(k+l-i-1)+(m+n)-1}R[[t]]$. Since $F_{n+1}(R)\subseteq F_n(R)$, this gives the
assertions on the $(L_{\le-n})_R$. For the last one, the representative of $x$ lies in
$F_{-D}(R)$, as $k+m-1\le D$ for $k\le e$, and $(L_{<-d-D})_R$ and $(L_{<-d})_R$ are the images
of $F_{d+D+1}(R)$ and $F_{d+1}(R)$.

(c) In the $t$-trivialization $\fL_Q$ is $\operatorname{Lie}(V,\C((t)))$, with bracket
represented by \eqref{eq:bk} (\cref{thm:lie}), and by (a) $L_{\le-n}$ is $(L_{\le-n})_\C$; so (b)
for $R=\C$ gives the subalgebra property, the inclusions, the brackets and the last assertion,
and the case $m=0$, $n=1$
is the ideal property. The subalgebra $L_{\mathrm{vac}}(Q)$ is the image of
$V\otimes\C[[t]]\,dt$, which \eqref{eq:bk} maps into itself, and it is $\fn_n$ for $n_d=0$
(\cref{def:open}). The subalgebra $L_{\le-n}$ is open, as it contains the image of
$V_{\le d}\otimes t^{d+n-1}\C[[t]]\,dt$ for every $d$.
\end{proof}

Taking $\Qb=\{Q\}$, we write $\Mm=\Mwk_{L_{<0}}$ for the cyclic module corresponding to the open
subalgebra $L_{<0}(Q)$ (\cref{def:Mwk}) and $\bar v=\bar v_{L_{<0}}$ for its generator.
Since $R_V(g)\vac=\vac$ for all $g$ (\cref{rec:RV}), the vacuum defines a
vector $\vac_Q$ in the fibre $\cV_Q$.

\begin{lemma}
\label{prop:V2}
The fibre $\cV_Q$ with the residue action $\gamma_Q$ (\cref{rec:residue})
lies in $\Gen_Q$, and there is
a unique isomorphism $\Mwk_{L_{\mathrm{vac}}}\cong(\cV_Q,\gamma_Q)$ with
$\bar v_{L_{\mathrm{vac}}}\mapsto\vac_Q$. For $W\in\Gen_Q$,
$f\mapsto f(\vac_Q)$ is a bijection from $\Hom(\cV_Q,W)$ onto the space of vectors killed by all
modes $a_{(m)}$, $m\ge0$, taken in any coordinate at $Q$.
\end{lemma}

\begin{proof}
In the
$t$-trivialization, $\cV_Q=V$ and $\gamma_Q(a\otimes g\,dt)=\sum_ng_na_{(n)}$
(\cref{rec:residue}), so $(\cV_Q,\gamma_Q)$ is the module of
\cref{lem:weak-genuine} for $V$; hence it is a $\cV$-module at $Q$. Regular sections act
on $\vac$ by modes $a_{(m)}$, $m\ge0$, which kill it.

\emph{Representability.} Let $W\in\Gen_Q$ and fix $t$. By \cref{thm:C0},
$W$ is a weak module in $t$, with $a_{(n)}:=\rho(a_{[n]})$. On each vector
an element of $L_{\mathrm{vac}}$ acts by a finite sum of modes $a_{(m)}$,
$m\ge0$ (\cref{def:smooth}). So $w\in W^{L_{\mathrm{vac}}}$ iff
$a_{(m)}w=0$ for all $a$ and all $m\ge0$. Given such $w$, the Borcherds
identity \eqref{eq:borcherds} with indices $(j,0,-1)$ reads
\[
 (a_{(j)}b)_{(-1)}w=\sum_{i\ge0}(-1)^i\binom ji
 \bigl[a_{(j-i)}b_{(i-1)}w-(-1)^jb_{(j-1-i)}a_{(i)}w\bigr].
\]
Every $a_{(i)}w$ with $i\ge0$ vanishes, and $b_{(i-1)}w=0$ for $i\ge1$. So
$(a_{(j)}b)_{(-1)}w=a_{(j)}b_{(-1)}w$ for all $j\in\Z$. Hence
$\varphi_w(b):=b_{(-1)}w$ commutes with every mode, and therefore with every
$\rho(x)$, $x\in\fL_Q$ (on each vector $\rho(x)$ is a finite sum of modes);
and $\varphi_w(\vac)=w$ by the vacuum axiom (\cref{rec:VOA}(ii)). If $f$ is a module map with
$f(\vac)=w$, then $f(b)=f(b_{(-1)}\vac)=b_{(-1)}w$. So
$f\mapsto f(\vac_Q)$ is bijective onto $W^{L_{\mathrm{vac}}}$, and
\cref{prop:U}(b) gives the isomorphism.
\end{proof}

\paragraph{The degree-zero part.}
For a formal coordinate $t$ at $Q$ and homogeneous $a\in V$ we write
$o(a)=a_{[\wt a-1]}=a\otimes t^{\wt a-1}dt$, extended linearly; it is a finite-piece section of
$\cV^{[Q]}\otimes\omC$ over $D_Q$ (\cref{prop:log-VOA}(b)), so its class lies in $L_{\le0}(Q)$. On a
weak module in $t$ (\cref{def:weak-in-t}), $o(a)$ acts by $a_{(\wt a-1)}$. With $R_0=L(0)+T$ as
in \cref{def:ev}, we put $\mathfrak l_0=V/R_0V$, and write $\langle a\rangle$ for the class of $a\in V$; the angle brackets
distinguish it from the class $[a]$ in Zhu's algebra $A(V)$ (\cref{def:zhu}).

\begin{lemma}
\label{prop:N0}
The map $\operatorname{ev}_Q$ (\cref{def:ev}, with $\Lambda=\{Q\}$) sends the finite-piece sections
of $\cV^{[Q]}\otimes\omC$ onto $V$, with kernel the finite-piece sections of
$\cV^{(Q)}\otimes\omC$, and $\operatorname{ev}_Q(o(a))=a$ in every formal coordinate. It induces a
linear isomorphism $\operatorname{gr}_0L(Q)\to\mathfrak l_0$, which does not depend on a coordinate.
Its inverse sends $\langle a\rangle$ to the class of $o(a)$, and the elements $o(a)$ formed in two
formal coordinates are congruent modulo $L_{<0}(Q)$.
\end{lemma}

\begin{proof}
Let $\Gamma_{\le0}$ and $\Gamma_{<0}$ be the finite-piece sections of $\cV^{[Q]}\otimes\omC$ and of
$\cV^{(Q)}\otimes\omC$. In the $t$-trivialization,
$\Gamma_{\le0}=\sum_kV_{(k)}\otimes t^{k-1}\C[[t]]\,dt$ (\cref{prop:log-VOA}(b)), and
$\operatorname{ev}_Q\sigma$ is the sum of the coefficients of the degree-zero modes
$a\otimes t^{\wt a-1}dt$ of $\sigma$; this gives the first assertion, and $\operatorname{ev}_Q$ does
not depend on $t$ (\cref{lem:ev}(a)). Since
$\operatorname{gr}_0L(Q)=\Gamma_{\le0}/(\Gamma_{<0}+\Gamma_{\le0}\cap\nabla\Gfin(D_Q^\times,\cV))$, it
remains to show that $\operatorname{ev}_Q$ maps $\Gamma_{\le0}\cap\nabla\Gfin(D_Q^\times,\cV)$ onto
$R_0V$. For $b\in V_{(k)}$, $b\otimes t^k$ is a section of $\cV^{(Q)}$, and
$\operatorname{ev}_Q\nabla(b\otimes t^k)=R_0b$ (\cref{lem:ev}(b)). Conversely, let
$\nabla F\in\Gamma_{\le0}$ with $F\in\Gfin(D_Q^\times,\cV)$, and let $F_0$ be the degree-zero
component of $F$, a finite sum of terms $b\otimes t^{\wt b}$. As $\nabla$ preserves degree, the
degree-zero component of $\nabla F$ is $\nabla F_0$, so
$\operatorname{ev}_Q\nabla F=\operatorname{ev}_Q\nabla F_0=R_0\operatorname{ev}_QF_0$
(\cref{lem:ev}(b)). The last two assertions follow from $\operatorname{ev}_Q(o(a))=a$.
\end{proof}

\begin{proposition}
\label{prop:N2}\label{rem:Anode}
Let $Q_\pm$ be distinct points of $C$, with formal coordinates $t_\pm$. Take $o(a)$ at $Q_+$ in
$t_+$ and $o(\Theta a)$ at $Q_-$ in $t_-$, with $\Theta$ as in \cref{rec:Theta}; thus, for
$a\in V_{(k)}$,
\[
 -o(\Theta a)=(-1)^{k+1}\sum_{j\ge0}\frac1{j!}\bigl(L(1)^ja\bigr)_{[k-j-1]},
\]
a finite sum. Then $L_{\mathrm{node}}(Q_+,Q_-)$ is the set of pairs
$(x,y)\in L_{\le0}(Q_+)\oplus L_{\le0}(Q_-)$ such that, for some $a\in V$,
$x\equiv o(a)$ modulo $L_{<0}(Q_+)$ and $y\equiv-o(\Theta a)$ modulo $L_{<0}(Q_-)$; that is,
\[
 L_{\mathrm{node}}=\bigl(L_{<0}(Q_+)\oplus L_{<0}(Q_-)\bigr)
 +\operatorname{span}\bigl\{(o(a),-o(\Theta a)):a\in V\text{ homogeneous}\bigr\}.
\]
It is an open Lie subalgebra of $\fL_{Q_+}\oplus\fL_{Q_-}$.
\end{proposition}

\begin{proof}
On $D_{Q_\pm}$, $\cV(\log\{Q_+,Q_-\})\otimes\omC(\log\{Q_+,Q_-\})$ is $\cV^{[Q_\pm]}\otimes\omC$
(\cref{prop:log-VOA}(b)). So, by \cref{def:nodal-bundle}(b) for the formal neighbourhood $N$ of the node, and
\cref{def:Gfin}, $\Gfin(N,(\cV\otimes\omega)_{C_0})$ consists of the pairs $(\sigma_+,\sigma_-)$ of
finite-piece sections of $\cV^{[Q_\pm]}\otimes\omC$ over $D_{Q_\pm}$ with
$\operatorname{ev}_{Q_-}\sigma_-=-\Theta\operatorname{ev}_{Q_+}\sigma_+$. By \cref{prop:N0}, this
condition holds for the pairs $(s_+,s_-)$ of finite-piece sections of
$\cV^{(Q_\pm)}\otimes\omC$ and for $(o(a),-o(\Theta a))$; and for a pair $(\sigma_+,\sigma_-)$
satisfying it, with $a=\operatorname{ev}_{Q_+}\sigma_+$, the sections $\sigma_+-o(a)$ and
$\sigma_-+o(\Theta a)$ have $\operatorname{ev}=0$, so they are finite-piece sections of
$\cV^{(Q_\pm)}\otimes\omC$. Taking images in $\fL_{Q_+}\oplus\fL_{Q_-}$ gives the displayed
equality, and the set of pairs described before it is the right-hand side, since
$a\mapsto(o(a),-o(\Theta a))$ is linear. The image of $\Gfin(N,(\cV\otimes\omega)_{C_0})$ is a Lie
subalgebra by \cref{rec:log-bracket}, and it is open since it contains
$L_{<0}(Q_+)\oplus L_{<0}(Q_-)$, which contains $\fn_n$ for $n_d=d$ (\cref{lem:Lle0}(a),
\cref{def:open}).
\end{proof}

\subsection{Coinvariants at regular points, log points, and nodes}
\label{sec:coinv-mixed}

As in \cref{sec:strong-approx}, $C$ is a smooth projective curve, possibly disconnected, and $\Pb$, $\Qb$ are disjoint finite sets of points of $C$ with $C\setminus\Pb$ affine; $\varphi:\gPQ\to\fL_{\Qb}$ is restriction and $\fh_L=\varphi^{-1}(L)$ (\cref{def:hL}).

\paragraph{Computing \texorpdfstring{$\fh_L$}{h\_L}.}
\label{sec:hL}
Write $\Qb=\bigsqcup_j\mathsf Q_j$, where each $\mathsf Q_j$ is a point or a pair of points. Put
$\fL_{\mathsf Q_j}=\bigoplus_{Q\in\mathsf Q_j}\fL_Q$, let $\Gfin(\mathsf Q_j^\times,\cdot)$ be the direct sum over
$Q\in\mathsf Q_j$ of the spaces $\Gfin(D_Q^\times,\cdot)$ of \cref{def:Gfin}, and write $s|_{\mathsf Q_j}$ for the
family of germs of a section $s$ at the points of $\mathsf Q_j$. For each $j$ let
$\cF_j\subseteq\Gfin(\mathsf Q_j^\times,\cV\otimes\omC)$ be a linear subspace, let
$L_j\subseteq\fL_{\mathsf Q_j}$ be the image of $\cF_j$, let $L'_j\subseteq L_j$ be subspaces, put
$L'=\bigoplus_jL'_j$, and put
\[
 \Gamma_{\cF,L'}=\{s\in\Gamma(C\setminus(\Pb\cup\Qb),\cV\otimes\omC):
 s|_{\mathsf Q_j}\in\cF_j\text{ and the class of }s|_{\mathsf Q_j}\text{ lies in }L'_j\text{ for all }j\}.
\]
For such a section $s$, $\rho(s)$ denotes the action of the class of $s$.

\begin{lemma}
\label{lem:H}
\begin{enumerate}[label=\textup{(\alph*)}]
\item For each $j$ let $\cE_j\subseteq\Gfin(\mathsf Q_j^\times,\cV)$ be a linear subspace with
  $\nabla\cE_j\subseteq\cF_j$, such that for each $d$ there is $m_{d,j}\in\Z$ with
  $\bigoplus_{Q\in\mathsf Q_j}\Gamma(D_Q,\cV_{\le d}(-m_{d,j}Q))\subseteq\cE_j$. Then
  $\fh_{L'}$ is the image in $\gPQ$ of $\Gamma_{\cF,L'}$.
\item The hypotheses of (a) hold in the following cases, with the stated $L_j$.
  \begin{enumerate}[label=\textup{(\roman*)},leftmargin=2em]
  \item $\mathsf Q_j=\{Q\}$, $\cF_j=\Gfin(D_Q,\cV\otimes\omC)$, $\cE_j=\Gfin(D_Q,\cV)$ and $m_{d,j}=0$;
    $L_j=L_{\mathrm{vac}}(Q)$.
  \item $\mathsf Q_j=\{Q\}$ and $n\in\Z$, $\cF_j=\Gfin(D_Q,\cV^{(Q)}\otimes\omC(\log Q)(-nQ))$,
    $\cE_j=\Gfin(D_Q,\cV^{(Q)}(-nQ))$ and $m_{d,j}=d+n$; for $n\ge0$, $L_j=L_{\le-n}(Q)$
    (\cref{def:Ale0}), and $L_{\le-1}(Q)=L_{<0}(Q)$ (\cref{lem:Lle0}(a)).
  \item $\mathsf Q_j=\{Q_+,Q_-\}$, $\cF_j=\Gfin(N,(\cV\otimes\omega)_{C_0})$ for the nodal curve $C_0$
    and the formal neighbourhood $N$ of \cref{def:Anode}(c) (this space depends only on the pair
    $Q_\pm$),
    $\cE_j=\Gfin(D_{Q_+},\cV^{(Q_+)}(-Q_+))\oplus\Gfin(D_{Q_-},\cV^{(Q_-)}(-Q_-))$ and
    $m_{d,j}=d+1$; $L_j=L_{\mathrm{node}}(Q_+,Q_-)$.
  \end{enumerate}
\end{enumerate}
\end{lemma}

\begin{proof}
(a) The image of $\Gamma_{\cF,L'}$ lies in $\fh_{L'}$. Conversely, let $[s]\in\fh_{L'}$. For each
$j$, $s|_{\mathsf Q_j}=r_j+\nabla u_j$ with $r_j\in\cF_j$ and $u_j\in\Gfin(\mathsf Q_j^\times,\cV)$. Choose $d$
and $m$ such that each component of each $u_j$ is a germ of $\cV_{\le d}(mQ)$ at its point $Q$, and
$m\ge-m_{d,j}$ for all $j$. As $C\setminus\Pb$ is affine, $H^1$ of quasicoherent sheaves vanishes on
it, so some $u'\in\Gamma(C\setminus\Pb,\cV_{\le d}(m\sum_{Q\in\Qb}Q))$ has
$u_j-u'|_{\mathsf Q_j}\in\bigoplus_{Q\in\mathsf Q_j}\Gamma(D_Q,\cV_{\le d}(-m_{d,j}Q))\subseteq\cE_j$ for all $j$.
Then $(s-\nabla u')|_{\mathsf Q_j}=r_j+\nabla(u_j-u'|_{\mathsf Q_j})$ lies in $\cF_j$, since $\cF_j$ is a
subspace containing $\nabla\cE_j$; and $s-\nabla u'$ has the class $[s]$ in $\gPQ$, so its germs have
the same classes as those of $s$. Hence $s-\nabla u'\in\Gamma_{\cF,L'}$.

(b) The images $L_j$ are those of \cref{def:Avac,def:Ale0}. Case (i) holds since $\nabla$ maps
$\cV_{\le d}$ into $\cV_{\le d+1}\otimes\omC$ (\cref{rec:connection}). In case (ii), in a formal
coordinate $t$ at $Q$, $\cV^{(Q)}(-nQ)=\bigoplus_kV_{(k)}\otimes t^{k+n}\C[[t]]$ and
$\cV^{(Q)}\otimes\omC(\log Q)(-nQ)=\bigoplus_kV_{(k)}\otimes t^{k+n-1}\C[[t]]\,dt$
(\cref{prop:log-VOA}(b)). As $\nabla(a\otimes f)=Ta\otimes f\,dt+a\otimes f'dt$ with
$Ta\in V_{(k+1)}$ for $a\in V_{(k)}$ (\cref{rec:connection}), $\nabla$ maps the first space into the
second, taking finite-piece sections to finite-piece sections; and $\cV_{\le d}(-(d+n)Q)$, which is
$V_{\le d}\otimes t^{d+n}\C[[t]]$ on $D_Q$, lies in the first. In case (iii), by (ii) with $n=1$,
$\nabla\cE_j$ consists of pairs of finite-piece sections of $\cV^{(Q_\pm)}\otimes\omC$, on which
$\operatorname{ev}_{Q_\pm}$ vanishes (\cref{prop:N0}); so it lies in
$\Gfin(N,(\cV\otimes\omega)_{C_0})$, which, for every nodal curve in which $Q_+$ and $Q_-$ are
identified, consists of the pairs $(\sigma_+,\sigma_-)$ of
finite-piece sections of $\cV^{[Q_\pm]}\otimes\omC$ with
$\operatorname{ev}_{Q_-}\sigma_-=-\Theta\operatorname{ev}_{Q_+}\sigma_+$ (\cref{def:nodal-bundle}(b),
proof of \cref{prop:N2}). The last hypothesis is that of (ii) with $n=1$ at $Q_+$ and at $Q_-$.
\end{proof}

For every $\gPQ$-module $W$, \cref{lem:H}(a) gives $\coinv W{\fh_{L'}}=W/\rho(\Gamma_{\cF,L'})W$:
sections that are $\nabla$-exact act by zero, so $\rho(s)$ depends only on the class of $s$, and
$\fh_{L'}W=\rho(\Gamma_{\cF,L'})W$.

\paragraph{Coinvariants of a log curve.}
In the rest of this subsection, $\Qb$ is a disjoint union
\[
 \Qb=\mathsf R\sqcup\Lambda\sqcup\textstyle\bigsqcup_{i\in E}\{Q_i^+,Q_i^-\}
\]
of a set $\mathsf R$ of \emph{regular points}, a set $\Lambda$ of log points (\cref{def:Aminus} and the
paragraph after it), and the two points $Q_i^\pm$ of each element $i$ of a finite set $E$ of
\emph{nodes}; any of $\mathsf R$, $\Lambda$ and $E$ may be empty. Let $C_0$ be the nodal curve
obtained from $C$ by identifying $Q_i^+$ with $Q_i^-$ for every $i\in E$, let $N_i$ be the formal
neighbourhood of its node $n_i$, and let $X=(C_0,\log\Lambda)$ be the log curve of \cref{rec:nodal}.
The points of $\Pb$ and of $\mathsf R$ are smooth points of $X$ that are not marked. Put
\[
 L_{\mathsf R,\Lambda,E}=\bigoplus_{Q\in\mathsf R}L_{\mathrm{vac}}(Q)\oplus\bigoplus_{Q\in\Lambda}L_{<0}(Q)
 \oplus\bigoplus_{i\in E}L_{\mathrm{node}}(Q_i^+,Q_i^-)\subseteq\fL_{\Qb},\qquad
 \Gamma_X=\Gamma\bigl(C_0\setminus\Pb,\cV_X\otimes\omega_{C_0}\bigr),
\]
where $\cV_X$ is the log VOA bundle of $X$ (\cref{def:log-VOA}). Near $\Pb$,
$\cV_X\otimes\omega_{C_0}$ is $\cV\otimes\omC$, and an element of $\Gamma_X$ acts on an object of
$\Gen_{\Pb}$ by residues at the points of $\Pb$ (\cref{def:coinvariants}).

\begin{definition}
\label{def:nodal-coinv}
For $\Wb\in\Gen_{\Pb}$, the space of \emph{coinvariants of $X\setminus\Pb$} is defined to be
$\coinv{\Wb}{X\setminus\Pb}=\Wb/\rho(\Gamma_X)\Wb$. For $\Lambda=\emptyset$ it is also written
$\coinv{\Wb}{C_0\setminus\Pb}$.
\end{definition}

For $\Lambda=E=\emptyset$, $X=C$ (\cref{rec:nodal}) and $\Gamma_X=\Gamma(C\setminus\Pb,\cV\otimes\omC)$,
so $\coinv{\Wb}{X\setminus\Pb}=\coinv{\Wb}{\cL(C\setminus\Pb)}$, since $\nabla$-exact sections act
by zero (\cref{rec:residue}).

\begin{lemma}
\label{lem:germs-extend}
Restriction along $\nu$ identifies $\Gamma_X$ with the space of sections $s$ of $\cV\otimes\omC$ over
$C\setminus(\Pb\cup\Qb)$ such that $s|_{\{Q\}}\in\Gfin(D_Q,\cV\otimes\omC)$ for $Q\in\mathsf R$,
$s|_{\{Q\}}\in\Gfin(D_Q,\cV^{(Q)}\otimes\omC)$ for $Q\in\Lambda$, and
$s|_{\{Q_i^+,Q_i^-\}}\in\Gfin(N_i,(\cV\otimes\omega)_{C_0})$ for $i\in E$.
\end{lemma}

\begin{proof}
By the last paragraph of \cref{rec:nodal} and \cref{prop:log-VOA}(a), restriction maps $\Gamma_X$
into the stated space. This map is injective because the pieces $\cV_{X,\le d}\otimes\omega_{C_0}$
are vector bundles (\cref{rec:bundle}) on the reduced curve $C_0$. Conversely, let $s$ lie in that space. By \cref{def:Gfin} and the paragraph
after it, there is $d$ such that $s$ is a section of $\cV_{\le d}\otimes\omC$ over
$C\setminus(\Pb\cup\Qb)$ and, for every $q\in\nu(\Qb)$, the germ of $s$ at $q$ lies in the
completion at $q$ of the vector bundle $\cV_{X,\le d}\otimes\omega_{C_0}$. Let $q\in\nu(\Qb)$, and
choose a basis of $\cV_{X,\le d}\otimes\omega_{C_0}$ over an open neighbourhood $W$ of $q$ in $C_0$
not meeting $\Pb$ or the other points of $\nu(\Qb)$. On $W\setminus\{q\}$ this bundle is
$\cV_{\le d}\otimes\omC$, by the same references, so the coordinates of $s$ in this basis are
regular functions on $W\setminus\{q\}$, and their expansions at $q$ lie in $\widehat\cO_{C_0,q}$.
For $q\in\mathsf R\cup\Lambda$ they are therefore regular at $q$. For $q=n_i$, their expansions at $Q_i^+$ and $Q_i^-$ lie in $\C[[t_+]]$ and $\C[[t_-]]$
with equal constant terms (\cref{rec:nodal}); so they are regular at $Q_i^\pm$ on $C$, with equal
values there, hence regular on $C_0$. So $s$ extends over $\nu(\Qb)$.
\end{proof}

\begin{lemma}
\label{lem:splitting}
On the affine curve $C\setminus\Pb$ (\cref{sec:strong-approx}) there is an isomorphism
$\cV\cong\bigoplus_kV_{(k)}\otimes\omC^{\otimes(-k)}$ compatible with the
filtration.
\end{lemma}

\begin{proof}
For each $d$, the exact sequence
$0\to\cV_{\le d-1}\to\cV_{\le d}\to V_{(d)}\otimes\omC^{\otimes(-d)}\to0$
(\cref{rec:bundle}) splits on the affine $C\setminus\Pb$, since
$\mathrm{Ext}^1(\mathcal A,\mathcal B)=0$ there for $\mathcal A$ locally free of
finite rank and $\mathcal B$ quasicoherent. Weights are
bounded below, so induction over $d$ gives the claim.
\end{proof}

In \cref{lem:mixed,cor:mixed} we write $L=L_{\mathsf R,\Lambda,E}$ and put
\[
 M_{\mathsf R,\Lambda,E}=\bigotimes_{Q\in\mathsf R}\cV_Q\otimes\bigotimes_{Q\in\Lambda}\Mwk_{L_{<0}(Q)}
 \otimes\bigotimes_{i\in E}\Mwk_{L_{\mathrm{node}}(Q_i^+,Q_i^-)},\qquad
 m_{\mathsf R,\Lambda,E}=\bigotimes_{Q\in\mathsf R}\vac_Q\otimes\bigotimes_{Q\in\Lambda}\bar v_{L_{<0}(Q)}
 \otimes\bigotimes_{i\in E}\bar v_{L_{\mathrm{node}}(Q_i^+,Q_i^-)},
\]
with $\fL_Q$ acting on the factor at $Q$ for $Q\in\mathsf R\sqcup\Lambda$, and
$\fL_{Q_i^+}\oplus\fL_{Q_i^-}$ acting on the factor of $i$.

\begin{lemma}
\label{lem:mixed}
\begin{enumerate}[label=\textup{(\alph*)}]
\item $L$ is open, and there is a unique isomorphism of pointed modules
  $\bM(L)\cong(M_{\mathsf R,\Lambda,E},m_{\mathsf R,\Lambda,E})$. For every $W\in\Gen_{\Qb}$,
  $f\mapsto f(m_{\mathsf R,\Lambda,E})$ is a bijection $\Hom(M_{\mathsf R,\Lambda,E},W)\to W^L$.
\item $\fh_L$ is the image in $\gPQ$ of $\Gamma_X$, regarded by restriction as a space of sections
  over $C\setminus(\Pb\cup\Qb)$, and $\coinv{\Wb}{\fh_L}=\coinv{\Wb}{X\setminus\Pb}$ for
  $\Wb\in\Gen_{\Pb}$.
\end{enumerate}
\end{lemma}

\begin{proof}
(a) The summands are open (\cref{lem:Lle0}(c), \cref{prop:N2}). By \cref{prop:U}(d),
applied repeatedly, $L$ is open and $\bM(L)$ is the tensor product of the
pointed modules $\bM(L_{\mathrm{vac}}(Q))$, $\bM(L_{<0}(Q))$ and
$\bM(L_{\mathrm{node}}(Q_i^+,Q_i^-))$, each point or pair acting on its factor.
The first is $(\cV_Q,\vac_Q)$ by \cref{prop:V2}. An isomorphism of pointed modules out of a
cyclic module is determined by the image of the generator, which gives
uniqueness. The bijection is \cref{prop:U}(a), transported along this
isomorphism.

(b) Apply \cref{lem:H}(a), and the paragraph after \cref{lem:H}, with $L'=L$, the sets $\{Q\}$ for $Q\in\mathsf R\cup\Lambda$ and
$\{Q_i^+,Q_i^-\}$ for $i\in E$, and the spaces of \cref{lem:H}(b): (i) at $\mathsf R$, (ii) with
$n=1$ at $\Lambda$, and (iii) at the nodes. The space $\Gamma_{\cF,L}$ is then $\Gamma_X$, by
\cref{lem:germs-extend}.
\end{proof}

\begin{theorem}
\label{cor:mixed}
Let $\Wb\in\Gen_{\Pb}$, and keep the notation introduced before \cref{lem:mixed}; thus $C$ is
projective, $C\setminus\Pb$ is affine, and $X=(C_0,\log\Lambda)$.
\begin{enumerate}[label=\textup{(\alph*)}]
\item The map $[w]\mapsto[w\otimes m_{\mathsf R,\Lambda,E}]$ is an isomorphism
  \[
   \coinv{\Wb}{X\setminus\Pb}\xrightarrow{\ \sim\ }
   \coinv{\Wb\otimes M_{\mathsf R,\Lambda,E}}{\cL(C\setminus(\Pb\cup\Qb))}.
  \]
\item Fix formal coordinates at the points of $\Lambda$ and at the points $Q_i^\pm$, and let $\cU$ be
  the completed algebra of \cref{def:cU}, a copy at each point, built in these coordinates. Then
  $[w]\mapsto\bigl[w\otimes\bigotimes_{Q\in\mathsf R}\vac_Q\otimes\bigotimes_{Q\in\Lambda}[1\otimes1]\otimes
  \bigotimes_{i\in E}[y_0\otimes y_0\otimes1]\bigr]$ is an isomorphism
  \[
   \coinv{\Wb}{X\setminus\Pb}\xrightarrow{\ \sim\ }
   \coinv{\Wb\otimes\textstyle\bigotimes_{Q\in\mathsf R}\cV_Q\otimes\bigotimes_{Q\in\Lambda}\Phi^L_\cU(A(V))
   \otimes\bigotimes_{i\in E}\fA_\cU}{\cL(C\setminus(\Pb\cup\Qb))}.
  \]
\end{enumerate}
\end{theorem}

\begin{proof}
(a) The subalgebra $L$ is open (\cref{lem:mixed}(a)), so \cref{cor:closure-coinv}(a) gives
$\coinv{\Wb}{\fh_L}\cong\coinv{\Wb\otimes\Mwk_L}{\gPQ}$, $[w]\mapsto[w\otimes\bar v_L]$. Compose
with the isomorphism of \cref{lem:mixed}(a), which is $\gPQ$-linear since $\gPQ$ acts through
$\varphi$, and use \cref{lem:mixed}(b).
(b) Compose the isomorphism of (a) with the tensor product of the isomorphisms
$\Mwk_{L_{<0}(Q)}\cong\Phi^L_\cU(A(V))$, $\bar v\mapsto[1\otimes1]$ (\cref{prop:verma}(c) and
\cref{lem:inst-log}(c)), and
$\Mwk_{L_{\mathrm{node}}(Q_i^+,Q_i^-)}\cong\fA_\cU$,
$\bar v_{L_{\mathrm{node}}}\mapsto[y_0\otimes y_0\otimes1]$ (\cref{thm:node}(a)).
\end{proof}

By \cref{lem:mixed}(b), the left side of the isomorphism in \cref{cor:mixed}(a) is
$\coinv{\Wb}{\fh_L}$, which equals $\coinv{\Wb}{\fh_{\bar L}}$ for the isotropy hull $\bar L$ of
$L$, by \cref{cor:closure-coinv}(b).
\begin{corollary}[Propagation of vacua]
\label{thm:V3}
Let $C$ be a smooth projective curve and $\Pb$ a finite set of points of $C$ with $C\setminus\Pb$ affine. Let $\Wb\in\Gen_{\Pb}$, and let $\Qb=\{Q_1,\dots,Q_r\}$ be distinct points of $C\setminus\Pb$. Let
$\cL(C\setminus\Pb)$ act on $\Wb$ by the sum of its residue actions at the
points of $\Pb$. Then
\[
 \coinv{\Wb}{\cL(C\setminus\Pb)}\xrightarrow{\ \sim\ }
 \coinv{\Wb\otimes\cV_{Q_1}\otimes\cdots\otimes\cV_{Q_r}}{\cL(C\setminus(\Pb\cup\Qb))},\qquad
 [w]\longmapsto[w\otimes\vac_{Q_1}\otimes\cdots\otimes\vac_{Q_r}].
\]
\end{corollary}

\begin{proof}
This is \cref{cor:mixed}(a) with $\mathsf R=\Qb$ and $\Lambda=E=\emptyset$, by the paragraph after
\cref{def:nodal-coinv}.
\end{proof}

Let $C$ and $\Pb$ be as in \cref{sec:strong-approx} and choose
$\Qb=\{Q_1,\dots,Q_n\}\subseteq C\setminus\Pb$. Put $L=\bigoplus_jL_{<0}(Q_j)$ and $X=(C,\log\Qb)$.
Write $\Gamma_X=\Gamma(C\setminus\Pb,\cV(\log\Qb)\otimes\omC)$ (\cref{rec:nodal}). We
write $\fh^{\log}=\fh_L$. By \cref{lem:mixed}(b), $\fh^{\log}$ is the image of $\Gamma_X$ in $\gPQ$,
and $\coinv{\Wb}{\fh^{\log}}=\coinv{\Wb}{X\setminus\Pb}$ for $\Wb\in\Gen_{\Pb}$.
Filtration-compatible splittings
$\cV|_{C\setminus\Pb}\cong\bigoplus_kV_{(k)}\otimes\omC^{\otimes(-k)}$ exist by \cref{lem:splitting}.

\begin{corollary}
\label{thm:log}
\label{thm:two-point}
\label{cor:log-verma}
Let $C$, $\Pb$, $\Qb$, $L$, $X$ and $\Gamma_X$ be as above, and let $\Wb\in\Gen_{\Pb}$.
\begin{enumerate}[label=\textup{(\alph*)}]
\item Fix formal coordinates $s_j$ at $Q_j$, and let $\cU$ be the completed algebra of
  \cref{def:cU}, a copy at each point built in $s_j$. Then $[w]\mapsto[w\otimes[1\otimes1]^{\otimes n}]$
  is an isomorphism
  \[
   \coinv{\Wb}{X\setminus\Pb}\xrightarrow{\ \sim\ }
   \coinv{\Wb\otimes\Phi^L_\cU(A(V))^{\otimes n}}{\gPQ}.
  \]
\item \emph{(Description of $\Gamma_X$ by a splitting)}. For every filtration-compatible splitting
  $\cV|_{C\setminus\Pb}\cong\bigoplus_kV_{(k)}\otimes\omC^{\otimes(-k)}$,
  \[
   \Gamma_X=\bigoplus_kH^0\bigl(C\setminus\Pb,\;V_{(k)}\otimes\omC^{\otimes(1-k)}(-k\textstyle\sum_jQ_j)\bigr)
  \]
  as subspaces of $\Gamma(C\setminus(\Pb\cup\Qb),\cV\otimes\omC)$, via the splitting, where for $k<0$, $\cO(-k\sum_jQ_j)$ allows poles of order $\le-k$ at the
  $Q_j$. If moreover all weights of $V$ are $\ge0$, then $\Gamma_X$ is the space of sections of
  $\cV\otimes\omC$ over $C\setminus\Pb$ with germs at every $Q_j$ in $\cV^{(Q_j)}\otimes\omC$, and
  restriction $\cL(C\setminus\Pb)\to\gPQ$ maps the image of $\Gamma_X$ in $\cL(C\setminus\Pb)$
  isomorphically onto $\fh^{\log}$.
\end{enumerate}
\end{corollary}

\begin{proof}
(a) This is \cref{cor:mixed}(b) with $\mathsf R=E=\emptyset$ and $\Lambda=\Qb$.

(b) The splitting identifies $\cV_{\le k}$ with $\bigoplus_{l\le k}V_{(l)}\otimes\omC^{\otimes(-l)}$.
So, by \cref{prop:log-VOA}(b), as subsheaves of $j_*(\cV|_{C\setminus(\Pb\cup\Qb)})$ for the inclusion
$j$ of $C\setminus(\Pb\cup\Qb)$ in $C\setminus\Pb$,
\[
 \cV(\log\Qb)=\textstyle\sum_k\cV_{\le k}(-k\sum_jQ_j)=\bigoplus_lV_{(l)}\otimes\omC^{\otimes(-l)}(-l\sum_jQ_j),
\]
since $\cO(-k\sum_jQ_j)\subseteq\cO(-l\sum_jQ_j)$ for $k\ge l$; tensoring with $\omC$ and taking
sections over $C\setminus\Pb$ gives the display. If all weights are $\ge0$, then $l\ge0$
throughout, so $\cV(\log\Qb)\subseteq\cV$; and a section $\sum_l\sigma_l$ of $\cV\otimes\omC$ over
$C\setminus\Pb$, with $\sigma_l$ in the summand of $V_{(l)}$, lies in $\Gamma_X$ if and only if each
$\sigma_l$ vanishes to order $\ge l$ at every $Q_j$, that is, if and only if its germs lie in the
$\cV^{(Q_j)}\otimes\omC$. Restriction $\cL(C\setminus\Pb)\to\gPQ$ is injective (\cref{thm:lie}),
and it maps the image of $\Gamma_X$ onto the image of $\Gamma_X$ in $\gPQ$, which is $\fh^{\log}$.
\end{proof}

\begin{corollary}
\label{cor:DGT2}
\label{rem:DGT2-6.2.1}
Assume that all weights of $V$ are $\ge0$. Let $C$ and $\Pb=\{P_1,\dots,P_r\}$ be as in
\cref{sec:strong-approx}, so that $C\setminus\Pb$ is affine. Choose
$\Qb=\{Q_+,Q_-\}\subseteq C\setminus\Pb$. At each $P_i$ take a weak $V$-module $M^i$ in a
coordinate $t_i$. The tensor product $M^\bullet=\bigotimes_iM^i$ is a $\cV$-module at $\Pb$. Let $M(A(V))$ be the
generalized Verma module (\cref{def:Verma}), realized as $\Phi^L_\cU(A(V))$ (\cref{def:cU,prop:verma}) at $Q_\pm$ in
coordinates $s_\pm$. Then
$w\mapsto w\otimes[1\otimes1]\otimes[1\otimes1]$ induces
$M^\bullet/\fh^{\log}M^\bullet\cong\coinv{M^\bullet\otimes M(A(V))^{\otimes2}}{\cL(C\setminus(\Pb\cup\Qb))}$,
where $\fh^{\log}$ is the Lie algebra defined before \cref{thm:log}, acting on $M^\bullet$ by residues at the
points of $\Pb$.
\end{corollary}

\begin{proof}
Damiolini, Tarasca, and the first author build the Lie algebra of \cite[(34)]{DGT2} as the image
of $\bigoplus_{k\ge0}H^0(C\setminus\Pb,V_{(k)}\otimes\omC^{\otimes(1-k)}(-kQ_+-kQ_-))$
modulo $\nabla$-exact sections, from a filtration-compatible splitting on
the affine $C\setminus\Pb$ \cite[Lemmas~2.6.1, 2.6.3]{DGT2}; by \cref{thm:log}(b), restriction maps
it isomorphically onto $\fh^{\log}$;
a tensor product of weak modules in coordinates lies in $\Gen_{\Pb}$
(\cref{lem:weak-genuine}). Apply \cref{thm:log}(a) and the paragraph before \cref{thm:log}.
\end{proof}
In \cite[\S\S1.6, 6.1]{DGT2} the module $M(A(V))$ is the algebraic induced module
$U(V)\otimes_{U(V)_{\le0}}A(V)$ over the algebra $U(V)$ of \cite[\S1.4]{DGT2}, which they present
following \cite{FBZ}; Damiolini and the authors compare it with $\cU$ in \cite[\S2.4.4]{DGK2}.
For $\cU$, the algebraic induced module $\cU\otimes_{\cU_{\le0}}A(V)$ corresponds under the Galois
correspondence to the same cyclic module $\Mm$ as $\Phi^L_\cU(A(V))$ (\cref{lem:alg-induced}).

\begin{remark}
\label{rem:NT-7.2.2}
Nagatomo--Tsuchiya's Prop.~7.2.2 \cite{NT} corresponds to the case of
\cref{thm:log}(a) on $\PP^1$ with one log point, with the module induced over their current algebra from
their zero-mode algebra, which they identify with $A(V)$ \cite[Thm.~A.2.11]{NT}; they prove it under the hypotheses of their
\S7.2 (Condition~III).
\end{remark}

\begin{corollary}
\label{cor:nodes}
\label{prop:nodal-coinv}
Let $C$ and $\Pb$ be as in \cref{sec:strong-approx} and let $\Wb\in\Gen_{\Pb}$. For a finite index
set $E$, choose a set $\Qb=\bigsqcup_{i\in E}\{Q_i^+,Q_i^-\}$ of distinct points of
$C\setminus\Pb$. Form the nodal curve $C_0$ by identifying $Q_i^+$ with $Q_i^-$ for every $i$. Put
$L=\bigoplus_{i\in E}L_{\mathrm{node}}(Q_i^+,Q_i^-)$. Then
$\coinv{\Wb}{C_0\setminus\Pb}=\coinv{\Wb}{\fh_L}$, and
$[w]\mapsto[w\otimes\bigotimes_{i\in E}\bar v_{L_{\mathrm{node}}(Q_i^+,Q_i^-)}]$ is an isomorphism
\[
 \coinv{\Wb}{C_0\setminus\Pb}\xrightarrow{\ \sim\ }
 \coinv{\Wb\otimes\textstyle\bigotimes_{i\in E}\Mwk_{L_{\mathrm{node}}(Q_i^+,Q_i^-)}}{\cL(C\setminus(\Pb\cup\Qb))}.
\]
For formal coordinates at the points $Q_i^\pm$ and $\cU$ as in \cref{cor:mixed}(b), the same holds
with $\fA_\cU^{\otimes E}$ and $[y_0\otimes y_0\otimes1]^{\otimes E}$ in place of the tensor products of
the $\Mwk_{L_{\mathrm{node}}(Q_i^+,Q_i^-)}$ and of their generators.
\end{corollary}

\begin{proof}
This is \cref{lem:mixed}(b) and \cref{cor:mixed} with $\mathsf R=\Lambda=\emptyset$, so that $X=C_0$.
\end{proof}

\begin{remark}
\label{rem:node-DGT}
The objects of \cref{sec:node}, of \cref{lem:mixed}, and of the nodal
curve (\cref{def:nodal-bundle,def:nodal-coinv,cor:nodes}) correspond to those of Damiolini, Tarasca,
and the first author \cite{DGT2} as follows; they prove their results under the hypotheses on $V$
made there. We take their coordinates $s_\pm$ to be $t_\pm$, and
section and equation numbers are those of \cite{DGT2}.
\begin{enumerate}[label=\textup{(\alph*)},leftmargin=2em]
\item \emph{Modes and degree.} $L_{Q_\pm}(V)\cong L(V)$ (\S1.3 and (22)) is
  $\fL_{Q_\pm}$ in $t_\pm$; the degree $\deg A_{[i]}=\deg A-i-1$ of their
  triangular decomposition (5) is our degree; $L(V)_{<0}$ is
  $L_{<0}(Q_\pm)$ and $L(V)_{\le0}$ is $L_{\le0}(Q_\pm)$. Their $L(V)_0$ is a
  complement of $L_{<0}$ in $L_{\le0}$, mapped isomorphically onto
  $\operatorname{gr}_0L(Q)=L_{\le0}/L_{<0}\cong\mathfrak l_0$ (\cref{prop:N0},
  \cref{cor:Lle0-hull}).
\item \emph{The involution.} Their involution $\vartheta$ of (7) (\S1.8.2),
  restricted to $L(V)_0$ as at the start of \S3.3, is
  \[
   \vartheta(A_{[a-1]})=(-1)^{a-1}\sum_i\frac1{i!}(L_1^iA)_{[a-i-1]}=-o(\Theta A)
  \]
  (\cref{prop:N2}). Their element $\gamma\in\operatorname{Aut}\cO$ of (9)
  acts on $V$ by $e^{L_1}(-1)^{L_0}$ (their (10)), which is $\Theta$.
\item \emph{The subalgebra.} The sum in \cref{prop:N2} is the subspace
  of $L_{Q_+}(V)\oplus L_{Q_-}(V)$ generated by $L(V)^{\oplus2}_{<0}$ and the
  elements $(A_{[a-1]},\vartheta(A_{[a-1]}))$ in the proof of Prop.~3.3.2, and the description of
  $L_{\mathrm{node}}$ in \cref{prop:N2} as a set of pairs in $L_{\le0}(Q_+)\oplus L_{\le0}(Q_-)$ is the pair of
  conditions (i), (ii) of Prop.~3.3.1.
\item \emph{The Lie algebra $\fh_{L_{\mathrm{node}}}$.} With $C$ in the role of their normalization
  $\widetilde C$, $\gPQ$ is their $L_{\widetilde C\setminus P_\bullet\sqcup Q_\bullet}(V)$ (\S3.1).
  Apply \cref{lem:H}(a) to the slot $\{Q_+,Q_-\}$. For $\cF_j$ and $\cE_j$ take the respective
  direct sums of the spaces of (b)(ii) with $n=0$ at $Q_+$ and $Q_-$. The hypotheses of (a) hold
  summandwise. Here $L_j=L_{\le0}(Q_+)\oplus L_{\le0}(Q_-)$ and we take $L'_j=L_{\mathrm{node}}$.
  The resulting conditions on $\fh_{L_{\mathrm{node}}}$ are precisely those used in Prop.~3.3.1 to
  describe the pullback $\eta^*L_{C\setminus P_\bullet}(V)$ of the chiral Lie algebra of the nodal
  curve. The comparison with the
  nodal curve itself is \cref{lem:mixed}(b). Their Prop.~3.3.2 holds
  \'etale-locally at the node.
\item \emph{The gluing.} Their sheaf $\mathcal V_C$ on the nodal curve
  (\S2.5, (12)--(14)) consists of the sections of $\widetilde{\mathcal V}$
  whose values at $Q_\pm$ are matched by $\gamma$, and $\omega_C$ glues
  $s_+^{-1}ds_+$ to $-s_-^{-1}ds_-$ (proof of Prop.~3.3.1; Lemma~1.9.1 with
  $k=1$); together these give the gluing (29) on
  $\widetilde{\mathcal V}\otimes\omega_{\widetilde C}(Q_++Q_-)$, which is
  $-\Theta$. The log VOA bundle $\cV_{C_0}$ and the sheaf $\omega_{C_0}$ of $C_0$
  (\cref{def:log-VOA,rec:nodal}) are given by
  the same matching (\cref{def:nodal-bundle}), in terms of the
  degree-zero parts $\operatorname{ev}_{Q_\pm}$ of germs at $Q_\pm$ (\cref{lem:ev}): $\operatorname{ev}_{Q_-}F=\Theta\operatorname{ev}_{Q_+}F$,
  residues at $Q_\pm$ summing to zero, and
  $\operatorname{ev}_{Q_-}\sigma=-\Theta\operatorname{ev}_{Q_+}\sigma$. Near
  $Q_\pm$ the germ conditions $\cV^{(Q_\pm)}$ and
  $\cV^{[Q_\pm]}\otimes\omC$ (\cref{def:Aminus,def:Ale0}) are their $\widetilde{\mathcal V}$ of (12),
  (13) and their $\widetilde{\mathcal V}\otimes\omega_{\widetilde C}(Q_++Q_-)$
  of (26), (27).
\item \emph{Coinvariants.} Their coinvariants at the nodal curve (\S4.2)
  correspond to $\coinv{\Wb}{C_0\setminus\Pb}=\coinv{\Wb}{\fh_{L_{\mathrm{node}}}}$
  (\cref{def:nodal-coinv}, \cref{lem:mixed}(b)).
\end{enumerate}
\end{remark}

\emph{Relation to prior work.} For affine Lie algebras at positive integer
level, propagation of vacua is due to Tsuchiya, Ueno, and Yamada
\cite[Prop.~2.2.3, Cor.~2.2.4]{TUY}. Their proof has the two steps of
\cref{thm:A}: it inserts the Verma module at the new point, and then shows
that the functional factors through the integrable quotient. For vertex
operator algebras, Nagatomo and Tsuchiya prove it on $\PP^1$
\cite[Thm.~5.6.1]{NT}, and Frenkel and Ben-Zvi prove it in \cite[Thm.~10.3.1]{FBZ}.
Beilinson and Drinfeld prove it in every degree of chiral homology, with modules at other
points, for a unital chiral algebra on a smooth curve that is homotopically flat over the
structure sheaf at the new points \cite[\S4.4.3, Rem.~(i)]{BD}; in
degree zero, chiral homology is the space of coinvariants \cite[\S4.4.4]{BD}.
For families of curves and for $V$ with a one-dimensional space of weight zero,
propagation of vacua is \cite[Thm.~4.3.1]{DGT2} (see also \cite[Thm.~6.2]{DGT1}). Griffin proves propagation of vacua for families
of curves, for $\N$-graded vertex algebras with an action of $\mathrm{Aut}\,\cO$
over any algebraically closed field, with a space of weight zero of any
dimension \cite[Thm.~8.2, Rem.~8.3]{Griffin}; Gui proves
an analytic version for $\N$-graded vertex operator algebras \cite[\S7]{Gui}.
Damiolini, Tarasca, and the first author
insert the generalized Verma module induced from $A(V)$ at two points, and
identify the coinvariants with those of an explicit Lie algebra, for $V$
that is $C_1$-cofinite and of CFT type \cite[Prop.~6.2.1]{DGT2}. Griffin
removes the $C_1$-cofiniteness hypothesis, for $\N$-graded vertex algebras
\cite[\S1]{Griffin}. Nagatomo and
Tsuchiya prove gluing at a node in genus zero, under their Condition~III
\cite[Thm.~8.4.3, \S8.6]{NT}, and Damiolini, Tarasca, and the first author
prove it in all genera, for rational and $C_2$-cofinite $V$ with a one-dimensional space of
weight zero \cite[Thm.~7.0.1]{DGT2}. The mode transition algebra is due to Damiolini and the
authors, for $V$ of CFT type \cite{DGK2,DGK1}; inserted at the two branches
of a node, it computes the coinvariants on the nodal curve when $V$ is
moreover $C_1$-cofinite \cite[Prop.~11.4.3]{DGK1}, \cite[Lemma~4.4.4]{DGK2}.
Griffin proves \cite[Lemma~4.4.4]{DGK2} for every
$\N$-graded vertex algebra with an action of $\mathrm{Aut}\,\cO$ over any
algebraically closed field \cite[Thm.~8.4, Rem.~8.5]{Griffin}. Barron,
Fasquel, Orosz Hunziker, and Yamskulna define the mode transition algebra for
$\Z$-graded vertex algebras \cite[\S2.5]{BFOY}, a setting that includes every
$V$ as in \cref{rec:VOA}.
Here \cref{thm:V3}, \cref{thm:log} and \cref{cor:nodes} are the cases $L=L_{\mathrm{vac}}$,
$L=\bigoplus_jL_{<0}(Q_j)$ and $L=L_{\mathrm{node}}$ of \cref{cor:closure-coinv}(a), which
\cref{cor:mixed} combines; they hold for every $V$ as in \cref{rec:VOA}, whose weights may be negative,
for any $\cV$-module $\Wb$ at $\Pb$ and any finite number of points. For $V$ with nonnegative weights,
\cref{cor:DGT2} uses neither $C_1$-cofiniteness, nor $V_{(0)}=\C\vac$, nor admissibility of the
modules. By \cref{thm:node}(a), the mode transition algebra, as a module, is the universal module of
$L_{\mathrm{node}}$; and \cref{cor:nodes} with $\fA_\cU$ corresponds, for one node, to the
identification of \cite[Prop.~11.4.3]{DGK1} and \cite[Lemma~4.4.4]{DGK2}, and holds for every $V$
(\cref{rem:node-DGT,rem:node-DGT-mta,lem:alg-induced-two}).

\subsection{Application 1: Restricted coinvariants}
\label{sec:cyclic-zhu}

In this subsection we consider the subalgebras $L_I$ between $L_{<0}$ and
$L_{\le0}$, one for each left ideal $I$ of Zhu's algebra (\cref{def:LI}).

Let $Q$ be a point, and give $A(V)$ the algebra structure of
\cref{thm:zhu-assoc}. Choose a formal coordinate $t$ at $Q$, and let $o(a)\in L_{\le0}$ be as before
\cref{prop:N0}. By
\cref{prop:N0}, every $x\in L_{\le0}$ is congruent modulo $L_{<0}$ to $o(a)$
for some $a\in V$, and $\langle a\rangle\in\mathfrak l_0$ is determined by $x$. Since
$(T+L(0))V\subseteq O(V)$ (\cref{lem:ZhuO}), the map
\[
 \pi=\pi_Q:L_{\le0}\to A(V),\qquad x\mapsto[a]\ \text{ if }x-o(a)\in L_{<0},
\]
is well defined, linear and onto. By its definition, its kernel is
$L_{<0}\oplus\{o(a):a\in O(V)\}$, and the sum is direct (\cref{cor:Lle0-hull}). The map $\pi$
does not depend on $t$, since the element $o(a)$ of $\fL_Q$ depends on
$t$ only modulo $L_{<0}$ (\cref{prop:N0}); the subspace $\{o(a):a\in O(V)\}$ does depend on $t$, but
$\ker\pi$ does not. For the central element $c_Q\in\fL_Q$ of \cref{lem:central}, $c_Q=o(\vac)$,
so $\pi(c_Q)=1$.

\begin{lemma}
\label{lem:zhu-quotient}
\begin{enumerate}[label=\textup{(\alph*)}]
\item For $W\in\Gen_Q$, the subspace $\Omega(W)=W^{L_{<0}}$ (\cref{def:Omega}) is stable under $L_{\le0}$; it is a left
  $A(V)$-module with $[a]\cdot w=o(a)w$; and $xw=\pi(x)\cdot w$ for $x\in L_{\le0}$
  and $w\in\Omega(W)$.
\item $\pi$ is a homomorphism of Lie algebras from $L_{\le0}$ onto $A(V)$ with
  the commutator bracket.
\end{enumerate}
\end{lemma}

\begin{proof}
(a) $L_{<0}$ is an ideal of $L_{\le0}$ (\cref{lem:Lle0}), so for $y\in L_{<0}$,
$x\in L_{\le0}$ and $w\in\Omega(W)$, $yxw=[y,x]w+xyw=0$. By \cref{prop:K5}, on
$\Omega(W)$ the operators $o(a)$ satisfy $o(a\circ b)=0$, $o(a*b)=o(a)o(b)$ and
$o(\vac)=\id$; so $[a]\cdot w=o(a)w$ is a well-defined left $A(V)$-module
structure. If $x-o(a)\in L_{<0}$, then $xw=o(a)w$.

(b) Let $x,x'\in L_{\le0}$, and apply (a) to $W=\Mm$ and $w=\bar v$, which lies in
$\Omega(\Mm)$ (\cref{prop:L2}). Since $x'\bar v\in\Omega(\Mm)$,
$[x,x']\bar v=\pi(x)\cdot(\pi(x')\cdot\bar v)-\pi(x')\cdot(\pi(x)\cdot\bar v)$; and since
$[x,x']\in L_{\le0}$, $[x,x']\bar v=\pi([x,x'])\cdot\bar v$. The map
$\zeta:A(V)\to(\Mm)_0$ of \cref{cor:zeta}, $\alpha\mapsto\alpha\cdot\bar v$, is injective
(\cref{thm:injectivity}), so $\pi([x,x'])=\pi(x)\pi(x')-\pi(x')\pi(x)$.
\end{proof}

\begin{definition}
\label{def:LI}
For a left ideal $I\subseteq A(V)$ put $L_I=L_I(Q)=\pi^{-1}(I)\subseteq L_{\le0}$.
\end{definition}

Fix a formal coordinate $s$ at $Q$, let $\cU$ be the completed algebra of
\cref{def:cU}, built in $s$, and for a left ideal $I\subseteq A(V)$ put
$u_I=[1\otimes[1]]\in\Phi^L_\cU(A(V)/I)$. As in the proof of \cref{lem:zhu-quotient}, let
$\zeta:A(V)\to(\Mm)_0$, $[a]\mapsto o(a)\bar v$, be the map of \cref{cor:zeta}, with modes in $t$.

\begin{lemma}
\label{lem:inst-cyclic}
Let $I\subseteq A(V)$ be a left ideal.
\begin{enumerate}[label=\textup{(\alph*)}]
\item $L_I$ is an open Lie subalgebra of $\fL_Q$, and
  $L_I=L_{<0}+\{o(a):[a]\in I\}$.
\item For $W\in\Gen_Q$,
  $W^{L_I}=\{w\in\Omega(W):I\cdot w=0\}$, and $g\mapsto g([1])$ identifies
  $\Hom_{A(V)}(A(V)/I,\Omega(W))$ with this space.
\item There is a unique $\fL_Q$-isomorphism
  $\Mwk_{L_I}\cong\Phi^L_\cU(A(V)/I)$ with $\bar v_{L_I}\mapsto u_I$; it
  sends $o(a)\bar v_{L_I}$ to $[1\otimes[a]]$. The isotropy subalgebra
  corresponding to $(\Phi^L_\cU(A(V)/I),u_I)$ under \cref{prop:GC}(e) is
  $\bar L_I=\Ann(u_I)$, and for $W\in\Gen_Q$, $f\mapsto(\alpha\mapsto f[1\otimes\alpha])$ is
  a bijection
  $\Hom(\Phi^L_\cU(A(V)/I),W)\to\Hom_{A(V)}(A(V)/I,\Omega(W))$.
\item The module $\Mwk_{L_I}=\bigoplus_{d\ge0}(\Mwk_{L_I})_d$ is graded as in \cref{prop:K1}. The
  map $\zeta$ induces an isomorphism $A(V)/I\cong(\Mwk_{L_I})_0$ given by
  $[a]\mapsto o(a)\bar v_{L_I}$. Moreover, $\Mwk_{L_I}\ne0$ if and only if $I\ne A(V)$.
\item For $I=0$, $L_{<0}\subseteq L_I\subseteq\bar L_{<0}$,
  and the isotropy hulls of $L_{<0}$ and $L_I$ agree. For $I=A(V)$,
  $L_I=L_{\le0}\ni c_Q$.
\end{enumerate}
\end{lemma}

\begin{proof}
(a) By \cref{lem:zhu-quotient}(b), and since a left ideal is closed under
commutators, $L_I$ is a Lie
subalgebra; it contains $L_{<0}\subseteq\ker\pi$, which is open (\cref{lem:L1}). The
second assertion holds because every $x\in L_{\le0}$ is congruent to some $o(a)$
modulo $L_{<0}$, with $\pi(x)=[a]$.

(b) By (a), $W^{L_I}=W^{L_{<0}}\cap\{w:o(a)w=0\text{ for }[a]\in I\}$, and
$W^{L_{<0}}=\Omega(W)$ (\cref{def:Omega}), on which $o(a)w=[a]\cdot w$
(\cref{lem:zhu-quotient}(a)). An $A(V)$-map $g:A(V)/I\to\Omega(W)$ is determined
by $g([1])$, which can be any $w$ with $I\cdot w=0$.

(c) By \cref{prop:U}(c) with $L_{<0}\subseteq L_I$,
$\Mwk_{L_I}\cong\Mm/\langle L_I\bar v\rangle$ with $\bar v_{L_I}\mapsto[\bar v]$, and by
(a), $L_I\bar v=\{o(a)\bar v:[a]\in I\}=\zeta(I)$. By \cref{lem:right-action}, the
$\fL_Q$-submodule generated by $\zeta(I)$ is $\Mm\cdot I$, so
$\Mwk_{L_I}\cong\Mm/\Mm\cdot I=\Mm\otimes_{A(V)}A(V)/I=\Phi^L(A(V)/I)$ (\cref{def:Verma}), with
$\bar v_{L_I}\mapsto\bar v\otimes[1]$ and $o(a)\bar v_{L_I}\mapsto o(a)\bar v\otimes[1]=\bar v\otimes[a]$. By
\cref{prop:verma}(c), $\Phi^L(A(V)/I)\cong\Phi^L_\cU(A(V)/I)$ with $\bar v\otimes\alpha\mapsto[1\otimes\alpha]$.
So the composite isomorphism
sends $\bar v_{L_I}$ to $u_I$ and $o(a)\bar v_{L_I}$ to $[1\otimes[a]]$, and it is unique
because $\bar v_{L_I}$ generates. The last two assertions of (c) follow from \cref{def:closure}, \cref{prop:GC}(d),(e),
\cref{prop:U}(a) and part (b) of this lemma, since
$f[1\otimes[a]]=f(o(a)u_I)=o(a)f(u_I)=[a]\cdot f(u_I)$.

(d) The vectors $o(a)\bar v$ lie in $(\Mm)_0$, so $\langle\zeta(I)\rangle$ is a graded
submodule of $\Mm$ (\cref{prop:K1}(d)), and $\Mwk_{L_I}=\Mm/\langle\zeta(I)\rangle$ is graded.
Modes of negative degree send $(\Mm)_0$ to $(\Mm)_{<0}=0$, so $(\Mm)_0\subseteq\Omega(\Mm)$,
and by \cref{lem:K4} the submodule generated by $\zeta(I)$ is spanned by the
$b_{(m)}o(a)\bar v$ with $b$ homogeneous and $[a]\in I$, each homogeneous of degree
$\deg b_{(m)}$. Its degree-zero part is therefore spanned by the
$o(b)o(a)\bar v=o(b*a)\bar v$ (\cref{prop:K5}), that is, it is $\zeta(A(V)*I)=\zeta(I)$.
So $(\Mwk_{L_I})_0\cong(\Mm)_0/\zeta(I)\cong A(V)/I$ by \cref{thm:injectivity}.
Finally, the image $\bar v_{L_I}$ of $\bar v\in(\Mm)_0$ (\cref{prop:K1}(d)) lies in
$(\Mwk_{L_I})_0$. Since $\bar v_{L_I}$ generates $\Mwk_{L_I}$, the module vanishes if and only if
its degree-zero part vanishes. As $(\Mwk_{L_I})_0\cong A(V)/I$, this happens precisely when
$I=A(V)$.

(e) Let $I=0$. Then $L_I=\pi^{-1}(0)=\ker\pi$, which is $L_{<0}\oplus\{o(a):a\in O(V)\}$ by the
paragraph before \cref{lem:zhu-quotient}. For $a\in O(V)$, $o(a)\bar v=0$ (\cref{prop:K5}); so
$L_{<0}\subseteq L_I\subseteq\bar L_{<0}$, by \cref{prop:GC}(b) the isotropy hulls agree, and by (c),
$\Phi^L_\cU(A(V))$ is the universal cyclic module. In this case (c) is \cref{lem:inst-log}(c)
with \cref{prop:verma}(c): $\bM(L_I)\cong\bM(\bar L_{<0})$ by \cref{prop:GC}(b),(d), and
\cref{lem:inst-log}(c) and \cref{prop:verma}(c) identify $\bM(\bar L_{<0})$ with
$(\Phi^L_\cU(A(V)),[1\otimes1])$. For $I=A(V)$, $L_I=\pi^{-1}(A(V))=L_{\le0}$; moreover, $c_Q=o(\vac)$
and $\pi(c_Q)=1$.
\end{proof}

Every irreducible $A(V)$-module is $A(V)/I$ for a maximal left ideal $I$.

Let $C$ and $\Pb$ be as in \cref{sec:strong-approx}, let $\Qb=\{Q_1,\dots,Q_k\}\subseteq C\setminus\Pb$, and for each $j$ let
$I_j\subseteq A(V)$ be a left ideal, $s_j$ a formal coordinate at $Q_j$, and $\cU$
the completed algebra of \cref{def:cU}, a copy at each point built in $s_j$. Let $\Gamma_{I_\bullet}$ be the space of sections
$\sigma$ of $\cV\otimes\omC$ over $C\setminus(\Pb\cup\Qb)$ whose germ at each $Q_j$
lies in $\Gamma(D_{Q_j},\cV^{[Q_j]}\otimes\omC)$ (\cref{def:Ale0}) and whose class
satisfies $\pi_{Q_j}([\sigma|_{D_{Q_j}}])\in I_j$, for the map $\pi_{Q_j}:L_{\le0}(Q_j)\to A(V)$ of \cref{sec:cyclic-zhu}.
Let $\fL_{Q_j}$ act on the $j$-th factor of
$\bigotimes_j\Phi^L_\cU(A(V)/I_j)$, and let $u_{I_j}=[1\otimes[1]]$ be as before
\cref{lem:inst-cyclic}.

\begin{corollary}
\label{cor:cyclic-coinv}
Let $C$, $\Pb$, $\Qb$, the $I_j$, the $s_j$ and $\cU$ be as above, and let $\Wb\in\Gen_{\Pb}$.
Then $[w]\mapsto[w\otimes u_{I_1}\otimes\cdots\otimes u_{I_k}]$ is an
isomorphism
\[
 \Wb/\rho(\Gamma_{I_\bullet})\Wb\xrightarrow{\ \sim\ }
 \coinv{\Wb\otimes\textstyle\bigotimes_j\Phi^L_\cU(A(V)/I_j)}{\gPQ}.
\]
\end{corollary}

\begin{proof}
Put $L=\bigoplus_jL_{I_j}(Q_j)$. By \cref{prop:U}(d), applied repeatedly, and \cref{lem:inst-cyclic}(c),
$\Mwk_L\cong\bigotimes_j\Phi^L_\cU(A(V)/I_j)$ with $\bar v_L\mapsto\bigotimes_ju_{I_j}$, an
$\fL_{\Qb}$-isomorphism, hence $\gPQ$-linear. By \cref{lem:H} and the paragraph after it, with the
spaces of (b)(ii) for $n=0$ at each $Q_j$, for which $L_j=L_{\le0}(Q_j)$, and with
$L'_j=L_{I_j}(Q_j)$, $\coinv{\Wb}{\fh_L}=\Wb/\rho(\Gamma_{I_\bullet})\Wb$. Apply
\cref{cor:closure-coinv}(a).
\end{proof}

If some $I_j=A(V)$, both sides of \cref{cor:cyclic-coinv} vanish: the factor at $Q_j$ is
$\Phi^L_\cU(0)=0$, so the right side vanishes, and the left side is isomorphic to it.

The same argument applies to the direct sum of subalgebras $L_I(Q)$ at some
points with the subalgebra $L_{\mathsf R,\Lambda,E}$ defined before \cref{lem:mixed} at others:
\cref{prop:U}(d) gives the cyclic module as a tensor product, and
\cref{lem:H} describes $\fh_L$.

\begin{remark}
\label{rem:GLZ-cyclic}
Gao, Liu, and Zhu work on cyclic covers of curves; for the trivial group \cite[Ex.~2.5]{GLZ},
their setting is a smooth projective curve with marked points. For $V$ with nonnegative weights,
they compare conformal blocks with generalized Verma modules $\mathsf M(U_j)$ at the points $Q_j$
with restricted conformal blocks, which are functionals on $\Wb\otimes\bigotimes_jU_j$ invariant
under the sections of degree at most zero at each $Q_j$ \cite[Def.~5.2, Thms.~5.18--5.19]{GLZ}. They show
that the comparison map is surjective for every $U_j$ \cite[Thm.~5.19]{GLZ} and injective when
each $\mathsf M(U_j)$ is a lowest-weight module, that is, when each $U_j$ is irreducible
\cite[Def.~2.39, Thm.~5.18, Cor.~6.15]{GLZ}. Their
proof of injectivity uses that $\mathsf M(U_j)$ is generated by its bottom level, which holds for
every $U_j$. For $U_j=A(V)/I_j$, the left side of \cref{cor:cyclic-coinv} is their space of
restricted coinvariants \cite[Def.~5.2, Thm.~6.14]{GLZ}. \Cref{cor:cyclic-coinv} holds for every
cyclic $A(V)$-module, including the irreducible ones and $A(V)$ itself. As in \cite[Prop.~6.2.1]{DGT2}, its left side
$\Wb/\rho(\Gamma_{I_\bullet})\Wb$ involves $\Wb$ alone. In it, $V$
may have negative weights and $\Wb$ is any $\cV$-module at $\Pb$, while the
modules of Gao, Liu, and Zhu at the points $P_i$ are admissible.
\end{remark}

\subsection{Application 2: Dual fusion products}
\label{sec:degree-cutoff}

In this subsection we consider the subalgebras $L_{<-d}\subseteq L_{<0}$ of
series of modes of degree $<-d$, for $d\ge0$ (\cref{def:Ale0,lem:Lle0}), and the outgoing module $\mathbb T(\Wb)$ assembled from
the duals of the corresponding coinvariants. Here $C$ and $\Pb\neq\emptyset$ are as in
\cref{sec:strong-approx}, and $\Qb=\{Q\}$ is a single point of $C\setminus\Pb$. Thus
$\gPQ=\cL(C\setminus(\Pb\cup\{Q\}))$ and $\fL_{\Qb}=\fL_Q$, and restriction is the map
$\varphi:\gPQ\to\fL_Q$. Degrees of modes are as in \cref{sec:log}.

\begin{definition}
\label{def:hd}
For $d\ge0$, the subspace $\fh_d\subseteq\gPQ$ is defined to be the image in $\gPQ$ of the
space of sections of $\cV\otimes\omC$ over $C\setminus(\Pb\cup\{Q\})$ whose expansion at $Q$ is a section
of $\cV^{(Q)}\otimes\omC(-dQ)$ (\cref{def:Aminus}).
\end{definition}

By \cref{lem:H} with the spaces of (b)(ii) for $n=d+1$, $\fh_d$ is
$\fh_{L_{<-d}}=\varphi^{-1}(L_{<-d})$ (\cref{def:Ale0,def:hL}), as
$\omC(\log Q)(-(d+1)Q)=\omC(-dQ)$. Hence $\fh_d$ is a Lie subalgebra of $\gPQ$, since
$\varphi$ is a Lie map and $L_{<-d}$ is a Lie subalgebra (\cref{lem:degree-cutoff}), and
$\fh_{d+1}\subseteq\fh_d$.

The action of $\fL_Q$ on the outgoing module (\cref{def:outgoing}) is obtained from the following
lemma, which extends an action from global sections. Let
$k$ be a commutative ring,
$\varphi':\fg\to\fL$ a map of Lie algebras over $k$, and $\cB$ a nonempty family of
$k$-submodules of $\fL$ such that any two members of $\cB$ contain a third, and such that
\begin{enumerate}[label=\textup{(D\arabic*)}]
\item the sum $\varphi'(\fg)+B$ equals $\fL$ for every $B\in\cB$;
\item for every $x\in\fL$ and every $B\in\cB$ there is $B'\in\cB$ with $[x,B']\subseteq B$;
\item for every $B\in\cB$ there is $B'\in\cB$ with $[B',B']\subseteq B$.
\end{enumerate}
In (D2) and (D3) the member $B'$ may be replaced by any smaller member of $\cB$. For $B\in\cB$ put
$\fh_B=\varphi'^{-1}(B)$. A $\fg$-module is called \emph{$\cB$-smooth} if every vector is killed by
$\fh_B$ for some $B\in\cB$, and an $\fL$-module is called $\cB$-smooth if every vector is killed
by some $B\in\cB$. Modules, enveloping algebras and induced modules are taken over $k$.

\begin{lemma}
\label{lem:fam-density}
In this situation the following hold.
\begin{enumerate}[label=\textup{(\alph*)}]
\item A $\cB$-smooth $\fg$-module $X$ carries a unique $\cB$-smooth $\fL$-module structure with
  $\varphi'(g)v=gv$ for $g\in\fg$ and $v\in X$. In this structure $xv=gv$ for every $g\in\fg$ with
  $\varphi'(g)-x\in B$, where $B\in\cB$ is such that $\fh_B$ kills $v$; and a vector is killed by
  $B\in\cB$ if and only if it is killed by $\fh_B$. A $\fg$-linear map between $\cB$-smooth
  $\fL$-modules is $\fL$-linear, and a $\fg$-submodule of a $\cB$-smooth $\fL$-module is an
  $\fL$-submodule.
\item Let $L\subseteq\fL$ be a Lie subalgebra over $k$ that contains a member of $\cB$, and put
  $\fh=\varphi'^{-1}(L)$. Then $\Ind_L^{\fL}k$ is a $\cB$-smooth $\fL$-module, and
  $\Ind(\varphi'):\Ind_{\fh}^{\fg}k\to\Ind_L^{\fL}k$, $u\mathbf1\mapsto U(\varphi')(u)\mathbf1$, is
  an isomorphism of $\fg$-modules.
\end{enumerate}
\end{lemma}

\begin{proof}[Sketch]
(a) For $x\in\fL$ and $v\in X$ killed by $\fh_B$, put $xv=gv$ for any $g\in\fg$ with
$\varphi'(g)-x\in B$. Such a $g$ exists by (D1). For fixed $B$, two choices differ by an element of
$\fh_B$ and hence give the same value of $gv$. To see that this value is independent of $B$,
suppose $\fh_{B'}$ also kills $v$ and $\varphi'(g')-x\in B'$. Choose $B''\in\cB$ contained in
$B\cap B'$ and $g''\in\fg$ with $\varphi'(g'')-x\in B''$. Then $g''-g\in\fh_B$ and
$g''-g'\in\fh_{B'}$, so $gv=g''v=g'v$. For the Lie property, given
$x,x'\in\fL$ choose $B_1\in\cB$ inside $B$ such that $\fh_{B_1}$ kills $xv$ and $x'v$, and such
that $[x,B_1]$, $[x',B_1]$ and $[B_1,B_1]$ lie in $B$, by (D2) and (D3). For lifts $g,g'$ of
$x,x'$ modulo $B_1$ we get $x(x'v)=gg'v$, $x'(xv)=g'gv$ and
$\varphi'([g,g'])-[x,x']\in[B_1,x'+B_1]+[x,B_1]\subseteq B$, so $[x,x']v=[g,g']v$. The other
assertions follow from the formula $xv=gv$.

(b) Put $X=\Ind_{\fh}^{\fg}k$, and let $B_0\in\cB$ lie in $L$. By (D2), the vectors of $X$ killed
by $\fh_B$ for some $B\in\cB$ form a $\fg$-submodule; it contains $\mathbf1$, so $X$ is
$\cB$-smooth. By (a) it is an $\fL$-module, and $L$ kills $\mathbf1$, since a lift modulo $B_0$
of an element of $L$ lies in $\fh$. Frobenius reciprocity gives an $\fL$-linear map
$\psi:\Ind_L^{\fL}k\to X$ with $\mathbf1\mapsto\mathbf1$. The same argument for the identity map
of $\fL$ shows that $\Ind_L^{\fL}k$ is $\cB$-smooth, so $\Ind(\varphi')$ is $\fL$-linear by (a),
and both composites of $\psi$ and $\Ind(\varphi')$ are endomorphisms of cyclic modules that fix
the generator.
\end{proof}

\begin{bpar}[Modules over a base ring]
\label[bpar]{sec:base-ring}
Let $k$ be a commutative $\C$-algebra and $t$ a variable. The Lie algebra
$\fL_k=\operatorname{Lie}(V,k((t)))$, for $\partial=d/dt$ (\cref{thm:lie}), is a Lie algebra over
$k$ with bracket represented by \eqref{eq:bk}; $\fL_\C$ is $\fL_Q$ in a formal coordinate $t$ at
$Q$, and $(L_{<-e})_k\subseteq\fL_k$, $e\ge0$, are the Lie subalgebras of \cref{lem:Lle0}(b). As in
\cref{def:smooth}, a $k$-linear action $\rho$ of $\fL_k$ on a $k$-module is called \emph{smooth}
if every vector is killed by $V_{\le e}\otimes t^nk[[t]]\,dt$ for $n$ large, depending on $e$; its
\emph{modes} $a_{(n)}=\rho(a\otimes t^n\,dt)$, with $Y(a,z)x=\sum_na_{(n)}x\,z^{-n-1}$, satisfy
$\rho(a\otimes g\,dt)x=\sum_ng_na_{(n)}x$, a finite sum, for $g=\sum_ng_nt^n$. By the last
assertion of \cref{thm:lie} and its proof, taken $k$-linearly, smooth $\fL_k$-modules are the
$k$-modules with $k$-linear operators $a_{(n)}$, linear in $a$, satisfying truncation,
$(Ta)_{(n)}=-n\,a_{(n-1)}$ and the commutator formula; for instance $k\otimes_\C M$ with the modes
of a weak module $M$. On them $\vac_{(n)}=0$ for $n\ne-1$, as
$\vac\otimes t^n\,dt=\nabla(\vac\otimes t^{n+1}/(n+1))$.
\end{bpar}

\begin{definition}
\label{def:rel-defect}
Let $k$ be a commutative $\C$-algebra and $X$ a $k$-module with a smooth $k$-linear action of
$\fL_k$ (\cref{sec:base-ring}). The \emph{relative defect submodule} of $X$ is the
$\fL_k$-submodule $K_k(X)$ of $X$ generated by the vectors
\[
 \sum_{i\ge0}\binom mi(a_{(j+i)}b)_{(m+n-i)}x
 -\sum_{i\ge0}(-1)^i\binom ji\bigl[a_{(m+j-i)}b_{(n+i)}x-(-1)^jb_{(j+n-i)}a_{(m+i)}x\bigr]
 \quad\text{and}\quad\vac_{(-1)}x-x,
\]
for $a,b\in V$, $j,m,n\in\Z$ and $x\in X$. The module $X$ is called a \emph{relative
$\cV$-module} if $K_k(X)=0$.
\end{definition}

The sums are finite, by smoothness and \cref{rec:VOA}(i). Each displayed vector is the value at
$x$ of a $k$-linear operator on $X$, which we call a \emph{monomial defect operator}: a sum of
products of modes, of which finitely many are nonzero on a given vector. As in the proof of
\cref{prop:C1}, a monomial defect operator commutes with every $k$-linear map of
$\fL_k$-modules and with every $k$-linear operator on $X$ that commutes with the modes; and it
induces the corresponding operator on every quotient of $X$ by a submodule, so $X/K_k(X)$ is a
relative $\cV$-module. A smooth $\fL_k$-module is a relative $\cV$-module exactly when its modes
satisfy the axioms of a weak module (\cref{def:weak-module}) with coefficients in $k$. For $k=\C$
and $\fL_\C=\fL_Q$ in a formal coordinate $t$ at $Q$, the displayed vectors are the monomial
defects of $x$ (\cref{def:defects} and the paragraph after \cref{rem:genuine-defects}), so
$K_\C(X)=K_Q(X)$ by \cref{thm:C0}(iii), and the relative $\cV$-modules are the objects of
$\Gen_Q$.

\begin{definition}
\label{def:level}\label{def:exhaustive}\label{def:outgoing}\label{def:rel-outgoing}
Let $k$ and $\fL_k$ be as in \cref{sec:base-ring}, and let $d\ge0$.
\begin{enumerate}[label=\textup{(\alph*)}]
\item For a $k$-module $\mathcal Y$ with a $k$-linear action of $\fL_k$, the $k$-submodule
  $\mathcal Y^{(L_{<-d})_k}$ of vectors killed by $(L_{<-d})_k$ is called the \emph{level-$d$
  submodule} of $\mathcal Y$, and $\mathcal Y$ is called \emph{exhaustive} if it is the union of
  its level-$d$ submodules for $d\ge0$.
\item Let $\varphi:\fg\to\fL_k$ be a map of Lie algebras over $k$, and $\mathcal W$ a $k$-module
  with a $k$-linear action of $\fg$. For $e\ge0$ put $\fh_e=\varphi^{-1}((L_{<-e})_k)$. The
  \emph{outgoing module} of $\mathcal W$ is the $k$-module
  $\mathbb T_k(\mathcal W)=\bigcup_{e\ge0}\Hom_k(\mathcal W/\fh_e\mathcal W,k)$. It consists of the
  $k$-linear forms on $\mathcal W$ that vanish on $\fh_e\mathcal W$ for some $e$.
\end{enumerate}
\end{definition}

\begin{bpar}[Levels over a base ring]
\label[bpar]{sec:levels-k}
Let $k$, $\fL_k$ and $\varphi:\fg\to\fL_k$ be as in \cref{def:level}, with
$\varphi(\fg)+(L_{<-e})_k=\fL_k$ for every $e\ge0$. The family $\{(L_{<-e})_k:e\ge0\}$ satisfies
(D1)--(D3) for $\varphi$ and for the identity map of $\fL_k$: (D1) by hypothesis, (D2) and (D3) by
\cref{lem:Lle0}(b). The exhaustive modules are the $\cB$-smooth ones for this family, and they
are smooth, since $(L_{<-d})_k$ contains $V_{\le e}\otimes t^nk[[t]]\,dt$ for $n\ge e+d$. By
\cref{lem:fam-density}(b) for the identity map of $\fL_k$, the induced module
$\Ind_{(L_{<-d})_k}^{\fL_k}k$ is exhaustive; let $\MM^d_k$ be its quotient by its relative defect
submodule (\cref{def:rel-defect}), with generator $\bar v_d$ the image of $\mathbf1$. For a
$k$-module $\mathcal W$ with a $k$-linear action of $\fg$, let $r_d:\mathcal W/\fh_d\mathcal W\to
\coinv{\mathcal W\otimes_k\MM^d_k}{\fg}$ be the map $[w]\mapsto[w\otimes\bar v_d]$, which is well
defined since $[hw\otimes\bar v_d]=-[w\otimes\varphi(h)\bar v_d]=0$ for $h\in\fh_d$. We write
$\Hom_{\fL_k}$ for the $k$-linear maps that commute with the action of $\fL_k$.

Take $k=\C$ and $\fg=\gPQ$ with $\varphi$ the restriction map. Choose a formal coordinate $t$ at
$Q$. Then $\fL_\C=\fL_Q$ and $(L_{<-e})_\C=L_{<-e}$ (\cref{lem:Lle0}(a)). The hypothesis on
$\varphi$ holds by \cref{prop:SA}, and $\fh_e$ is the subalgebra of \cref{def:hd}. Neither the
level-$d$ submodule $Y^{L_{<-d}}$ of a smooth $\fL_Q$-module $Y$ nor
$\mathbb T(\Wb)=\mathbb T_\C(\Wb)$ depends on $t$. Since $K_\C=K_Q$ (see the paragraph after
\cref{def:rel-defect}), the relative $\cV$-modules are the objects of $\Gen_Q$ and $\MM^d=\MM^d_\C$
is the cyclic module $\Mwk_{L_{<-d}}$ of \cref{def:Mwk} with generator $\bar v^d=\bar v_d$. For
$d=0$ the module and generator are $\Mm$ and $\bar v$ (\cref{def:Aminus}).
\end{bpar}

\begin{definition}
\label{def:level-module}
Let $d\ge0$. A pair consisting of a $\cV$-module $M$ at $Q$ and a vector $m$ in its level-$d$
submodule is called a \emph{level-$d$ module} if, for every $Y\in\Gen_Q$, the map $f\mapsto f(m)$
is a bijection $\Hom(M,Y)\to Y^{L_{<-d}}$, where $\Hom$ denotes $\fL_Q$-linear maps.
\end{definition}

A level-$d$ module represents the functor $Y\mapsto Y^{L_{<-d}}$ on $\Gen_Q$, so it is unique up
to a unique isomorphism that preserves the vectors. Since $L_{<-d}$ is open
(\cref{lem:degree-cutoff}), $(\MM^d,\bar v^d)$ is a level-$d$ module, by \cref{prop:U}(a).

\begin{lemma}
\label{lem:levels}
In the situation of \cref{sec:levels-k}, let $d\ge0$, let $\mathcal Y$ be a relative $\cV$-module
(\cref{def:rel-defect}), and let $\mathcal W$ be a $k$-module with a $k$-linear action of $\fg$.
\begin{enumerate}[label=\textup{(\alph*)}]
\item The level-$d$ submodule of $\mathcal Y$ is the set of vectors killed by every mode
  $a_{(n)}$, with $a$ homogeneous, of degree $<-d$; it is also the set of vectors killed by every
  word $a^1_{(n_1)}\cdots a^r_{(n_r)}$, with $r\ge1$ and all $a^i$ homogeneous, of total degree
  $<-d$.
\item The module $\MM^d_k$ is an exhaustive relative $\cV$-module, and $f\mapsto f(\bar v_d)$ is a
  bijection from $\Hom_{\fL_k}(\MM^d_k,\mathcal Y)$ onto the level-$d$ submodule of $\mathcal Y$.
  If an exhaustive relative $\cV$-module $\mathcal M$ and a vector $m$ in its level-$d$ submodule
  are such that $f\mapsto f(m)$ is a bijection from $\Hom_{\fL_k}(\mathcal M,\mathcal Y')$ onto the
  level-$d$ submodule of $\mathcal Y'$ for every exhaustive relative $\cV$-module $\mathcal Y'$,
  then there is a unique isomorphism $\MM^d_k\to\mathcal M$ with $\bar v_d\mapsto m$.
\item The map $r_d$ is natural in $\mathcal W$, and compatible with the $\fL_k$-linear map
  $\MM^{d+1}_k\to\MM^d_k$ with $\bar v_{d+1}\mapsto\bar v_d$ and with
  $\mathcal W/\fh_{d+1}\mathcal W\to\mathcal W/\fh_d\mathcal W$. Suppose that $r_d$ is an
  isomorphism. If $x_1,\dots,x_\ell\in\fL_k$ and $y_1,\dots,y_\ell\in\fg$ are such that
  $\varphi(y_i)-x_i$ kills $x_{i+1}\cdots x_\ell\bar v_d$ for each $i$, then
  $r_d^{-1}[w\otimes x_1\cdots x_\ell\bar v_d]=[(-1)^\ell y_\ell\cdots y_1w]$; such $y_i$ exist for
  all $x_i$.
\end{enumerate}
\end{lemma}

\begin{proof}
(a) The modes of $\mathcal Y$ satisfy \eqref{eq:borcherds} with coefficients in $k$, since its
relative defects vanish. An element of $(L_{<-d})_k$ acts on each vector by a finite
$k$-combination of modes of degree $<-d$, by smoothness, so the level-$d$ submodule is the set
$\mathcal Y_{[d]}$ of vectors killed by all modes of degree $<-d$, where $\mathcal Y_{[f]}$ is
defined in this way for every $f\in\Z$. For words it suffices to show that $b_{(n)}a_{(m)}y=0$ for
$y\in\mathcal Y_{[f]}$ and homogeneous $a,b$ with $\deg b_{(n)}+\deg a_{(m)}<-f$, that is,
$a_{(m)}\mathcal Y_{[f]}\subseteq\mathcal Y_{[f+\deg a_{(m)}]}$; words then follow by induction on
their length. The inclusion is proved by descending induction on $m$, starting from $a_{(m)}y=0$
for $m\ge\wt a+f$, by applying \eqref{eq:borcherds} with indices $(j,m,\wt b+f)$, $j=n-\wt b-f$, to
$y$: the left side vanishes, since each of its modes $(a_{(j+i)}b)_{(m+\wt b+f-i)}$ has degree
$\deg a_{(m)}+\deg b_{(n)}<-f$; the terms $a_{(m+j-i)}b_{(\wt b+f+i)}y$ vanish, since
$b_{(\wt b+f+i)}$ has degree $-f-1-i<-f$; and of the remaining terms $b_{(n-i)}a_{(m+i)}y$ those
with $i\ge1$ vanish by induction.

(b) The module $\MM^d_k$ is a relative $\cV$-module (the paragraph after \cref{def:rel-defect}),
and it is exhaustive as a quotient of the induced module. By Frobenius reciprocity, the
$\fL_k$-linear maps from $\Ind_{(L_{<-d})_k}^{\fL_k}k$ to $\mathcal Y$ correspond to the vectors of
level $d$; such a map commutes with the monomial defect operators, so it maps the relative defect
submodule into $K_k(\mathcal Y)=0$ and factors uniquely through $\MM^d_k$. The last assertion
follows as in the proof of \cref{prop:U}(b), with exhaustive relative $\cV$-modules in place of
the objects of $\Gen_{\Qb}$.

(c) A $\fg$-linear map $h:\mathcal W\to\mathcal W'$ maps $\fh_d\mathcal W$ into $\fh_d\mathcal W'$
and $[w\otimes\bar v_d]$ to $[h(w)\otimes\bar v_d]$; this is naturality. Since
$(L_{<-d-1})_k\subseteq(L_{<-d})_k$ kills $\bar v_d$, (b) gives the map $\MM^{d+1}_k\to\MM^d_k$; it
is $\fg$-linear, so it induces a map of coinvariants, and both composites from
$\mathcal W/\fh_{d+1}\mathcal W$ to $\coinv{\mathcal W\otimes_k\MM^d_k}{\fg}$ send $[w]$ to
$[w\otimes\bar v_d]$. The formula for $r_d^{-1}$ follows by induction on $\ell$, since $x_1$ and
$\varphi(y_1)$ agree on $x_2\cdots x_\ell\bar v_d$ and $[w\otimes\varphi(y)m]=-[yw\otimes m]$ in
the coinvariants. The $y_i$ exist because $\MM^d_k$ is exhaustive and
$\varphi(\fg)+(L_{<-e})_k=\fL_k$ for every $e$.
\end{proof}

\begin{theorem}
\label{thm:degree-cutoff}\label{prop:degree-cutoff}
Let $C$, $\Pb$ and $Q$ be as at the beginning of this subsection, let $\Wb\in\Gen_{\Pb}$, and let
$d\ge0$. The map $r_d:\Wb/\fh_d\Wb\to\coinv{\Wb\otimes\MM^d}{\gPQ}$,
$[w]\mapsto[w\otimes\bar v^d]$, is an isomorphism, natural in $\Wb$ and compatible with the maps
$\MM^{d+1}\to\MM^d$ and $\Wb/\fh_{d+1}\Wb\to\Wb/\fh_d\Wb$.
\end{theorem}

\begin{proof}
Since $L_{<-d}$ is open and $\fh_d=\fh_{L_{<-d}}$, the map $r_d$ is the isomorphism of
\cref{cor:closure-coinv}(a) for $L=L_{<-d}$. Morphisms in $\Gen_{\Pb}$ are $\gPQ$-linear, so
naturality and compatibility are \cref{lem:levels}(c) for $k=\C$ (\cref{sec:levels-k}).
\end{proof}

For a $k$-module $\mathcal W$ with a $k$-linear action of $\fg$, $g\in\fg$ and a $k$-linear form
$\lambda$ on $\mathcal W$, we write $g\lambda$ for the $k$-linear form $(g\lambda)(w)=-\lambda(gw)$.

\begin{lemma}
\label{lem:outgoing}
In the situation of \cref{sec:levels-k}, let $\mathcal W$ be a $k$-module with a $k$-linear action
of $\fg$.
\begin{enumerate}[label=\textup{(\alph*)}]
\item The outgoing module $\mathbb T_k(\mathcal W)$ carries a unique $k$-linear action of $\fL_k$
  in which every vector is killed by some $(L_{<-e})_k$ and $\varphi(g)\lambda=g\lambda$ for
  $g\in\fg$. In it, $(x\lambda)(w)=-\lambda(yw)$ whenever
  $\lambda$ vanishes on $\fh_e\mathcal W$ and $y\in\fg$ satisfies $\varphi(y)-x\in(L_{<-e})_k$.
  The module $\mathbb T_k(\mathcal W)$ is exhaustive, and its level-$e$ submodule is
  $\Hom_k(\mathcal W/\fh_e\mathcal W,k)$. A $\fg$-linear map $h:\mathcal W\to\mathcal W'$ of
  $k$-modules induces an $\fL_k$-linear map $\lambda\mapsto\lambda\circ h$ from
  $\mathbb T_k(\mathcal W')$ to $\mathbb T_k(\mathcal W)$. If $r_e$ is an isomorphism for every
  $e\ge0$, then $\mathbb T_k(\mathcal W)$ is a relative $\cV$-module.
\item For every exhaustive $k$-module $\mathcal Y$ with a $k$-linear action of $\fL_k$, the map
  $f\mapsto\bigl([w\otimes y]\mapsto f(y)(w)\bigr)$ is a bijection
  \[
   \Hom_{\fL_k}\bigl(\mathcal Y,\mathbb T_k(\mathcal W)\bigr)\to
   \Hom_k\bigl(\coinv{\mathcal W\otimes_k\mathcal Y}{\fg},k\bigr),
  \]
  natural in $\mathcal W$ and $\mathcal Y$. If $r_e$ is an isomorphism for every $e\ge0$ and
  $\mathcal Y=\MM^d_k$, it is the bijection of \cref{lem:levels}(b) for $\mathbb T_k(\mathcal W)$
  followed by the inverse of the transpose of $r_d$.
\end{enumerate}
\end{lemma}

\begin{proof}[Sketch]
(a) Put $\mathbb T_e=\Hom_k(\mathcal W/\fh_e\mathcal W,k)$, a submodule of the dual of
$\mathcal W$, on which $\fg$ acts by $(g\lambda)(w)=-\lambda(gw)$. For $\lambda\in\mathbb T_e$ and
$g\in\fg$, (D2) for $\varphi(g)$ gives $e'$ such that $[h,g]\in\fh_e$ for $h\in\fh_{e'}$, and then
$(g\lambda)(hw)=-\lambda([g,h]w)-\lambda(hgw)=0$; so $g\,\mathbb T_e\subseteq\mathbb T_{e'}$, and
$\mathbb T_k(\mathcal W)$ is a $\fg$-submodule that is $\cB$-smooth for the family
$\{(L_{<-e})_k\}$. \Cref{lem:fam-density}(a) gives the action and its uniqueness, the formula, the
levels, and the linearity of $\lambda\mapsto\lambda\circ h$. Now let every $r_e$ be an
isomorphism. For $\lambda\in\mathbb T_e$ define $\kappa_\lambda$ on $\MM^e_k$ by
$\kappa_\lambda(m)(w)=\lambda(r_e^{-1}[w\otimes m])$. If $(L_{<-f})_k$ kills $m$, then
$\kappa_\lambda(m)\in\mathbb T_f$, because $[hw\otimes m]=-[w\otimes\varphi(h)m]=0$ for
$h\in\fh_f$; and $\kappa_\lambda(xm)=x\kappa_\lambda(m)$ for $x\in\fL_k$, by the formula for the
action and a lift of $x$ modulo $(L_{<-f})_k$. Monomial defect operators commute with the
$\fL_k$-linear map $\kappa_\lambda$ and kill $\bar v_e$ (the paragraph after
\cref{def:rel-defect}, \cref{lem:levels}(b)), so they kill $\lambda=\kappa_\lambda(\bar v_e)$.
Hence the generators of the relative defect submodule of the smooth module
$\mathbb T_k(\mathcal W)$ vanish.

(b) The map is well defined because $\varphi(g)$ acts on $\mathbb T_k(\mathcal W)$ by
$(g\lambda)(w)=-\lambda(gw)$. Its inverse sends a $k$-linear form $\mu$ on the coinvariants to
$y\mapsto\mu[\,\cdot\otimes y]$. For $y$ in the level-$e$ submodule this form vanishes on
$\fh_e\mathcal W$, since $\mu[hw\otimes y]=-\mu[w\otimes\varphi(h)y]$; as $\mathcal Y$ is
exhaustive, the inverse takes values in $\mathbb T_k(\mathcal W)$, and it is $\fL_k$-linear by the
formula of (a). For $\mathcal Y=\MM^d_k$ the form attached to $f$ sends $r_d[w]$ to
$f(\bar v_d)(w)$.
\end{proof}

For $k=\C$ and $\Wb\in\Gen_{\Pb}$ every $r_e$ is an isomorphism (\cref{thm:degree-cutoff}), so by
\cref{lem:outgoing}(a) the outgoing module $\mathbb T(\Wb)$ is an exhaustive object of $\Gen_Q$,
with level-$d$ submodule $(\Wb/\fh_d\Wb)^*$, and a morphism $\Wb\to W'^\bullet$ in $\Gen_{\Pb}$
induces a morphism $\mathbb T(W'^\bullet)\to\mathbb T(\Wb)$ in $\Gen_Q$.

\begin{lemma}
\label{lem:outgoing-vacuum}
Let $\Wb\in\Gen_{\Pb}$, and let $P'\in C\setminus(\Pb\cup\{Q\})$. The map
$\lambda\mapsto\lambda(\cdot\otimes\vac_{P'})$ is an isomorphism
$\mathbb T(\Wb\otimes\cV_{P'})\to\mathbb T(\Wb)$ in $\Gen_Q$. It maps the level-$d$ submodule onto
the level-$d$ submodule for every $d$, and it corresponds under \cref{lem:outgoing}(b) to the
isomorphism of \cref{thm:V3}, with $\Pb\cup\{Q\}$ in place of $\Pb$ and the single point $P'$ in
place of $\Qb$.
\end{lemma}

\begin{proof}[Sketch]
Let $\fg'=\cL(C\setminus(\Pb\cup\{Q,P'\}))$, and let $\fh'_d\subseteq\fg'$ be the preimage of
$L_{<-d}$. For $Y\in\Gen_Q$, the map $\iota_{P'}:[w\otimes y]\mapsto[w\otimes\vac_{P'}\otimes y]$ from
$\coinv{\Wb\otimes Y}{\gPQ}$ to $\coinv{\Wb\otimes\cV_{P'}\otimes Y}{\fg'}$ is an isomorphism, by
\cref{thm:V3} for the points $\Pb\cup\{Q\}$, the module $\Wb\otimes Y$ (\cref{lem:tensor-K}) and
the single point $P'$. Let $j:\Wb/\fh_d\Wb\to(\Wb\otimes\cV_{P'})/\fh'_d(\Wb\otimes\cV_{P'})$ be the map
$[w]\mapsto[w\otimes\vac_{P'}]$, and let $r'_d$ be the map of \cref{thm:degree-cutoff} for $\Pb\cup\{P'\}$ and
$\Wb\otimes\cV_{P'}$ (\cref{prop:V2}). Then $r'_d\circ j=\iota_{P'}\circ r_d$, for
$Y=\MM^d$, so $j$ is an isomorphism. The map $\lambda\mapsto\lambda(\cdot\otimes\vac_{P'})$
is the transpose of $j$ on each level. It is $\fL_Q$-linear, because a lift in $\gPQ$ of an
element of $\fL_Q$ is regular at $P'$ and so kills $\vac_{P'}$ (\cref{prop:V2}). Under
\cref{lem:outgoing}(b), both this map composed with $f$ and the transpose of $\iota_{P'}$ applied
to the form of $f$ send $[w\otimes y]$ to $f(y)(w\otimes\vac_{P'})$.
\end{proof}

\begin{remark}
\label{rem:dual-fusion}
Gui and Zhang work on a compact Riemann surface of any genus, with $N$ incoming and $M$ outgoing
points, in the analytic setting with fixed coordinates, for $\N$-graded $V$ with
finite-dimensional weight spaces and admissible $W$ (finitely admissible for the module
structure). Their dual fusion product \cite[Def.~3.7]{GZ} is the direct limit, over the levels
$a$, of the duals of $W$ modulo a truncation, defined through a sheaf whose sections near the
outgoing point are the series of modes of degree $<-a$ \cite[Def.~3.3]{GZ}. For one outgoing
point this truncation is $\fh_aW$, by \cref{lem:H} and the paragraph after it, so their dual fusion product is
$\mathbb T(W)$. The formula in \cref{lem:outgoing}(a) gives its module structure
\cite[Prop.~4.19]{GZ}. The weakly admissible modules of Gui and Zhang \cite[Def.~4.16]{GZ} coincide
with our exhaustive modules. For these modules the universal property of the dual fusion product
\cite[Thm.~4.20]{GZ} is the bijection of \cref{lem:outgoing}(b). Under $C_2$-cofiniteness, and for finitely generated $W$, they prove that it is grading-restricted
\cite[\S\S4.4--4.5]{GZ}; for $C_2$-cofinite $V$ and grading-restricted $W$ its contragredient is
their fusion product; and on the sphere with three points and grading-restricted modules they
identify it with the construction of Huang, Lepowsky, and Zhang \cite[Ex.~1.10]{GZ}. Their
propagation is the insertion of the vacuum, as in \cref{lem:outgoing-vacuum} and
\cref{thm:V3}. For $C_2$-cofinite $V$ and the points $\infty$, $1$, $0$ of $\PP^1$, Tsuchiya and
Wood define the fusion product of $M$ and $N$ as the sum of the generalized eigenspaces of $L(0)$
in the projective limit of quotients $M\otimes N/\mathfrak g^P_k(M\otimes N)$
\cite[(2.80)--(2.82)]{TW}, and show that its level-$k$ quotient is
$M\otimes N/\mathfrak g^P_{k+1}(M\otimes N)$ \cite[Prop.~22]{TW}. In the $z$-trivialization,
$\mathfrak g^P_{k+1}$ consists of the sections whose expansion at $\infty$ has all
components of degree $<-k$. A sum of terms $a\otimes f_a\,dz$, over a homogeneous basis of $V$,
has all components at $\infty$ of degree $<-k$ only if each term has: by \cref{lem:C1}, the
components at $\infty$ of $a\otimes z^n\,dz$ are multiples of $(L(1)^ja)\otimes w^{2\wt a-j-n-2}\,dw$,
$j\ge0$, all of degree $n-\wt a+1$; so in the largest degree attained by a term, the part of the sum
of highest weight comes only from the summands with $j=0$, and these do not cancel, as the $a$ are
linearly independent. By \cref{lem:C1,lem:H}, $\mathfrak g^P_{k+1}$ is $\fh_k$, for $\Pb=\{1,0\}$ and
$Q=\infty$, so these quotients are the spaces $\Wb/\fh_k\Wb$ for $\Wb=M\otimes N$. For $V$ of CFT
type, on $\PP^1$ with the same three points, the contracted tensor product of Liu
\cite[Def.~4.3]{LiuFusion} is, in the same way, $\Wb/\fh_0\Wb$ for $\Wb=M^1\otimes M^2$; it is an
$A(V)$-module when $M^1$ or $M^2$ is generated by its bottom degree \cite[Thm.~4.8]{LiuFusion},
and for strongly rational $V$ and irreducible $M^1,M^2$ it recovers the $P(1)$-tensor product
through generalized Verma modules \cite[Prop.~6.5, Thm.~6.8]{LiuFusion}. \Cref{thm:degree-cutoff} identifies each level $\Wb/\fh_d\Wb$ with a space of coinvariants
in which the level-$d$ module $\MM^d$ is inserted at $Q$, and \cref{lem:levels} describes the
levels by words in the modes. The theorem holds for every $V$ as in \cref{rec:VOA}, with no $C_2$-cofiniteness and with negative
weights allowed, and for every $\cV$-module $\Wb$ at $\Pb$, and it is algebraic and independent
of coordinates. It treats one outgoing point, while Gui and Zhang allow several, and it contains
no finiteness statement.
\end{remark}

\section{Propagation in genus-zero families}
\label{sec:dc}\label{sec:dc-families}

Let $R$ be an arbitrary commutative $\C$-algebra. Consider a smooth proper family of curves of any
genus over $R$ with geometrically connected fibres and pairwise disjoint marked sections. Assume
that at least one marked section is incoming. The arguments for the defect-erasure and
restriction-insertion theorems extend to this family. Propagation of vacua follows as well. In this section we treat the projective line over $R$,
where global coordinates make every construction transparent and where the coinvariants of moving
points carry an explicit flat connection. Over $\C$, insertion of the vacuum at a finite section
(\cref{prop:fam-propagation}) is the case $C=\PP^1$ of propagation of vacua in arbitrary genus
(\cref{thm:V3}).

\subsection{The setting and relative \texorpdfstring{$\cV$}{V}-modules}
\label{sec:fam-setting}

Throughout \cref{sec:dc}, $R$ is a commutative $\C$-algebra, and $z_1,\dots,z_N\in R$,
with $N\ge1$, satisfy $z_i-z_j\in R^\times$ for $i\ne j$. Let $z$ be the coordinate on
$\mathbb A^1_R\subset\PP^1_R$. Call the sections $z=z_1,\dots,z=z_N$ \emph{finite} and let $S$
consist of these sections and $\infty$. Write $S=\Pb\sqcup\{Q\}$, so that $\Pb\ne\emptyset$. At a
finite section $q$ given by $z=z_i$ we use the relative formal coordinate $t_q=z-z_i$. At $\infty$
we use $t_\infty=w=1/z$. The scheme $U_R=\PP^1_R\setminus S$ is affine, with coordinate ring
\[
 A=R[z]\bigl[(z-z_1)^{-1},\dots,(z-z_N)^{-1}\bigr].
\]
Since the differences $z_i-z_j$ are invertible, partial fractions show that the $R$-module $A$ is
spanned by the elements $z^n$, $n\ge0$, and $(z-z_i)^{-n}$, $n\ge1$, $1\le i\le N$. The
\emph{expansion} at $q\in S$ is defined to be the $R$-algebra map $\varepsilon_q:A\to R((t_q))$
given by $f\mapsto f(z_i+t_q)$ if $q$ is $z=z_i$, and by $f\mapsto f(1/w)$ if $q=\infty$; it sends each
$z-z_j$ to an invertible element, and it intertwines $\partial_z$ with $\partial_{t_q}$ at a
finite section and with $-w^2\partial_w$ at $\infty$.

The VOA bundle $\cV$ of $\PP^1$ (\cref{def:log-VOA}) and its connection $\nabla$
(\cref{rec:connection}) pull back to $\PP^1_R$, and we take $\nabla$ to be $R$-linear; we write
$\omega_{\PP^1_R/R}$ for the sheaf of relative differentials. Tensor products of $V$ with $R$-modules are taken
over $\C$. On $\mathbb A^1_R$ the $z$-trivialization (\cref{rec:translated}) identifies $\cV$ with
$V\otimes\cO$ and $\nabla$ with $a\otimes f\mapsto(Ta\otimes f+a\otimes\partial_zf)\,dz$. Near
$\infty$ the $w$-trivialization is related to it by \cref{lem:C1}: with the operators $\Theta(u)$ of
\cref{rec:Theta}, for a variable $u$, the $z$-constant section $a$ is the section
$\Theta(w)a$ in the $w$-trivialization. The operator $\Theta(u)$ preserves each
$V_{\le e}\otimes\C[u,u^{-1}]$, and $\Theta(u)\vac=\vac$. Put
\[
 \fg_R=(V\otimes A\,dz)\big/\nabla(V\otimes A),\qquad
 \fL_{q,R}=\bigl(V\otimes R((t_q))\,dt_q\bigr)\big/\nabla\bigl(V\otimes R((t_q))\bigr)\quad(q\in S),
\]
where $\nabla$ is the connection of \cref{rec:connection} in the $t_q$-trivialization,
$\nabla(a\otimes g)=(Ta\otimes g+a\otimes\partial_{t_q}g)\,dt_q$. These are the chiral Lie algebras
of \cref{def:chiral-lie} for $\PP^1_R$: the sections of $\cV\otimes\omega_{\PP^1_R/R}$ over $U_R$,
and its finite-piece sections over the punctured formal neighbourhood of $q$, modulo
$\nabla$-exact sections, written in the $z$- and $t_q$-trivializations. They are Lie algebras over $R$, with
brackets represented by \eqref{eq:bk}, and the maps $\varphi_q$ defined next are well-defined Lie
maps; this is proved in \cref{lem:fam-inputs}(a) below. Let
$\varphi_q:\fg_R\to\fL_{q,R}$ be the expansion at $q$, read in the $t_q$-trivialization:
\[
 \varphi_q(a\otimes f\,dz)=a\otimes\varepsilon_q(f)\,dt_q\quad(q\text{ finite}),\qquad
 \varphi_\infty(a\otimes f\,dz)=-\Theta(w)a\otimes w^{-2}\varepsilon_\infty(f)\,dw,
\]
and put $\varphi=\varphi_Q$. For $d\ge0$ let
$(L_{<-d})_R\subseteq\fL_{Q,R}$ be the image of
$\sum_{e\in\Z}V_{(e)}\otimes t_Q^{e+d}R[[t_Q]]\,dt_Q$, the subalgebra of \cref{lem:Lle0}(b) in the
variable $t_Q$, and, when $Q$ is a finite section, let
$(L_{\mathrm{vac}})_R$ be the image of $V\otimes R[[t_Q]]\,dt_Q$. For an $R$-submodule
$L\subseteq\fL_{Q,R}$ put $\fh_{L,R}=\varphi^{-1}(L)$, and put $\fh_{d,R}=\fh_{(L_{<-d})_R,R}$.

In the variable $t_q$, $\fL_{q,R}$ is the Lie algebra $\fL_R$ of \cref{sec:base-ring}. Smooth actions of $\fL_{q,R}$, their modes
$a_{(n)}$ and the series $Y_q(a,t)x=\sum_na_{(n)}x\,t^{-n-1}$ are those of \cref{sec:base-ring}, in
$t_q$; for a weak module $M$, the formula $\rho_q(a\otimes g\,dt_q)=\sum_ng_n\,a_{(n)}$ makes
$R\otimes_\C M$ a smooth $\fL_{q,R}$-module (\cref{sec:base-ring,lem:fam-inputs}). For an $R$-module $\mathcal W$ with commuting smooth actions of the
$\fL_{q,R}$, $q\in\Pb$, and an $R$-module $\mathcal X$ with a smooth action of $\fL_{Q,R}$, the Lie
algebra $\fg_R$ acts on $\mathcal W$ by $\sum_{q\in\Pb}\rho_q\circ\varphi_q$ and on
$\mathcal W\otimes_R\mathcal X$ by $\sum_{q\in S}\rho_q\circ\varphi_q$.

For $R=\C$ these are the objects of \cref{def:chiral-lie,def:smooth,def:coinvariants} for $C=\PP^1$
and the points $z_i$ and $\infty$, written in the coordinates $t_q$
(\cref{rec:translated,lem:C1}), and $(L_{<-d})_\C$ is the subalgebra of \cref{lem:degree-cutoff} at $Q$; when $Q$ is a finite
section, $(L_{\mathrm{vac}})_\C$ is the vacuum subalgebra $L_{\mathrm{vac}}(Q)$ of \cref{def:Avac}.
For $R=\C$ we write $\fL_Q$, $L_{<-d}$ and $L_{\mathrm{vac}}$ for $\fL_{Q,\C}$, $(L_{<-d})_\C$ and
$(L_{\mathrm{vac}})_\C$. The modules $\Mt_{L_{<-d}}$ and $\MM^d$, with generator $\bar v^d$,
are those of \cref{def:Mwk,sec:levels-k}.

For $c\in V$ and a coefficient $g$ we write $Y(c\otimes g,h)=g\,Y(c,h)$.

\begin{lemma}
\label{lem:fam-infty}
Let $\Theta(u)$ be as in \cref{rec:Theta}, for a variable $u$, and let $a,b\in V$ and $j\in\Z$.
\begin{enumerate}[label=\textup{(\alph*)}]
\item The identities $\Theta(u)\Theta(u^{-1})=\id$ and
  $(T+\partial_u)\Theta(u)a=-u^{-2}\,\Theta(u)Ta$ hold on $V\otimes\C[u,u^{-1}]$.
\item In $V\otimes\C[u,u^{-1}]$,
  \[
   \Theta(u)\bigl(a_{(j)}b\bigr)=-\Res_h\Bigl[\Bigl(\frac1{u+h}-\frac1u\Bigr)^{\!j}(u+h)^{-2}\,
   Y\bigl(\Theta(u+h)a,h\bigr)\Theta(u)b\Bigr]dh,
  \]
  where the functions of $u+h$ are expanded in nonnegative powers of $h$.
\end{enumerate}
\end{lemma}

\begin{proof}[Sketch]
(a) The first identity follows from $c^{L(0)}L(1)c^{-L(0)}=c^{-1}L(1)$. For the second, the
Virasoro relations give $T\,e^{\lambda L(1)}=e^{\lambda L(1)}(T-2\lambda L(0)+\lambda^2L(1))$;
apply this with $\lambda=u^{-1}$ to $\Theta(u)a=(-1)^ku^{2k}e^{u^{-1}L(1)}a$, for $a\in V_{(k)}$,
and differentiate in $u$: the terms with $L(0)$ and $L(1)$ cancel.

(b) On $\PP^1$ let $y$ be a coordinate and $u=1/y$, and take the formal coordinates $t=y-y(q)$
and $t'=u-u(q)$ at a point $q$ with $y(q)\ne0,\infty$. By \cref{lem:C1}, a $t$-constant section
$c$ is the section $\Theta(u)c$ in the $t'$-trivialization. The diagonal product (\cref{def:B})
of the test $a\boxtimes b\otimes(t_1-t_2)^j\,dt_1dt_2$, with $a$ and $b$ taken $t$-constant, is
$(a_{(j)}b)\otimes dt=-u^{-2}\,\Theta(u)(a_{(j)}b)\otimes du$ when computed in $t$. In $t'$, with
$u_i=u(q)+t'_i$, the test is
$\Theta(u_1)a\boxtimes\Theta(u_2)b\otimes(u_1^{-1}-u_2^{-1})^ju_1^{-2}u_2^{-2}\,dt'_1dt'_2$, and its
diagonal product is $u^{-2}$ times the residue in the statement, tensored with $du$. By
\cref{lem:E} the two agree, and $V\otimes\C[u,u^{-1}]$ embeds in $V\otimes\C[[t']]$.
\end{proof}

For $q\in S$ and an $R$-module $X$ with a smooth $R$-linear action of $\fL_{q,R}$, the
\emph{relative defect submodule} $K_{q,R}(X)$ of $X$ at $q$ and the \emph{monomial defect
operators} at $q$ are those of \cref{def:rel-defect} and the paragraph after it, for $k=R$ and
the variable $t_q$. For commuting smooth actions at several sections, the operators
$\rho_s(y)$, $y\in\fL_{s,R}$, $s\ne q$, commute with the modes at $q$; so they commute with the
monomial defect operators at $q$ and preserve $K_{q,R}(X)$, and $\sum_qK_{q,R}(X)$ is stable under
all the $\fL_{q,R}$.

\begin{lemma}
\label{lem:fam-inputs}
Let $R$ be a commutative $\C$-algebra, let $z_1,\dots,z_N\in R$, with $N\ge1$, satisfy
$z_i-z_j\in R^\times$ for $i\ne j$, and write the set $S$ of sections $z=z_i$ and $\infty$ of
$\PP^1_R$ as $S=\Pb\sqcup\{Q\}$. With the notation of \cref{sec:fam-setting}, the following hold.
\begin{enumerate}[label=\textup{(\alph*)}]
\item The spaces $\fg_R$ and $\fL_{q,R}$ are Lie algebras over $R$, with brackets represented by
  \eqref{eq:bk} in the variables $z$ and $t_q$, and every $\varphi_q$ is a well-defined
  $R$-linear Lie map. For a weak module $M$ the module $R\otimes_\C M$ of \cref{sec:fam-setting} is a smooth
  $\fL_{q,R}$-module, and the actions of $\fg_R$ in \cref{sec:fam-setting} are Lie actions. For a map
  $R\to R'$ of commutative $\C$-algebras, with the images of the $z_i$ in $R'$, the natural map
  $\fg_R\otimes_RR'\to\fg_{R'}$ is an isomorphism compatible with the maps $\varphi_q$.
\item Let $q\in S$, and let $x\in\fL_{q,R}$ have a representative in
  $V_{\le e}\otimes R((t_q))\,dt_q$. For every $k$ there is $g\in\fg_R$ such that
  $\varphi_q(g)-x$ lies in the image of $V_{\le e}\otimes t_q^kR[[t_q]]\,dt_q$. For $d\ge0$,
  $(L_{<-d})_R$ is a Lie subalgebra of $\fL_{Q,R}$ that contains $(L_{<-d-1})_R$, and
  $\varphi(\fg_R)+(L_{<-d})_R=\fL_{Q,R}$. If $x\in\fL_{Q,R}$ has a representative in
  $V_{\le e}\otimes t_Q^{-m}R[[t_Q]]\,dt_Q$ and $D=\max(e+m-1,0)$, then
  $[x,(L_{<-d-D})_R]\subseteq(L_{<-d})_R$ for every $d\ge0$. The natural map
  $R\otimes_\C\fL_Q\to\fL_{Q,R}$ induces an isomorphism
  $R\otimes_\C(\fL_Q/L_{<-d})\to\fL_{Q,R}/(L_{<-d})_R$, compatible with every map of
  commutative $\C$-algebras $R\to R'$.
\end{enumerate}
\end{lemma}

\begin{proof}[Sketch]
(a) In the $z$- and $t_q$-trivializations, $\fg_R$ and $\fL_{q,R}$ are
$\operatorname{Lie}(V,A)$ and $\operatorname{Lie}(V,R((t_q)))$ for the $R$-linear derivations
$\partial_z$ and $\partial_{t_q}$ (\cref{thm:lie} and the paragraph after it), whose brackets are
bilinear over $\ker\partial\supseteq R$; and at a finite section $\varepsilon_q$ intertwines them,
so $\varphi_q$ is a Lie map (the paragraph after \cref{thm:lie}). At $\infty$,
\cref{lem:fam-infty}(a) and
$\partial_w\varepsilon_\infty(f)=-w^{-2}\varepsilon_\infty(\partial_zf)$ show that
$\varphi_\infty$ maps $\nabla$-exact elements to $\nabla$-exact elements. For fixed $a,b\in V$,
the failure of $\varphi_\infty$ to preserve \eqref{eq:bk} on $a\otimes f\,dz$ and $b\otimes g\,dz$
has the form $\sum_kc_k\,\varepsilon_\infty(\partial_z^kf)\,\varepsilon_\infty(g)\,dw$, with
finitely many $c_k\in V\otimes\C[w,w^{-1}]$ that depend only on $a$ and $b$. The same $c_k$
occur for $R=\C$ and $f,g\in\C[z,z^{-1}]$, where the sum vanishes because the representative
\eqref{eq:bk} does not depend on the trivialization (\cref{thm:lie}); taking $g=1$ and
$f=1,z,z^2,\dots$ gives $c_k=0$. The statement on $R\otimes_\C M$ is in \cref{sec:base-ring}. For $R\to R'$, the ring $A\otimes_RR'$ is the ring $A$ of
\cref{sec:fam-setting} over $R'$, and $\fg_R$ is a cokernel.

(b) The ring $A$ contains an invertible element $v$ with
$\varepsilon_q(v)=t_q\cdot(\text{a unit of }R[[t_q]])$, namely $z-z_i$ at $z=z_i$ and
$(z-z_1)^{-1}$ at $\infty$; so Laurent polynomials in $v$ approximate every element of
$R((t_q))$ to any order. This gives the first assertion, at $\infty$ together with the fact that
$a\otimes h\mapsto-\Theta(w)a\otimes w^{-2}h$ is an automorphism of $V_{\le e}\otimes R((w))$ that
lowers the order in $w$ by a bounded amount. The subalgebra $(L_{<-d})_R$ is that of
\cref{lem:Lle0}(b) in the variable $t_Q$, which gives the assertions on it and the bracket
estimate, and the first assertion with $k\ge e+d$ gives $\varphi(\fg_R)+(L_{<-d})_R=\fL_{Q,R}$.
With $t=t_Q$, $F_{d+1}(R)$ as in \cref{lem:Lle0}(b) and
$E_d(R)=\sum_eV_{(e)}\otimes t^{e+d+1}R[[t]]$, the quotient $\fL_{Q,R}/(L_{<-d})_R$ is the cokernel
of the map induced by $\nabla$ from $(V\otimes R((t)))/E_d(R)$ to $(V\otimes R((t))\,dt)/F_{d+1}(R)$,
since $\nabla$ preserves degree (\cref{sec:log}); this map is obtained by applying the exact
functor $R\otimes_\C-$ to the map for $R=\C$.
\end{proof}

\begin{definition}
\label{def:rel-module}
Let $R$ be a commutative $\C$-algebra and fix $N\ge1$. Choose $z_1,\dots,z_N\in R$ such that
$z_i-z_j\in R^\times$ for $i\ne j$. Let $S$ consist of the sections $z=z_i$ and $\infty$ of
$\PP^1_R$ and fix $S'\subseteq S$. Let $X$ be an $R$-module with commuting smooth $R$-linear
actions of the Lie algebras $\fL_{q,R}$ for $q\in S'$ (\cref{sec:fam-setting}). We call $X$ a
\emph{relative $\cV$-module at $S'$} if its relative defect submodule at $q$
(\cref{def:rel-defect}) vanishes for every $q\in S'$.
\end{definition}

A relative $\cV$-module at $\{q\}$ is a relative $\cV$-module of \cref{def:rel-defect}, in $t_q$;
for $R=\C$ a relative $\cV$-module at $S'$ is an object of $\Gen_{S'}$ (the paragraph after
\cref{def:rel-defect}). For weak modules $M_q$, $q\in\Pb$, the module
$R\otimes_\C\bigotimes_{q\in\Pb}M_q$, with $\fL_{q,R}$ acting on the factor $M_q$ as in
\cref{sec:fam-setting}, is a relative $\cV$-module at $\Pb$.

\paragraph{Residues and expansions.}
\label{sec:fam-curve}

For an $R$-module $H$ and $q\in S$ we write again $\varepsilon_q$ for the map $A\otimes_RH\to H((t_q))$ induced by the expansion at $q$, and for $\phi\in H((t_q))$ and
$g\in A$ (\cref{sec:fam-setting}) we put
\[
 \langle\phi,g\rangle_q=\Res_{t_q}\phi\,\varepsilon_q(g)\,dt_q\quad(q\text{ finite}),\qquad
 \langle\phi,g\rangle_\infty=-\Res_w\phi\,\varepsilon_\infty(g)\,w^{-2}\,dw.
\]

\begin{lemma}
\label{lem:fam-curve}
Let $R$ be a commutative $\C$-algebra, let $z_1,\dots,z_N\in R$, with $N\ge1$, satisfy
$z_i-z_j\in R^\times$ for $i\ne j$, let $S$ be the set of sections $z=z_i$ and $\infty$ of
$\PP^1_R$, and let $H$ be an $R$-module.
\begin{enumerate}[label=\textup{(\alph*)}]
\item \emph{(Identity principle on $\PP^1_R$.)} For every $q\in S$ the map
  $\varepsilon_q:A\otimes_RH\to H((t_q))$ is injective, and so is the map
  $A[z^{-1}]\otimes_RH\to H((w))$ induced by the expansion at $\infty$.
\item \emph{(Residue theorem on $\PP^1_R$.)} For $f\in A\otimes_RH$ and $g\in A$,
  $\sum_{q\in S}\langle\varepsilon_q(f),g\rangle_q=0$.
\item \emph{(Strong residue theorem on $\PP^1_R$; cf.\ SR of \cref{sec:curve-facts}.)} Let $\phi_q\in H((t_q))$, $q\in S$, be such that
  $\sum_{q\in S}\langle\phi_q,g\rangle_q=0$ for every $g\in A$. Then there is a unique
  $f\in A\otimes_RH$ with $\varepsilon_q(f)=\phi_q$ for every $q\in S$.
\end{enumerate}
\end{lemma}

\begin{proof}[Sketch]
(a) The module $A\otimes_RH$ is the localization of $H[z]$ at $D=\prod_i(z-z_i)$, so the claim
is that a polynomial $h\in H[z]$ with $h(z_i+t)=0$, or with $h(1/w)=0$, is zero; for $A[z^{-1}]$
replace $D$ by $zD$.
(b) It suffices to take $g=1$ and $f=f_0\otimes\eta$, with $\eta\in H$ and $f_0$ one of the elements
$z^n$, $(z-z_i)^{-n}$ that span $A$. Nonzero terms occur only for $f_0=(z-z_i)^{-1}$: the term
at $z=z_i$ is $1$ and the term at $\infty$ is $-1$.
(c) Uniqueness is (a). Let $f_0\in A\otimes_RH$ be the sum of the principal parts of the $\phi_q$
at the finite sections and of the part of $\phi_\infty$ in nonpositive powers of $w$. The series
$\psi_q=\phi_q-\varepsilon_q(f_0)$ lie in $H[[t_q]]$ for $q$ finite and in $wH[[w]]$ for
$q=\infty$, and by (b) they pair to zero with every $g\in A$. Pairing with $(z-z_i)^{-n}$,
$n\ge1$, gives the coefficient of $t^{n-1}$ in $\psi_{z_i}$; then pairing with $z^n$, $n\ge0$,
gives the coefficient of $w^{n+1}$ in $\psi_\infty$, up to sign. So all $\psi_q$ vanish.
\end{proof}

\subsection{Defect erasure over a base ring}
\label{sec:fam-transfer}

\begin{proposition}
\label{prop:fam-transfer}
Let $R$ be a commutative $\C$-algebra, let $z_1,\dots,z_N\in R$, with $N\ge1$, satisfy
$z_i-z_j\in R^\times$ for $i\ne j$, and let $S$ be the set of sections $z=z_i$ and $\infty$ of
$\PP^1_R$. Let $X$ be an $R$-module with commuting smooth $R$-linear actions
$\rho_q$ of the Lie algebras $\fL_{q,R}$, $q\in S$, and let $\fg_R$ (\cref{sec:fam-setting}) act on $X$ by
$\rho=\sum_{q\in S}\rho_q\circ\varphi_q$. Suppose that $K_{p,R}(X)=0$ for some $p\in S$. Then
$K_{q,R}(X)\subseteq\fg_RX$ for every $q\in S$, and the quotient map induces an isomorphism
$X/\fg_RX\to\coinv{X/\sum_{q\in S}K_{q,R}(X)}{\fg_R}$.
\end{proposition}

\begin{proof}[Sketch]
We follow the proof of \cref{thm:transfer} with two changes. In place of a functional we apply the
quotient map $\pi:X\to H:=X/\fg_RX$ to each coefficient of a series. We use \cref{lem:fam-curve} in
place of the facts of \cref{sec:curve-facts}. For
$c=\sum_ic_i\otimes g_i\in V\otimes\C[w,w^{-1}]$ write
$Y_\infty(c,w)x=\sum_ig_i(w)\,Y_\infty(c_i,w)x$.

\emph{Step 1 (one-point functions).} For $x\in X$ and $c\in V$ there is a unique
$f_c(x)\in A\otimes_RH$ with $\varepsilon_q(f_c(x))=\pi(Y_q(c,t_q)x)$ for $q$ finite and
$\varepsilon_\infty(f_c(x))=\pi(Y_\infty(\Theta(w)c,w)x)$. This is \cref{lem:fam-curve}(c): the
pairings of these series with $g\in A$ sum to $\pi(\rho(c\otimes g\,dz)x)=0$. We extend $f_c(x)$
to $c\in V\otimes\C[z,z^{-1}]$ linearly over the coefficients. For $c,b\in V$ and $g\in A$,
\[
 f_b\bigl(\rho(c\otimes g\,dz)x\bigr)=-\sum_{k\ge0}\frac1{k!}\,\partial_z^kg\;f_{c_{(k)}b}(x);
\]
by \cref{lem:fam-curve}(a) this is checked on expansions at one finite section $s$, where, since
$\pi\circ\rho(\sigma)=0$ for $\sigma\in\fg_R$ and the actions at the other sections commute with
$Y_s$, it is the commutator formula \eqref{eq:commutator}.

\emph{Step 2 (two-point functions).} Let $A_1$ and $A_2$ be the ring $A$ written in variables
$\zeta_1$ and $\zeta_2$, and put $A_{12}=A_1\otimes_RA_2$,
$A_\Delta=A_{12}[(\zeta_1-\zeta_2)^{-1}]$ and $H_2=A_2\otimes_RH$. Apply the construction of
\cref{sec:fam-setting} over $A_2$ with variable $\zeta_1$. The finite sections $z_1,\dots,z_N$ give
the ring $A_{12}$. Adding the finite section $\zeta_2$ gives $A_\Delta$. Let $\varepsilon^{(1)}_q$ be the expansions in the
first variable at the sections $q\in S$, and $\varepsilon_\Delta$ the expansion at
$\zeta_1=\zeta_2$, in the variable $h=\zeta_1-\zeta_2$; elements of $A\otimes_RH$ are regarded as
elements of $H_2$, with $\zeta_2$ for $z$. Fix $a,b\in V$ and $x\in X$, choose $\ell$ with
$a_{(k)}b=0$ for $k\ge\ell$, and put
$\Lambda=\sum_{k<\ell}(\zeta_1-\zeta_2)^{-k-1}f_{a_{(k)}b}(x)$. There is a unique
$r=r_{a,b}(x)\in A_\Delta\otimes_RH$ with $r-\Lambda\in A_{12}\otimes_RH$ and the following
expansions in the first variable. At each finite section $q$ we have
$\varepsilon^{(1)}_q(r)=\sum_mf_b(a_{(m)}x)\,t_q^{-m-1}$ with modes taken at $q$. At $\infty$ the
expansion is the corresponding series built from $Y_\infty(\Theta(w)a,w)x$. This is
\cref{lem:fam-curve}(c) over $A_2$, with the module $H_2$, for these series minus the expansions
of $\Lambda$: the hypothesis holds by the identity of Step~1 and by \cref{lem:fam-curve}(b) over
$A_2$ for the sections $S$ and $\zeta_1=\zeta_2$, applied to $\Lambda g$ with $g\in A_{12}$. We
extend $r_{a,b}(x)$ to $a\in V\otimes\C[\zeta_1,\zeta_1^{-1}]$ and
$b\in V\otimes\C[\zeta_2,\zeta_2^{-1}]$ linearly over the coefficients, and put
\[
 \mathsf A_j(a,b)=\Res_hh^j\varepsilon_\Delta\bigl(r_{a,b}(x)\bigr)\,dh-f_{a_{(j)}b}(x)
 \in A\otimes_RH\qquad(j\in\Z),
\]
which vanishes for $j\ge0$; we extend $\mathsf A_j$ $\C[z,z^{-1}]$-bilinearly to
$V\otimes\C[z,z^{-1}]$.

\emph{Step 3 (defects at a finite section).} Let $s$ be a finite section, say $z=z_s$, put
$u_k=\zeta_k-z_s$, and let $e_s$ be the $R$-algebra map from $A_\Delta$ to
$\cR_R=R[[u_1,u_2]][u_1^{-1},u_2^{-1},(u_1-u_2)^{-1}]$ with $\zeta_k\mapsto z_s+u_k$. With the
expansions $\iota_{12}$, $\iota_{21}$, $\iota_{20}$ defined before \cref{lem:iterated}, over $R$, expanding at
$s$ in the first variable and then in the second is $\iota_{21}\circ e_s$, and
$\varepsilon_\Delta$ followed by the expansion at $s$ is $\iota_{20}\circ e_s$.
So $\iota_{21}e_s(r)=\sum_{m,n}\pi(b_{(n)}a_{(m)}x)u_1^{-m-1}u_2^{-n-1}$, with modes at $s$, and,
as in Step~4 of the proof of \cref{thm:transfer},
$\iota_{12}e_s(r)=\sum_{m,n}\pi(a_{(m)}b_{(n)}x)u_1^{-m-1}u_2^{-n-1}$. For $j,m,n\in\Z$ let
$\delta x$ be the first vector of \cref{def:rel-defect} at $s$. The identity of \cref{lem:LL}
over $R$, applied to the element $u_1^m(u_1-u_2)^je_s(r)$ of $\cR_R\otimes_RH$,
together with Step~1 for the first sum of \cref{def:rel-defect} and the expansion of
$(\zeta_2-z_s+h)^m$ in powers of $h$, gives a finite sum
\begin{equation}
\label{eq:fam-defect}
 \pi(\delta x)=-\Res_{u_2}u_2^n\,
 \varepsilon_s\Bigl(\sum_{i\ge0}\binom mi(\zeta_2-z_s)^{m-i}\,\mathsf A_{j+i}(a,b)\Bigr).
\end{equation}

\emph{Step 4 (the section $\infty$).} Let $w_k=1/\zeta_k$ and $h'=w_1-w_2$. Put
$r'_{a,b}=r_{\Theta(\zeta_1)a,\Theta(\zeta_2)b}(x)\in A_\Delta[\zeta_1^{-1},\zeta_2^{-1}]\otimes_RH$ and
$f'_c(y)=f_{\Theta(z)c}(y)$. The element $r'_{a,b}$ is a finite combination of elements
$r_{a_i,b_l}(x)$ with coefficients in $\C[\zeta_1^{\pm1},\zeta_2^{\pm1}]$, so
$(w_1-w_2)^{\ell'}r'_{a,b}$ has no pole along $w_1=w_2$ for an exponent $\ell'$ large. By \cref{lem:fam-infty}(a),
$\varepsilon_\infty(f'_c(y))=\pi(Y_\infty(c,w)y)$ and
$\varepsilon^{(1)}_\infty(r'_{a,b})=\sum_mf'_b(a_{(m)}x)w_1^{-m-1}$, with modes at $\infty$. Let
$\varepsilon'_\Delta:A_\Delta[\zeta_1^{-1},\zeta_2^{-1}]\to A_2[\zeta_2^{-1}]((h'))$ be the
$A_2[\zeta_2^{-1}]$-algebra map with $\zeta_1\mapsto(w_2+h')^{-1}$, and put
$\mathsf A'_j(a,b)=\Res_{h'}h'^j\varepsilon'_\Delta(r'_{a,b})\,dh'-f'_{a_{(j)}b}(x)$, an element of
$A[z^{-1}]\otimes_RH$ that vanishes for $j$ large. The argument of Step~3, in the variables $w_1$
and $w_2$, shows that, for the first vector $\delta'x$ of \cref{def:rel-defect} at $\infty$,
\begin{equation}
\label{eq:fam-defect-infty}
 \pi(\delta'x)=-\Res_ww^n\,
 \varepsilon_\infty\Bigl(\sum_{i\ge0}\binom miz^{i-m}\,\mathsf A'_{j+i}(a,b)\Bigr),
\end{equation}
a finite sum. The substitution $h\mapsto(w_2+h')^{-1}-w_2^{-1}$ carries $\varepsilon_\Delta$ to
$\varepsilon'_\Delta$, and residues are invariant under it.
With this and $dw_1=-\zeta_1^{-2}d\zeta_1$, \cref{lem:fam-infty}(b) for $u=\zeta_2$ expresses $\mathsf A'_j(a,b)$ as a finite sum
of terms $\mathsf A_{j+k}(a',b')$, $k\ge0$, with coefficients in $\C[z,z^{-1}]$, in which the terms
with $k=0$ sum to $(-1)^{j+1}z^{-2j-2}\,\mathsf A_j(\Theta(z)a,\Theta(z)b)$. Since $\Theta(z)$ is
invertible and $A\otimes_RH\to A[z^{-1}]\otimes_RH$ is injective (\cref{lem:fam-curve}(a)),
descending induction on $j$ shows that all $\mathsf A_j(a,b)$ vanish if and only if all
$\mathsf A'_j(a,b)$ vanish.

\emph{Step 5 (conclusion).} If $p<\infty$, then \eqref{eq:fam-defect} at $s=p$ with $m=0$ and
$K_{p,R}(X)=0$ give $\varepsilon_p(\mathsf A_j(a,b))=0$, hence $\mathsf A_j(a,b)=0$ by
\cref{lem:fam-curve}(a), for all $a$, $b$, $j$ and $x$; if $p=\infty$, the same holds for
$\mathsf A'_j(a,b)$. By Step~4 all $\mathsf A_j(a,b)$ and $\mathsf A'_j(a,b)$ vanish, and then
\eqref{eq:fam-defect} and \eqref{eq:fam-defect-infty} show that $\pi$ kills the first vector of
\cref{def:rel-defect} at every section. For the second vector at $q\ne p$, argue as in Step~7 of the proof of \cref{thm:transfer}, with
$\vac\otimes g\,dz\in\fg_R$ for some $g\in A$ equal to $(z-z_i)^{-1}$ up to sign or to a
difference of two such elements, which acts by $\vac_{(-1)}$ at $q$ minus $\vac_{(-1)}$ at $p$
(\cref{sec:base-ring}). Finally,
$K_{q,R}(X)$ is spanned by the vectors $\rho_q(y_1)\cdots\rho_q(y_k)\delta x$ with $\delta$ a
monomial defect operator at $q$, and $\pi$ kills them by the induction on $k$ of Step~8 of the
proof of \cref{thm:transfer}, with $\pi$ in place of $\lambda$, \cref{lem:fam-inputs}(b) in place
of SA, and the commutation of the actions at the other sections with $\delta$
(\cref{sec:fam-setting}) in place of \cref{prop:C1}.
\end{proof}

\subsection{Propagation over a base ring}
\label{sec:fam-propagation}

By \cref{lem:fam-inputs}(b), the maps $\varphi:\fg_R\to\fL_{Q,R}$ and
$R\otimes_\C\fL_Q\to\fL_{Q,R}$, for which $\fh_{(L_{<-e})_R}=R\otimes_\C L_{<-e}$, satisfy the
hypothesis of \cref{sec:levels-k}; so the family $\{(L_{<-e})_R:e\ge0\}$ satisfies (D1)--(D3) for
both, and a $\cB$-smooth $\fL_{Q,R}$-module is smooth.

Enveloping algebras and induced modules over $\fL_{Q,R}$ and $\fg_R$ are taken over $R$. For a
Lie subalgebra $L\subseteq\fL_{Q,R}$ over $R$ that contains some $(L_{<-d'})_R$, the induced module
$\Ind_L^{\fL_{Q,R}}R$ is $\cB$-smooth, hence smooth, by \cref{lem:fam-density}(b) applied to
$\varphi$ and this family. We write $\Mwk_{L,R}$ for its quotient by
its relative defect submodule at $Q$ (\cref{def:rel-defect}), with generator $\bar v_L$ the
image of $\mathbf1$.

\begin{proposition}
\label{prop:fam-propagation}
Let $R$ be a commutative $\C$-algebra, let $z_1,\dots,z_N\in R$, with $N\ge1$, satisfy
$z_i-z_j\in R^\times$ for $i\ne j$, and write the set $S$ of sections $z=z_i$ and $\infty$ of
$\PP^1_R$ as $S=\Pb\sqcup\{Q\}$. Let $\mathcal W$ be an $R$-module with an $R$-linear action of
$\fg_R$ (\cref{sec:fam-setting}), for instance a relative $\cV$-module at $\Pb$ (\cref{def:rel-module}), and let $d\ge0$.
\begin{enumerate}[label=\textup{(\alph*)}]
\item Let $L\subseteq\fL_{Q,R}$ be a Lie subalgebra over $R$ that contains some $(L_{<-d'})_R$.
  The map
  \[
   \alpha_L:\mathcal W/\fh_{L,R}\mathcal W\to\coinv{\mathcal W\otimes_R\Ind_L^{\fL_{Q,R}}R}{\fg_R},
   \qquad[w]\mapsto[w\otimes\mathbf1],
  \]
  is an isomorphism of $R$-modules. The induced module is spanned by the words
  $\varphi(y_1)\cdots\varphi(y_\ell)\mathbf1$ with $y_i\in\fg_R$, and
  $\alpha_L^{-1}[w\otimes\varphi(y_1)\cdots\varphi(y_\ell)\mathbf1]=[(-1)^\ell y_\ell\cdots y_1w]$.
  The module $\Mwk_{L,R}$ is a
  relative $\cV$-module at $Q$. If $\mathcal W$ is a relative $\cV$-module at $\Pb$, then
  \[
   \mathcal W/\fh_{L,R}\mathcal W\to\coinv{\mathcal W\otimes_R\Mwk_{L,R}}{\fg_R},
   \qquad[w]\mapsto[w\otimes\bar v_L],
  \]
  is an isomorphism of $R$-modules, with inverse
  $[w\otimes\varphi(y_1)\cdots\varphi(y_\ell)\bar v_L]\mapsto[(-1)^\ell y_\ell\cdots y_1w]$.
\item The module $R\otimes_\C\MM^d$ carries a unique $R$-linear action of $\fL_{Q,R}$
  that extends the action of $\fL_Q$ and in which every vector is killed by some
  $(L_{<-f})_R$. With it, $R\otimes_\C\MM^d$ is a relative $\cV$-module at $Q$, and
  $\bar v_L\mapsto1\otimes\bar v^d$ identifies $\Mwk_{L,R}$, for $L=(L_{<-d})_R$, with
  it. The map
  \[
   r_{d,R}:\mathcal W/\fh_{d,R}\mathcal W\to
   \coinv{\mathcal W\otimes_R(R\otimes_\C\MM^d)}{\fg_R},\qquad
   [w]\mapsto[w\otimes1\otimes\bar v^d],
  \]
  is surjective, and it is an isomorphism if $\mathcal W$ is a relative $\cV$-module at $\Pb$.
  The $R$-module $\fh_{d,R}$ is a direct summand of $\fg_R$. Let $R\to R'$ be a map of
  commutative $\C$-algebras, and use the images of the $z_i$ in $R'$. Then
  $\fh_{d,R}\otimes_RR'=\fh_{d,R'}$, and the formation of $r_{d,R}$, of its source and of its
  target commutes with $\otimes_RR'$.
\end{enumerate}
When $Q$ is a finite section, statement \textup{(b)} holds with $(L_{\mathrm{vac}})_R$,
$R\otimes_\C V$ and $1\otimes\vac$ in place of $(L_{<-d})_R$, $R\otimes_\C\MM^d$ and
$1\otimes\bar v^d$; here $\fL_{Q,R}$ acts on $R\otimes_\C V$ by the modes of $V$ in $t_Q$.
\end{proposition}

\begin{proof}[Sketch]
(a) By \cref{lem:fam-density}(b), applied to $\varphi$ and the family $\{(L_{<-e})_R\}$, the map
$\Ind(\varphi):\Ind_{\fh_{L,R}}^{\fg_R}R\to\Ind_L^{\fL_{Q,R}}R$ is an isomorphism of
$\fg_R$-modules, and the target, which we write $\Mt$, is smooth; so \cref{thm:core}, over $R$,
gives $\alpha_L$, the spanning words and the inverse. The quotient $\Mwk_{L,R}$ is a relative $\cV$-module at $Q$ (the paragraph after
\cref{def:rel-defect}). If $\mathcal W$ is a relative $\cV$-module at $\Pb$, put
$X=\mathcal W\otimes_R\Mt$. A monomial defect operator at $p\in\Pb$ acts on the first factor only, so
$K_{p,R}(X)=0$, and \cref{prop:fam-transfer} gives $K_{Q,R}(X)\subseteq\fg_RX$. The kernel of
$X\to\mathcal W\otimes_R\Mwk_{L,R}$ is spanned by the vectors
$w\otimes u\delta m=u\delta(w\otimes m)$, with $u$ a product of elements of $\fL_{Q,R}$ and
$\delta$ a monomial defect operator at $Q$, which lie in $K_{Q,R}(X)$. So the quotient map induces an
isomorphism of $\fg_R$-coinvariants.

(b) By \cref{lem:fam-density}(b) for the identity map of $\fL_Q$, every vector of $\Mt_{L_{<-d}}$
is killed by some $L_{<-f}$. Apply \cref{lem:fam-density} to
$\varphi':R\otimes_\C\fL_Q\to\fL_{Q,R}$ and $L=(L_{<-d})_R$, for which
$\fh=R\otimes_\C L_{<-d}$ (\cref{lem:fam-inputs}(b)): part (b) identifies
$R\otimes_\C\Mt_{L_{<-d}}$ with $\Mt=\Ind_L^{\fL_{Q,R}}R$, and part (a) gives the uniqueness of
the action. The modes in $t_Q$ act through the second factor, so the vectors of
\cref{def:rel-defect} span $R\otimes_\C K'$, with $K'$ the span of the monomial defects of
$\Mt_{L_{<-d}}$. The submodule $R\otimes_\C K_Q(\Mt_{L_{<-d}})$ is generated by
$R\otimes_\C K'$ over $R\otimes_\C\fL_Q$ (\cref{thm:C0}(iii)) and is an $\fL_{Q,R}$-submodule
(\cref{lem:fam-density}(a)); so it is the relative defect submodule, and
$\Mwk_{L,R}=R\otimes_\C\MM^d$. The map $r_{d,R}$ is $\alpha_L$ followed by the map
induced by $\Mt\to\Mwk_{L,R}$, and (a) applies. By \cref{lem:fam-inputs}(b), $\varphi$ induces a
surjection, with kernel $\fh_{d,R}$, from $\fg_R$ onto the free $R$-module
$R\otimes_\C(\fL_Q/L_{<-d})$, compatibly with $R\to R'$; this gives the direct summand and
$\fh_{d,R}\otimes_RR'=\fh_{d,R'}$. The source and the target of $r_{d,R}$ are cokernels of action
maps, which are compatible with $R\to R'$: by \cref{lem:fam-density}(a), an element of
$\fL_{Q,R}$ acts on a vector killed by $(L_{<-f})_R$ as any of its lifts to $R\otimes_\C\fL_Q$
modulo $(L_{<-f})_R$, and the image of such a lift is a lift over $R'$.

The subalgebra $(L_{\mathrm{vac}})_R$ contains $(L_{<-d_0})_R$, where $V_{(e)}=0$ for $e<-d_0$,
and its preimage in $R\otimes_\C\fL_Q$ is $R\otimes_\C L_{\mathrm{vac}}$, by
\cref{lem:fam-inputs}(b), since modulo $(L_{<-d_0})_R$ an element of $(L_{\mathrm{vac}})_R$ is a
finite $R$-combination of classes $a\otimes t_Q^n\,dt_Q$ with $n\ge0$; so the proof above
applies, with \cref{prop:V2} for the cyclic module of $L_{\mathrm{vac}}$. The resulting action on
$R\otimes_\C V$ is the action by the modes of $V$ in $t_Q$, by uniqueness: a mode of degree $<-f$
maps $V_{(k')}$ into $V_{(e)}$ with $e<k'-f$, and for $k'\le k$ and $f\ge k+d_0$ this weight is less
than $-d_0$, so the mode kills $V_{\le k}$.
\end{proof}

\subsection{Levels and the outgoing module over a base ring}
\label{sec:fam-degree-cutoff}

\begin{proposition}
\label{prop:fam-degree-cutoff}
Let $R$ be a commutative $\C$-algebra, let $z_1,\dots,z_N\in R$, with $N\ge1$, satisfy
$z_i-z_j\in R^\times$ for $i\ne j$, and write the set $S$ of sections $z=z_i$ and $\infty$ of
$\PP^1_R$ as $S=\Pb\sqcup\{Q\}$. The map $\varphi:\fg_R\to\fL_{Q,R}$ (\cref{sec:fam-setting})
satisfies the hypothesis of \cref{sec:levels-k} for $k=R$ and the variable $t_Q$, and then
$\fh_e=\fh_{e,R}$. Let $d\ge0$. The isomorphism of \cref{prop:fam-propagation}(b) for
$L=(L_{<-d})_R$ is an isomorphism $\MM^d_R\to R\otimes_\C\MM^d$ with $\bar v_d\mapsto1\otimes\bar v^d$,
and it carries the map $\MM^{d+1}_R\to\MM^d_R$ of \cref{lem:levels}(c) to the map induced by
$\MM^{d+1}\to\MM^d$. For a relative $\cV$-module $\mathcal W$ at $\Pb$, under this isomorphism the
map $r_d$ of \cref{sec:levels-k} is the isomorphism $r_{d,R}$ of \cref{prop:fam-propagation}(b).
\end{proposition}

\begin{proof}
The hypothesis is \cref{lem:fam-inputs}, and $\MM^d_R$ is the module $\Mwk_{L,R}$ of
\cref{prop:fam-propagation}(a) for $L=(L_{<-d})_R$. The map induced by $\MM^{d+1}\to\MM^d$ is
$R\otimes_\C\fL_Q$-linear between modules on which every vector is killed by some $(L_{<-f})_R$,
so it is $\fL_{Q,R}$-linear by \cref{lem:fam-density}(a), for the family $\{(L_{<-e})_R\}$ and the
map $R\otimes_\C\fL_Q\to\fL_{Q,R}$ (\cref{sec:fam-propagation}); it maps $1\otimes\bar v^{d+1}$ to
$1\otimes\bar v^d$, so it is the map of \cref{lem:levels}(c), by \cref{lem:levels}(b). Both
$r_d$ and $r_{d,R}$ send $[w]$ to the class of $w$ tensored with the generator.
\end{proof}

Accordingly we write $\bar v_d=1\otimes\bar v^d$, and $\mathbb T_R(\mathcal W)$ (\cref{def:outgoing},
$k=R$) is called the \emph{relative outgoing module} of $\mathcal W$. \Cref{lem:levels,lem:outgoing}
hold for $\varphi$, with $R\otimes_\C\MM^d$, $\bar v_d$ and $r_{d,R}$; in particular, for a relative
$\cV$-module $\mathcal W$ at $\Pb$, every $r_{e,R}$ is an isomorphism and $\mathbb T_R(\mathcal W)$
is a relative $\cV$-module at $Q$.

\subsection{Moving points and the connection on coinvariants}
\label{sec:fam-moving}

For a commutative $\C$-algebra $R$, recall that a connection on an $R$-module $\mathcal M$ may be
given as a family of additive operators $D_\xi$, $\xi\in\operatorname{Der}_\C(R)$, that is
$R$-linear in $\xi$ and satisfies $D_\xi(rm)=\xi(r)m+rD_\xi(m)$; it is flat if
$[D_\xi,D_\zeta]=D_{[\xi,\zeta]}$. When $R$ is smooth over $\C$ this is a flat connection in the usual
sense.

In this subsection, $R$ is a commutative $\C$-algebra, $z_1,\dots,z_N\in R$, with $N\ge1$,
satisfy $z_i-z_j\in R^\times$ for $i\ne j$, and the set $S$ of sections $z=z_i$ and $\infty$ of
$\PP^1_R$ is written $S=\Pb\sqcup\{Q\}$ with
$\Pb=\{z_1,\dots,z_N\}$ and $Q=\infty$. Let $\mathcal W=R\otimes_\C\Wb$ with
$\Wb=M_1\otimes\cdots\otimes M_N$ for weak modules $M_i$, with $\fL_{z_i,R}$ acting on the factor
$M_i$ as in \cref{sec:fam-setting}. Let $Y\in\Gen_Q$ be a $\cV$-module at the point $\infty$ of $\PP^1$, and
let $\fL_{\infty,R}$ act on $R\otimes_\C Y$ through the modes of $Y$ in $1/z$ (\cref{thm:C0}). A
derivation $\xi\in\operatorname{Der}_\C(R)$ is extended to $A$ by $\xi(z)=0$, and it acts on
$\fg_R$, $\fL_{\infty,R}$, $R\otimes_\C\MM^d$ for $d\ge0$, and $R\otimes_\C Y$ through the
coefficients, in the $z$- and $1/z$-trivializations. Put
\[
 D_\xi=\xi\otimes1+\sum_{i=1}^N\xi(z_i)\,L(-1)^{(i)}
\]
on $\mathcal W$ and on $\mathcal W\otimes_R\mathcal X$ for
$\mathcal X\in\{R\otimes_\C Y,\ R\otimes_\C\MM^d\}$, where $L(-1)^{(i)}$ acts on the
factor $M_i$ and $\xi\otimes1$ acts on the coefficients. For an $R$-linear form $\lambda$ on
$\mathcal W$ put $(D_\xi\lambda)(w)=\xi(\lambda(w))-\lambda(D_\xi w)$, again an $R$-linear form,
since $D_\xi(rw)=\xi(r)w+rD_\xi w$ for $r\in R$.

\begin{proposition}
\label{prop:fam-moving}
Let $R$, $z_1,\dots,z_N$, $\mathcal W$, $Y$ and the operators $D_\xi$ be as above.
\begin{enumerate}[label=\textup{(\alph*)}]
\item The operators $D_\xi$ descend to flat connections on $\coinv{\mathcal W\otimes_R(R\otimes_\C Y)}{\fg_R}$,
  on each $\mathcal W/\fh_{d,R}\mathcal W$ and on the target of $r_{d,R}$, and $r_{d,R}$ and the
  quotient maps $\mathcal W/\fh_{d+1,R}\mathcal W\to\mathcal W/\fh_{d,R}\mathcal W$ are horizontal.
\item The map $r_{d,R}$ is a horizontal isomorphism. Suppose, for the rest of \textup{(b)}, that
  $R$ is smooth of finite type over $\C$. If $\mathcal W/\fh_{d,R}\mathcal W$ is
  finitely generated over $R$, then it is locally free, and $r_{d,R}$ is an isomorphism of vector
  bundles with flat connection. If $\coinv{\mathcal W\otimes_R(R\otimes_\C Y)}{\fg_R}$ is finitely
  generated over $R$, then it is locally free.
\item Let $R'=R[z_{N+1}][\prod_{i\le N}(z_{N+1}-z_i)^{-1}]$, let $\fg'_{R'}$ be the Lie algebra
  $\fg_{R'}$ of \cref{sec:fam-setting} for the sections $z=z_1,\dots,z=z_{N+1}$ and $\infty$ over $R'$, and
  let $V$ sit at $z=z_{N+1}$ as in \cref{sec:fam-setting}. The map
  \[
   \iota:\coinv{\mathcal W\otimes_R(R\otimes_\C Y)}{\fg_R}\otimes_RR'\to
   \coinv{R'\otimes_\C(\Wb\otimes V\otimes Y)}{\fg'_{R'}},\qquad
   [w\otimes y]\otimes r'\mapsto[r'(w\otimes\vac\otimes y)],
  \]
  is an isomorphism. The map $\iota$ is horizontal for the following connections. For
  $\xi\in\operatorname{Der}_\C(R')$ the connection on the source is given by
  $\xi\otimes1+\sum_{i\le N}\xi(z_i)L(-1)^{(i)}$. On the target we add the term $\xi(z_{N+1})L(-1)$
  acting on $V$.
\item The relative outgoing module $\mathbb T_R(\mathcal W)$, with the action of $\fL_{\infty,R}$
  of \cref{lem:outgoing}(a) (\cref{sec:fam-degree-cutoff}), is a relative $\cV$-module at $\infty$. The operators
  $D_\xi$ on $R$-linear forms on $\mathcal W$ preserve
  $\mathbb T_R(\mathcal W)$ and each of its levels, and $[D_\xi,x]=\xi(x)$ for
  $x\in\fL_{\infty,R}$. For $\mathcal Y=R\otimes_\C Y$ with $Y$ exhaustive, the bijection of
  \cref{lem:outgoing}(b) intertwines $f\mapsto D_\xi\circ f-f\circ(\xi\otimes1)$ with
  $\mu\mapsto\xi\circ\mu-\mu\circ D_\xi$.
\end{enumerate}
\end{proposition}

\begin{proof}[Sketch]
(a) We first show that, for $\sigma\in\fg_R$ and $\xi,\zeta\in\operatorname{Der}_\C(R)$,
\begin{equation}
\label{eq:fam-moving-comm}
 [D_\xi,\rho(\sigma)]=\rho(\xi\sigma),\qquad[D_\xi,D_\zeta]=D_{[\xi,\zeta]}.
\end{equation}
The derivation $\xi$ of $A$ commutes with $\partial_z$ and with $\varepsilon_\infty$, and
$\Theta(w)$ has complex coefficients; so $\xi$ acts on $\fg_R$ by a derivation of the Lie
algebra, $\varphi_\infty(\xi\sigma)=\xi\varphi_\infty(\sigma)$, and $\xi$ preserves each $(L_{<-d})_R$, hence
$\fh_{d,R}$.
Let $\sigma=b\otimes f\,dz$. At $z=z_j$ it acts by $\sum_mf_{j,m}b_{(m)}$, where
$\varepsilon_{z_j}(f)=\sum_mf_{j,m}t^m$. By the chain rule, $\xi(f_{j,m})$ is the coefficient of
$t^m$ in $\varepsilon_{z_j}(\xi f)+\xi(z_j)\varepsilon_{z_j}(\partial_zf)$, and
$[L(-1),b_{(m)}]=(Tb)_{(m)}=-m\,b_{(m-1)}$ cancels the second term; the first equality is the case
$j=0$ of \eqref{eq:borcherds} for $\omega_{(0)}=L(-1)$, and the second is \cref{lem:wk-identities}.
At $\infty$, an element $x$ of $\fL_{\infty,R}$ acts on a given vector of $R\otimes_\C Y$ or
$R\otimes_\C\MM^d$ by a finite $R$-combination of operators $1\otimes x_i$ with
$x_i\in\fL_\infty$, and $\xi x$ acts by the combination with $\xi$ applied to the coefficients
(for $R\otimes_\C\MM^d$, by \cref{lem:fam-density}(a) and because $\xi$ preserves each
$(L_{<-e})_R$); so
$[\xi\otimes1,\rho_\infty(x)]=\rho_\infty(\xi x)$. This gives the first identity of
\eqref{eq:fam-moving-comm}; the second
holds because the $L(-1)^{(i)}$ commute with each other. The first identity shows that $D$
descends. The second gives flatness of the descended connections. The map $r_{d,R}$ is horizontal
because $\xi\otimes1$ kills $1\otimes\bar v^d$. The quotient maps
$\mathcal W/\fh_{d+1,R}\mathcal W\to\mathcal W/\fh_{d,R}\mathcal W$ are horizontal, since both
connections are induced by the same operators $D_\xi$ on $\mathcal W$.

(b) The map $r_{d,R}$ is an isomorphism by \cref{prop:fam-propagation}(b), over every $R$. Now
let $R$ be smooth of finite type over $\C$. A finitely generated $R$-module with a flat connection
is locally free \cite[Prop.~(8.8)]{Katz-nilpotent} (see also \cite[Thm.~1.4.10]{HTT}); the
connections of (a) on $\mathcal W/\fh_{d,R}\mathcal W$ and on
$\coinv{\mathcal W\otimes_R(R\otimes_\C Y)}{\fg_R}$ are flat.

(c) By \cref{lem:fam-inputs}(a), the source of $\iota$ is $\coinv{\mathcal W'}{\fg_{R'}}$, where
$\mathcal W'=R'\otimes_\C(\Wb\otimes Y)$ and $\fg_{R'}$ is the Lie algebra of \cref{sec:fam-setting} for the
sections $z=z_1,\dots,z=z_N$ and $\infty$ over $R'$. By \cref{prop:fam-propagation} over $R'$,
with the inserted section $z=z_{N+1}$ and the subalgebra $(L_{\mathrm{vac}})_{R'}$, the map
$[w']\mapsto[w'\otimes1\otimes\vac]$ is an isomorphism from $\mathcal W'/\fh\mathcal W'$ onto the
target of $\iota$, where $\fh\subseteq\fg'_{R'}$ is the preimage of $(L_{\mathrm{vac}})_{R'}$. The
image of $\fg_{R'}$ in $\fg'_{R'}$ is $\fh$: the expansion at $z=z_{N+1}$ of a representative
of an element of $\fh$ is $\tau+\nabla\upsilon$ with $\tau$ regular. The principal part of
$\upsilon$ is an element of $V\otimes R'[(z-z_{N+1})^{-1}]$, hence a section of $\cV$ over the complement of
the marked sections; subtracting
its image under $\nabla$ from the representative makes the expansion regular, and by
partial fractions the representative then has no pole there. The map $\iota$ is horizontal because
$L(-1)\vac=0$.

(d) The first assertion is in \cref{sec:fam-degree-cutoff}. If $\lambda$ vanishes on
$\fh_{e,R}\mathcal W$, then so does $D_\xi\lambda$, by the first identity of
\eqref{eq:fam-moving-comm}, as $\xi$ preserves $\fh_{e,R}$. For $x\in\fL_{\infty,R}$ and
$g\in\fg_R$ with $\varphi(g)-x\in(L_{<-e})_R$, the element $\xi g$ is such a lift of $\xi x$, since $\xi$ preserves $(L_{<-e})_R$, and
the formula for the action and \eqref{eq:fam-moving-comm} give
$([D_\xi,x]\lambda)(w)=-\lambda((\xi g)w)=((\xi x)\lambda)(w)$. If $Y$ is exhaustive, then so
is $R\otimes_\C Y$, and both sides of the last assertion send $[w\otimes y]$ to
$\xi(f(y)(w))-f(y)(D_\xi w)-f(\xi y)(w)$.
\end{proof}

 \appendix

\section{The cyclic modules at log points and nodes}
\label{sec:identify}

In this appendix we identify the cyclic modules of the log subalgebra and of the node subalgebra
with the modules used for them in the literature: $\Mm=\Mwk_{L_{<0}}$ is the
generalized Verma module induced from Zhu's algebra (\cref{lem:inst-log,prop:verma}), and
$\Mwk_{L_{\mathrm{node}}}$ is the mode transition algebra (\cref{thm:node}).

\subsection{The log point: invariants and grading}
\label{sec:log-module}

Here $\Qb=\{Q\}$ is a single point, and $L_{<0}$, $\Mm$ and $\bar v$ are as in
\cref{def:Aminus}.

\begin{definition}
\label{def:Omega}
For $W\in\Gen_Q$ we define $\Omega(W)=W^{L_{<0}}$, the space of vectors killed by the log
subalgebra. For a weak $V$-module $W$ (\cref{def:weak-module}) we define
$\Omega(W)=\{w\in W:a_{(n)}w=0\text{ for homogeneous }a\text{ and }n\ge\wt a\}$.
\end{definition}

\begin{lemma}
\label{prop:L2}
Let $W\in\Gen_Q$ and let $t$ be a formal coordinate at $Q$. Then $\Omega(W)$ is the subspace
$\Omega$ of the weak module $W$ in $t$ (\cref{thm:C0}), with modes $a_{(n)}=\rho(a_{[n]})$.
\end{lemma}

\begin{proof}
Each $a_{[n]}$ with $n\ge\wt a$ lies in $L_{<0}$. Conversely an element of $L_{<0}$
is a finite sum of $a\otimes f\,dt$ with $a\in V_{(k)}$, $f\in t^k\C[[t]]$, which
acts on each vector as a finite sum of modes $a_{(n)}$, $n\ge k$
(\cref{def:smooth}).
\end{proof}

\begin{corollary}
\label{cor:L3a}
Write $\Mm=\Mwk_{L_{<0}}$ and $\bar v=\bar v_{L_{<0}}$ as in \cref{def:Aminus}. For every
$W\in\Gen_Q$ the evaluation map $f\mapsto f(\bar v)$ is a bijection from $\Hom(\Mm,W)$ to
$\Omega(W)$.
\end{corollary}

\begin{proof}
\Cref{prop:U}(a) and \cref{prop:L2}.
\end{proof}

Fix a formal coordinate $t$ at $Q$; unless another coordinate is named,
modes are taken in $t$ from here on. A
\emph{homogeneous polynomial element} of degree $e$ is a finite sum of
$a\otimes t^n\,dt$ of degree $e$. Every finite-piece series is a sum of
homogeneous polynomial components whose degrees are bounded above, with
finitely many components of degree $\ge e$ for each $e$ (each $V_{\le d}$ is
finite-dimensional and the $t$-exponents are bounded below). Let
$G_e\subseteq\fL_Q$ be the series all of whose components have
degree $\le e$; for $e<0$, $G_e\subseteq L_{<0}$ (\cref{lem:L1}). Let
$\fb_{\ge0}\subseteq\fL_Q$ be the image of the span of the $a_{[n]}$ with
$\deg a_{[n]}\ge0$, and let
$\fb_0\subseteq\fb_{\ge0}$ be the image of the degree-zero polynomial elements, the classes
$o(a)$ of the $a_{[\wt a-1]}$.

\begin{lemma}
\label{prop:K1}
\begin{enumerate}[label=\textup{(\alph*)}]
\item $\fb_{\ge0}$ is a graded Lie subalgebra, and $\fL_Q=\fb_{\ge0}\oplus L_{<0}$
  as vector spaces.
\item $\Mt_{L_{<0}}=\bigoplus_{d\ge0}(\Mt_{L_{<0}})_d$, with homogeneous pieces $(\Mt_{L_{<0}})_d=U(\fb_{\ge0})_d\,v$, and
  $v\in(\Mt_{L_{<0}})_0$.
\item If $\tilde x=\sum_{j\le J}x_j$ is a finite-piece representative split
  into homogeneous polynomial components, then
  $\rho(\tilde x)m=\sum_{j\ge-d}\rho(x_j)m$ for $m\in(\Mt_{L_{<0}})_d$, with
  $\rho(x_j)m\in(\Mt_{L_{<0}})_{d+j}$.
\item $\Mm=\bigoplus_{d\ge0}(\Mm)_d$, with homogeneous pieces $(\Mm)_d$ the images of the
  $(\Mt_{L_{<0}})_d$, $\bar v\in(\Mm)_0$ and
  $\rho(a_{[n]})(\Mm)_d\subseteq(\Mm)_{d+\deg a_{[n]}}$; (c) holds verbatim on
  $\Mm$; and the $\fL_Q$-submodule generated by homogeneous vectors
  of $\Mm$ is graded.
\end{enumerate}
\end{lemma}

\begin{proof}[Sketch]
(a) A finite-piece series has only finitely many components of degree
$\ge0$ (as $a\in V_{\le d}$ forces $n\le d-1$), and taking them commutes with
$\nabla$, which preserves degree; this identifies $\fL_Q/L_{<0}$ with the degree-$\ge0$
polynomial elements modulo $\nabla$ of degree-$\ge0$ polynomials, and
$\fb_{\ge0}$ maps isomorphically onto this quotient (\cref{lem:L1}). By
\eqref{eq:bk} the degree is additive on brackets of modes. (b) By the fourth fact of
\cref{sec:lie-prelim}, for $\fL_Q=\fb_{\ge0}\oplus L_{<0}$, the map $u\mapsto uv$ is a bijection
$U(\fb_{\ge0})\to\Mt_{L_{<0}}$. (c) Write $m=y_1m'$ with $y_1\in\fb_{\ge0}$ homogeneous polynomial and $m'=y_2\cdots y_rv$. By
induction on $r$, simultaneously for all $z$, we prove: if $z\in G_e$ and $d+e<0$, then $zm=0$;
and if $z$ is homogeneous polynomial of degree $e$, then
$z(\Mt_{L_{<0}})_d\subseteq(\Mt_{L_{<0}})_{d+e}$. The inductive step uses $zm=[z,y_1]m'+y_1(zm')$
and the fact that $[z,y_1]\in G_{e+\deg y_1}$, homogeneous of that degree when $z$ is
(\eqref{eq:bk}). (d) By
\cref{thm:C0}(iii), $K_Q(\Mt_{L_{<0}})$ is generated by monomial defects of
homogeneous vectors, which are homogeneous by (c); a submodule generated
by homogeneous vectors is graded by (c). So the quotient $\Mm=\Mt_{L_{<0}}/K_Q(\Mt_{L_{<0}})$ is
graded, with $(\Mm)_d$ the image of $(\Mt_{L_{<0}})_d$ and $\bar v$ the image of $v$; (c) passes
to the quotient, and, as above, it shows that a submodule generated by homogeneous vectors of
$\Mm$ is graded.
\end{proof}

\begin{corollary}
\label{cor:Lle0-hull}
With the coordinate $t$ and the subspace $\fb_0$ fixed before \cref{prop:K1}, $L_{\le0}=L_{<0}\oplus\fb_0$, and
$o(a)\mapsto\langle a\rangle$ is a linear isomorphism $\fb_0\to\mathfrak l_0$.
\end{corollary}

\begin{proof}
By \cref{prop:N0}, $o(a)\mapsto\langle a\rangle$ is onto, and $o(a)$ lies in $L_{<0}$ only if
$a=R_0b$, in which case $o(a)=\nabla(\sum_kb_k\otimes t^k)=0$ in $\fL_Q$, where $b_k$ is the
component of $b$ in $V_{(k)}$.
\end{proof}

\subsection{Zhu's algebra and the degree-zero part of \texorpdfstring{$\Mm$}{M\_\{<0\}}}

\begin{definition}
\label{def:zhu}
For homogeneous $a$ and any $b$ in $V$ put
\[
 a*b=\Res_zY(a,z)\frac{(1+z)^{\wt a}}{z}b,\qquad
 a\circ b=\Res_zY(a,z)\frac{(1+z)^{\wt a}}{z^2}b,
\]
extended linearly in $a$. Let $O(V)=\operatorname{span}\{a\circ b\}$ and
$A(V)=V/O(V)$, a vector space, and write $[a]$ for the class of $a$. On a weak module we write
$o(a)=a_{(\wt a-1)}$ for homogeneous $a$, extended linearly; this is the action of the element
$o(a)$ of $\fL_Q$ (\cref{prop:N0}) on a weak module in a coordinate.
\end{definition}

Zhu proves the following for $\N$-graded $V$ \cite[Thm.~2.1.1]{Zhu}; Barron, Fasquel, Orosz
Hunziker, and Yamskulna show it for $\Z$-graded vertex algebras \cite[Prop.~2.2]{BFOY}.

\begin{proposition}
\label{thm:zhu-assoc}
Zhu's algebra $A(V)$ is an associative unital algebra under $*$.
\end{proposition}

Dong, Li, and Mason prove the following \cite[Thm.~2.3(ii)]{DLM}.

\begin{proposition}
\label{thm:T}
The operator $\Theta=e^{L(1)}(-1)^{L(0)}$ of \cref{rec:Theta} preserves $O(V)$ and
reverses $*$ modulo $O(V)$. For the algebra structure of \cref{thm:zhu-assoc}, the map
$A(V)\to A(V)$, $[a]\mapsto[\Theta a]$, induced by $\Theta$ is a well-defined
anti-automorphism of the unital algebra $A(V)$, and its square is the identity.
\end{proposition}

We write $\theta$ for this anti-involution, $\theta[a]=[\Theta a]$. The identity $\theta^2=\id$
holds because $\Theta^2=\id_V$ (\cref{lem:vartheta-inv}(b)).

\begin{lemma}
\label{lem:ZhuO}
For $a\in V_{(k)}$,
$a\circ\vac=Ta+ka$.
\end{lemma}

\begin{proof}
By \cref{def:zhu}, $a\circ\vac=\sum_{i\ge0}\binom ki\,a_{(i-2)}\vac$. As $a_{(n)}\vac=0$ for
$n\ge0$ and $\binom k1=k$, this is $a_{(-2)}\vac+k\,a_{(-1)}\vac$, which is $Ta+ka$ by
\cref{rec:VOA}(ii),(iv).
\end{proof}

\begin{lemma}
\label{lem:K4}
Let $W$ be a weak module. For every $w\in W$, the submodule generated by $w$
is $\operatorname{span}\{a_{(n)}w:a\in V,n\in\Z\}$. For the grading $\Mm=\bigoplus_{d\ge0}(\Mm)_d$ of \cref{prop:K1}(d),
$(\Mm)_d=\operatorname{span}\{a_{(n)}\bar v:\deg a_{(n)}=d\}$ and
$(\Mm)_0=\{o(a)\bar v:a\in V\}$.
\end{lemma}

\begin{proof}
Let $S$ be the span; it contains $w=\vac_{(-1)}w$. It suffices that
$b_{(p)}a_{(q)}w\in S$ for all $a,b\in V$ and $p,q\in\Z$. By truncation there are $N_a,N_b$ with
$a_{(N_a+i)}w=0$ and $b_{(N_b+i)}w=0$ for $i\ge0$. The Borcherds identity with
$(j,m,n)=(p-N_b,q,N_b)$, using $b_{(N_b+i)}w=0$ for $i\ge0$, reads
\[
 \sum_i\binom qi(a_{(j+i)}b)_{(q+N_b-i)}w
 =-(-1)^j\sum_i(-1)^i\binom ji\,b_{(p-i)}a_{(q+i)}w.
\]
The left side lies in $S$; on the right $a_{(q+i)}w=0$ once $q+i\ge N_a$.
Descending induction on $q$ (trivial for $q\ge N_a$) puts the $i=0$ term
$b_{(p)}a_{(q)}w$ in $S$. Series act by finite sums of modes, so the
$\fL_Q$-submodule generated is $S$. For $\Mm$, which is a $\cV$-module at $Q$
(\cref{prop:maximal}) with $\bar v\in\Omega$ (\cref{prop:L2}), take homogeneous
components using \cref{prop:K1}(d).
\end{proof}
The first assertion of \cref{lem:K4} is \cref{prop:one-point}(i), for $W$ regarded as a
$\cV$-module at $Q$ with the same modes (\cref{lem:weak-genuine}(a)), with the same proof.

\begin{lemma}
\label{prop:K5}
Let $W$ be a weak module, $w\in\Omega(W)$ and $a,b\in V$. Then
\[
 o(a\circ b)w=0,\qquad o(a*b)w=o(a)o(b)w,\qquad o(\vac)w=w.
\]
\end{lemma}

\begin{proof}
Take $a,b$ homogeneous, and the Borcherds identity with $m=\wt a$, so that
$a_{(m+i)}w=0$ for $i\ge0$. With $n=\wt b$ and $j=-2$ the right side
vanishes, and since $\wt(a_{(i-2)}b)-1=\wt a+\wt b-i$, the left side is
$\sum_i\binom{\wt a}i(a_{(i-2)}b)_{(\wt a+\wt b-i)}w=o(a\circ b)w$. With
$n=\wt b-1$ and $j=-1$, the left side is $o(a*b)w$ and the right side is
$\sum_ia_{(\wt a-1-i)}b_{(\wt b-1+i)}w=o(a)o(b)w$, since
$b_{(\wt b-1+i)}w=0$ for $i\ge1$. Finally $o(\vac)=\vac_{(-1)}=\id$.
\end{proof}

\Cref{lem:K4,prop:K5} use no $\N$-grading of $V$ or of $W$.

\begin{corollary}
\label{cor:zeta}
Let $(\Mm)_0$ be the homogeneous piece of degree zero of $\Mm$ (\cref{prop:K1}(d)), with modes in the coordinate $t$ fixed before \cref{prop:K1}. The map $\zeta:A(V)\to(\Mm)_0$, $[a]\mapsto o(a)\bar v$, is well defined and
onto, and
\[
 \ker\zeta=\bigcap_{W\in\Gen_Q,\ w\in\Omega(W)}\{[a]:o(a)w=0\}.
\]
\end{corollary}

\begin{proof}
The vector $\bar v$ lies in $\Omega(\Mm)$ (\cref{prop:L2}), and $\Mm$ is a weak
module in $t$ (\cref{thm:C0}). \Cref{prop:K5} gives $o(a\circ b)\bar v=0$ for $a,b\in V$, so
$\zeta$ is well defined, and
\cref{lem:K4} gives surjectivity. For the kernel formula, ``$\supseteq$'' is
$W=\Mm$; for ``$\subseteq$'', the map $f:\Mm\to W$ with
$\bar v\mapsto w$ of \cref{cor:L3a} sends $o(a)\bar v$ to $o(a)w$.
\end{proof}

\subsection{Injectivity: \texorpdfstring{$(\Mm)_0\cong A(V)$}{M0 is A(V)}}
\label{sec:injectivity}

We prove that $\zeta$ is injective by applying \cref{cor:closure-coinv}(a)
on $\PP^1$, with the module $V$ at $\infty$ and the subalgebra $L_{<0}$ at the
two points $0$ and $-1$. The corresponding statement for the generalized Verma module is known
(cf.\ \cite{FZ,DLM}).

\begin{corollary}
\label{cor:C2}
In the setting of \cref{lem:C1}, for $a\in V_{(k)}$ and $f$ regular on a punctured neighbourhood of
$\infty$, with $P=\{y=\infty\}$ and $\cV_P\cong V$ by the $u$-trivialization,
\begin{equation*}
 \gamma_P\bigl(a^{(y)}\otimes f(y)\,dy\bigr)
 =(-1)^{k+1}\sum_{j\ge0}\frac1{j!}\Res_uY(L(1)^ja,u)\,f(1/u)\,u^{2k-2-j}\,du.
\end{equation*}
\end{corollary}

\begin{proof}
Restrict \cref{lem:C1} to $D_P^\times$ and substitute $dy=-u^{-2}du$. Since
$u(P)=0$, the $u$-trivialization (\cref{rec:translated}) is the one used in \cref{rec:residue}, which
applies.
\end{proof}

\begin{lemma}
\label{lem:OZ}
For homogeneous $b$, all $c\in V$ and $m\ge n\ge0$,
$\Res_zY(b,z)(1+z)^{\wt b+n}z^{-2-m}c\in O(V)$.
\end{lemma}

\begin{proof}
Expanding $(1+z)^n$ reduces to $n=0$. Let
$F_b(m)=\Res_zY(b,z)(1+z)^{\wt b}z^{-2-m}c$, so $F_b(0)=b\circ c$. The residue of
$\partial_z\bigl[Y(b,z)(1+z)^{\wt b+1}z^{-2-m}c\bigr]$ vanishes; with
$Y(Tb,z)=\partial_zY(b,z)$ (\cref{lem:wk-identities}) and
$(1+z)z^{-3-m}=z^{-3-m}+z^{-2-m}$ this gives
$(m+2)F_b(m+1)=F_{Tb}(m)+(\wt b-1-m)F_b(m)$. Induct on $m$, for all
homogeneous $b$ at once.
\end{proof}

For $\N$-graded $V$ with $V_{(0)}=\C\vac$, \cref{lem:OZ} is \cite[Prop.~A.2.2(4)]{NT}, where
Nagatomo and Tsuchiya attribute it to Zhu; they use it, as we do in
\cref{prop:C4}(a), for forms with zeros at the two points carrying the induced
module.

On $\PP^1$, with $y$ and $u=1/y$ as in \cref{lem:C1}, let $P=\{\infty\}$ carry the module $(V,\gamma_P)$ (in the $u$-trivialization), let
$Q_a=\{y=0\}$ and $Q_b=\{y=-1\}$ with coordinates $y$ and $y+1$, and put
$L=L_{<0}(Q_a)\oplus L_{<0}(Q_b)$. For $a\in V_{(k)}$ put
$\mu_a=a\otimes y^{k-1}(y+1)^kdy\in\cL(\PP^1\setminus\{0,-1,\infty\})$ and
$\varepsilon(a)=\gamma_P(\mu_a)\vac\in V$.

\begin{lemma}
\label{prop:C4}
In this configuration, the following hold.
\begin{enumerate}[label=\textup{(\alph*)}]
\item $\fh_L\cdot V\subseteq O(V)$, for the action at $P$.
\item Let $a\in V_{(k)}$. In the coordinate $y$ at $Q_a$, $\mu_a$ acts as $o(a)$ on $\Omega(\Mm)$
  and in particular on $\bar v$. In the coordinate $y+1$ at $Q_b$, $\mu_a$ kills $\bar v$ in $\Mm$.
  Moreover, $\varepsilon(a)\equiv-\Theta a$ mod $O(V)$.
\end{enumerate}
\end{lemma}

\begin{proof}
(a) First, $\fh_L$ is the image of
$\operatorname{span}\{a\otimes y^{k+p}(y+1)^kdy:a\in V_{(k)},\ p\ge0\}$
($y$-trivialization). Indeed, by \cref{lem:mixed}(b), with $\mathsf R=E=\emptyset$ and
$\Lambda=\{Q_a,Q_b\}$, $\fh_L$ is the image of
the sections of $\cV(\log\{Q_a,Q_b\})\otimes\omega_{\PP^1}$ over $\PP^1\setminus\{\infty\}$. In the
$y$-trivialization these are $\bigoplus_kV_{(k)}\otimes y^k(y+1)^k\C[y]\,dy$, by
\cref{prop:log-VOA}(b), as in the proof of \cref{thm:log}(b), and $y^k(y+1)^k\C[y]$ is spanned by
the $y^{k+p}(y+1)^k$, $p\ge0$.

Now, for $a\otimes y^{k+p}(y+1)^kdy$, \cref{cor:C2} with
$f(1/u)=(1+u)^ku^{-2k-p}$ gives
\[
 (-1)^{k+1}\sum_j\frac1{j!}\Res_uY(L(1)^ja,u)(1+u)^ku^{-2-(p+j)}.
\]
Applied to any $c\in V$, each summand lies in $O(V)$ by
\cref{lem:OZ} with $b=L(1)^ja$, $n=j$, $m=p+j$.

(b) At $Q_a$, $\mu_a=\sum_i\binom kia\otimes y^{k-1+i}dy$: the term $i=0$ is
$o(a)$, and the terms $i\ge1$ form one element of
$V_{(k)}\otimes y^k\C[[y]]dy$, in $L_{<0}$, which kills $\Omega(\Mm)=\Mm^{L_{<0}}$ (\cref{prop:L2}).
At $Q_b$, with $s=y+1$, $\mu_a=a\otimes(s-1)^{k-1}s^kds\in L_{<0}(Q_b)$. At $P$,
\cref{cor:C2} with $f(1/u)u^{2k-2-j}=(1+u)^ku^{-1-j}$, the vacuum axiom (\cref{rec:VOA}(ii)), and
$b_{(-1-r)}\vac=T^rb/r!$ give
\[
 \varepsilon(a)=(-1)^{k+1}\sum_j\frac1{j!}\sum_{i\le j}\binom ki\frac{T^{j-i}L(1)^ja}{(j-i)!}.
\]
By \cref{lem:ZhuO} applied to $c=T^{r-1}b$, of weight $\wt b+r-1$,
$T^rb\equiv-(\wt b+r-1)T^{r-1}b$, hence
$T^rb\equiv(-1)^r\prod_{s<r}(\wt b+s)\,b$ modulo $O(V)$. For $b=L(1)^ja$ of weight $k-j$ and $r=j-i$,
$\frac1{r!}(k-j)\cdots(k-i-1)=\binom{k-i-1}r$ as polynomials in $k$, and
$(-1)^r\binom{k-i-1}r=\binom{j-k}{j-i}$. So the coefficient of $L(1)^ja$ is
\[
 \frac{(-1)^{k+1}}{j!}\sum_{i=0}^j\binom ki\binom{j-k}{j-i}
 =\frac{(-1)^{k+1}}{j!}\binom jj=\frac{(-1)^{k+1}}{j!}
\]
by Chu--Vandermonde. Hence
$\varepsilon(a)\equiv(-1)^{k+1}\sum_jL(1)^ja/j!=-\Theta a$.
\end{proof}

\begin{lemma}
\label{lem:K-indep}
Let $(C,Q,t)$ and $(C',Q',t')$ be smooth curves with points
and formal coordinates, and $M$, $M'$ the corresponding modules
$\Mm$. There is an isomorphism $M\cong M'$ with $\bar v\mapsto\bar v'$
intertwining $\rho(a_{[n]})$ in $t$ with $\rho(a_{[n]})$ in $t'$; in particular
$o(a)\mapsto o(a)$.
\end{lemma}

\begin{proof}
The $t$- and $t'$-trivializations identify
$\Gfin(D_Q^\times,\cV\otimes\omC)$ and $\Gfin(D_{Q'}^\times,\cV\otimes\omC)$ with
the finite-piece part of $V\otimes\C((t))dt$, with
$\nabla=T\otimes1+1\otimes d/dt$ (\cref{rec:connection}); so
$a\otimes f(t)\,dt\mapsto a\otimes f(t')\,dt'$ induces a Lie isomorphism
$\fL_Q\cong\fL_{Q'}$, $a_{[n]}\mapsto a_{[n]}$ (both brackets are
\eqref{eq:bk}), carrying $L_{<0}$ to $L_{<0}$ (\cref{lem:L1}). It induces
$\Mt_{L_{<0}}\cong\Mt'_{L_{<0}}$, and carries $K_Q(\Mt_{L_{<0}})$ onto
$K_{Q'}(\Mt'_{L_{<0}})$, since by \cref{thm:C0}(iii) both are generated by the
same expressions in the operators $\rho(a_{[n]})$; so it descends to $M\cong M'$.
\end{proof}

\begin{proposition}
\label{thm:injectivity}
Let $Q$ be a point with a formal coordinate $t$, and let $\Mm=\bigoplus_d(\Mm)_d$ be the graded cyclic module corresponding to $L_{<0}(Q)$, with generator $\bar v$ (\cref{def:Aminus,prop:K1}). The map
\[
 \zeta:A(V)\xrightarrow{\ \sim\ }(\Mm)_0,\qquad[a]\mapsto o(a)\bar v,
\]
of \cref{cor:zeta} is a linear isomorphism.
\end{proposition}

\begin{proof}
Put $O'=\{a\in V:o(a)\bar v=0\}$. The map $\zeta$ is well defined and onto (\cref{cor:zeta}), so
$O(V)\subseteq O'$ and $\ker\zeta=O'/O(V)$; it remains to show $O'\subseteq O(V)$.
Extend $\mu_a$ and $\varepsilon$, defined before \cref{prop:C4}, linearly in $a$; since $o$
and $\Theta$ are linear, \cref{prop:C4}(b) then holds for all $a\in V$.
The isomorphism of \cref{lem:K-indep} sends $\bar v$ to $\bar v'$ and $o(a)$ to $o(a)$, so $O'$
is the same for every choice of the curve, the point and the formal coordinate, and it may be
computed at $Q_a$ in the
configuration of
\cref{prop:C4}. There $L$ is open (\cref{lem:L1}). Put $W^P=(V,\gamma_P)$; in the
$u$-trivialization at $P$ it is the module of \cref{lem:weak-genuine} for the weak
module $V$ over itself, so it lies in $\Gen_{\{P\}}$ (as in \cref{prop:V2}).
\Cref{cor:closure-coinv}(a) with \cref{prop:U}(d) gives
$\coinv V{\fh_L}\cong\coinv{V\otimes\Mm\otimes\Mm}{\cL(\PP^1\setminus\{0,-1,\infty\})}$ via
$[x]\mapsto[x\otimes\bar v\otimes\bar v]$. The section $\mu_a$ lies in
$\cL(\PP^1\setminus\{0,-1,\infty\})$, which acts by the sum of the three point actions, and by
\cref{prop:C4}(b) it sends $\vac\otimes\bar v\otimes\bar v$ to
$\varepsilon(a)\otimes\bar v\otimes\bar v+\vac\otimes o(a)\bar v\otimes\bar v$; this vector vanishes in
the coinvariants, so $[\varepsilon(a)\otimes\bar v\otimes\bar v]=-[\vac\otimes o(a)\bar v\otimes\bar v]$. If
$a\in O'$, the right side is $0$, so $[\varepsilon(a)]=0$ in $\coinv V{\fh_L}$, i.e.\
$\varepsilon(a)\in\fh_LV\subseteq O(V)$ (\cref{prop:C4}(a)), and hence
$\Theta(a)\in O(V)$. As $O(V)\subseteq O'$,
$\Theta(O(V))\subseteq O(V)$; by \cref{lem:vartheta-inv}(b),
$\Theta(O(V))=O(V)$. Finally, for $x\in O'$,
$x=\Theta(\Theta x)\in\Theta(O(V))=O(V)$; so $O'=O(V)$. Hence the kernel $O'/O(V)$ of $\zeta$
is $0$, and $\zeta$ is a linear isomorphism.
\end{proof}

\begin{corollary}
\label{cor:top-module}
Give $A(V)$ the algebra structure of \cref{thm:zhu-assoc}. Every $o(b)$ preserves the degree-zero
part $(\Mm)_0$ of $\Mm$ (\cref{prop:K1}(d)). Let $[b]$ act on $(\Mm)_0$ by $o(b)$. Then the map
$\zeta$ of \cref{thm:injectivity} is an isomorphism of left $A(V)$-modules from the regular module
$A(V)$ onto $(\Mm)_0$.
\end{corollary}

\begin{proof}
The map $\zeta$ is a linear isomorphism (\cref{thm:injectivity}) and $*$ descends
to $A(V)$ (\cref{thm:zhu-assoc}). The operator $o(b)$ has degree $0$ (\cref{prop:K1}(d)),
and, as $\bar v\in\Omega(\Mm)$ (\cref{prop:L2}),
$o(b)\zeta[a]=o(b)o(a)\bar v=o(b*a)\bar v=\zeta([b]*[a])$ by \cref{prop:K5}.
\end{proof}

\subsection{The generalized Verma module}
\label{sec:verma}
\label{sec:verma-id}

Let $Q$ be a point with a formal coordinate $t$.

\begin{lemma}
\label{lem:right-action}
For $c\in V$ there is a unique $\fL_Q$-endomorphism $f_c$ of $\Mm$ with
$f_c(\bar v)=o(c)\bar v$. It depends only on $[c]\in A(V)$ and preserves the grading of $\Mm$,
and $\Mm$ is an $(\fL_Q,A(V))$-bimodule in which $[c]$ acts on the right by $f_c$. For this structure,
$\zeta:A(V)\to(\Mm)_0$ is an isomorphism of $A(V)$-bimodules, and for a left ideal
$I\subseteq A(V)$ the subspace $\sum_{[c]\in I}f_c(\Mm)$ is the $\fL_Q$-submodule of $\Mm$ generated by
$\zeta(I)$.
\end{lemma}

\begin{proof}
The vector $o(c)\bar v$ lies in $(\Mm)_0\subseteq\Omega(\Mm)$ (modes $a_{(n)}$ with $n\ge\wt a$ have negative degree and map $(\Mm)_0$ into $(\Mm)_{<0}=0$, \cref{prop:K1}(d)), so
\cref{cor:L3a} gives $f_c$, and it depends only on $o(c)\bar v=\zeta[c]$. Every element of
$\Mm$ is $u\bar v$ for some $u\in U(\fL_Q)$, and $f_c(u\bar v)=u\,o(c)\bar v$; so $f_c$ preserves
the grading: $(\Mm)_d$ is spanned by the vectors $u\bar v$ with $u\in U(\fb_{\ge0})_d$, and such a $u$ maps $(\Mm)_0$ into $(\Mm)_d$ (\cref{prop:K1}(b),(d)). Since $f_{c'}$ is $\fL_Q$-linear,
$f_{c'}f_c(\bar v)=o(c)f_{c'}(\bar v)=o(c)o(c')\bar v=o(c*c')\bar v$ by \cref{prop:K5}; hence
$f_{c'}\circ f_c=f_{c*c'}$ by the uniqueness in \cref{cor:L3a}, and $f_\vac=\id$. So
$[c]$ acting by $f_c$ is a right action of $A(V)$, and it commutes with $\fL_Q$. On $(\Mm)_0$,
$f_c(\zeta[a])=f_c(o(a)\bar v)=o(a)o(c)\bar v=\zeta[a*c]$, and $\zeta$ is an isomorphism of left
modules by \cref{cor:top-module}. Finally, $\sum_{[c]\in I}f_c(\Mm)$ is spanned by the vectors
$f_c(u\bar v)=u\,\zeta[c]$ with $[c]\in I$ and $u\in U(\fL_Q)$.
\end{proof}

We write $x\cdot[c]=f_c(x)$ for $x\in\Mm$ and $c\in V$, and
$\Mm\cdot I=\sum_{[c]\in I}f_c(\Mm)$ for a left ideal $I\subseteq A(V)$.

\begin{definition}
\label{def:Verma}
For a left $A(V)$-module $W_0$, the \emph{generalized Verma module} induced from $W_0$ is
defined to be
\[
 \Phi^L(W_0)=\Mm\otimes_{A(V)}W_0,
\]
with the right action of \cref{lem:right-action} on $\Mm$, with $\fL_Q$ acting on the first
factor, and with the grading induced from $\Mm$.
\end{definition}

The generalized Verma module is due to Dong, Li, and Mason \cite[\S4]{DLM}. From an $A(V)$-module
$W_0$, Zhu constructs a $V$-module whose degree-zero part is $W_0$ and whose nonzero graded
submodules all meet $W_0$ \cite[Thm.~2.2.1]{Zhu}. In
\cite{DGT2,NT,DGK2} the generalized Verma module is defined as an induced module over a completion of the enveloping algebra of
the modes (see \cref{prop:verma}).

\begin{lemma}
\label{lem:inst-log}
Let $\Qb=\{Q\}$, fix a formal coordinate at $Q$, and let $W_0$ be a left $A(V)$-module.
\begin{enumerate}[label=\textup{(\alph*)}]
\item The module $\Phi^L(W_0)$ lies in $\Gen_Q$ and is $\N$-graded. The map $w\mapsto\bar v\otimes w$
  is an isomorphism of $W_0$ onto its degree-zero part, which generates $\Phi^L(W_0)$.
\item For $W\in\Gen_Q$, with the $A(V)$-module structure on $\Omega(W)$ of
  \cref{lem:zhu-quotient}(a), the map $f\mapsto(w\mapsto f(\bar v\otimes w))$ is a bijection
  $\Hom(\Phi^L(W_0),W)\to\Hom_{A(V)}(W_0,\Omega(W))$.
\item The isotropy hull $\bar L_{<0}$ of $L_{<0}$ corresponds under \cref{prop:GC}(e) to the
  generalized Verma module induced from $A(V)$: there is a unique isomorphism of pointed modules
  $\bM(\bar L_{<0})\cong(\Phi^L(A(V)),\bar v\otimes1)$, and $\Ann(\bar v\otimes1)=\bar L_{<0}$. The map
  $x\mapsto x\otimes1$ is an $\fL_Q$-isomorphism $\Mm\cong\Phi^L(A(V))$; it is graded and sends
  $o(a)\bar v$ to $\bar v\otimes[a]$. For $W\in\Gen_Q$, $f\mapsto f(\bar v\otimes1)$ is a bijection
  $\Hom(\Phi^L(A(V)),W)\to\Omega(W)$.
\end{enumerate}
\end{lemma}

\begin{proof}
(a) The module $\Mm\otimes_\C W_0$, with $\fL_Q$ acting on the first factor, is smooth, and it lies
in $\Gen_Q$ by \cref{lem:tensor-K}(b); its quotient $\Phi^L(W_0)$ lies in $\Gen_Q$ by
\cref{thm:C0}. The right action preserves the grading of $\Mm$ (\cref{lem:right-action}), so
$\Phi^L(W_0)=\bigoplus_{d\ge0}(\Mm)_d\otimes_{A(V)}W_0$, and its degree-zero part is
$(\Mm)_0\otimes_{A(V)}W_0\cong A(V)\otimes_{A(V)}W_0=W_0$, by the bimodule isomorphism $\zeta$, with
$\zeta[\vac]=\bar v$. As $\Mm=U(\fL_Q)\bar v$, the vectors $\bar v\otimes w$ generate.

(b) An $\fL_Q$-map $f:\Phi^L(W_0)\to W$ is the same as a linear map
$w\mapsto\varphi_w$ from $W_0$ to $\Hom(\Mm,W)$ with $\varphi_{[c]w}(x)=\varphi_w(x\cdot[c])$, where
$\varphi_w(x)=f(x\otimes w)$. By \cref{cor:L3a}, $\varphi\mapsto\varphi(\bar v)$ identifies
$\Hom(\Mm,W)$ with $\Omega(W)$, and
$\varphi(\bar v\cdot[c])=\varphi(o(c)\bar v)=o(c)\varphi(\bar v)=[c]\cdot\varphi(\bar v)$. Both sides of the
condition are $\fL_Q$-maps in $x$, so the condition holds as soon as it holds at $x=\bar v$, where it says that
$w\mapsto\varphi_w(\bar v)=f(\bar v\otimes w)$ is $A(V)$-linear.

(c) The map $x\mapsto x\otimes1$ is an isomorphism $\Mm\to\Mm\otimes_{A(V)}A(V)$ of graded
$\fL_Q$-modules, and $o(a)\bar v\otimes1=\bar v\cdot[a]\otimes1=\bar v\otimes[a]$. By
\cref{prop:GC}(a),(d) and \cref{def:closure}, $\bM(L_{<0})\cong\bM(\bar L_{<0})$ and $\Ann(\bar v)=\bar L_{<0}$; the isomorphism of
pointed modules is unique since $\Mm$ is generated by $\bar v$. The bijection is
\cref{cor:L3a} and \cref{prop:L2}.
\end{proof}

For $W\in\Gen_Q$, $\Omega(W)=W^{L_{<0}}$ (\cref{def:Omega}), and $W^{L_{<0}}=W^{\bar L_{<0}}$,
since a vector killed by $L_{<0}$ is the image of $\bar v$ under a map out of $\Mm$
(\cref{cor:L3a}), so it is killed by $\Ann(\bar v)$, which is $\bar L_{<0}$ by definition.

\subsection{The completed algebra of modes and the presentation of \texorpdfstring{$A(V)$}{A(V)}}
\label{sec:cU}

Let $Q$ be a point with a formal coordinate $t$, and let $\fb^f\subseteq\fL_Q$ be the span of the
modes $a_{[n]}$. If a finite sum of homogeneous polynomial elements of distinct degrees is $\nabla G$ for a
finite-piece series $G$, then each of them is $\nabla$ of the component of $G$ of the same degree,
which is polynomial, since $\nabla$ preserves degree. So $\fb^f=\bigoplus_j\fb_j$, with $\fb_j$ the span of the modes of degree $j$,
and by \eqref{eq:bk} it is a graded Lie subalgebra; moreover, $\fb^f=\fb_{\ge0}\oplus\fb^f_{<0}$ with
$\fb^f_{<0}=\bigoplus_{j<0}\fb_j\subseteq L_{<0}$ (\cref{lem:L1}). Grade $U(\fb^f)$ by degree, write
$U(\fb^f)_{\le-n}=\bigoplus_{q\le-n}U(\fb^f)_q$, and for $n\ge1$ let
$\mathcal N^n=U(\fb^f)\,U(\fb^f)_{\le-n}$, a graded left ideal with degree-$p$ part $\mathcal N^n_p$.

\begin{definition}[{\cite[\S2.4, Defs.~3.1.1, B.1.2]{DGK2}}]
\label{def:cU}
Put $\widehat U=\bigoplus_p\widehat U_p$ with $\widehat U_p=\varprojlim_nU(\fb^f)_p/\mathcal N^n_p$, and
let $N^n_p\subseteq\widehat U_p$ be the kernel of $\widehat U_p\to U(\fb^f)_p/\mathcal N^n_p$; give
$\widehat U_p$ the topology with the $N^n_p$ as a basis of neighbourhoods of $0$. Since
\begin{equation}
\label{eq:cN-incl}
 U(\fb^f)_p\,\mathcal N^n_q\subseteq\mathcal N^n_{p+q},\qquad
 \mathcal N^n_p\,U(\fb^f)_q\subseteq\mathcal N^{n-q}_{p+q}\quad(n-q\ge1),
\end{equation}
the product of $U(\fb^f)$ extends by continuity to $\widehat U$, and $N^n=\bigoplus_pN^n_p$ is a
left ideal. For homogeneous $a,b\in V$ omit the vector $c$ from \eqref{eq:borcherds} and replace
each $x_{(k)}$ by $x_{[k]}$. The differences of the two sides obtained in this way are the
\emph{Jacobi elements}. They converge in $\widehat U$ because the degrees of the right factors
$b_{[n+i]}$ and $a_{[m+i]}$ tend to $-\infty$. Let $J\subseteq\widehat U$ be the two-sided ideal
generated by the Jacobi elements and $\vac_{[-1]}-1$, and let $\bar J$ be its closure, degree by
degree; it is a two-sided ideal, since the product is continuous. Put
\[
 \cU=\widehat U/\bar J,\qquad Y_\cU=\cU/N^1\cU,\qquad y_0=[1]\in Y_\cU,\qquad
 A_0(\cU)=\cU_0/(N^1\cU)_0,
\]
where $N^1\cU$ is the image of $N^1$ and $(N^1\cU)_0$ is its degree-zero part. By
\eqref{eq:cN-incl} with $q=0$, $N^1\cU\cdot\cU_0\subseteq N^1\cU$, so $\cU_0$ acts on the right of
$Y_\cU$; put $\Phi^L_\cU(W_0)=Y_\cU\otimes_{\cU_0}W_0$ for a left
$A_0(\cU)$-module $W_0$. We say that $\cU$ is \emph{built in $t$}, and write $a_{[n]}$ and
$o(a)$ also for the images in $\cU$ of the modes.
\end{definition}

\begin{proposition}
\label{prop:verma}
Let $Q$ be a point with a formal coordinate $t$, let $\cU$ be built in $t$, and let
$\Mm=\Mwk_{L_{<0}(Q)}$, with generator $\bar v$ and modes in $t$.
\begin{enumerate}[label=\textup{(\alph*)}]
\item The quotient $Y_\cU$ is an $\N$-graded weak module in $\Gen_Q$, and there is a unique
  $\fL_Q$-isomorphism $\Mm\cong Y_\cU$ with $\bar v\mapsto y_0$; it is graded
  and intertwines the modes.
\item The subspace $(N^1\cU)_0$ is a two-sided ideal of $\cU_0$, and $[o(a)]\mapsto[a]$ is
  an algebra isomorphism $A_0(\cU)\cong A(V)$. For $u\in\cU_0$, right multiplication by $u$ on
  $Y_\cU$ corresponds under (a) to the right action on $\Mm$ of the class of $u$ in $A(V)$
  (\cref{lem:right-action}).
\item For every left $A(V)$-module $W_0$, the isomorphism of (a) induces an $\fL_Q$-isomorphism
  $\Phi^L_\cU(W_0)\cong\Phi^L(W_0)$ with $[1\otimes w]\mapsto\bar v\otimes w$.
\end{enumerate}
\end{proposition}

\begin{proof}
(a) \emph{The quotient by $N^1$.} Let $v$ be the generator of $\Mt=\Mt_{L_{<0}}$. By the fourth fact of \cref{sec:lie-prelim}, for the splitting
$\fb^f=\fb_{\ge0}\oplus\fb^f_{<0}$ into subalgebras, $U(\fb^f)=U(\fb_{\ge0})\oplus U(\fb^f)\fb^f_{<0}$. The map
$u\mapsto uv$ from $U(\fb^f)$ to $\Mt$ is graded (\cref{prop:K1}(c)), it kills the second summand since
$\fb^f_{<0}\subseteq L_{<0}$, and it is bijective on the first (\cref{prop:K1}(b)). It also kills
$\mathcal N^1$, as $\Mt$ has no vectors of negative degree. So its kernel is
$U(\fb^f)\fb^f_{<0}=\mathcal N^1$, and since $\widehat U_p\to U(\fb^f)_p/\mathcal N^1_p$ is onto,
\[
 \widehat U/N^1\cong U(\fb^f)/\mathcal N^1\cong\Mt
\]
as graded left $U(\fb^f)$-modules. This makes $\Mt$ a left $\widehat U$-module. By
\eqref{eq:cN-incl} and continuity, $N^{d+1}_k\,U(\fb^f)_d\subseteq N^1$, so $N^{d+1}$ kills $(\Mt_{L_{<0}})_d$; so an element $w\in\widehat U_k$ acts on $(\Mt_{L_{<0}})_d$ as
any $w'\in U(\fb^f)_k$ with $w-w'\in N^{d+1}_k$.

\emph{The image of $J$.} As $N^1_p$ is open in $\widehat U_p$, the subgroup $J_p+N^1_p$ is open,
hence closed, so $\bar J\subseteq J+N^1$ and $Y_\cU=\widehat U/(J+N^1)=\Mt/\mathcal S$, where
$\mathcal S$ is the image of $J$. The ideal $J$ is spanned by the products $xRy$ with $R$ a
generator and $x,y\in\widehat U$ homogeneous, and the image of $xRy$ is $x\cdot(R\cdot z)$, with
$z\in\Mt$ the image of $y$. By the previous paragraph, a Jacobi element $R$ acts on $z\in(\Mt_{L_{<0}})_d$
as a finite partial sum, and the omitted terms of \eqref{eq:borcherds} vanish on $z$, since their right
factors have degree less than $-d$. So $R\cdot z$ is the difference of the two sides of
\eqref{eq:borcherds} at $c=z$, for the operators $\rho(a_{[n]})$ on $\Mt$. Again by the previous
paragraph, $\mathcal S$ is the $U(\fb^f)$-submodule generated by the vectors $R\cdot z$ and
$(\vac_{[-1]}-1)z$ with $z$ homogeneous; these vectors are homogeneous, so $\mathcal S$ is graded, and it is
an $\fL_Q$-submodule, since a series acts on a homogeneous vector of $\Mt$ through finitely many of
its homogeneous polynomial components (\cref{prop:K1}(c)).

\emph{The isomorphism.} The quotient $Y_\cU=\Mt/\mathcal S$ is a smooth $\fL_Q$-module (a quotient of $\Mt$), graded in degrees
$\ge0$, with $y_0$ the image of $v$. Put $a_{(n)}=\rho(a_{[n]})$. The identities
\eqref{eq:borcherds} hold on $Y_\cU$ by the definition of $\mathcal S$. For homogeneous $a$ the
mode $a_{(n)}$ changes the degree by $\wt a-n-1$. Since $Y_\cU$ has no vectors of negative degree,
$a_{(n)}y=0$ for $n\gg0$. We also have $\vac_{(-1)}=\id$. For $n\ne-1$ the identity $T\vac=0$ gives
$\vac\otimes t^n\,dt=\nabla(\vac\otimes t^{n+1}/(n+1))$. Thus $\vac_{[n]}=0$ in $\fL_Q$ and
$\vac_{(n)}=0$. So $Y_\cU$ is a weak module in
$t$, hence lies in $\Gen_Q$ (\cref{thm:C0}), and $y_0\in\Omega(Y_\cU)$, since $y_0$ has degree $0$ and the modes $a_{(n)}$ with $n\ge\wt a$ have
negative degree. \Cref{cor:L3a}
gives an $\fL_Q$-map $f:\Mm\to Y_\cU$ with $f(\bar v)=y_0$. Conversely, the quotient map
$\Mt\to\Mm$ is graded and $\fL_Q$-linear, and $\Mm$ is a weak module in $t$
(\cref{thm:C0}, \cref{prop:K1}(d)); so it kills the generators of $\mathcal S$, and induces a graded
$\fL_Q$-map $g:Y_\cU\to\Mm$ with $g(y_0)=\bar v$. Now $gf$ fixes $\bar v$, so $gf=\id$
(\cref{cor:L3a}), and $fg$ fixes $y_0$, which generates $Y_\cU$, so $fg=\id$. Hence $f$ is a graded
isomorphism, unique because $\bar v$ generates $\Mm$, and $\mathcal S=\ker(\Mt\to\Mm)=K_Q(\Mt)$.

(b) By \eqref{eq:cN-incl} with $q=0$ and continuity, $N^1_p\,\widehat U_0\subseteq N^1_p$ for every
$p$. So $(N^1\cU)_0$ is a two-sided ideal of $\cU_0$, and for $u'\in\cU_0$ right multiplication
$r_{u'}:[x]\mapsto[xu']$ is a well-defined endomorphism of $Y_\cU$ that commutes with the left
action of $\cU$. It commutes with the modes, hence with $\fL_Q$, since series act on each vector of
the smooth module $Y_\cU$ by finite sums of modes (\cref{thm:lie}). The degree-zero part of
$Y_\cU$ is $A_0(\cU)$, and $g$ maps it isomorphically onto $(\Mm)_0$. Let
$p:\cU_0\to A(V)$, $p(u)=\zeta^{-1}(g[u])$, with $\zeta$ the isomorphism of \cref{thm:injectivity}.
It is onto, its kernel is $(N^1\cU)_0$, and $p(o(a))=\zeta^{-1}(o(a)\bar v)=[a]$. Let
$u,u'\in\cU_0$ with $p(u)=[c]$ and $p(u')=[c']$. Then $g\,r_{u'}f$ is an $\fL_Q$-endomorphism of
$\Mm$ sending $\bar v$ to $g[u']=o(c')\bar v$, so it is $f_{c'}$ (\cref{lem:right-action}), and
\[
 g[uu']=g\,r_{u'}[u]=f_{c'}(o(c)\bar v)=\zeta\bigl([c]*[c']\bigr).
\]
So $p$ is multiplicative, and $p(1)=[\vac]$ is the unit.

(c) By (b), $\cU_0$ acts on $Y_\cU$ and on $W_0$ through the surjection $p$, so
$Y_\cU\otimes_{\cU_0}W_0=Y_\cU\otimes_{A(V)}W_0$, and $g\otimes\id$ is an $\fL_Q$-isomorphism onto
$\Mm\otimes_{A(V)}W_0$.
\end{proof}

For $W_0=A(V)$, \cref{prop:verma}(c) composed with the inverse of the isomorphism
$\Mm\cong\Phi^L(A(V))$ of \cref{lem:inst-log}(c) gives $\Phi^L_\cU(A(V))=Y_\cU\cong\Mm$, with
$[1\otimes1]\mapsto\bar v$ and $[1\otimes[a]]\mapsto o(a)\bar v$; so \cref{lem:inst-log}(c) holds
with $(\Phi^L_\cU(A(V)),[1\otimes1])$ in place of $(\Phi^L(A(V)),\bar v\otimes1)$.

In the literature the generalized Verma module is also written as the algebraic induced module
$\cB\otimes_{\cB_{\le0}}A(V)$ over a completed algebra $\cB$ of modes, for example in
\cite[\S6.1]{DGT2}. For $\cU$, let $\cU_{\le0}=\bigoplus_{k\le0}\cU_k$ act on $A(V)$ through the
quotient map $\cU_0\to A_0(\cU)\cong A(V)$ of \cref{prop:verma}(b) on $\cU_0$, and by $0$ on
$\cU_k$ for $k<0$, and put
\[
 M^{\mathrm{alg}}=\cU\otimes_{\cU_{\le0}}A(V),\qquad m=1\otimes1.
\]

\begin{lemma}
\label{lem:alg-induced}
With the modes acting by left multiplication, $M^{\mathrm{alg}}$ is a smooth $\fL_Q$-module, and
$L_{<0}\subseteq\Ann(m)\subseteq\bar L_{<0}$. The pointed module corresponding to $\Ann(m)$ is
$\bM(L_{<0})$. In the setting of \cref{thm:A} with $\Qb=\{Q\}$, the quotient map
$\coinv{\Wb}{\fh_{L_{<0}}}\to\coinv{\Wb}{\fh_{\Ann(m)}}$ is an isomorphism for every $\Wb\in\Gen_{\Pb}$.
\end{lemma}

\begin{proof}
The action of $\cU_{\le0}$ on $A(V)$ is well defined: a product of homogeneous elements of
$\cU_{\le0}$ has degree $0$ only if both factors do, and $\cU_0\to A(V)$ is an algebra map
(\cref{prop:verma}(b)). Grade $M^{\mathrm{alg}}$ by the degree
of $\cU$. For $x\in\cU_k$ with $k<0$, $x\otimes\alpha=1\otimes x\alpha=0$, so $M^{\mathrm{alg}}$ has no
vectors of negative degree. The operators $a_{(n)}$ given by left multiplication by $a_{[n]}$
therefore satisfy truncation; they satisfy $(Ta)_{(n)}=-n\,a_{(n-1)}$ and the commutator formula,
which hold in $\fb^f\subseteq\fL_Q$ by $\nabla(a\otimes t^n)=(Ta)_{[n]}+n\,a_{[n-1]}$ and \eqref{eq:bk}.
By \cref{thm:lie}, $M^{\mathrm{alg}}$ is a smooth $\fL_Q$-module, on which series act by finite sums
of modes. An element of $L_{<0}$ is a series of modes of negative degree (\cref{lem:L1}), so it
kills $m$. The map $x\otimes\alpha\mapsto[x]\otimes\alpha$ from $M^{\mathrm{alg}}$ to
$\Phi^L_\cU(A(V))$ is well defined: for $\beta\in\cU_0$ this is clear, and for
$\beta\in\cU_k$ with $k<0$, $\beta\alpha=0$ and $x\beta\in N^1\cU$, since $\mathcal N^1_k=U(\fb^f)_k$ gives
$\cU_k\subseteq N^1\cU$, a left ideal. It is $\cU$-linear, hence
commutes with the modes, hence is $\fL_Q$-linear, and it is onto. Composing with
$\Phi^L_\cU(A(V))\cong\Mm$ (\cref{prop:verma}(c) and \cref{lem:inst-log}(c)) gives an $\fL_Q$-map
$M^{\mathrm{alg}}\to\Mm$ with $m\mapsto\bar v$, and \cref{lem:closure-invisible}, applied to
$(M^{\mathrm{alg}},m)$, gives the remaining assertions.
\end{proof}

\begin{remark}
\label{rem:AV-literature}
Zhu's algebra $A(V)$ is due to Zhu \cite[Def.~2.1.2, Thm.~2.1.1]{Zhu}. \Cref{prop:verma}(b)
presents $A(V)$ as the degree-zero part of the completed algebra $\cU$ modulo the closure of the
left ideal generated by the elements of negative degree. Frenkel and Zhu build their completed
algebra of modes from the free algebra on symbols $a(n)$. Their version of this presentation uses
the left ideal in place of its closure \cite[\S1.4]{FZ}. For $V$ with weights bounded below, Xiao
He gives an analogous presentation for the degreewise completion of the enveloping algebra of the
Lie algebra of modes modulo the vacuum, Virasoro and Jacobi relations
\cite[Def.~2.2, Cor.~3.3]{He}. For the completion $\cU$, with the
closure, and for $\Z$-graded vertex algebras with negative weights allowed, the presentation is
\cite[Prop.~2.7]{BFOY}, the case $n=0$ of their presentation of the higher Zhu algebras. Nagatomo and Tsuchiya prove the presentation
$A(V)\cong F^0U(V)/\bigl(\overline{U(V)F^1U(V)}\cap F^0U(V)\bigr)$, where $U(V)$ is their current
algebra, $F^\bullet$ its filtration and the bar denotes the closure in $U(V)$ \cite[\S3.3, App.~A.2, Thm.~A.2.11]{NT}. Their proof takes place in
the configuration of \cref{sec:injectivity}. Here \cref{prop:verma}(b) is proved through coinvariants on $\PP^1$. Barron, Fasquel, Orosz Hunziker, and Yamskulna
define Zhu's algebra, the completions and induced modules of \cite{DGK2} and the mode
transition algebra for $\Z$-graded vertex algebras with negative weights allowed
\cite[Def.~2.1, \S\S2.2--2.5]{BFOY}.
\end{remark}

\subsection{Zhu's algebra and the degree-zero part of \texorpdfstring{$\Mwk_{L_{\mathrm{node}}}$}{M\_\{Lnode\}}}

In this subsection and the next we identify $\Mwk_{L_{\mathrm{node}}}$ with the mode transition algebra.

Fix coordinates $t_\pm$ at $Q_\pm$ and write $o(a)$ at $Q_\pm$ in them.
Regard $\Mm=\Mwk_{L_{<0}}$ at $Q_+$ and at $Q_-$; in $\Mm\otimes\Mm$ the first
factor sits at $Q_+$. Grade $\Mm$ by \cref{prop:K1} in $t_+$ and in $t_-$, and $\Mm\otimes\Mm$ by
bidegree. For $a\in V$ let
\[
 g_a=o(a)\bar v\otimes\bar v-\bar v\otimes o(\Theta a)\bar v\in \Mm\otimes\Mm,
\]
and let $S\subseteq\Mm\otimes\Mm$ be the $\fL_{Q_+}\oplus\fL_{Q_-}$-submodule generated by the
$g_a$, $a\in V$.

\begin{lemma}
\label{prop:N3}
Let $\Qb=\{Q_+,Q_-\}$. Then $\Mwk_{L_{\mathrm{node}}}\cong(\Mm\otimes\Mm)/S$, and the
generator corresponds to the class of $\bar v\otimes\bar v$.
\end{lemma}

\begin{proof}
By \cref{prop:U}(c),(d) with $L_{<0}(Q_+)\oplus L_{<0}(Q_-)\subseteq L_{\mathrm{node}}$ (\cref{prop:N2}),
$\Mwk_{L_{\mathrm{node}}}\cong(\Mm\otimes\Mm)/\langle L_{\mathrm{node}}(\bar v\otimes\bar v)\rangle$.
By \cref{rem:Anode}, $L_{\mathrm{node}}$ is spanned by $L_{<0}(Q_+)\oplus L_{<0}(Q_-)$, which kills
$\bar v\otimes\bar v$, and the pairs $(o(a),-o(\Theta a))$, which send $\bar v\otimes\bar v$ to $g_a$;
so $L_{\mathrm{node}}(\bar v\otimes\bar v)$ is the span of the $g_a$, and the submodule it generates
is $S$.
\end{proof}

Give $A(V)$ the algebra structure of \cref{thm:zhu-assoc}, let $I\subseteq A(V)^{\otimes2}$ be the
left ideal generated by the $[a]\otimes1-1\otimes[\Theta a]$, $a\in V$, and put
$E_0=A(V)^{\otimes2}/I$.

\begin{lemma}
\label{prop:node00}
Let $\Qb=\{Q_+,Q_-\}$ with coordinates $t_\pm$, and let $\zeta:A(V)\to(\Mm)_0$ be the isomorphism of \cref{thm:injectivity} at $(Q_\pm,t_\pm)$.
Then the bigrading of $\Mm\otimes\Mm$ induces a bigrading of the quotient
$(\Mm\otimes\Mm)/S\cong\Mwk_{L_{\mathrm{node}}}$ of \cref{prop:N3}, and
$\zeta\otimes\zeta$ induces
\[
 \bigl(\Mwk_{L_{\mathrm{node}}}\bigr)_{(0,0)}\cong E_0.
\]
\end{lemma}

The
results of \cref{lem:Lle0,prop:N0} and \cref{sec:log-module} apply at $(Q_+,t_+)$ and at $(Q_-,t_-)$ by
\cref{lem:K-indep}.

\begin{proof}
\emph{Bigrading.} Each $\fL_{Q_\pm}$ acts on one factor and the two commute,
so $S$ is spanned by vectors $u_+u_-g_a$ with $u_\pm$ words at $Q_\pm$, which by
\cref{prop:K1}(c),(d) may be taken to be words in homogeneous polynomial
elements. As $\bar v,o(a)\bar v,o(\Theta a)\bar v\in(\Mm)_0$, the vector
$u_+u_-g_a=u_+o(a)\bar v\otimes u_-\bar v-u_+\bar v\otimes u_-o(\Theta a)\bar v$
is bihomogeneous of bidegree $(\deg u_+,\deg u_-)$. So $S$ is bigraded, hence so is
$\Mwk_{L_{\mathrm{node}}}\cong(\Mm\otimes\Mm)/S$ (\cref{prop:N3}), and
$S_{(0,0)}$ is spanned by the $u_+u_-g_a$ with $\deg u_\pm=0$.

\emph{Degree-zero words.} $(\Mm)_0\subseteq\Omega(\Mm)$, since modes $a_{(n)}$ with
$n\ge\wt a$ have negative degree (\cref{prop:K1}(d), for any signs of
weights). We show by induction on the length that a degree-zero word $u$ in homogeneous polynomial
elements acts on $(\Mm)_0$ as an element of $\operatorname{span}\{o(b_1)\cdots o(b_r)\}$. The empty
word is $\id=o(\vac)$. If all letters have degree $0$, each is a finite sum of $o(b)$'s. Otherwise
some letter has negative degree. Move it to the right end one swap at a time. Each swap changes the
word by shorter degree-zero words since each commutator is a homogeneous polynomial element by
\eqref{eq:bk}. The resulting word ends in a letter of negative degree and hence kills $(\Mm)_0$. On $x\in(\Mm)_0$, \cref{prop:K5} gives
$o(b_1)\cdots o(b_r)x=o(b_1*(b_2*\cdots*b_r))x$.

\emph{Identification.} Hence, as $g_a\in(\Mm)_0\otimes(\Mm)_0$ and each
$(o(b)\otimes o(c))g_a$ lies in $S$,
$S_{(0,0)}=\operatorname{span}\{(o(b)\otimes o(c))g_a:a,b,c\in V\}$, inside
$(\Mm\otimes\Mm)_{(0,0)}=(\Mm)_0\otimes(\Mm)_0$. By \cref{thm:injectivity} and
\cref{cor:top-module} at $(Q_\pm,t_\pm)$ (\cref{lem:K-indep}),
$\zeta\otimes\zeta:A(V)^{\otimes2}\to(\Mm)_0\otimes(\Mm)_0$ is an isomorphism of
left $A(V)^{\otimes2}$-modules, and since $\zeta[\vac]=\bar v$ it sends
$[a]\otimes1-1\otimes[\Theta a]$ to $g_a$. So $S_{(0,0)}$ is the image of $I$.
\end{proof}

Let $\theta$ be the anti-involution of $A(V)$ of \cref{thm:T}, and let $A(V)_\theta$ be $A(V)$ as a
left $A(V)^{\otimes2}$-module with $(b\otimes c)\cdot x=b*x*\theta(c)$.

\begin{lemma}
\label{thm:N5}
The map $c\mapsto[c\otimes1]$ is an isomorphism of left $A(V)^{\otimes2}$-modules from $A(V)_\theta$
onto $E_0$.
\end{lemma}

\begin{proof}
Since $\theta[b]=[\Theta b]$, we have
$\theta[\Theta a]=[\Theta^2a]=[a]$ for $a\in V$ (\cref{lem:vartheta-inv}(b)). The
map $\mu:A(V)^{\otimes2}\to A(V)_\theta$, $b\otimes c\mapsto b*\theta(c)$, is a map of
left $A(V)^{\otimes2}$-modules because $\theta$ is an anti-homomorphism, and it
kills the generators of $I$: $\mu([a]\otimes1-1\otimes[\Theta a])=[a]-\theta[\Theta a]=0$.
So it factors through $E_0$, and $\mu(c\otimes1)=c$ since $\theta(1)=1$. Hence
$c\mapsto[c\otimes1]$ is injective. It is onto: the map $a\mapsto[\Theta a]$ is onto $A(V)$
(\cref{lem:vartheta-inv}(b)), and
$c\otimes[\Theta a]=(c\otimes1)(1\otimes[\Theta a])\equiv(c*[a])\otimes1$ modulo $I$, since
$(c\otimes1)([a]\otimes1-1\otimes[\Theta a])\in I$; as the elements $c\otimes[\Theta a]$ span
$A(V)^{\otimes2}$, every element of $E_0$ is the class of some $c\otimes1$. Its inverse is the map
$E_0\to A(V)_\theta$ induced by $\mu$, which is $A(V)^{\otimes2}$-linear.
\end{proof}

\subsection{The cyclic module at a node is the mode transition algebra}
\label{sec:mta}

Write $o^\pm(a)$ and $\Omega_\pm$ for $o(a)$ and $\Omega$ at $Q_\pm$, in $t_\pm$.
For $W\in\Gen_{\Qb}$ put
$\Omega^{(2)}(W)=\Omega_+(W)\cap\Omega_-(W)=W^{L_{<0}(Q_+)\oplus L_{<0}(Q_-)}$.

\begin{definition}[{\cite[Def.~11.3.1]{DGK1}}, {\cite[Def.~3.2.1]{DGK2}}]
\label{def:MTA}
Let $A(V)_\theta$ be the left $A(V)^{\otimes2}$-module of \cref{thm:N5}, and let $A(V)^{\otimes2}$ act on
the right of $\Mm\otimes\Mm$ by the action of \cref{lem:right-action} on each factor. The
\emph{mode transition algebra} is defined to be the $\fL_{Q_+}\oplus\fL_{Q_-}$-module
\[
 \fA=(\Mm\otimes\Mm)\otimes_{A(V)^{\otimes2}}A(V)_\theta,
\]
with $\fL_{Q_\pm}$ acting on the corresponding factor $\Mm$.
\end{definition}

With a copy at each point of the completed algebra $\cU$ of \cref{def:cU}, built in $t_\pm$, the
mode transition algebra is realized as
\[
 \fA_\cU=(Y_\cU\otimes Y_\cU)\otimes_{\cU_0\otimes\cU_0}A(V)_\theta,
\]
where $\cU_0$ acts on $A(V)$ through $A_0(\cU)\cong A(V)$: by \cref{prop:verma}(a),(b), the
isomorphism $\Mm\cong Y_\cU$ at each point induces an isomorphism $\fA\cong\fA_\cU$ of
$\fL_{Q_+}\oplus\fL_{Q_-}$-modules, with $[\bar v\otimes\bar v\otimes c]\mapsto[y_0\otimes y_0\otimes c]$.

Damiolini and the authors write the mode transition algebra as $\Phi(A(V))$
\cite[Def.~11.3.1]{DGK1}. Let $U(V)$ be the current algebra of Nagatomo and Tsuchiya, which
generalizes the completed universal enveloping algebra of Frenkel and Zhu. To define $\Phi$, we
regard an $A(V)$-bimodule $E$ as a left $A(V)^{\otimes2}$-module by
$(a\otimes b)\cdot e=a\,e\,\theta(b)$. The induced module over the completed algebra is
$\Phi(E)=U(V)^{\otimes2}\otimes_{U(V)^{\otimes2}_{\le0}}E$. To form the corresponding module
$\fA_\cU$ over $\cU$ we induce through the quotient $Y_\cU$ as in \cref{def:cU}. Damiolini and the authors also write the mode transition algebra as a bimodule, with a left induced
module at one point and a right induced module at the other, define its associative product
(which explains the name) in that form, and identify it with $\Phi(A(V))$
\cite[\S3, Def.~3.2.1, Lemma~3.4.5]{DGK2}; only its module structure is used here.

\begin{proposition}
\label{thm:node}
Let $\Qb=\{Q_+,Q_-\}$, with formal coordinates $t_\pm$.
\begin{enumerate}[label=\textup{(\alph*)}]
\item There is a unique $\fL_{Q_+}\oplus\fL_{Q_-}$-isomorphism
  \[
   \Mwk_{L_{\mathrm{node}}}\xrightarrow{\ \sim\ }\fA\cong\fA_\cU,\qquad
   \bar v_{L_{\mathrm{node}}}\mapsto[\bar v\otimes\bar v\otimes1]\mapsto[y_0\otimes y_0\otimes1],
  \]
  and it sends $o^+(b)\,o^-(c)\,\bar v_{L_{\mathrm{node}}}$ to $[y_0\otimes y_0\otimes[b]\,\theta[c]]$.
\item The map $c\mapsto[y_0\otimes y_0\otimes c]$ from $A(V)$ to $\fA_\cU$ is injective, and its image
  corresponds under (a) to the bidegree-$(0,0)$ part of $\Mwk_{L_{\mathrm{node}}}$.
\item The isotropy hull $\bar L_{\mathrm{node}}$ of $L_{\mathrm{node}}$ corresponds under
  \cref{prop:GC}(e) to the mode transition algebra: there is a unique isomorphism of pointed
  modules $\bM(\bar L_{\mathrm{node}})\cong(\fA_\cU,[y_0\otimes y_0\otimes1])$, and
  $\Ann([y_0\otimes y_0\otimes1])=\bar L_{\mathrm{node}}$. For $W\in\Gen_{\Qb}$,
  $f\mapsto f[y_0\otimes y_0\otimes1]$ is a bijection from $\Hom(\fA_\cU,W)$ onto
  $W^{L_{\mathrm{node}}}$, the space of
  $w\in\Omega^{(2)}(W)$ with $o^+(a)w-o^-(\Theta a)w=0$ for all $a\in V$.
\end{enumerate}
\end{proposition}

\begin{proof}
(a) By \cref{thm:N5}, $A(V)_\theta\cong A(V)^{\otimes2}/I$ as left
$A(V)^{\otimes2}$-modules, with $1$ corresponding to the class of $1\otimes1$ and $I$ the left ideal
defined before \cref{prop:node00}. Hence
$\fA=(\Mm\otimes\Mm)/(\Mm\otimes\Mm)\cdot I$, with $[\bar v\otimes\bar v\otimes1]$ the class of
$\bar v\otimes\bar v$. Since $I$ is generated as a left ideal by the elements
$e_a=[a]\otimes1-1\otimes[\Theta a]$, the subspace $(\Mm\otimes\Mm)\cdot I$ is the sum of the
subspaces $(\Mm\otimes\Mm)\cdot e_a$. Every element of $\Mm\otimes\Mm$ is $u(\bar v\otimes\bar v)$ for some
$u\in U(\fL_{Q_+}\oplus\fL_{Q_-})$, and by \cref{lem:right-action}
\[
 u(\bar v\otimes\bar v)\cdot e_a=u\bigl(o(a)\bar v\otimes\bar v-\bar v\otimes o(\Theta a)\bar v\bigr)=u\,g_a .
\]
So $(\Mm\otimes\Mm)\cdot I=S$, and \cref{prop:N3} gives the isomorphism; it is unique since
$\bar v_{L_{\mathrm{node}}}$ generates. It sends $o^+(b)o^-(c)\bar v_{L_{\mathrm{node}}}$ to the class of
$o(b)\bar v\otimes o(c)\bar v=(\bar v\otimes\bar v)\cdot([b]\otimes[c])$, which is
$[\bar v\otimes\bar v\otimes[b]\,\theta[c]]$.
(b) By (a) with $c=\vac$, the isomorphism of (a) sends $o^+(b)\bar v_{L_{\mathrm{node}}}$ to
$[y_0\otimes y_0\otimes[b]]$, since $o^-(\vac)=\id$ and $\theta(1)=1$. By
\cref{prop:node00,thm:N5} together, the map $c\mapsto[c\otimes1]$ from $A(V)$ onto $E_0$,
followed by the isomorphism $E_0\cong(\Mwk_{L_{\mathrm{node}}})_{(0,0)}$ induced by
$\zeta\otimes\zeta$, is an isomorphism of $A(V)$ onto the bidegree-$(0,0)$ part of
$\Mwk_{L_{\mathrm{node}}}$. It sends $[b]$ to the class of
$\zeta[b]\otimes\zeta[\vac]=o(b)\bar v\otimes\bar v$, which corresponds to
$o^+(b)\bar v_{L_{\mathrm{node}}}$ under \cref{prop:N3}. So $c\mapsto[y_0\otimes y_0\otimes c]$ is the
composite of the isomorphism $[b]\mapsto o^+(b)\bar v_{L_{\mathrm{node}}}$ with that of (a); in
particular it is injective, with the stated image.
(c) By (a), \cref{prop:GC}(a),(d) and \cref{def:closure},
$\bM(L_{\mathrm{node}})\cong\bM(\bar L_{\mathrm{node}})\cong(\fA_\cU,[y_0\otimes y_0\otimes1])$ and
$\Ann(\bar v_{L_{\mathrm{node}}})=\bar L_{\mathrm{node}}$; the bijection is \cref{prop:U}(a). By \cref{rem:Anode},
$L_{\mathrm{node}}$ is spanned by $L_{<0}(Q_+)\oplus L_{<0}(Q_-)$ and the pairs
$(o(a),-o(\Theta a))$, which gives the description of $W^{L_{\mathrm{node}}}$.
\end{proof}

For $W\in\Gen_{\Qb}$, $W^{L_{\mathrm{node}}}=W^{\bar L_{\mathrm{node}}}$, as in the paragraph after
\cref{lem:inst-log}: a vector killed by $L_{\mathrm{node}}$ is the image of
$\bar v_{L_{\mathrm{node}}}$ under a map out of $\Mwk_{L_{\mathrm{node}}}$ (\cref{prop:U}(a)), so it is
killed by $\Ann(\bar v_{L_{\mathrm{node}}})$, which is $\bar L_{\mathrm{node}}$ by definition.

The mode transition algebra is also written as an algebraic induced module
over two copies of a completed algebra of modes. Let $\cU$ be built in $t_\pm$ at $Q_\pm$, let
$\cU_{\le0}\otimes\cU_{\le0}$ act on $A(V)_\theta$ through the quotient map
$\cU_0\to A_0(\cU)\cong A(V)$ of \cref{prop:verma}(b) on each factor of $\cU_0\otimes\cU_0$, and
by $0$ on $\cU_k\otimes\cU_l$ for $(k,l)\ne(0,0)$, and put
\[
 Z^{\mathrm{alg}}=(\cU\otimes\cU)\otimes_{\cU_{\le0}\otimes\cU_{\le0}}A(V)_\theta,\qquad z=1\otimes1\otimes1.
\]

\begin{lemma}
\label{lem:alg-induced-two}
With the modes at $Q_+$ and $Q_-$ acting on the first and second factor, $Z^{\mathrm{alg}}$ is a
smooth $\fL_{Q_+}\oplus\fL_{Q_-}$-module, and
$L_{\mathrm{node}}\subseteq\Ann(z)\subseteq\bar L_{\mathrm{node}}$. The pointed module corresponding
to $\Ann(z)$ is $\bM(L_{\mathrm{node}})$. In the setting of \cref{thm:A} with
$\Qb=\{Q_+,Q_-\}$, the quotient map
$\coinv{\Wb}{\fh_{L_{\mathrm{node}}}}\to\coinv{\Wb}{\fh_{\Ann(z)}}$ is an isomorphism for every
$\Wb\in\Gen_{\Pb}$.
\end{lemma}

\begin{proof}
As in the proof of \cref{lem:alg-induced}, the action on $A(V)_\theta$ is well defined, and
$Z^{\mathrm{alg}}$ is bigraded with no vectors of negative degree in either factor: for
$x\in\cU_k$ with $k<0$, $(x\otimes x')\otimes\alpha=(1\otimes x')\otimes(x\otimes1)\alpha=0$, and
likewise in the second factor. So the modes at $Q_\pm$ satisfy truncation; they satisfy the two identities of
\cref{thm:lie}, as in the proof of \cref{lem:alg-induced}; and by
\cref{thm:lie} they make $Z^{\mathrm{alg}}$ a smooth module over each $\fL_{Q_\pm}$, the two
actions commuting, on which $L_{<0}(Q_+)\oplus L_{<0}(Q_-)$ kills $z$. The pair
$(o(a),-o(\Theta a))$ sends $z$ to
$1\otimes1\otimes([a]-\theta[\Theta a])=0$, since $\theta[\Theta a]=[\Theta^2a]=[a]$
(\cref{thm:T,lem:vartheta-inv}). So $L_{\mathrm{node}}$
kills $z$ (\cref{rem:Anode}). The map $x\otimes x'\otimes\alpha\mapsto[[x]\otimes[x']\otimes\alpha]$
from $Z^{\mathrm{alg}}$ to $\fA_\cU$ is well defined, since
$\cU_k\subseteq N^1\cU$ for $k<0$; it is $\cU\otimes\cU$-linear, hence
$\fL_{Q_+}\oplus\fL_{Q_-}$-linear, and onto. Composing with the inverse of the isomorphism of
\cref{thm:node}(a) gives a map $Z^{\mathrm{alg}}\to\Mwk_{L_{\mathrm{node}}}$ with
$z\mapsto\bar v_{L_{\mathrm{node}}}$, and \cref{lem:closure-invisible}, applied to
$(Z^{\mathrm{alg}},z)$, gives the remaining assertions.
\end{proof}

As a module,
$\fA_\cU$ corresponds to the module $\bar Z$ of \cite[\S6.1]{DGT2}, an algebraic induced module
of this kind over the algebra of modes used there (\cref{rem:node-DGT-mta}(g)), and
$\bar Z=\Phi(A(V))$ \cite[Rem.~11.3.4]{DGK1}.

\begin{remark}
\label{rem:node-DGT-mta}
Continuing \cref{rem:node-DGT}, with the same conventions:
\begin{enumerate}[label=\textup{(\alph*)},leftmargin=2em,start=7]
\item \emph{Modules.} $\Mm\otimes\Mm\cong\Mwk_{L_{<0}(Q_+)\oplus L_{<0}(Q_-)}$
  corresponds to $Z=M(A(V))^{\otimes2}$ (\S6.1), with $M(A(V))$ read as
  $\Phi^L_\cU(A(V))$ (\cref{cor:DGT2}; by \cref{lem:alg-induced}, the algebraic induced module over $\cU$
  has the same corresponding cyclic module). The vectors $g_a$ of \cref{prop:N3} are, up to
  sign, their vectors (42) with $B=a$ (proof of Thm.~7.0.1, Step~3(b)), so
  the submodule $S$ of \cref{prop:N3} corresponds to the submodule generated
  by their gluing vectors. The isomorphism $\Mwk_{L_{\mathrm{node}}}\cong\fA_\cU$
  corresponds to $\bar Z$ (\S6.1), whose twist $(a\otimes b)c=a\,c\,(-\vartheta(b))$
  is that of $A(V)_\theta$, since $-\vartheta=\theta$ on $A(V)$ (\cref{thm:T}).
\item \emph{Theorems.} The isomorphism
  $\coinv{\Wb}{C_0\setminus\Pb}\cong\coinv{\Wb\otimes\fA_\cU}{\gPQ}$ of \cref{cor:nodes}
  corresponds to the bottom map $f$ of the diagram in the proof of
  Thm.~7.0.1, which they prove to be an isomorphism under the hypotheses of that
  theorem; the top map $h$ is the map of Prop.~6.2.1, to which the case $n=2$ of
  \cref{thm:log} corresponds (\cref{cor:DGT2}).
\end{enumerate}
\end{remark}

\begingroup
\raggedright\small
\providecommand{\bysame}{\leavevmode\hbox to3em{\hrulefill}\thinspace}
\providecommand{\MR}{\relax\ifhmode\unskip\space\fi MR }
\providecommand{\MRhref}[2]{%
  \href{http://www.ams.org/mathscinet-getitem?mr=#1}{#2}
}
\providecommand{\href}[2]{#2}

 \endgroup
\bigskip
\begingroup
\small\raggedright\parindent=0pt
(A.~Gibney) Department of Mathematics, University of Pennsylvania,
David Rittenhouse Laboratory, 209 South 33rd Street, Philadelphia, PA~19104-6395, USA\par
\emph{Email address:} \href{mailto:agibney@math.upenn.edu}{\texttt{agibney@math.upenn.edu}}\par
\medskip
(D.~Krashen) Department of Mathematics, University of Pennsylvania,
David Rittenhouse Laboratory, 209 South 33rd Street, Philadelphia, PA~19104-6395, USA\par
\emph{Email address:} \href{mailto:dkrashen@math.upenn.edu}{\texttt{dkrashen@math.upenn.edu}}\par
\endgroup
\end{document}